\documentclass[10pt,a4paper]{article}
\usepackage[utf8]{inputenc}
\usepackage{amsmath,amssymb,amsthm,mathtools,microtype,enumitem}
\usepackage{mathrsfs,needspace}
\usepackage[margin=1in]{geometry}
\usepackage{tcolorbox}
\tcbuselibrary{skins,breakable}
\tcbset{
    theorembox/.style={
        colback=white!95!gray,
        colframe=black,
        boxrule=0.5pt,
        left=5pt,
        right=5pt,
        top=3pt,
        bottom=3pt,
        before skip=1\baselineskip,
        after skip=1\baselineskip,
        sharp corners,
        enhanced,
        breakable=false
    }
}
\usepackage[sort,nocompress]{cite}
\usepackage{hyperref}
\usepackage[sort,capitalise,noabbrev,nameinlink]{cleveref}
\usepackage{mleftright}
\mleftright

\ExplSyntaxOn

\bool_new:N \g_debug_colors_bool
\bool_gset_false:N \g_debug_colors_bool
\bool_new:N \g_debug_logs_bool

\seq_new:N \g_cflist_loaded
\seq_new:N \g_cflist_pending
\NewDocumentCommand{\cfref}{m}{\cref{#1}}

\NewDocumentCommand{\cfadd} { m } {
  \seq_if_in:NnF \g_cflist_loaded { #1 } {
    \seq_if_in:NnF \g_cflist_pending { #1 } {
      \seq_gput_right:Nn \g_cflist_pending { #1 }
    }
  }
}

\NewDocumentCommand{\cfconsiderloaded} { m } {
  \seq_gput_right:Nn \g_cflist_loaded {#1}
}

\NewDocumentCommand{\cfremove} { m } {
  \seq_gremove_all:Nn \g_cflist_pending { #1 }
}

\NewDocumentCommand{\cfload} { o } {
  \seq_if_empty:NTF \g_cflist_pending {
    \IfValueTF{#1}{\ignorespaces}{\unskip}
  } {
    (cf.\ \cfref{\seq_use:Nn \g_cflist_pending {,}})\IfValueTF{#1}{#1~}{\unskip}
    \seq_gconcat:NNN \g_cflist_loaded \g_cflist_loaded \g_cflist_pending
    \seq_gclear:N \g_cflist_pending
    \IfValueT{#1}{\ignorespaces}
  }
}

\NewDocumentCommand{\cfclear} {} {
  \seq_gclear:N \g_cflist_loaded
  \seq_gclear:N \g_cflist_pending
}

\NewDocumentCommand{\cfout} { o } {
  \seq_if_empty:NTF \g_cflist_pending {\unskip\IfValueT{#1}{\ignorespaces}} {
    (cf.\ \cfref{\seq_use:Nn \g_cflist_pending {,}})\IfValueTF{#1}{#1~}{\unskip}
    \seq_gclear:N \g_cflist_pending
    \IfValueT{#1}{\ignorespaces}
  }
}

\NewDocumentCommand{\ifnocf} { m } {
  \seq_if_empty:NT \g_cflist_pending { #1 }
}

\ExplSyntaxOff

\ExplSyntaxOn

\bool_new:N \g_noteobserve

\NewDocumentCommand{\setnote}{}{
  \bool_gset_true:N \g_noteobserve
}

\NewDocumentCommand{\setobserve}{}{
  \bool_gset_false:N \g_noteobserve
}

\NewDocumentCommand{\nobs}{ o }{
  \IfValueT{#1}{
    \str_if_eq:noTF {note} {#1} {
      \bool_gset_true:N \g_noteobserve
    } {
      \str_if_eq:noTF {Note} {#1} {
        \bool_gset_true:N \g_noteobserve
      } {
        \bool_gset_false:N \g_noteobserve
      }
    }
  }
  \bool_if:nTF { \g_noteobserve } {
    \bool_gset_false:N \g_noteobserve
    note
  } {
    \bool_gset_true:N \g_noteobserve
    observe
  }
  \IfValueF{#1}{~}
}

\NewDocumentCommand{\Nobs}{ o }{
  \IfValueT{#1}{
    \str_if_eq:noTF {note} {#1} {
      \bool_gset_true:N \g_noteobserve
    } {
      \str_if_eq:noTF {Note} {#1} {
        \bool_gset_true:N \g_noteobserve
      } {
        \bool_gset_false:N \g_noteobserve
      }
    }
  }
  \bool_if:nTF { \g_noteobserve } {
    \bool_gset_false:N \g_noteobserve
    Note
  } {
    \bool_gset_true:N \g_noteobserve
    Observe
  }
  \IfValueF{#1}{~}
}

\ExplSyntaxOff

\ExplSyntaxOn

\bool_new:N \g_hencetherefore

\NewDocumentCommand{\hence}{ o }{
  \IfValueT{#1}{
    \str_if_eq:noTF {hence} {#1} {
      \bool_gset_true:N \g_hencetherefore
    } {
      \str_if_eq:noTF {Hence} {#1} {
        \bool_gset_true:N \g_hencetherefore
      } {
        \bool_gset_false:N \g_hencetherefore
      }
    }
  }
  \bool_if:nTF { \g_hencetherefore } {
    \bool_gset_false:N \g_hencetherefore
    hence
  } {
    \bool_gset_true:N \g_hencetherefore
    therefore
  }
  \IfValueF{#1}{~}
}

\NewDocumentCommand{\Hence}{ o }{
  \IfValueT{#1}{
    \str_if_eq:noTF {hence} {#1} {
      \bool_gset_true:N \g_hencetherefore
    } {
      \str_if_eq:noTF {Hence} {#1} {
        \bool_gset_true:N \g_hencetherefore
      } {
        \bool_gset_false:N \g_hencetherefore
      }
    }
  }
  \bool_if:nTF { \g_hencetherefore } {
    \bool_gset_false:N \g_hencetherefore
    Hence,~we~obtain
  } {
    \bool_gset_true:N \g_hencetherefore
    Therefore,~we~obtain
  }
  \IfValueF{#1}{~}
}

\ExplSyntaxOff

\ExplSyntaxOn

\int_new:N \g_furthermore

\NewDocumentCommand{\Moreover}{ o o }{
  \IfValueT{#1}{
    \str_case:nn {#1} {
      {Next} {\int_gset:Nn {\g_furthermore} {0}}
      {Furthermore} {\int_gset:Nn {\g_furthermore} {1}}
      {Moreover} {\int_gset:Nn {\g_furthermore} {2}}
      {In~addition} {\int_gset:Nn {\g_furthermore} {3}}
      {note} {\bool_gset_true:N \g_noteobserve}
      {observe} {\bool_gset_false:N \g_noteobserve}
    }
    \IfValueT{#2}{
      \str_case:nn {#2} {
        {Next} {\int_gset:Nn {\g_furthermore} {0}}
        {Furthermore} {\int_gset:Nn {\g_furthermore} {1}}
        {Moreover} {\int_gset:Nn {\g_furthermore} {2}}
        {In~addition} {\int_gset:Nn {\g_furthermore} {3}}
        {note} {\bool_gset_true:N \g_noteobserve}
        {observe} {\bool_gset_false:N \g_noteobserve}
      }
    }
  }
  \int_case:nn { \int_mod:nn {\g_furthermore} {4} } {
    { 0 } { Next~\nobs that}
    { 1 } { Furthermore,~\nobs that}
    { 2 } { Moreover,~\nobs that}
    { 3 } { In~addition,~\nobs that}
  }
  \int_incr:N \g_furthermore
  \peek_charcode:NTF , {  } { ~ }
}

\ExplSyntaxOff

\ExplSyntaxOn

\seq_const_from_clist:Nn \g_prove_mru {
  establish,
  demonstrate,
  prove,
  show,
  imply,
  ensure
}

\prop_new:N \l__verbs
\prop_put:Nnn \l__verbs {show} {shows}
\prop_put:Nnn \l__verbs {imply} {implies}
\prop_put:Nnn \l__verbs {demonstrate} {demonstrates}
\prop_put:Nnn \l__verbs {prove} {proves}
\prop_put:Nnn \l__verbs {establish} {establishes}
\prop_put:Nnn \l__verbs {ensure} {ensures}
\prop_put:Nnn \l__verbs {assure} {assures}

\tl_new:N \g_wordtmp
\seq_new:N \l_mytmps

\cs_generate_variant:Nn \str_if_in:nnTF { nVTF }
\cs_generate_variant:Nn \str_if_in:nnTF { xVTF }

\NewDocumentCommand{\prove}{ o }{
  \IfValueTF{#1}{
    \seq_clear:N \l_mytmps
    \seq_map_inline:Nn \g_prove_mru {
      \str_if_eq:nnTF {##1} {ensure} {
        \str_set:Nn \l_temps {n}
      } {
        \str_set:Nx \l_temps {\str_head_ignore_spaces:n {##1}}
      }
      \str_if_in:xVTF {#1} \l_temps {
        \seq_put_right:Nn \l_mytmps {##1}
      } { }
    }
    \seq_get_right:NN \l_mytmps \g_wordtmp
  } {
    \seq_get_right:NN \g_prove_mru \g_wordtmp
  }
  \tl_use:N \g_wordtmp
  \IfValueTF{#1}{}{~}
  \seq_gput_left:NV \g_prove_mru \g_wordtmp
  \seq_gremove_duplicates:N \g_prove_mru
}

\NewDocumentCommand{\proves}{ o }{
  \IfValueTF{#1}{
    \seq_clear:N \l_mytmps
    \seq_map_inline:Nn \g_prove_mru {
      \str_if_eq:nnTF {##1} {ensure} {
        \str_set:Nn \l_temps {n}
      } {
        \str_set:Nx \l_temps {\str_head_ignore_spaces:n {##1}}
      }
      \str_if_in:xVTF {#1} \l_temps {
        \seq_put_right:Nn \l_mytmps {##1}
      } { }
    }
    \seq_get_right:NN \l_mytmps \g_wordtmp
  } {
    \seq_get_right:NN \g_prove_mru \g_wordtmp
  }
  \str_set:NV \l_tmpa_str \g_wordtmp
  \prop_get:NVN \l__verbs \l_tmpa_str \l_tmpa_tl
  \tl_use:N \l_tmpa_tl
  \IfValueTF{#1}{}{~}
  \seq_gput_left:NV \g_prove_mru \g_wordtmp
  \seq_gremove_duplicates:N \g_prove_mru
}

\ExplSyntaxOff

\ExplSyntaxOn

\newcommand{\llabel}[1]{\savelabel{#1}\label{\loc.#1}\ignorespaces}

\clist_new:N \l_localreflist
\clist_new:N \l_reflist

\NewDocumentCommand{\lref} { m } {
  \clist_set:No \l_localreflist {#1}
  \clist_clear:N \l_reflist
  \clist_map_inline:Nn \l_localreflist { \clist_put_right:Nn \l_reflist {\loc.##1} }
  \cref{\l_reflist}
}

\NewDocumentCommand{\Lref} { m } {
  \clist_set:No \l_localreflist {#1}
  \clist_clear:N \l_reflist
  \clist_map_inline:Nn \l_localreflist { \clist_put_right:Nn \l_reflist {\loc.##1} }
  \Cref{\l_reflist}
}

\NewDocumentCommand{\itref}{ m m }{
  \clist_set:No \l_localreflist {#2}
  \clist_clear:N \l_reflist
  \clist_map_inline:Nn \l_localreflist { \clist_put_right:Nn \l_reflist {#1.##1} }
  \cref{\l_reflist}~in~\cref{#1}
}

\ExplSyntaxOff

\ExplSyntaxOn

\seq_new:N \l_enum_seq
\int_new:N \l_num_items

\bool_new:N \g_commaused_bool

\providecommand{\comma}{}

\cs_new:Nn \enum_it:nn {
  \int_case:nnF {\l_num_items - #1} {
    {0} {
      \renewcommand{\comma}{}
      #2\space
    }
    {1} {
      \bool_gset_false:N \g_commaused_bool
      \renewcommand{\comma}{,~\bool_gset_true:N \g_commaused_bool}
      #2
      \bool_if:NTF \g_commaused_bool {} {,~}
      and~
    }
  } {
    \bool_gset_false:N \g_commaused_bool
    \renewcommand{\comma}{,~\bool_gset_true:N \g_commaused_bool}
    #2
    \bool_if:NTF \g_commaused_bool {} {,~}
  }
}

\cs_new:Nn \enum_it_U:nn {
  \int_case:nnF {\l_num_items - #1} {
    {0} {
      \renewcommand{\comma}{}
      #2
      \space
    }
    {1} {
      \bool_gset_false:N \g_commaused_bool
      \renewcommand{\comma}{,~\bool_gset_true:N \g_commaused_bool}
      #2
      \bool_if:NTF \g_commaused_bool {} {,~}
      and~
    }
  } {
    \bool_gset_false:N \g_commaused_bool
    \renewcommand{\comma}{,~\bool_gset_true:N \g_commaused_bool}
    \int_compare:nTF {#1=1} {
      \text_titlecase_first:n {#2}
    } {
      #2
    }
    \bool_if:NTF \g_commaused_bool {} {,~}
  }
}

\cs_generate_variant:Nn \tl_if_eq:nnTF {onTF}

\cs_new:Nn \enum:nnnn {
  \seq_set_split:Nnn \l_enum_seq ; {#1}
  \seq_remove_all:Nn \l_enum_seq { }
  \seq_remove_all:Nn \l_enum_seq {#2}
  \bool_if:NT \g_debug_logs_bool { \seq_log:N \l_enum_seq }
  \int_set:Nn \l_num_items {\seq_count:N \l_enum_seq}
  \bool_if:NT \g_debug_logs_bool { \int_log:N \l_num_items }
  \int_case:nnF {\l_num_items} {
    { 0 } { 0 }
    { 1 } {
      \IfBooleanTF{#4} {
        \tl_set:Nn \l_text_case_exclude_arg_tl {\cref}
        \bool_set_false:N \l_text_titlecase_check_letter_bool
        \text_titlecase_first:n {\seq_use:Nn \l_enum_seq {}}
      } {
        \seq_use:Nn \l_enum_seq {}
      }
      \space
      \tl_if_eq:onTF{#3}{-}{}{
        \bool_if:NTF \l_plural_bool {
          \prove[#3]~
        } {
          \proves[#3]~
        }
      }
    }
    { 2 } {
      \IfBooleanTF{#4} {
        \tl_set:Nn \l_text_case_exclude_arg_tl {\cref}
        \bool_set_false:N \l_text_titlecase_check_letter_bool
        \text_titlecase_first:n {\seq_item:Nn \l_enum_seq {1}}
        {} ~and~
        \seq_item:Nn \l_enum_seq {2}
      } {
        \seq_use:Nn \l_enum_seq {~and~}
      }
      \space
      \tl_if_eq:onTF{#3}{-}{}{
        \prove[#3]~
      }
    }
  } {
    \IfBooleanTF{#4} {
      \tl_set:Nn \l_text_case_exclude_arg_tl {\cref}
      \seq_indexed_map_function:NN \l_enum_seq \enum_it_U:nn
    } {
      \seq_indexed_map_function:NN \l_enum_seq \enum_it:nn
    }
    \tl_if_eq:onTF{#3}{-}{}{
      \prove[#3]~
    }
  }
}

\cs_generate_variant:Nn \enum:nnnn {nxnn}
\cs_generate_variant:Nn \enum:nnnn {nxxn}

\NewDocumentCommand{\enum}{O{} m O{-} s}{
  \IfBooleanTF{#4}{
    \enum:nxnn {#2} {#1} {sindep} \BooleanFalse
  } {
    \enum:nxxn {#2} {#1} {#3} \BooleanFalse
  }
}

\ExplSyntaxOff

\ExplSyntaxOn

\NewDocumentCommand{\dott}{}{\ifnocf{.}\space}

\bool_new:N \g_arg_start_bool
\bool_gset_true:N \g_arg_start_bool

\NewDocumentCommand{\startnewargseq}{}{\bool_gset_true:N \g_arg_start_bool \tl_set:Nn \g_label_tl {}}

\cs_generate_variant:Nn \seq_if_in:NnTF {NxTF}
\cs_generate_variant:Nn \seq_remove_all:Nn {Nx}

\int_new:N \l_random_int

\cs_generate_variant:Nn \tl_if_head_eq_catcode:nNTF {oNTF}
\cs_generate_variant:Nn \tl_if_head_eq_catcode:nNTF {VNTF}

\cs_generate_variant:Nn \tl_if_head_eq_catcode:nNTF {eNTF}
\cs_generate_variant:Nn \tl_log:n {o}
\cs_generate_variant:Nn \tl_log:n {f}
\cs_generate_variant:Nn \tl_log:n {x}
\cs_generate_variant:Nn \tl_log:n {e}

\cs_generate_variant:Nn \tl_if_in:nnTF {onTF}
\cs_generate_variant:Nn \tl_if_in:nnTF {nVTF}
\cs_generate_variant:Nn \tl_if_in:NnTF {NeTF}

\cs_generate_variant:Nn \tl_if_head_eq_meaning:nNTF {VNTF}

\seq_const_from_clist:Nn \g_arg_mru_this {
  Ahpr,
  Tapr,
  Ctapr,
  H
}

\seq_const_from_clist:Nn \g_arg_mru_nothis {
  Ia,
  Nwc,
  N,
  Itns,
  Fm,
  Itnswc,
  Mo
}

\seq_new:N \l_arg_seq
\tl_new:N \l_cons_tl
\tl_new:N \l_dummy_tl
\tl_new:N \l_arg_this_tl

\bool_new:N \g_debug_bool
\bool_gset_false:N \g_debug_bool

\bool_new:N \l_insidearg_bool

\bool_new:N \g_firstargletter_bool

\sys_gset_rand_seed:n {0903}

\bool_new:N \l_plural_bool
\tl_new:N \l_arg_verbs_tl

\NewDocumentCommand{\argument}{mom}{
  \mode_leave_vertical:
  \group_begin:
  \bool_if:NT \g_debug_colors_bool {
    \color{blue}
    \hypersetup{allcolors=blue}
  }
  \bool_set_false:N \l_plural_bool
  \tl_set:Nn \l_arg_verbs_tl {sindep}
  \keys_define:nn { benno/argument } {
    plural .value_forbidden:n = true,
    plural .code:n = {\bool_set_true:N \l_plural_bool},
    verbs .value_required:n = false,
    verbs .tl_set:N = \l_arg_verbs_tl,
  }
  \IfValueT{#2}{
    \keys_set:nn { benno/argument } {#2}
  }
  \bool_if:NT \g_debug_logs_bool { \bool_log:N \l_plural_bool }
  \bool_gset_true:N \l_insidearg_bool
  \seq_set_split:Nnn \l_arg_seq ; {#1}
  \seq_remove_all:Nn \l_arg_seq { }
  \bool_if:NT \g_debug_logs_bool { \seq_log:N \l_arg_seq }
  \tl_set:Nn \l_cons_tl {#3}
  \tl_trim_spaces:N \l_cons_tl
  \tl_set_eq:NN \l_arg_this_tl \g_label_tl
  \tl_gclear:N \g_label_tl
  \seq_if_in:NxTF \l_arg_seq {\lref{\l_arg_this_tl}} {
    \seq_remove_all:Nx \l_arg_seq {\lref{\l_arg_this_tl}}
    \seq_get_left:NNTF \l_arg_seq \l_dummy_tl {
      \tl_trim_spaces:N \l_dummy_tl
      \bool_gset_false:N \g_firstargletter_bool
      \tl_if_head_eq_catcode:nNTF \l_dummy_tl a {
        \bool_gset_true:N \g_firstargletter_bool
      } {
        \tl_if_head_eq_meaning:VNTF \l_dummy_tl {\cref} {
          \tl_set:Nx \l_tmpa_tl {\tl_tail:N \l_dummy_tl}
          \tl_set:Nx \l_tmpb_tl {\tl_head:N \l_tmpa_tl}
          \bool_gset_true:N \g_firstargletter_bool
          \tl_if_in:NeTF \l_tmpb_tl {lem\c_colon_str} {} {
            \tl_if_in:NeTF \l_tmpb_tl {thm\c_colon_str} {} {
              \tl_if_in:NeTF \l_tmpb_tl {prop\c_colon_str} {} {
                \tl_if_in:NeTF \l_tmpb_tl {cor\c_colon_str} {} {
                  \bool_gset_false:N \g_firstargletter_bool
                }
              }
            }
          }
        } {
        }
      }
      \bool_if:NTF \g_firstargletter_bool {
        \seq_set_eq:NN \l_tmpa_seq \g_arg_mru_this
        \seq_remove_all:Nn \l_tmpa_seq {H}
        \seq_get_right:NN \l_tmpa_seq \l_tmpa_tl
        \int_case:nnF {\seq_count:N \l_arg_seq} {
          {1} {
            \str_case:VnF {\l_tmpa_tl} {
              {Ahpr} {
                \bool_if:NT \g_debug_bool {C1.1}
                \seq_gput_left:Nn \g_arg_mru_this {Ahpr}
                \seq_gremove_duplicates:N \g_arg_mru_this
                \enum:nxnn {#1} {\lref{\l_arg_this_tl}} {-} {\BooleanTrue}
                \hence~
                \bool_if:NTF \l_plural_bool {
                  \prove[\l_arg_verbs_tl]~\ignorespaces #3
                } {
                  \proves[\l_arg_verbs_tl]~\ignorespaces #3
                }
              }
              {Tapr} {
                \bool_if:NT \g_debug_bool {C1.2}
                \seq_gput_left:Nn \g_arg_mru_this {Tapr}
                \seq_gremove_duplicates:N \g_arg_mru_this
                \enum[\lref{\l_arg_this_tl}]{
                  This;
                  #1
                }[\l_arg_verbs_tl]\ignorespaces #3
              }
              {Ctapr} {
                \bool_if:NT \g_debug_bool {C1.3}
                \seq_gput_left:Nn \g_arg_mru_this {Ctapr}
                \seq_gremove_duplicates:N \g_arg_mru_this
                Combining~
                \enum[\lref{\l_arg_this_tl}]{
                  this;
                  #1
                } \proves[\l_arg_verbs_tl]~\ignorespaces #3
              }
            } {}
          }
        } {
          \str_case:VnF {\l_tmpa_tl} {
            {Ahpr} {
              \bool_if:NT \g_debug_bool {C2.1}
              \seq_gput_left:Nn \g_arg_mru_this {Ahpr}
              \seq_gremove_duplicates:N \g_arg_mru_this
              \enum:nxnn {#1} {\lref{\l_arg_this_tl}} {-} {\BooleanTrue}
              \hence~
              \prove[\l_arg_verbs_tl]~\ignorespaces #3
            }
            {Tapr} {
              \bool_if:NT \g_debug_bool {C2.2}
              \seq_gput_left:Nn \g_arg_mru_this {Tapr}
              \seq_gremove_duplicates:N \g_arg_mru_this
              \enum[\lref{\l_arg_this_tl}]{
                This;
                #1
              }[\l_arg_verbs_tl]\ignorespaces #3
            }
            {Ctapr} {
              \int_case:nn {\int_rand:nn {0} {1}} {
                {0} {
                  \bool_if:NT \g_debug_bool {C2.3}
                  \seq_gput_left:Nn \g_arg_mru_this {Ctapr}
                  \seq_gremove_duplicates:N \g_arg_mru_this
                  Combining~
                  \enum[\lref{\l_arg_this_tl}]{
                    this;
                    #1
                  } \proves[\l_arg_verbs_tl]~\ignorespaces #3
                }
                {1} {
                  \bool_if:NT \g_debug_bool {C2.4}
                  \seq_gput_left:Nn \g_arg_mru_this {Ctapr}
                  \seq_gremove_duplicates:N \g_arg_mru_this
                  Combining~
                  \enum:nxnn {#1} {\lref{\l_arg_this_tl}} {-} {\BooleanFalse}
                  \hence~
                  \proves[\l_arg_verbs_tl]~\ignorespaces #3
                }
              }
            }
          } {}
        }
      } {
        \seq_set_eq:NN \l_tmpa_seq \g_arg_mru_this
        \seq_remove_all:Nn \l_tmpa_seq {H}
        \seq_remove_all:Nn \l_tmpa_seq {Ahpr}
        \seq_get_right:NN \l_tmpa_seq \l_tmpa_tl
        \int_case:nnF {\seq_count:N \l_arg_seq} {
          {1} {
            \str_case:VnF {\l_tmpa_tl} {
              {Tapr} {
                \bool_if:NT \g_debug_bool {C3.1}
                \seq_gput_left:Nn \g_arg_mru_this {Tapr}
                \seq_gremove_duplicates:N \g_arg_mru_this
                \enum[\lref{\l_arg_this_tl}]{
                  This;
                  #1
                }[\l_arg_verbs_tl]\ignorespaces #3
              }
              {Ctapr} {
                \bool_if:NT \g_debug_bool {C3.2}
                \seq_gput_left:Nn \g_arg_mru_this {Ctapr}
                \seq_gremove_duplicates:N \g_arg_mru_this
                Combining~
                \enum[\lref{\l_arg_this_tl}]{
                  this;
                  #1
                } \proves[\l_arg_verbs_tl]~\ignorespaces #3
              }
            } {}
          }
        } {
          \str_case:VnF {\l_tmpa_tl} {
            {Tapr} {
              \bool_if:NT \g_debug_bool {C4.1}
              \seq_gput_left:Nn \g_arg_mru_this {Tapr}
              \seq_gremove_duplicates:N \g_arg_mru_this
              \enum[\lref{\l_arg_this_tl}]{
                This;
                #1
              }[\l_arg_verbs_tl]\ignorespaces #3
            }
            {Ctapr} {
              \int_case:nn {\int_rand:nn {0} {1}} {
                {0} {
                  \bool_if:NT \g_debug_bool {C4.2}
                  \seq_gput_left:Nn \g_arg_mru_this {Ctapr}
                  \seq_gremove_duplicates:N \g_arg_mru_this
                  Combining~
                  \enum[\lref{\l_arg_this_tl}]{
                    this;
                    #1
                  } \proves[\l_arg_verbs_tl]~\ignorespaces #3
                }
                {1} {
                  \bool_if:NT \g_debug_bool {C4.3}
                  \seq_gput_left:Nn \g_arg_mru_this {Ctapr}
                  \seq_gremove_duplicates:N \g_arg_mru_this
                  Combining~
                  \enum:nxnn {#1} {\lref{\l_arg_this_tl}} {-} {\BooleanFalse}
                  \hence~
                  \proves[\l_arg_verbs_tl]~\ignorespaces #3
                }
              }
            }
          } {}
        }
      }
    } {
      \tl_if_head_eq_catcode:oNTF \l_cons_tl a {
        \seq_set_eq:NN \l_tmpa_seq \g_arg_mru_this
        \seq_remove_all:Nn \l_tmpa_seq {Ctapr}
        \seq_remove_all:Nn \l_tmpa_seq {Ahpr}
        \seq_get_right:NN \l_tmpa_seq \l_tmpa_tl
        \str_case:VnF {\l_tmpa_tl} {
          {H} {
            \bool_if:NT \g_debug_bool {C5.1}
            \seq_gput_left:Nn \g_arg_mru_this {H}
            \seq_gremove_duplicates:N \g_arg_mru_this
            Hence,~we~obtain~\ignorespaces #3
          }
          {Tapr} {
            \bool_if:NT \g_debug_bool {C5.2}
            \seq_gput_left:Nn \g_arg_mru_this {Tapr}
            \seq_gremove_duplicates:N \g_arg_mru_this
            This~\proves[\l_arg_verbs_tl]~\ignorespaces #3
          }
        } {}
      } {
        \bool_if:NT \g_debug_bool {C6.1}
        \seq_gput_left:Nn \g_arg_mru_this {Tapr}
        \seq_gremove_duplicates:N \g_arg_mru_this
        This~\proves[\l_arg_verbs_tl]~\ignorespaces #3
      }
    }
  } {
    \int_compare:nNnTF {\seq_count:N \l_arg_seq} = {0} {
      \bool_if:NTF \g_arg_start_bool {
        \bool_if:NT \g_debug_bool {C7.1}
        \Nobs\unskip
        #3
      } {
        \bool_if:NT \g_debug_bool {C7.2}
        \Moreover~
        #3
      }
    } {
      \bool_if:NTF \g_arg_start_bool {
        \bool_if:NT \g_debug_bool {C8.1}
        \bool_if:NT \g_debug_logs_bool { \tl_log:N \l_arg_verbs_tl }
        \Nobs~that~
        \enum{
          #1
        }[\l_arg_verbs_tl]\ignorespaces #3
      } {
        \int_compare:nNnTF {\seq_count:N \l_arg_seq} = {1} {
          \seq_set_eq:NN \l_tmpa_seq \g_arg_mru_nothis
          \seq_remove_all:Nn \l_tmpa_seq {Nwc}
          \seq_remove_all:Nn \l_tmpa_seq {Itnswc}
          \seq_get_right:NN \l_tmpa_seq \l_tmpa_tl
        } {
          \seq_get_right:NN \g_arg_mru_nothis \l_tmpa_tl
        }
        \str_case:VnF {\l_tmpa_tl} {
          {Mo} {
            \bool_if:NT \g_debug_bool {C9.1}
            \seq_gput_left:Nn \g_arg_mru_nothis {Mo}
            \seq_gremove_duplicates:N \g_arg_mru_nothis
            Moreover,~\nobs~that~
            \enum{
              #1
            }[\l_arg_verbs_tl]\ignorespaces #3
          }
          {Fm} {
            \bool_if:NT \g_debug_bool {C9.2}
            \seq_gput_left:Nn \g_arg_mru_nothis {Fm}
            \seq_gremove_duplicates:N \g_arg_mru_nothis
            Furthermore,~\nobs~that~
            \enum{
              #1
            }[\l_arg_verbs_tl]\ignorespaces #3
          }
          {Ia} {
            \bool_if:NT \g_debug_bool {C9.3}
            \seq_gput_left:Nn \g_arg_mru_nothis {Ia}
            \seq_gremove_duplicates:N \g_arg_mru_nothis
            In~addition,~\nobs~that~
            \enum{
              #1
            }[\l_arg_verbs_tl]\ignorespaces #3
          }
          {N} {
            \bool_if:NT \g_debug_bool {C9.4}
            \seq_gput_left:Nn \g_arg_mru_nothis {N}
            \seq_gremove_duplicates:N \g_arg_mru_nothis
            Next,~\nobs~that~
            \enum{
              #1
            }[\l_arg_verbs_tl]\ignorespaces #3
          }
          {Itns} {
            \bool_if:NT \g_debug_bool {C9.5}
            \seq_gput_left:Nn \g_arg_mru_nothis {Itnswc}
            \seq_gput_left:Nn \g_arg_mru_nothis {Itns}
            \seq_gremove_duplicates:N \g_arg_mru_nothis
            In~the~next~step~we~\nobs~that~
            \enum{
              #1
            }[\l_arg_verbs_tl]\ignorespaces #3
          }
          {Nwc} {
            \bool_if:NT \g_debug_bool {C9.6}
            \seq_gput_left:Nn \g_arg_mru_nothis {Nwc}
            \seq_gremove_duplicates:N \g_arg_mru_nothis
            Next~we~combine~
            \enum{
              #1
            }to~obtain~\ignorespaces #3
          }
          {Itnswc} {
            \bool_if:NT \g_debug_bool {C9.7}
            \seq_gput_left:Nn \g_arg_mru_nothis {Itns}
            \seq_gput_left:Nn \g_arg_mru_nothis {Itnswc}
            \seq_gremove_duplicates:N \g_arg_mru_nothis
            In~the~next~step~we~combine~
            \enum{
              #1
            }to~obtain~\ignorespaces #3
          }
        } {}
      }
    }
  }
  \bool_gset_false:N \g_arg_start_bool
  \bool_gset_false:N \l_insidearg_bool
  \cfload[.]
  \peek_remove_spaces:n {
    \peek_meaning_remove:NTF \par { \par \group_end: } { \group_end: }
  }
}

\tl_new:N \g_label_tl
\tl_gset:Nn \g_label_tl { }

\NewDocumentCommand{\savelabel}{m}{
  \bool_if:NTF \l_insidearg_bool {
    \tl_gset:Nn \g_label_tl {#1}
  } {
    \tl_gset:Nn \g_label_tl { }
  }
}

\ExplSyntaxOff

\ExplSyntaxOn

\NewDocumentEnvironment {athm} {m m o} {
\str_if_eq:noTF {example} {#1} {
  \bool_gset_true:N \g_example_bool
} {
  \bool_gset_false:N \g_example_bool
}
\cfclear
\IfNoValueTF{#3}{
\begin{#1}\label{#2}\global\def\loc{#2}
}{
\begin{#1}[#3]\label{#2}\global\def\loc{#2}
}
}{
\end{#1}
}

\NewDocumentEnvironment {adef} {m} {
\begin{definition}\label{#1}\global\def\loc{#1}
}{
\end{definition}
}

\NewDocumentEnvironment{aproof} {} {
\bool_if:NTF \g_example_bool {
  \bool_gset_true:N \g_arg_start_bool
  \begin{proof}[Proof~for~\cref{\loc}]
} {
  \bool_gset_true:N \g_arg_start_bool
  \begin{proof}[Proof~of~\cref{\loc}]
}
\bool_gset_false:N \g_finishproof_bool
}{
\bool_if:NTF \g_finishproof_bool {}
{\finishproofthus}
\end{proof}
}

\NewDocumentCommand{\finishproofthus} {} {
  \bool_gset_true:N \g_finishproof_bool
  \bool_if:NTF \g_example_bool {
    The~proof~for~\cref{\loc}~is~thus~complete.
  } {
    The~proof~of~\cref{\loc}~is~thus~complete.
  }
}
\NewDocumentCommand{\finishproofthis} {} {
  \bool_gset_true:N \g_finishproof_bool
  \bool_if:NTF \g_example_bool {
    This~completes~the~proof~for~\cref{\loc}.
  } {
    This~completes~the~proof~of~\cref{\loc}.
  }
}

\ExplSyntaxOff

\usepackage{mleftright}

\ExplSyntaxOn

\cs_generate_variant:Nn \seq_set_split:Nnn { NnV }

\tl_new:N \l_content_tl
\tl_new:N \l_last_tl

\tl_new:N \l_eqn_type

\NewDocumentEnvironment{eqn}{ob}{
  \tl_set:Nn \l_tmpa_tl {#2}
  \tl_trim_spaces:N \l_tmpa_tl
  \tl_set:Nx \l_last_tl  { \tl_range:Nnn { \l_tmpa_tl } { -1 } { -1 } }
  \tl_if_in:nVTF {.,} \l_last_tl {
    \tl_set:Nx \l_content_tl  { \tl_range:Nnn { \l_tmpa_tl } { 1 }  { -2 } }
  } {
    \tl_set:NV \l_content_tl  { \l_tmpa_tl }
    \tl_set:Nn \l_last_tl {}
  }
  \tl_set:Nn \l_eqn_type {d}
  \keys_define:nn { benno/argument } {
    inline .value_forbidden:n = true,
    inline .code:n = {\tl_set:Nn \l_eqn_type {i}},
    i .value_forbidden:n = true,
    i .code:n = {\tl_set:Nn \l_eqn_type {i}},
    align .value_forbidden:n = true,
    align .code:n = {\tl_set:Nn \l_eqn_type {a}},
    a .value_forbidden:n = true,
    a .code:n = {\tl_set:Nn \l_eqn_type {a}},
    display .value_forbidden:n = true,
    display .code:n = {\tl_set:Nn \l_eqn_type {d}},
    d .value_forbidden:n = true,
    d .code:n = {\tl_set:Nn \l_eqn_type {d}},
    oneline .value_forbidden:n = true,
    oneline .code:n = {\tl_remove_all:Nn \l_content_tl {&}
                        \tl_remove_all:Nn \l_content_tl {\\}},
    autosize .value_forbidden:n = true,
    autosize .code:n = {
                        \tl_replace_all:Nnn \l_content_tl {\lvert}{\mleft\lvert}
                        \tl_replace_all:Nnn \l_content_tl {\rvert}{\mright\rvert}
                        \tl_replace_all:Nnn \l_content_tl {\lVert}{\mleft\lVert}
                        \tl_replace_all:Nnn \l_content_tl {\rVert}{\mright\rVert}
                        \tl_replace_all:Nnn \l_content_tl {\langle}{\mleft\langle}
                        \tl_replace_all:Nnn \l_content_tl {\rangle}{\mright\rangle}
                        \tl_replace_all:Nnn \l_content_tl {(|}{\mleft\lvert}
                        \tl_replace_all:Nnn \l_content_tl {|)}{\mright\rvert}
                        \tl_replace_all:Nnn \l_content_tl {(||}{\mleft\lVert}
                        \tl_replace_all:Nnn \l_content_tl {||)}{\mright\rVert}
                        \tl_replace_all:Nnn \l_content_tl {(<}{\mleft\langle}
                        \tl_replace_all:Nnn \l_content_tl {>)}{\mright\rangle}
                        \tl_replace_all:Nnn \l_content_tl {(}{\mleft(}
                        \tl_replace_all:Nnn \l_content_tl {)}{\mright)}
                        \tl_replace_all:Nnn \l_content_tl {[}{\mleft[}
                        \tl_replace_all:Nnn \l_content_tl {]}{\mright]}
                        \tl_replace_all:Nnn \l_content_tl {\{}{\mleft\{}
                        \tl_replace_all:Nnn \l_content_tl {\}}{\mright\}}
                        \tl_replace_all:Nnn \l_content_tl {\lceil}{\mleft\lceil}
                        \tl_replace_all:Nnn \l_content_tl {\rceil}{\mright\rceil}
                        \tl_replace_all:Nnn \l_content_tl {\lfloor}{\mleft\lfloor}
                        \tl_replace_all:Nnn \l_content_tl {\rfloor}{\mright\rfloor}
                        },
  }
  \IfValueT{#1}{
    \keys_set:nn { benno/argument } {#1}
  }
  \bool_if:NT \g_debug_logs_bool { \tl_log:N \l_content_tl }
  \str_case:Vn \l_eqn_type {
    {i} {
      \math
      \l_content_tl
    }
    {a} {
      \equation
      \aligned
      \l_content_tl
    }
    {d} {
      \equation
      \l_content_tl
    }
  }
} {
  \str_case:Vn \l_eqn_type {
    {i} {
      \tl_if_eq:NnTF \l_last_tl {.} {
        \endmath \ifnocf{.}
      } {
        \l_last_tl\endmath
      }
    }
    {a} {
      \endaligned
      \endequation
    }
    {d} {
      \tl_if_eq:NnTF \l_last_tl {.} {
        \ifnocf{.}\endequation
      } {
        \l_last_tl\endequation
      }
    }
  }
}

\ExplSyntaxOff

\makeatletter
\ExplSyntaxOn
\seq_new:N \g_abbrs
\prop_new:N \g_abbr_counts
\tl_new:N \l_abbr_count_tl

\ExplSyntaxOn

\bool_new:N \g_forexample

\NewDocumentCommand{\eg}{ o }{
	\IfValueT{#1}{
		\str_if_eq:noTF {fe} {#1} {
			\bool_gset_true:N \g_forexample
		} {\bool_gset_false:N \g_forexample}
	}
	\bool_if:nTF { \g_forexample } {
		\bool_gset_false:N \g_forexample
		for~example
	}{
		\bool_gset_true:N \g_forexample
		for~instance
	}
}

\NewDocumentCommand{\abbr}{m m O{#1} m m O{#4} m}{
	\expandafter\newcommand\csname#3\endcsname[1][]{
		\seq_if_in:NnTF \g_abbrs {#1} {
			\prop_get:NnN \g_abbr_counts {#1} \l_abbr_count_tl
			\prop_gput:Nnx \g_abbr_counts {#1} {\int_eval:n {\l_abbr_count_tl + 1}}
			\hyperref[#1]{#7}
		} {
			\seq_gput_left:Nn \g_abbrs {#1}
			\prop_gput:Nnn \g_abbr_counts {#1} {1}
			\expandafter\gdef\csname#1@def\endcsname{#2}
			\phantomsection\label{#1}
			\str_if_eq:nnTF{##1}{}{\emph{#2}}{##1}~(\hyperref[#1]{#7})
		}
	}
	\expandafter\newcommand\csname#6\endcsname[1][]{
		\seq_if_in:NnTF \g_abbrs {#1} {
			\prop_get:NnN \g_abbr_counts {#1} \l_abbr_count_tl
			\prop_gput:Nnx \g_abbr_counts {#1} {\int_eval:n {\l_abbr_count_tl + 1}}
			\hyperref[#1]{#4}
		} {
			\expandafter\gdef\csname#1@def\endcsname{#5}
			\seq_gput_left:Nn \g_abbrs {#1}
			\prop_gput:Nnn \g_abbr_counts {#1} {1}
			\phantomsection\label{#1}
			\str_if_eq:nnTF{##1}{}{\emph{#5}}{##1}~(\hyperref[#1]{#4})
		}
	}
}

\ExplSyntaxOff

\makeatother
\ExplSyntaxOn
\bool_gset_false:N \g_debug_colors_bool
\AddToHook{env/equation/after}{\tl_gclear:N \g_label_tl}
\AddToHook{env/example/begin}{\bool_gset_false:N \g_example_bool}
\ExplSyntaxOff
\providecommand{\creflastconjunction}{, and~}
\renewcommand{\creflastconjunction}{, and~}
\crefname{subsection}{Subsection}{Subsections}
\Crefname{subsection}{Subsection}{Subsections}
\crefname{enumi}{item}{items}
\Crefname{enumi}{Item}{Items}
\crefname{enumii}{item}{items}
\Crefname{enumii}{Item}{Items}
\crefname{setting}{Setting}{Settings}
\Crefname{setting}{Setting}{Settings}
\crefname{example}{Example}{Examples}
\Crefname{example}{Example}{Examples}
\crefformat{equation}{#2(#1)#3}
\Crefformat{equation}{#2(#1)#3}
\crefmultiformat{equation}{#2(#1)#3}{ and~#2(#1)#3}{, #2(#1)#3}{, and~#2(#1)#3}
\Crefmultiformat{equation}{#2(#1)#3}{ and~#2(#1)#3}{, #2(#1)#3}{, and~#2(#1)#3}
\hypersetup{
    colorlinks=true,
    linkcolor=blue!80!black,
    citecolor=green!40!black,
    urlcolor=blue!80!black
}
\hypersetup{pdftitle={Resolution of the converse Lagrange--Dirichlet conjecture: Stability classification for locally definable potentials},
pdfsubject={Lyapunov stability of natural mechanical systems},
pdfauthor={Thomas Beretti, Arnulf Jentzen, and Benno Kuckuck}}
\theoremstyle{plain}
\newtheorem{theorem}{Theorem}[section]

\newtheorem{corollary}[theorem]{Corollary}
\newtheorem{definition}[theorem]{Definition}

\ifdefined\LinkTargetOff
  \AddToHook{env/athm/begin}{%
    \LinkTargetOff
    \AddToHookNext{cmd/thmhead/before}{\LinkTargetOn\MakeLinkTarget{theorem}}%
    \AddToHookNext{para/begin}{\LinkTargetOn}%
  }
\fi
\AddToHook{env/theorem/before}{\ifinner\else\Needspace{14\baselineskip}\fi}
\AddToHook{env/theorem/begin}{\crefalias{theorem}{theorem}}
\AddToHook{env/lemma/begin}{\crefalias{theorem}{lemma}}
\AddToHook{env/proposition/begin}{\crefalias{theorem}{proposition}}
\AddToHook{env/corollary/begin}{\crefalias{theorem}{corollary}}
\AddToHook{env/definition/begin}{\crefalias{theorem}{definition}}
\AddToHook{env/setting/begin}{\crefalias{theorem}{setting}}
\AddToHook{env/example/begin}{\crefalias{theorem}{example}}
\newcommand{\resumeproof}[1]{\cfclear\gdef\loc{#1}\startnewargseq}
\DeclarePairedDelimiter{\abs}{\lvert}{\rvert}
\DeclarePairedDelimiter{\norm}{\lVert}{\rVert}
\DeclarePairedDelimiter{\ip}{\langle}{\rangle}
\DeclarePairedDelimiter{\p}{(}{)}
\DeclarePairedDelimiter{\br}{[}{]}
\DeclarePairedDelimiter{\set}{\lbrace}{\rbrace}
\DeclarePairedDelimiter{\oc}{(}{]}
\DeclarePairedDelimiter{\co}{[}{)}
\DeclareMathOperator{\Hess}{Hess}
\DeclareMathOperator{\dist}{dist}
\DeclareMathOperator{\dcl}{dcl}
\DeclareMathOperator{\diag}{diag}
\DeclareMathOperator{\sgn}{sgn}
\DeclareMathOperator{\Dom}{dom}
\DeclareMathOperator{\Span}{span}
\DeclareMathOperator{\id}{id}
\DeclareMathOperator{\res}{res}
\DeclareMathOperator{\tr}{tr}
\newcommand{\dd}{\,\mathrm{d}}

\newcommand{\opnorm}{\cfadd{def:norm}\norm}
\newcommand{\ball}{\cfadd{def:ball}\mathbb B}
\newcommand{\rankT}{\cfadd{def:dimension}\dim_T}
\newcommand{\PB}{\cfadd{definition:o-minimal-structure}\cfadd{definition:polynomially-bounded}polynomially bounded o-minimal structure}
\newcommand{\localdef}{\cfadd{definition:locally-definable-function}locally $\mathcal S$-definable}
\newcommand{\sdef}{\cfadd{definition:definable-set}$\mathcal S$-definable}
\newcommand{\stabeq}{\cfadd{def:phase-stability}Lyapunov-stable equilibrium}
\newcommand{\Tder}{\cfadd{def:derivation}$T$-derivation}
\newcommand{\realize}{\cfadd{def:realization}pointwise realization}
\newcommand{\drealize}{\cfadd{def:realization}pointwise differential realization}
\newcommand{\jet}{\cfadd{def:polynomial}\operatorname{J}}
\newcommand{\dc}{\mathcal D}
\newcommand{\Nzero}{\mathbb N_0}
\newcommand{\Sym}{\cfadd{def:positive}\mathbb S}
\newcommand{\pull}[1]{\cfadd{def:pullback}#1^{*}}
\newcommand{\Christ}{\cfadd{def:christoffel}\Gamma}
\newcommand{\Cov}{\cfadd{def:covariant}\nabla}
\newcommand{\GR}{\cfadd{def:mechanics}\operatorname{grad}}
\newcommand{\En}{\cfadd{def:mechanics}\mathcal E}
\newcommand{\Newt}{\cfadd{def:mechanics}\mathcal F}
\newcommand{\hardy}{\cfadd{def:hardy}$\mathcal S$-closed Hardy field}
\newcommand{\transdata}{\cfadd{def:transport}transport system}
\newcommand{\angdata}{\cfadd{def:approximation}angular approximation}
\newcommand{\stereo}{\cfadd{def:stereo}\Theta}
\newcommand{\Euler}{\cfadd{def:euler}D}
\newcommand{\radial}{\cfadd{def:euler}\partial_0}
\newcommand{\factorH}{\cfadd{def:speed}H}
\newcommand{\inertia}{\cfadd{def:inertia}\mathcal J}
\newcommand{\linertia}{\cfadd{def:inertia}\mathcal L}
\newcommand{\residual}{\cfadd{def:residual}\mathcal R}
\newcommand{\normalrad}{\cfadd{def:normal}normal radius}
\newcommand{\normalx}{\cfadd{def:profile}X}
\newcommand{\depth}{\cfadd{def:profile}a}
\newcommand{\admissible}{\cfadd{def:admissible}admissible direction}
\newcommand{\escape}{\cfadd{def:escape}directional escape trajectory}
\newcommand{\tracked}{\cfadd{def:tracking}tracked}
\newcommand{\guide}{\cfadd{def:guide}supported guide}
\newcommand{\wn}{\cfadd{def:power-norm}\mathfrak n}
\newcommand{\dg}{\cfadd{def:distance}d}
\newcommand{\orbit}{\cfadd{def:newton}Newton trajectory}
\newcommand{\flatg}{\cfadd{def:flat}flat}
\newcommand{\tandir}{\cfadd{def:tangent}unit tangent direction}
\newcommand{\TE}{\cfadd{def:taylor}\mathscr T}
\newcommand{\argmin}{\operatorname*{arg\,min}}
\newcommand{\loss}[1]{\cfadd{def:jets}differential realization of $#1$ up to flat errors}

\abbr{DE}{differential equation}{DEs}{differential equations}{DE}
\newcommand{\R}{\mathbb R}
\newcommand{\N}{\mathbb N}
\newcommand{\Power}[1]{\mathcal{P}\p{#1}}
\newcommand{\Q}{\mathbb Q}
\newcommand{\Cloc}{\cfadd{def:regularity}C^{1,1}_{\mathrm{loc}}}
\numberwithin{equation}{section}

\allowdisplaybreaks[2]
\title{Resolution of the converse Lagrange--Dirichlet conjecture:\\
Stability classification for locally definable potentials}
\author{Thomas Beretti$^{1}$, Arnulf Jentzen$^{2,3}$, and Benno Kuckuck$^{4,5}$
    \bigskip
    \\
    \small{$^1$ e-mail: \texttt{thomasberetti@outlook.com}}
    \smallskip
    \\
    \small{$^2$ School of Data Science, The Chinese University of Hong Kong, Shenzhen}
    \vspace{-0.1cm}\\
    \small{(CUHK-Shenzhen), China, e-mail: \texttt{ajentzen@cuhk.edu.cn}}
    \smallskip
    \\
    \small{$^3$ Applied Mathematics: Institute for Analysis and Numerics, Faculty of Mathematics and}
    \vspace{-0.1cm}\\
    \small{Computer Science, University of M{\"u}nster, Germany, e-mail: \texttt{ajentzen@uni-muenster.de}}
    \smallskip
    \\
    \small{$^4$ Applied Mathematics: Institute for Analysis and Numerics, Faculty of Mathematics and}
    \vspace{-0.1cm}\\
    \small{Computer Science, University of M{\"u}nster, Germany, e-mail: \texttt{bkuckuck@uni-muenster.de}}
    \smallskip
    \\
    \small{$^5$ School of Data Science, The Chinese University of Hong Kong, Shenzhen}
    \vspace{-0.1cm}\\
    \small{(CUHK-Shenzhen), China, e-mail: \texttt{bkuckuck@cuhk.edu.cn}}
    \smallskip
    \\
}
\date{December 22, 2026}
\begin{document}
\maketitle
\begin{abstract}
The \emph{Lagrange--Dirichlet theorem} (Lagrange 1788, Dirichlet 1846) shows for every
$n\in\N$, every open $\Omega\subseteq\R^n$, and every $q\in\Omega$
that in a conservative mechanical system on $\Omega$ with a kinetic
metric and a potential we have that
strict local minimality of the potential energy at $q$ implies Lyapunov stability in the
sense that $\p{q,0}$ is a Lyapunov-stable equilibrium of the associated
Euler--Lagrange equation, the Riemannian Newton equation.

The \emph{converse Lagrange--Dirichlet conjecture} (Lyapunov 1892)
asks whether the converse implication
holds for every analytic kinetic metric and every analytic
potential, that is, whether Lyapunov stability of $\p{q,0}$ implies that $q$
is a strict local minimum of the potential energy.

In this work we establish a complete affirmative answer to this
conjecture. We prove this implication in
the significantly wider generality where the kinetic metric is smooth
and where the potential is $C^1$ with locally Lipschitz gradient and
\emph{locally definable} with respect to a polynomially bounded o-minimal
structure.
Specifically, we prove for every $n\in\N$, every open
$\Omega\subseteq\R^n$, every $q\in\Omega$, every $C^\infty$ kinetic metric
$g$ on $\Omega$, every polynomially bounded o-minimal structure
$\mathcal S$, and every locally $\mathcal S$-definable $C^1$ potential
$U\colon\Omega\to\R$ with locally Lipschitz gradient that
$\p{q,0}$ is a Lyapunov-stable equilibrium of the Riemannian Newton equation
if and only if $q$ is a strict local minimum of $U$.
The theorems, propositions, lemmas, corollaries, and examples are formalized in {\sc Lean 4}.
\end{abstract}

\pagebreak
\setcounter{tocdepth}{2}
\tableofcontents
\clearpage

\section{Introduction}
The famous \emph{Lagrange--Dirichlet theorem} (see \cite{lagrange-1788},
\cite{dirichlet-1846}, and, \eg, \cite[Section~1]{bmp})
provides a sufficient condition for states in a conservative mechanical
system with a kinetic metric and a potential to be Lyapunov stable.
Specifically, it asserts for every dimension $n\in\N=\{1,2,3,\ldots\}$,
every open $\Omega\subseteq\R^n$, every $q\in\Omega$, every $C^2$ kinetic
metric $g$ on $\Omega$, and every $C^1$ potential $U\colon\Omega\to\R$
with locally Lipschitz gradient that strict local minimality of $U$ at
$q$ implies that $(q,0)$ is a Lyapunov-stable state in the phase space
$\Omega\times\R^n$ of the associated Euler--Lagrange equation, the
Riemannian Newton equation.

\emph{Lyapunov stability} means here that for every $\varepsilon\in(0,\infty)$
there exists $\delta\in(0,\varepsilon)$ such that every phase-space
solution of the Riemannian Newton equation starting at time zero
in the $\delta$-ball around $(q,0)$ stays for all times in the
$\varepsilon$-ball around $(q,0)$. In
\Cref{def:phase-stability} in
\hyperref[sec:intro-definability]{Subsection~\ref*{sec:intro-definability}}
below we precisely recall the concept of Lyapunov stability.

The \emph{converse Lagrange--Dirichlet conjecture} asks whether the
converse implication holds in the case where the kinetic metric $g$
and the potential $U$ are analytic functions, that is, whether
Lyapunov stability of the state $(q,0)\in\Omega\times\R^n$ implies
that $q$ is a strict local minimum of the potential energy function
$U$ (cf.\ \cite[Section~25]{lyapunov} and, \eg,
\cite[Subsection~1.2]{burgos-mcgehee}).
In this context it should be noted that there are counterexamples
with the standard Euclidean metric (which is constant and, thus,
analytic) that show that this converse implication is false in general
if the potential is merely assumed to be $C^\infty$ instead of analytic
(see \cite[Section~135]{wintner-celestial} and
\cite[Subsection~2.1]{laloy-instability}).

In this work we provide in \Cref{cor:analytic-lagrange-dirichlet} in
\hyperref[sec:analytic-converse]{Subsection~\ref*{sec:analytic-converse}}
below a complete resolution of the converse Lagrange--Dirichlet
conjecture. In the main result of this work,
\Cref{th:pb-phase-classification} in
\hyperref[sec:riemannian-classification]{Subsection~\ref*{sec:riemannian-classification}}
below, we establish the converse implication in the much wider
generality where the kinetic metric is $C^\infty$ and where the
potential is $C^1$ with locally Lipschitz gradient and
\emph{locally definable} with respect to some polynomially bounded
o-minimal structure.

The notion of an o-minimal structure comes from model theory, a branch
of mathematical logic, and, roughly speaking, determines in every
dimension which sets are definable (elements of the o-minimal structure)
while requiring that every definable set in dimension one must coincide
with a finite union of convex sets.
In {\renewcommand{\creflastconjunction}{, and }%
\Cref{definition:o-minimal-structure,definition:polynomially-bounded,definition:locally-definable-function}}
in \hyperref[sec:intro-definability]{Subsection~\ref*{sec:intro-definability}}
below we briefly recall the precise mathematical meaning of a
polynomially bounded o-minimal structure and of a function that is
locally definable with respect to such a structure.
We also refer, \eg, to \cite[Chapter~1, Section~3]{vd-dries-tame}, \cite{wilkie-ominimal}, and
\cite[Section~2]{jones-kirby-servi} for further reading on these notions and on o-minimal geometry in general.

\subsection{The Euclidean Lagrange--Dirichlet converse for locally definable potentials}
In \Cref{th:pb-phase-classification} in
\hyperref[sec:riemannian-classification]{Subsection~\ref*{sec:riemannian-classification}}
below we establish the converse of the Lagrange--Dirichlet theorem for
a potential that is locally definable
(see \Cref{definition:locally-definable-function} below) with respect to
some polynomially bounded o-minimal structure
(see \Cref{definition:polynomially-bounded} below) and a general
$C^\infty$ kinetic metric.
Before presenting this general result, we first illustrate the
contribution of \Cref{th:pb-phase-classification} in the special case
where the kinetic metric is nothing else but the standard Euclidean
metric. This is precisely the subject of the following theorem.

\begin{tcolorbox}[theorembox]
\begin{theorem}\label{th:pb-euclidean-classification}
Let $n\in\N$, let $\Omega\subseteq\R^n$ be open, let $q\in\Omega$,
$v\in\R^n$, let $\mathcal S$ be a polynomially bounded o-minimal
structure, let $U\in C^1(\Omega,\R)$ be locally $\mathcal S$-definable, assume
that $\nabla U$ is locally Lipschitz, and let
$f\colon\Omega\times\R^n\to\R^{2n}$ satisfy for all
$x\in\Omega$, $y\in\R^n$ that $f(x,y)=(y,-(\nabla U)(x))$.
Then $(q,v)$ is a Lyapunov-stable equilibrium of $f$ if and only if
it holds that $q$ is a strict local minimum\footnotemark{} of $U$ and that $v=0$.
\end{theorem}
\end{tcolorbox}
\footnotetext{Note that for all $n\in\N$,
all $\Omega\subseteq\R^n$, all $q\in\Omega$, and all
$U\colon\Omega\to\R$ it holds that $q$ is a strict local minimum
of $U$ if and only if there exists $r\in(0,\infty)$ such that for all
$x\in\Omega$ with $x-q\in(-r,r)^n\backslash\{0\}$ it holds that
$U(x)>U(q)$.}

\Cref{th:pb-euclidean-classification} is an immediate consequence of
the more general result in \Cref{th:pb-phase-classification}
(applied\footnote{Note that for all $n\in\N$, $v\in\R^n$ it holds that
$\mathbb{I}_n v=v$ (unit matrix in $\R^{n\times n}$).}
with $g=(\Omega\ni x\mapsto \mathbb{I}_n\in\mathbb S)$ in the notation
of \Cref{th:pb-phase-classification}) in
\hyperref[sec:riemannian-classification]{Subsection~\ref*{sec:riemannian-classification}}
below.

In the setup of \Cref{th:pb-euclidean-classification}, let us consider a
continuously differentiable $X=(Q,V)\colon[0,\infty)\to\Omega\times\R^n$
which satisfies for all $t\in[0,\infty)$ that
$\dot X(t)=X'(t)=f(X(t))$. The fact that for all $x\in\Omega$,
$y\in\R^n$ it holds that $f(x,y)=(y,-(\nabla U)(x))$ then ensures
that for all $t\in[0,\infty)$ it holds that $\dot Q(t)=V(t)$ and
$\ddot Q(t)=-(\nabla U)(Q(t))$, which is nothing else but Newton's
equation of motion for a conservative system.

\Needspace{5\baselineskip}
In particular, we observe that solutions of Newton's \DE\ conserve the mechanical
energy $\mathcal E\colon\Omega\times\R^n\to\R$ which
satisfies for\footnote{Note that for all $n\in\N$,
$x=(x_1,\ldots,x_n)$, $y=(y_1,\ldots,y_n)\in\R^n$ it holds that
$\langle x,y\rangle=\sum_{i=1}^n x_i y_i$ (standard scalar product)
and $|x|=(\langle x,x\rangle)^{1/2}$ (standard norm).}
all $q\in\Omega$, $v\in\R^n$ that
$\mathcal E(q,v)=\tfrac12|v|^2+U(q)$. Indeed, note that for all
$t\in[0,\infty)$ it holds that
$\frac{\mathrm{d}}{\mathrm{d}t}\mathcal E(X(t))
=\frac{\mathrm{d}}{\mathrm{d}t}\mathcal E(Q(t),V(t))
=\langle V(t),\dot V(t)\rangle+U'(Q(t))\dot Q(t)
=\langle\dot Q(t),\ddot Q(t)\rangle+
\langle(\nabla U)(Q(t)),\dot Q(t)\rangle=0$.
We recall these notions in \hyperref[sec:intro-definability]{Subsection~\ref*{sec:intro-definability}}.

\subsection{The Riemannian Lagrange--Dirichlet converse for locally definable potentials}
\label{sec:riemannian-classification}
In the following theorem, \Cref{th:pb-phase-classification} below,
we now present the main result of this work, which establishes the
converse of the Lagrange--Dirichlet theorem for general $C^\infty$
kinetic metrics and potentials that are locally definable with respect
to some polynomially bounded o-minimal structure.

\begin{tcolorbox}[theorembox]
\begin{theorem}\label{th:pb-phase-classification}
Let $n\in\N$, let $\mathbb S$ be the set of symmetric
positive-definite matrices in $\R^{n\times n}$, let
$\Omega\subseteq\R^n$ be open, let $q\in\Omega$, $v\in\R^n$,
$g\in C^\infty(\Omega,\mathbb S)$, let
$\mathcal S$ be a polynomially bounded o-minimal structure, let
$U\in C^1(\Omega,\R)$ be locally $\mathcal S$-definable, assume that
$\nabla U$ is locally Lipschitz, and let
$f\colon\Omega\times\R^n\to\R^{2n}$ satisfy for all $x\in\Omega$,
$y\in\R^n$ that
\begin{equation}\label{th:pb-phase-classification.field}
 f(x,y)=\bigl(y,(g(x))^{-1}\bigl(\tfrac12\nabla_x\langle y,g(x)y\rangle
 -(g'(x)y)y-(\nabla U)(x)\bigr)\bigr).
\end{equation}
Then $(q,v)$ is a Lyapunov-stable equilibrium of $f$ if and only if
it holds that $q$ is a strict local minimum of $U$ and that $v=0$.
\end{theorem}
\end{tcolorbox}

\Cref{th:pb-phase-classification} is proved in
\hyperref[sec:angular-transport]{Subsection~\ref*{sec:angular-transport}} below.
Our proof of \Cref{th:pb-phase-classification} is based on an application
of the escape result for non-strict local minima in \Cref{th:pb-smooth-min}
in \Cref{pbv:sec:minimum} below and on an application of the escape result
for critical points in \Cref{th:pbm-negative} in \Cref{sec:pbm-negative}
below.
Under the additional assumption that the kinetic metric $g$ is also
locally $\mathcal S$-definable, we establish in \Cref{th:pb-tracking}
a tracking result for non-strict local minima that complements the
escape result in \Cref{th:pb-smooth-min}.

\subsection{Resolution of the converse Lagrange--Dirichlet conjecture}
\label{sec:analytic-converse}

Every analytic function on an open subset of $\R^n$ is also locally
definable with respect to the polynomially bounded o-minimal structure
$\mathbb R_{\rm an}$ (the o-minimal structure generated by all
restricted analytic functions; cf.\ \Cref{definition:o-minimal-structure}
below). Combining this with
\Cref{th:pb-phase-classification} above allows us to establish a full
resolution of the converse Lagrange--Dirichlet conjecture. This is the
subject of the following corollary of \Cref{th:pb-phase-classification}.

\begin{tcolorbox}[theorembox]
\begin{corollary}
\label[corollary]{cor:analytic-lagrange-dirichlet}
Let $n\in\N$, let $\Omega\subseteq\R^n$ be open, let $q\in\Omega$, let
$\mathbb S$ be the set of symmetric positive-definite matrices in
$\R^{n\times n}$, let $g\colon\Omega\to\mathbb S$ and
$U\colon\Omega\to\R$ be analytic, and let
$f\colon\Omega\times\R^n\to\R^{2n}$ satisfy for all $x\in\Omega$,
$y\in\R^n$ that
\begin{equation}\label{cor:analytic-lagrange-dirichlet.field}
 f(x,y)=\bigl(y,(g(x))^{-1}\bigl(\tfrac12\nabla_x\langle y,g(x)y\rangle
 -(g'(x)y)y-(\nabla U)(x)\bigr)\bigr).
\end{equation}
Then $(q,0)$ is a Lyapunov-stable equilibrium of $f$ if and only if
$q$ is a strict local minimum of $U$.
\end{corollary}
\end{tcolorbox}

\Cref{cor:analytic-lagrange-dirichlet} is proved in
\hyperref[sec:angular-transport]{Subsection~\ref*{sec:angular-transport}}
below.
In our proof of \Cref{cor:analytic-lagrange-dirichlet} we employ
\Cref{th:pb-phase-classification} and the fact that every analytic
function on an open subset of $\R^n$ is locally
$\mathbb R_{\rm an}$-definable, which follows from the description of
$\mathbb R_{\rm an}$ in \cite[Subsection~3.1]{wilkie-ominimal}.

\subsection{Related works and key novelty of this article}
In this subsection we review selected articles in the scientific literature
that are related to the findings of this work.
In 1788, Lagrange~\cite[Part~I, Section~III]{lagrange-1788} stated a
stability criterion for minima of the potential energy, and in 1846
Dirichlet~\cite{dirichlet-1846} proved stability at strict local minima
using conservation of energy.
In 1892, Lyapunov~\cite[Section~25]{lyapunov} posed the converse question,
which in modern terms asks whether stability of $(q,0)$ implies that $q$ is
a strict local minimum of the potential $U$.
For Painlev\'e's $C^2$ potential on $\R$~\cite{painleve-1904}
(see Wintner~\cite{wintner-celestial} for a smooth variant) and Laloy's
smooth potential on $\R^2$~\cite[Subsection~2.1]{laloy-instability}, the
equilibrium at the origin is stable although $U$ has no local minimum there.
Bertotti \& Bolotin~\cite[Theorem~1]{bertotti-bolotin} constructed a smooth
potential on $\R^2$ for which the equilibrium at the origin is stable for
one smooth kinetic metric and unstable for another.

For real analytic potentials and the standard Euclidean metric,
Arnold~\cite[Problem~1971-4]{arnold-problems} asked for a proof of
instability at isolated critical points that are not local minima.
Palamodov~\cite[Theorem~1(A)]{palamodov-1977} and
Taliaferro~\cite[Section~2]{taliaferro-1980} independently proved instability
in dimension two without assuming isolation.
For real analytic potentials and general kinetic metrics, Kozlov's
conjecture~\cite{kozlov-1982,kozlov-palamodov} asserts that every critical
point $q$ (isolated or not) at which $U$ has no local minimum admits a
nonconstant solution converging to $(q,0)$ in phase space as $t\to\infty$.
Time reversal yields solutions starting arbitrarily close to $(q,0)$ that
leave a fixed neighborhood of $(q,0)$.
Using a result of Barone-Netto, Gorni, and
Zampieri~\cite[Theorem~1.1]{barone-netto-gorni-zampieri}, Garcia \&
Tal~\cite[Theorem~1]{garcia-tal} proved Kozlov's conjecture in dimension two
(cf., \eg, \cite{kozlov-palamodov,freire-garcia-tal} for partial results in
higher dimensions).
Yuan~\cite[Theorem~1.1]{yuan} proved the conjecture
for the standard Euclidean metric in every dimension.
For arbitrary smooth kinetic metrics, we obtain the same conclusion
by reversing the escape trajectory given by
\Cref{lem:pbm-depth} and \Cref{th:pbm-negative}~below.

At a non-strict local minimum $q$ of $U$, conservation of energy rules
out nonconstant solutions converging to $(q,0)$. Therefore, proving instability requires a different argument.
Laloy \& Peiffer~\cite[Theorem~II]{laloy-peiffer} proved instability at
every non-strict local minimum of a real analytic potential in dimension
two.
In arbitrary dimension, Wiener~\cite{wiener} proved instability at a
minimum of a smooth potential if the nearby critical points form a smooth
manifold of positive dimension and the potential has a positive second derivative in every direction normal to the manifold.
Even without quadratic growth, every equilibrium on the regular level set
$\varphi^{-1}(0)$ in $\R^n$, $n\ge2$, is unstable for $U=h\circ\varphi$ if
$\varphi\colon\R^n\to\R$ and $h\colon\R\to[0,\infty)$ are smooth and
$h^{-1}(0)=\{0\}$ (cf.~\cite{bmp} for the Euclidean metric
and~\cite[Corollary~1.2]{bp-criterion} for general kinetic metrics).
For real analytic potentials and smooth kinetic metrics,
Burgos \& Paternain~\cite[Theorem~1.1]{bp} proved instability on a
relatively open dense subset of the non-strict local minima in dimension
three, whereas we prove instability at every non-strict local minimum in
every finite dimension.

Our main result, \Cref{th:pb-phase-classification} above, establishes the
Lagrange--Dirichlet converse when the kinetic metric is smooth and the potential
is a $C^1$ function that has a locally Lipschitz gradient and is locally definable
with respect to a polynomially bounded o-minimal structure.
To the best of our knowledge, \Cref{cor:analytic-lagrange-dirichlet} above
gives the first complete answer to Lyapunov's question in dimensions greater
than two when both the potential and the metric are real analytic (cf.\
Burgos~\cite[Subsection~1.2]{burgos-mcgehee} for the history of the
problem).

\subsection{Lyapunov stability, polynomially bounded o-minimal structures, and local definability}
\label{sec:intro-definability}

In this subsection we briefly recall several notions from the literature
that we have used to formulate \Cref{th:pb-euclidean-classification},
\Cref{th:pb-phase-classification}, and \Cref{cor:analytic-lagrange-dirichlet}.
Specifically, we recall here the notions of Lyapunov stability for a
state of a \DE\ (\Cref{def:phase-stability}), of an o-minimal structure
(\Cref{definition:o-minimal-structure}), of a set that is definable
with respect to an o-minimal structure
(\hyperref[item:definable-set]{item~(\ref*{item:definable-set})} in
\Cref{definition:definable-set}), of a function that is definable with
respect to an o-minimal structure
(\hyperref[item:definable-function]{item~(\ref*{item:definable-function})} in
\Cref{definition:definable-function}), of a polynomially bounded
o-minimal structure (\Cref{definition:polynomially-bounded}), and of
a function that is locally definable with respect to an o-minimal
structure (\Cref{definition:locally-definable-function}).
For further reading on these notions and o-minimal geometry in general
we refer, \eg, to \cite[Chapter~1, Section~3]{vd-dries-tame},
\cite{wilkie-ominimal}, \cite[Section~2]{jones-kirby-servi}, and \cite[Chapter~1]{coste-ominimal}.

\begin{tcolorbox}[theorembox]
\begin{definition}[Lyapunov stability]\label[definition]{def:phase-stability}
Let $n\in\N$, let $\Omega\subseteq\R^n$ be open, let
$f\colon\Omega\to\R^n$ be locally Lipschitz continuous, and let
$\vartheta\in\Omega$. Then we say that $\vartheta$ is a Lyapunov-stable
equilibrium of $f$ if and only if
for every $\varepsilon\in(0,\infty)$ there exists $\delta\in(0,\infty)$
such that for all $r\in(0,\infty)$, $x\in C^1([0,r),\Omega)$ with
$|x(0)-\vartheta|<\delta$ and
$\forall\,t\in[0,r)\colon x'(t)=f(x(t))$
it holds that
\begin{equation}
 x([0,r))\subseteq\{y\in\Omega\colon |\vartheta-y|<\varepsilon\}.
\end{equation}
\end{definition}
\end{tcolorbox}

\begin{tcolorbox}[theorembox]
\begin{definition}[O-minimal structures]\label[definition]{definition:o-minimal-structure}
We say that $ \mathcal{S} $ is an o-minimal structure if and only if
it holds that
$ \mathcal S = ( \mathcal S_n )_{ n \in \N } \colon \N \to ( \bigcup_{ n = 1 }^{ \infty } \Power{ \Power{ \R^n } } ) $
is a function from $ \N $ to $ ( \bigcup_{ n = 1 }^{ \infty } \Power{ \Power{ \R^n } } ) $
which satisfies that
\begin{enumerate}[label=(\roman*)]

\item it holds for every $ n \in \N $, every polynomial
$ p \colon \R^n \to \R $, and every
convex $ I \subseteq \R $ that
$ p^{ - 1 }( I ) \in \mathcal{S}_n $,

\item it holds for all $ n \in \N $, $ A, B \in \mathcal{S}_n $ that
$ \{ A \cap B, A \cup B, A \backslash B \} \subseteq \mathcal{S}_n \subseteq \Power{ \R^n } $,

\item it holds for all $ n, m \in \N $, $ A \in \mathcal{S}_n $,
$ B \in \mathcal{S}_m $ that $ A \times B \in \mathcal{S}_{ n + m } $,

\item it holds for all $ n \in \N $, $ A \in \mathcal{S}_{ n + 1 } $ that
$ \bigcup_{ x = (x_1, \dots, x_{n+1}) \in A } \{ ( x_1, \dots, x_n ) \} \in \mathcal{S}_n $,
and

\item it holds for all $ A \in \mathcal S_1 $ that
$ A $ is a finite union of convex sets.
\end{enumerate}
\end{definition}
\end{tcolorbox}

\begin{tcolorbox}[theorembox]
\begin{definition}[Definability]\label[definition]{definition:definable-set}\label[definition]{definition:definable-function}
Let $ \mathcal S $
be an o-minimal structure (cf. \Cref{definition:o-minimal-structure}).
Then
\begin{enumerate}[label=(\roman*),ref=\roman*]
\item\label{item:definable-set}\label{definition:definable-set.set} we say that $ A $ is an $ \mathcal{S} $-definable set
(we say that $ A $ is $\mathcal S$-definable) if and only if
$ A \in \left( \bigcup_{n=1}^{\infty} \mathcal{S}_n \right) $ and
\item\label{item:definable-function}\label{definition:definable-set.function} we say that $ A $ is an $ \mathcal{S} $-definable function
(we say that $ A $ is $\mathcal S$-definable) if and only if
it holds that $ A $ is a function which satisfies\footnotemark{}
that $ \operatorname{Graph}(A) $
is an $ \mathcal{S} $-definable set.
\end{enumerate}
\end{definition}
\end{tcolorbox}
\footnotetext{Note that for every $ X $, every $ Y $, and every $ A \colon X \to Y $ it holds that
$ \operatorname{Graph}(A) = \{ (x,y) \in X \times Y \colon y = A(x) \} $.}

\begin{tcolorbox}[theorembox,before skip=0pt]
\begin{definition}[Polynomial boundedness]
\label[definition]{definition:polynomially-bounded}
Let $\mathcal S$ be an o-minimal structure
(cf. \Cref{definition:o-minimal-structure}). Then we say that
$\mathcal S$ is polynomially bounded if and only if for every
$\mathcal S$-definable function $A\colon\R\to\R$ there exists
$n\in\N$ such that for all $x\in[n,\infty)$ it holds that
$|A(x)|\le x^n$.
\end{definition}
\end{tcolorbox}

\begin{tcolorbox}[theorembox]
\begin{definition}[Local definability]\label[definition]{definition:locally-definable-function}
Let \(\mathcal S\) be an o-minimal structure
(cf. \Cref{definition:o-minimal-structure}). Then we say that \(A\)
is a locally \(\mathcal S\)-definable function
(we say that \(A\) is locally \(\mathcal S\)-definable) if and only if
there exist \(n,m\in\N\) and an open \(U\subseteq\R^n\) such that
\(A\colon U\to\R^m\) is a function from \(U\) to \(\R^m\)
which satisfies for all \(q\in U\) that there exists
\(\varepsilon\in(0,\infty)\) such that
\(A|_{\{x\in U\colon |x-q|<\varepsilon\}}\) is an
\(\mathcal S\)-definable function.
\end{definition}
\end{tcolorbox}

\section{Preliminaries}\label{sec:preliminaries}

\subsection{Realizations of Euler equations over a field of germs}

\label{sec:germ-fields}

\begin{athm}{definition}{def:derivation}
Let $\mathcal S$ be a \PB, let $T$ be the theory of the real field with
names for all real constants and all \sdef{} functions, let $E$ be a
model of $T$, let $\delta\colon E\to E$ be a derivation, for every
$m\in\N$ and every \sdef{} $V\subseteq\R^m$ let $V\p{E}$ be the
interpretation of $V$ in $E$, and for every $m\in\N$, every \sdef{}
$V\subseteq\R^m$, and every \sdef{} $f\colon V\to\R$ let
$f_E\colon V\p{E}\to E$ be the interpretation of $f$ in $E$ \cfload.
Then we say that $\delta$ is a $T$-derivation on $E$ if and only if
for all $m\in\N$, all open \sdef{} $V\subseteq\R^m$,
all \sdef{} $f\in C^1\p{V,\R}$, and all
$x=\p{x_1,x_2,\dots,x_m}\in V\p{E}$ it holds that
$\delta\p{f_E\p{x}}=\sum_{j=1}^m\p{\partial_j f}_E\p{x}\delta\p{x_j}$ \cfout.
\end{athm}

\begin{athm}{setting}{set:germs}
Let $\mathcal S$ be a \PB, let $T$ be the theory of the real field with
names for all real constants and all \sdef{} functions,
let $I$ be a nonempty set, let $\mathcal U$ be an ultrafilter on $I$,
let $\Bbbk=\R^I/\mathcal U$, let $\mathscr M$ be an elementary extension of $\Bbbk$,
let $r\in\mathscr M$ satisfy for all $a\in\Bbbk_{>0}$ that $0<r<a$,
let $\dcl_T$ be definable closure in the language of $T$,
let $K=\dcl_T\p{\Bbbk,r}$, let $\eth$ be the Euler derivation
$r\tfrac{\mathrm d}{\mathrm dr}$ on the field of unary $\Bbbk$-definable germs
at $0^+$ evaluated at $r$, let
$\Lambda=\set{s\in\R\colon \p{\p{0,\infty}\ni x\mapsto x^s\in\R}
                  \text{ is }\mathcal S\text{-definable}}$,
let $v$ be the valuation of the convex hull of $\Bbbk$ in any
elementary extension of $K$ with $v\p{r}=1$
and $v\p{0}=\infty$, let $\res$ be the residue function of $v$, and
assume for all $m\in\N$, $x=\p{x_1,x_2,\dots,x_m}\in\p{\mathscr M}^m$ that
$v\p{x}=\min_{1\le j\le m}v\p{x_j}$ \cfload.
\end{athm}

\begin{athm}{lemma}{lem:power-law}
Let $\mathcal S$ be a \PB, let $a\in\p{0,\infty}$, and let
$f\colon\p{0,a}\to\R\backslash\set{0}$ be \sdef{} (cf.\ Miller~\cite[Proposition]{pb-miller}) \cfload.
Then there exist $s\in\R$, $c\in\R\backslash\set{0}$ such that
\begin{enumerate}[label=(\roman*)]
\item\llabel{exponent} it holds that $\p{\p{0,\infty}\ni x\mapsto x^s\in\R}$
is \sdef{} and
\item\llabel{limits} it holds that
$\limsup_{t\to0}\abs{t^{-s}f\p{t}-c}=0
 $ and $\limsup_{t\to0}\abs{\frac{tf'\p{t}}{f\p{t}}-s}=0$.
\end{enumerate}
\cfout
\end{athm}

\begin{aproof}
Throughout this proof let $u\colon\p{a^{-1},\infty}\to\p{0,\infty}$ satisfy
for all $x\in\p{a^{-1},\infty}$ that $u\p{x}=\abs{f\p{1/x}}$ and let
$L\colon\p{0,\infty}\to\br{0,\infty}$ satisfy for all $t\in\p{0,\infty}$ that
$L\p{t}=\limsup_{x\to\infty}\frac{u\p{tx}}{u\p{x}}$ \cfload.
\argument{the o-minimal monotonicity theorem; the assumption that $f$ is \sdef{}}{
 that for all $t\in\p{0,\infty}$ it holds that
 \begin{equation}\llabel{ratio-limit}
 L\p{t}=\liminf_{x\to\infty}\frac{u\p{tx}}{u\p{x}}
 =\limsup_{x\to\infty}\frac{u\p{tx}}{u\p{x}}\dott
 \end{equation}}
\argument{the assumption that $\mathcal S$ is polynomially bounded;
 the fact that $u$ and $1/u$ are \sdef{}}{
 that there exists $n\in\N\cap\p{a^{-1},\infty}$ such that for all
 $x\in\co{n,\infty}$ it holds that $x^{-n}\le u\p{x}\le x^n$\dott}
\argument{the fact that $\forall\,x\in\co{n,\infty}\colon x^{-n}\le u\p{x}\le x^n$;
 the squeeze theorem}{
 that for all $t\in\p{1,\infty}$ it holds that
 \begin{equation}\llabel{iterate}
 \textstyle t^{-n}\le\liminf_{j\to\infty}\p{\frac{u\p{t^jn}}{u\p{n}}}^{1/j}
 \le\limsup_{j\to\infty}\p{\frac{u\p{t^jn}}{u\p{n}}}^{1/j}\le t^n\dott
 \end{equation}}
\argument{the logarithm product rule;
 the fact that $u\p{\p{a^{-1},\infty}}\subseteq\p{0,\infty}$}{
 that for all $j\in\N$, $t\in\p{1,\infty}$ it holds that
 \begin{equation}\llabel{products}
 \textstyle j^{-1}\log\frac{u\p{t^jn}}{u\p{n}}=j^{-1}\sum_{k=1}^j\log\frac{u\p{t^kn}}{u\p{t^{k-1}n}}\dott
 \end{equation}}
\argument{\lref{products}; \lref{iterate}; \lref{ratio-limit}; the Ces\`aro mean theorem}{
 that for all $t\in\p{1,\infty}$ it holds that
 $t^{-n}\le L\p{t}\le t^n$\dott}
\argument{\lref{ratio-limit}; the limit theorem for reciprocals; the fact that $L\p{1}=1$;
 the fact that $L\p{\p{1,\infty}}\subseteq\p{0,\infty}$;
 the fact that for all $t\in\p{0,1}$, $x\in\p{a^{-1}/t,\infty}$ it holds that
 $\frac{u\p{tx}}{u\p{x}}=\p{\frac{u\p{t^{-1}tx}}{u\p{tx}}}^{-1}$}{
 that $L\p{\p{0,\infty}}\subseteq\p{0,\infty}$\dott}
\argument{\lref{ratio-limit}; the limit theorem for products;
 the fact that $L\p{\p{0,\infty}}\subseteq\p{0,\infty}$;
 the fact that for all $t,z\in\p{0,\infty}$, $x\in\p{a^{-1},\infty}$ with
 $\min\set{zx,tzx}>a^{-1}$ it holds that
 $\frac{u\p{tzx}}{u\p{x}}=\frac{u\p{tzx}}{u\p{zx}}\frac{u\p{zx}}{u\p{x}}$}{
 that for all $t,z\in\p{0,\infty}$ it holds that
 \begin{equation}\llabel{multiplicative}
 L\p{t}\in\p{0,\infty}\qquad\text{and}\qquad L\p{tz}=L\p{t}L\p{z}\dott
 \end{equation}}
\argument{\lref{multiplicative}; the monotone multiplicative Cauchy equation; the o-minimal monotonicity theorem;
 the fact that $L$ is \sdef{}}{
 that there exists $s\in\R$ such that for all $t\in\p{0,\infty}$
 it holds that $L\p{t}=t^{-s}$\dott}
\argument{the fact that $L$ is \sdef{};
 the fact that $\forall\,t\in\p{0,\infty}\colon t^s=L\p{1/t}$}{\lref{exponent}\dott}
In the following let $w\colon\p{a^{-1},\infty}\to\p{0,\infty}$ satisfy for all
$x\in\p{a^{-1},\infty}$ that $w\p{x}=x^su\p{x}$ \cfload.
\argument{\lref{exponent}; the fact that $L\p{2}=2^{-s}$;
 the o-minimal monotonicity theorem}{
 that for all $h\in\set{w,1/w}$ it holds that $h$ is eventually monotone
 and that
 \begin{equation}\llabel{doubling}
 \limsup_{x\to\infty}\abs{\tfrac{h\p{2x}}{h\p{x}}-1}=0\dott
 \end{equation}}
\argument{\lref{doubling}; the o-minimal monotonicity theorem; the assumption that
 $\mathcal S$ is polynomially bounded; the fact that for all strictly
 increasing \sdef{} $h\colon\p{n,\infty}\to\R$ it holds that $h^{-1}$ is \sdef{}}{
 that for all $h\in\set{w,1/w}$ with $\liminf_{x\to\infty}h\p{x}=\infty$
 there exist $k\in\N$, $b\in\p{n,\infty}$ such that for all
 $x\in\co{b,\infty}$ it holds that
 \begin{equation}\llabel{inverse}
 x^{1/k}\le h\p{x}\qquad\text{and}\qquad h\p{2x}\le 2^{\frac1{2k}}h\p{x}\dott
 \end{equation}}
\argument{\lref{inverse}; the telescoping product identity}{
 that for all $h\in\set{w,1/w}$ with $\liminf_{x\to\infty}h\p{x}=\infty$
 there exist $k\in\N$, $b\in\p{n,\infty}$ such that for all $j\in\N$ it holds that
 \begin{equation}\llabel{iteration}
 2^{j/k}b^{1/k}\le h\p{2^jb}\le 2^{\frac j{2k}}h\p{b}\dott
 \end{equation}}
\argument{\lref{iteration}; the o-minimal monotonicity theorem;
 the fact that for all $k\in\N$ it holds that $\liminf_{j\to\infty}2^{\frac j{2k}}=\infty$}{
 that there exists $d\in\p{0,\infty}$ such that
 $\limsup_{x\to\infty}\abs{w\p{x}-d}=0$\dott}
\argument{the o-minimal monotonicity theorem; the fact that $w$ is \sdef{}}{
 that $\liminf_{x\to\infty}xw'\p{x}=\limsup_{x\to\infty}xw'\p{x}$\dott}
\argument{the fact that $\liminf_{x\to\infty}xw'\p{x}=\limsup_{x\to\infty}xw'\p{x}$; l'H\^opital's rule; the product rule;
 the fact that $\limsup_{x\to\infty}\abs{w\p{x}-d}=0$;
 the fact that $\forall\,x\in\p{n,\infty}\colon xw\p{x}/x=w\p{x}$}{
 that $\limsup_{x\to\infty}\abs{xw'\p{x}}=0$\dott}
\argument{the chain rule; the o-minimal monotonicity theorem;
 the fact that $\limsup_{x\to\infty}\p{\abs{w\p{x}-d}+\abs{xw'\p{x}}}=0$}{
 that there exists $c\in\set{-d,d}$ such that
 $\limsup_{t\to0}\abs{t^{-s}f\p{t}-c}=0$ and
 $\limsup_{t\to0}\abs{\frac{tf'\p{t}}{f\p{t}}-s}=0$\dott}
\end{aproof}

\begin{athm}{lemma}{lem:powers}
Assume \cref{set:germs} \cfload.
Then
\begin{enumerate}[label=(\roman*)]
\item\llabel{family} for all $m\in\N$ and all \sdef{}
$f\colon\R^m\times\p{0,\infty}\to\R$ there exists a finite $A\subseteq\Lambda$
such that for all $b\in\Bbbk^m$ with $f\p{b,r}\ne0$ there exist
$s\in A$, $c\in\Bbbk\backslash\set{0}$ such that $v\p{f\p{b,r}-cr^s}>s$,
\item\llabel{field} it holds that $K\models T$, $v\p{K\backslash\set{0}}=\Lambda$,
and $\res K=\Bbbk$,
\item\llabel{derivative} it holds that $\eth$ is a \Tder{} on $K$
and that $\forall\,h\in K\colon v\p{\eth h}\ge v\p{h}$, and
\item\llabel{unit} it holds for all $h\in K$ with $\abs h\le1$ that $\abs{\eth h}\le1$.
\end{enumerate}
\cfout
\end{athm}

\begin{aproof}
Throughout this proof let $m\in\N$, let $f\colon\R^m\times\p{0,\infty}\to\R$
be \sdef{}, let $B=\set{b\in\R^m\colon
\exists\,a\in\p{0,\infty}\colon\forall\,x\in\p{0,a}\colon f\p{b,x}\ne0}$,
and let $\lambda\colon B\to\R$ satisfy for all $b\in B$ that
$\lambda\p{b}=\limsup_{x\to0}\frac{x\partial_{m+1}f\p{b,x}}{f\p{b,x}}$ \cfload.
\argument{\cref{lem:power-law}; the assumption that $f$ is \sdef{}}{
 that $\lambda\p{B}\subseteq\Lambda$ and that for all $b\in B$, $t\in\p{0,\infty}$
 it holds that
 \begin{equation}\llabel{ratio}
 \textstyle t^{\lambda\p{b}}=\lim_{x\to0}\frac{f\p{b,tx}}{f\p{b,x}}\dott
 \end{equation}}
\argument{\lref{ratio}; the definable choice theorem}{
 that $\lambda$ is \sdef{} and that
 $\set{\p{s,t,y}\in\lambda\p{B}\times\p{0,\infty}\times\R\colon y=t^s}$ is \sdef{}\dott}
\argument{the fact that $\set{\p{s,t,y}\in\lambda\p{B}\times\p{0,\infty}\times\R\colon y=t^s}$ is \sdef{};
 the fact that $\forall\,t\in\p{0,\infty},\ s\in\R\colon\partial_s t^s=t^s\log t$}{
 that for all $s\in\operatorname{int}\p{\lambda\p{B}}$ it holds that
 $\p{\p{0,\infty}\ni t\mapsto\log t\in\R}$ is \sdef{}\dott}
\argument{the fact that for all $s\in\operatorname{int}\p{\lambda\p{B}}$ it holds that
 $\p{\p{0,\infty}\ni t\mapsto\log t\in\R}$ is \sdef{}; the assumption that $\mathcal S$ is polynomially bounded;
 the fact that $\exp=\log^{-1}$;
 the fact that $\forall\,j\in\N\colon\liminf_{t\to\infty}t^{-j}\exp\p{t}=\infty$}{
 that $\operatorname{int}\p{\lambda\p{B}}=\varnothing$\dott}
\argument{the fact that $\operatorname{int}\p{\lambda\p{B}}=\varnothing$; the assumption that $\mathcal S$ is o-minimal;
 the fact that $\lambda\p{B}$ is \sdef{}}{
 that $\lambda\p{B}$ is finite\dott}
\argument{the fact that $\lambda\p{B}$ is finite; the fact that $\lambda\p{B}\subseteq\Lambda$;
 \cref{lem:power-law}; \L o\'s's theorem}{
 \lref{family}\dott}
\argument{the definable choice theorem; the Tarski--Vaught test; \lref{family};
 the fact that $\forall\,s\in\Lambda\colon r^s\in K$}{\lref{field}\dott}
\argument{the chain rule; \itref{lem:power-law}{limits}; \L o\'s's theorem;
 the fact that $\forall\,s\in\Lambda\colon \eth\p{r^s}=sr^s$}{
 \lref{derivative}\dott}
\argument{\lref{derivative}; \lref{field}; the fact that $\eth\p{\Bbbk}=\set{0}$;
 the fact that $\forall\,h\in K\colon\p{\abs h\le1}\Longrightarrow\p{v\p{h-\res h}>0}$}{
 \lref{unit}\dott}
\end{aproof}

\begin{athm}{lemma}{lem:distortion}
Let $\mathcal S$ be a \PB, let $m\in\N$, let
$f\colon\R^m\times\R\to\R$ be \sdef{}, and for every $P\subseteq\R^m\times\R$
and every $b\in\R^m$ let $P_b=\set{t\in\R\colon\p{b,t}\in P}$ \cfload.
Then there exist $c\in\p{0,\infty}$, $N\in\N$ and an \sdef{}
$P\subseteq\R^m\times\R$ such that for all $b\in\R^m$ it holds that
\begin{enumerate}[label=(\roman*)]
\item\llabel{partition} it holds that $0\in P_b$ and $\#P_b\le N$,
\item\llabel{log} it holds for all $x\in\R\backslash P_b$ that
$f\p{b,\cdot}$ is differentiable at $x$ and that
$\dist\p{x,P_b}\abs{\partial_{m+1}f\p{b,x}}\le c\abs{f\p{b,x}}$, and
\item\llabel{variation} it holds for all $x,y\in\R$ with
$2\abs{x-y}<\dist\p{x,P_b}$ that
\begin{equation}\llabel{variation-formula}
 \dist\p{x,P_b}\abs{f\p{b,x}-f\p{b,y}}
 \le 2c\abs{x-y}\max\set{\abs{f\p{b,x}},\abs{f\p{b,y}}}.
\end{equation}
\end{enumerate}
\cfout
\end{athm}

\begin{aproof}
Throughout this proof let $\p{u_b}_{b\in\R^m}$ satisfy for all $b\in\R^m$ that
$u_b=f\p{b,\cdot}$, let $\p{D_b}_{b\in\R^m}$ satisfy for all $b\in\R^m$ that
$D_b=\set{x\in\Dom\p{u_b'}\colon u_b\p{x}\ne0}$, and let
$\p{\ell_b}_{b\in\R^m}\in\p{\co{0,\infty}^{\R}}^{\R^m}$ satisfy for all $b\in\R^m$, $x\in\R$ that
\begin{equation}\llabel{logarithmic}
 \ell_b\p{x}=
 \begin{cases}
 \abs{\frac{u_b'\p{x}}{u_b\p{x}}} &\colon x\in D_b\\
 0 &\colon x\notin D_b\ifnocf.
 \end{cases}
\end{equation}
\cfload[.]
\argument{\lref{logarithmic}; the assumption that $f$ is \sdef{};
 the fact that for all $b\in\R^m$ it holds that $u_b=f\p{b,\cdot}$;
 the fact that $\partial_{m+1}f$ is \sdef{}}{
 that $\p{\R^m\times\R\ni\p{b,x}\mapsto\ell_b\p{x}\in\R}$ is \sdef{}\dott}
\argument{the $C^1$ cell decomposition theorem; the uniform monotonicity theorem;
 the assumption that $f$ is \sdef{}; the fact that for all $b\in\R^m$ it holds that $u_b=f\p{b,\cdot}$;
 the fact that $\p{\R^m\times\R\ni\p{b,x}\mapsto\ell_b\p{x}\in\R}$ is \sdef{}}{
 that there exist $N\in\N$ and an \sdef{} $P\subseteq\R^{m+1}$ with
 $\forall\,b\in\R^m\colon\p{0\in P_b}\land\p{\#P_b\le N}$
 such that for every $b\in\R^m$ and every open interval $J\subseteq\R$ with
 $J\cap P_b=\varnothing$ it holds that $u_b|_J\in C^1\p{J,\R}$, that
 \begin{equation}\llabel{zero}
 \p{0\notin u_b\p{J}}\lor\p{u_b\p{J}=\set{0}},
 \end{equation}
 and that
 $\abs{u_b}|_J$ and $\ell_b|_J$ are monotone\dott}
In the following let $\p{d_b}_{b\in\R^m}\in\p{\co{0,\infty}^{\R}}^{\R^m}$
satisfy for all $b\in\R^m$, $x\in\R$ that
$d_b\p{x}=\dist\p{x,P_b}$ \cfload.
\argument{\lref{logarithmic}; \lref{zero}; the chain rule; the fundamental theorem of calculus;
 the fact that for all $b\in\R^m$, $x\in\R\backslash P_b$,
 $J\in\Power{\R}$ with $J=\p{x-d_b\p{x},x+d_b\p{x}}$ and $u_b\p{x}\ne0$
 it holds that $u_b|_J\in C^1\p{J,\R}$, that $0\notin u_b\p{J}$, and that
 $\abs{u_b}|_J$ and $\ell_b|_J$ are monotone}{
 that for all $b\in\R^m$, $x\in\R\backslash P_b$, $y\in\R$ with
 $u_b\p{x}\ne0$ and $\abs{y-x}<d_b\p{x}$ it holds that
 \begin{equation}\llabel{log-change}
 \abs{\log\abs{u_b\p{y}}-\log\abs{u_b\p{x}}}
 =\int_{\min\set{x,y}}^{\max\set{x,y}}\ell_b\p{t}\,\mathrm dt\dott
 \end{equation}}
\argument{\lref{log-change}; the fact that for all $b\in\R^m$, $x\in\R\backslash P_b$
 with $u_b\p{x}\ne0$ it holds that $d_b\p{x}>0$,
 that $0\notin u_b\p{\p{x-d_b\p{x},x+d_b\p{x}}}$, and that
 $\ell_b|_{\p{x-d_b\p{x},x+d_b\p{x}}}$ is monotone}{
 that for all $b\in\R^m$, $x\in\R\backslash P_b$ with $u_b\p{x}\ne0$
 there exists $y\in\set{x-d_b\p{x}/2,x+d_b\p{x}/2}$ such that $u_b\p{y}\ne0$ and
 \begin{equation}\llabel{ratio}
 \max\set{\abs{\tfrac{u_b\p{x}}{u_b\p{y}}},\abs{\tfrac{u_b\p{y}}{u_b\p{x}}}}
 \ge \exp\p{\tfrac{d_b\p{x}\ell_b\p{x}}{2}}\dott
 \end{equation}}
In the following let
$H=\set{t\in\co{0,\infty}\colon\exists\,b\in\R^m,\ x\in\R\backslash P_b\colon
t=d_b\p{x}\ell_b\p{x}}$ \cfload.
\argument{the definable choice theorem; the fact that $P$ is \sdef{};
 the fact that $\p{\R^m\times\R\ni\p{b,x}\mapsto\ell_b\p{x}\in\R}$ is \sdef{};
 the fact that for all $b\in\R^m$, $x\in\R$ it holds that $d_b\p{x}=\dist\p{x,P_b}$}{
 that there exist an \sdef{} $\beta\colon\R\to\R^m$ and an \sdef{} $\xi\colon\R\to\R$ such that
 for all $t\in\p{0,\infty}$ with $H\cap\p{2t,\infty}\ne\varnothing$ it holds that
 \begin{equation}\llabel{choice}
 \xi\p{t}\notin P_{\beta\p{t}}\qquad\text{and}\qquad
 d_{\beta\p{t}}\p{\xi\p{t}}\ell_{\beta\p{t}}\p{\xi\p{t}}>2t\dott
 \end{equation}}
\argument{\lref{choice}; \lref{ratio}; \lref{logarithmic};
 the assumption that $f$ is \sdef{}; the fact that $P$ is \sdef{};
 the fact that for all $b\in\R^m$, $x\in\R$ it holds that $d_b\p{x}=\dist\p{x,P_b}$;
 the fact that $\beta$ and $\xi$ are \sdef{}}{
 that there exists an \sdef{} $h\colon\R\to\R$ such that for all
 $t\in\p{0,\infty}$ with $H\cap\p{2t,\infty}\ne\varnothing$ it holds that
 \begin{equation}\llabel{dominate}
 h\p{t}\ge\exp\p{t}\dott
 \end{equation}}
\argument{\lref{dominate}; the assumption that $\mathcal S$ is polynomially bounded;
 the fact that $\forall\,j\in\N\colon\liminf_{t\to\infty}t^{-j}\exp\p{t}=\infty$}{
 that there exists $c\in\p{0,\infty}$ such that $H\subseteq\br{0,c}$\dott}
\argument{\lref{logarithmic}; \lref{zero}; the fact that $H\subseteq\br{0,c}$;
 the fact that for all $b\in\R^m$, $x\in\R\backslash P_b$ with $u_b\p{x}=0$
 it holds that $u_b'\p{x}=0$}{
 that for all $b\in\R^m$, $x\in\R\backslash P_b$ it holds that
 \begin{equation}\llabel{bound}
 d_b\p{x}\abs{u_b'\p{x}}\le c\abs{u_b\p{x}}\dott
 \end{equation}}
\argument{\lref{bound}; \lref{zero}; the mean value theorem; the reverse triangle inequality;
 the fact that for all $b\in\R^m$, $x\in\R\backslash P_b$ it holds that
 $\abs{u_b}|_{\p{x-d_b\p{x},x+d_b\p{x}}}$ is monotone}{
 \lref{partition,log,variation}\dott}
\end{aproof}

\begin{athm}{lemma}{lem:nest}
Assume \cref{set:germs}, let $L$ be a countably saturated elementary
extension of $K$, let $E$ be an elementary intermediate field of $L/K$
with $v\p{E\backslash\set{0}}=\Lambda$ and $\res E=\Bbbk$, and let
$\mathcal B$ be a nonempty nest of closed valuation balls in $E$
with $\bigcap_{G\in\mathcal B}G=\varnothing$ \cfload.
Then there exists $x\in L\backslash E$ such that
$v\p{\dcl_T\p{E,x}\backslash\set{0}}=\Lambda$ and
$\res\dcl_T\p{E,x}=\Bbbk$ \cfout.
\end{athm}

\begin{aproof}
Throughout this proof let $B_{\cdot,\cdot}\colon E\times\Lambda\to\Power{E}$
satisfy for all $a\in E$, $s\in\Lambda$ that
$B_{a,s}=\set{z\in E\colon v\p{z-a}\ge s}$ and let
$H=\set{s\in\Lambda\colon\exists\,a\in E\colon B_{a,s}\in\mathcal B}$ \cfload.
\argument{the assumption that $\mathcal B$ is a nonempty nest of closed valuation balls in $E$;
 the assumption that $\bigcap_{G\in\mathcal B}G=\varnothing$; the ultrametric inequality;
 the assumption that $v\p{E\backslash\set{0}}=\Lambda$}{
 that $H\ne\varnothing$ and that for all $h\in H$ there exists $s\in H$ such that $h<s$\dott}
\argument{the fact that $H\ne\varnothing$;
 the fact that for all $h\in H$ there exists $s\in H$ such that $h<s$;
 the fact that $H\subseteq\R$; the fact that $\Q$ is countable;
 the fact that for all $a,b\in\R$ with $a<b$ it holds that $\Q\cap\p{a,b}\ne\varnothing$}{
 that there exist $a\in E^\N$, $s\in\Lambda^\N$, $t\in\Q^\N$ such that
 for all $j\in\N$ it holds that
 \begin{equation}\llabel{nest}
 t_j<s_j<t_{j+1},\quad B_{a_j,s_j}\in\mathcal B,\quad\text{and}\quad
 \forall\,h\in H\colon\exists\,k\in\N\colon h<s_k\dott
 \end{equation}}
\argument{\lref{nest}; the assumption that $\mathcal B$ is a nest of closed valuation balls in $E$;
 the ultrametric inequality}{
 that for all $G\in\mathcal B$ there exists $k\in\N$ such that $B_{a_k,s_k}\subseteq G$\dott}
\argument{the fact that for all $G\in\mathcal B$ there exists $k\in\N$ such that $B_{a_k,s_k}\subseteq G$;
 the assumption that $\bigcap_{G\in\mathcal B}G=\varnothing$}{
 that
 \begin{equation}\llabel{empty-intersection}
 \bigcap_{k=1}^\infty B_{a_k,s_k}=\varnothing\dott
 \end{equation}}
\argument{\lref{nest}; the assumption that $L$ is countably saturated;
 the fact that $\forall\,j,k\in\N\colon\p{j<k}\Longrightarrow\p{\abs{a_k-a_j}<r^{t_j}}$}{
 that there exists $x\in L$ such that for all $j\in\N$ it holds that
 $\abs{x-a_j}\le r^{t_j}$\dott}
\argument{\lref{nest}; \lref{empty-intersection}; the ultrametric inequality;
 the fact that $\forall\,j\in\N\colon v\p{x-a_{j+1}}\ge t_{j+1}>s_j$}{
 that $x\notin E$ and that for all $b\in E$ there exists $k\in\N$ such
 that for all $j\in\N\cap\co{k,\infty}$ it holds that
 \begin{equation}\llabel{cut}
 v\p{x-a_j}\ge s_j>v\p{x-b}=v\p{a_j-b}\dott
 \end{equation}}
In the following let $f\colon L\to L$ be $E$-definable with $f\p{x}\ne0$ \cfload.
\argument{\cref{lem:distortion}; the assumption that $E\preccurlyeq L$;
 \lref{cut}; the ultrametric inequality}{
 that there exist a nonempty finite $A\subseteq E$ and $j\in\N$, $c\in\p{0,\infty}$
 such that $v\p{x-a_j}>v\p{\dist\p{x,A}}$ and
 \begin{equation}\llabel{preserve}
 \abs{f\p{x}-f\p{a_j}}
 \le\tfrac{c\abs{x-a_j}}{\dist\p{x,A}}
 \max\set{\abs{f\p{x}},\abs{f\p{a_j}}}\dott
 \end{equation}}
\argument{\lref{preserve}; the fact that $f\p{a_j}\in E$;
 the fact that $v\p{\frac{c\abs{x-a_j}}{\dist\p{x,A}}}>0$}{
 that for all $E$-definable $h\colon L\to L$ with $h\p{x}\ne0$ there exists
 $b\in E$ such that $v\p{h\p{x}-b}>v\p{h\p{x}}$\dott}
\argument{the definable choice theorem; the ultrametric inequality;
 the assumption that $v\p{E\backslash\set{0}}=\Lambda$; the assumption that
 $\res E=\Bbbk$; the fact that for all $y\in\dcl_T\p{E,x}\backslash\set{0}$
 there exists $b\in E$ such that $v\p{y-b}>v\p{y}$}{
 that $v\p{\dcl_T\p{E,x}\backslash\set{0}}=\Lambda$ and $\res\dcl_T\p{E,x}=\Bbbk$\dott}
\end{aproof}

\begin{athm}{lemma}{lem:retraction}
Let $\p{L,v}$ be a valued field, let $F$ be a spherically complete
valued subfield of $L$, and let $\Gamma=v\p{F\backslash\set{0}}$ \cfload.
Then there exists an $F$-linear $R\colon L\to F$ with $R|_F=\id_F$
such that for all $u\in L$, $s\in\Gamma$ with $v\p{u}\ge s$
it holds that $v\p{Ru}\ge s$ \cfout.
\end{athm}

\begin{aproof}
Throughout this proof let $\mathcal P$ be the set of all $F$-linear functions
$T\colon W\to F$ on $F$-linear subspaces $W\subseteq L$ with
$F\subseteq W$, $T|_F=\id_F$, and
$\forall\,u\in W,\ s\in\Gamma\colon\p{v\p{u}\ge s}\Longrightarrow\p{v\p{Tu}\ge s}$ \cfload.
\argument{the fact that $\id_F$ is $F$-linear;
 the fact that $\forall\,u\in F\colon v\p{\id_F\p{u}}=v\p{u}$}{
 that $\id_F\in\mathcal P$\dott}
\argument{the fact that for every nonempty chain $\mathcal C$ in
 $\p{\mathcal P,\subseteq}$ and every $T_1,T_2\in\mathcal C$ it holds that
 $\p{T_1\subseteq T_2}\lor\p{T_2\subseteq T_1}$}{
 that for every nonempty chain $\mathcal C$ in
 $\p{\mathcal P,\subseteq}$ it holds that
 \begin{equation}\llabel{chain-union}
 \bigcup_{T\in\mathcal C}T\in\mathcal P\qquad\text{and}\qquad \forall\,T\in\mathcal C\colon T\subseteq\bigcup_{Q\in\mathcal C}Q\dott
 \end{equation}}
\argument{the fact that $\id_F\in\mathcal P$; \lref{chain-union}; Zorn's lemma}{
 that there exists $P\in\mathcal P$ such that for all $Q\in\mathcal P$
 with $P\subseteq Q$ it holds that $P=Q$\dott}
In the following let $V=\Dom\p{P}$, for every $z\in L\backslash V$ let
$A_z=\set{\p{u,s}\in V\times\Gamma\colon v\p{z-u}\ge s}$, and for every
$u\in V$, $s\in\Gamma$ let $B_{u,s}=\set{w\in F\colon v\p{w-Pu}\ge s}$ \cfload.
\argument{the ultrametric inequality; the fact that $P\in\mathcal P$}{
 that for all $z\in L\backslash V$, $\p{u,s},\p{w,r}\in A_z$ with $s\le r$ it holds that
 $v\p{Pu-Pw}\ge s$ and $B_{w,r}\subseteq B_{u,s}$\dott}
\argument{the assumption that $F$ is spherically complete; the fact that for all $z\in L\backslash V$,
 $\p{u,s},\p{w,r}\in A_z$ with $s\le r$ it holds that $B_{w,r}\subseteq B_{u,s}$}{
 that for all $z\in L\backslash V$ there exists $w\in F$ such that for all $\p{u,s}\in A_z$
 it holds that
 \begin{equation}\llabel{balls}
 v\p{w-Pu}\ge s\dott
 \end{equation}}
\argument{\lref{balls}; the fact that $P\in\mathcal P$;
 the fact that $v\p{F\backslash\set{0}}=\Gamma$;
 the fact that for all $z\in L\backslash V$, $u\in V$, $b\in F\backslash\set{0}$
 it holds that $u+bz=b\p{z-\p{-u/b}}$}{
 that for all $z\in L\backslash V$ there exist $w\in F$, $Q\in\mathcal P$
 with $\Dom\p{Q}=V+Fz$ such that for all $u\in V$, $b\in F$ it holds that
 \begin{equation}\llabel{extend}
 Q\p{u+bz}=Pu+bw\dott
 \end{equation}}
\argument{\lref{extend}; the fact that for all $Q\in\mathcal P$ with $P\subseteq Q$ it holds that $P=Q$}{
 that $V=L$\dott}
\argument{the fact that $P\in\mathcal P$; the fact that $\Dom\p{P}=L$}{
 that there exists an $F$-linear $R\colon L\to F$ with $R|_F=\id_F$
 such that for all $u\in L$, $s\in\Gamma$ with $v\p{u}\ge s$ it holds that $v\p{Ru}\ge s$\dott}
\end{aproof}

\begin{athm}{lemma}{lem:pb-germ-extension}
Assume \cref{set:germs} (cf.\ Kaplan~\cite[Corollary~7.4]{pb-kaplan}) \cfload.
Then there exist a spherically complete valued field $F$ and
a \Tder{} $\delta\colon F\to F$ such that
\begin{enumerate}[label=(\roman*)]
\item\llabel{extension} it holds that $F$ is an elementary extension of $K$,
\item\llabel{immediate} it holds that $v\p{F\backslash\set{0}}=\Lambda$
and $\res F=\Bbbk$,
\item\llabel{leading} for all $h\in F\backslash\set{0}$ there exists
$c\in\Bbbk\backslash\set{0}$ such that $v\p{h-cr^{v\p{h}}}>v\p{h}$,
\item\llabel{constants} it holds that $\delta|_K=\eth$ and $\ker\delta=\Bbbk$,
\item\llabel{valuation} it holds for all $h\in F$ that $v\p{\delta h}\ge v\p{h}$, and
\item\llabel{jets} it holds for all $h\in F$, $c\in\Bbbk$,
$s\in\Lambda$, $j\in\N$ with $v\p{h-cr^s}>s$ that
$v\p{\delta^j h-s^jcr^s}>s$.
\end{enumerate}
\cfout
\end{athm}

\begin{aproof}
Throughout this proof let $\mathcal V$ be a nonprincipal ultrafilter on $\N$,
let $\p{L,\partial}=\p{K,\eth}^\N/\mathcal V$, and let
$\mathcal A$ be the set of all elementary intermediate fields $E$ of
$L/K$ with $v\p{E\backslash\set{0}}=\Lambda$ and $\res E=\Bbbk$ \cfload.
\argument{\cref{lem:powers}; \L o\'s's theorem; the elementary chain theorem;
 Zorn's lemma}{
 that there exists $F\in\mathcal A$ such that for all $E\in\mathcal A$
 with $F\subseteq E$ it holds that $E=F$\dott}
\argument{the countable saturation theorem for ultraproducts;
 the fact that $\mathcal V$ is nonprincipal; \cref{lem:nest};
 the Tarski--Vaught test; the definable choice theorem;
 the fact that $\forall\,E\in\mathcal A\colon\p{F\subseteq E}\Longrightarrow\p{F=E}$}{
 that $F$ is spherically complete\dott}
\argument{the fact that $F\in\mathcal A$;
 the fact that $\forall\,h\in F\backslash\set{0}\colon v\p{r^{-v\p{h}}h}=0$}{
 \lref{extension,immediate,leading}\dott}
\argument{\cref{lem:retraction}; \lref{immediate}; the fact that $F$ is spherically complete}{
 that there exists an $F$-linear $R\colon L\to F$ with $R|_F=\id_F$
 such that for all $u\in L$, $s\in\Lambda$ with $v\p{u}\ge s$
 it holds that $v\p{Ru}\ge s$\dott}
In the following let $\delta=R\circ\partial|_F$ \cfload.
\argument{\cref{lem:powers}; \L o\'s's theorem;
 the fact that $R$ is $F$-linear; the fact that $R|_F=\id_F$;
 the fact that $\partial|_K=\eth$; the fact that $\dcl_T\p{F}=F$}{
 that $\delta$ is a \Tder{} on $F$ and that $\delta|_K=\eth$\dott}
\argument{\cref{lem:powers}; \L o\'s's theorem;
 the fact that for all $u\in L$ with $v\p{u}\ge0$ it holds that $v\p{Ru}\ge0$}{
 that for all $u\in L$ with $\abs{u}\le1$ it holds that
 $\abs{\partial u}\le1$ and $v\p{R\partial u}\ge0$\dott}
\argument{the product rule; the fact that $\delta\p{\Bbbk}=\set{0}$;
 the fact that for all $u\in L$ with $\abs{u}\le1$ it holds that $v\p{R\partial u}\ge0$;
 the fact that for all $y\in F$ with $v\p{y}\ge0$ there exists
 $a\in\Bbbk_{>0}$ such that $\abs{y/a}\le1$}{
 that for all $y\in F$ with $v\p{y}\ge0$ it holds that $v\p{\delta y}\ge0$\dott}
\argument{the product rule; the fact that $\forall\,s\in\Lambda\colon\delta\p{r^s}=sr^s$;
 the fact that for all $h\in F\backslash\set{0}$ it holds that $v\p{r^{-v\p{h}}h}=0$;
 the fact that for all $y\in F$ with $v\p{y}\ge0$ it holds that $v\p{\delta y}\ge0$}{
 \lref{valuation}\dott}
\argument{\lref{valuation}; the fact that $\forall\,s\in\Lambda\colon \delta\p{r^s}=sr^s$;
 the fact that $\forall\,j\in\N,\ s\in\Lambda\colon\delta^j\p{r^s}=s^jr^s$}{
 \lref{jets}\dott}
\argument{\lref{leading}; \lref{jets}; the fact that $\delta|_K=\eth$;
 the fact that $\delta\p{\Bbbk}=\set{0}$;
 the fact that for all $h\in F$ with $v\p{h}=0$ it holds that $v\p{h-\res h}>0$}{
 \lref{constants}\dott}
\end{aproof}

\begin{athm}{definition}{def:realization}
Let $\mathcal S$ be a \PB, let $I$ be a nonempty set, let $\mathcal U$
be an ultrafilter on $I$, let $\Bbbk=\R^I/\mathcal U$, let $E$ be an
elementary extension of $\Bbbk$, let $r\in E$ satisfy for all
$a\in\Bbbk_{>0}$ that $0<r<a$, let $\mathcal G$ be the ring of real unary
germs at $0^+$, let $t$ be the identity germ, let
$\mathcal H=\mathcal G^I/\mathcal U$\footnote{Note that for all $i\in I$,
$a\in\R^I\cup\mathcal G^I$ with $I=\set{i}$ it holds that $\br{a}=a_i$
(canonical identifications of $\Bbbk$ with $\R$ and of $\mathcal H$ with
$\mathcal G$ by evaluation at $i$).}, for every $c\in\R$ let $\kappa_c\in\mathcal G$
be the germ of the constant function with value $c$, let $\iota\colon E\to\mathcal H$
be a function, for every nonempty finite $J$ let
$\iota_J\colon E^J\to\mathcal H^J$ satisfy for all $x\in E^J$ that
$\iota_J\p{x}=\iota\p{x}=\p{\iota\p{x_j}}_{j\in J}$, and for every $m\in\N$ and every \sdef{} $f\colon\R^m\to\R$ let
$f^\#\colon\mathcal H^m\to\mathcal H$ satisfy for all $x=\p{x_i}_{i\in I}\in\p{\mathcal G^m}^I$
that $f^\#\p{\br{x}}=\br{\p{f\circ x_i}_{i\in I}}$ \cfload.
Then
\begin{enumerate}[label=(\roman*)]
\item\llabel{pointwise} we say that $\iota$ is a pointwise realization of $E$
if and only if
\begin{enumerate}[label=(\alph*)]
\item\llabel{base} it holds that $\iota\p{r}=\br{\p{t}_{i\in I}}$ and
$\forall\,c\in\R^I\colon\iota\p{\br{c}}=\br{\p{\kappa_{c_i}}_{i\in I}}$ and
\item\llabel{functions} it holds for all $m\in\N$, $x\in E^m$
and all \sdef{} $f\colon\R^m\to\R$ that
$\iota\p{f\p{x}}=f^\#\p{\iota_{\set{1,2,\dots,m}}\p{x}}$ and
\end{enumerate}
\item\llabel{differential} for every derivation $D\colon E\to E$
we say that $\iota$ is a pointwise differential realization of $\p{E,D}$
if and only if
\begin{enumerate}[label=(\alph*)]
\item\llabel{realization} it holds that $\iota$ is a pointwise realization of $E$ and
\item\llabel{derivative} it holds for all $x\in E$, $u=\p{u_i}_{i\in I}$,
$w=\p{w_i}_{i\in I}\in\mathcal G^I$ with $\iota\p{x}=\br{u}$ and $\iota\p{Dx}=\br{w}$ that
\begin{equation}\llabel{euler}
 \set{i\in\set{j\in I\colon u_j\text{ is continuously differentiable}}
 \colon tu_i'=w_i}\in\mathcal U.
\end{equation}
\end{enumerate}
\end{enumerate}
\cfout
\end{athm}

\begin{athm}{setting}{set:formal}
Assume \cref{set:germs}, let $F$ be a spherically complete elementary
extension of $K$ with $v\p{F\backslash\set{0}}=\Lambda$ and $\res F=\Bbbk$,
let $D$ be a \Tder{} on $F$ with $D|_K=\eth$ and $\ker D=\Bbbk$,
assume for all $x\in F$ that $v\p{Dx}\ge v\p{x}$, let $\mathcal G$ be the
ring of real unary germs at $0^+$, let $\mathcal H=\mathcal G^I/\mathcal U$,
let $t$ be the identity germ, let $\partial$ be the componentwise Euler
operator $t\tfrac{\mathrm d}{\mathrm dt}$ on the classes of differentiable
representatives in $\mathcal H$, for every $s\in\R$ let
\begin{equation}\llabel{order}
 \mathcal O_s=\set{\br{\p{u_i}_{i\in I}}\in\mathcal H\colon
 \set{i\in I\colon\limsup_{t\to0}t^{-s}\abs{u_i\p{t}}<\infty}\in\mathcal U},
\end{equation}
for every $A\subseteq F$ let $\overline A$ be the valuation closure of $A$ in $F$,
let $\mathfrak E=\set{E\in\Power{F}\colon K\subseteq E=\dcl_T\p{E}}$,
let $\mathfrak H=\set{E\in\mathfrak E\colon D\p{E}\subseteq E}$,
for every $E\in\mathfrak E$ let
$\mathfrak R_E=\set{\iota\in\mathcal H^E\colon
 \iota\text{ is a \realize{} of }E}$, and for every $E\in\mathfrak H$ let
$\mathfrak J_E=\set{\iota\in\mathfrak R_E\colon
 \iota\text{ is a \drealize{} of }\p{E,D}}$ \cfload.
\end{athm}

\begin{athm}{definition}{def:dimension}
Let $\mathcal S$ be a \PB, let $T$ be the theory of the real field with
names for all real constants and all \sdef{} functions, let $F$ be a
model of $T$, let $\dcl_T$ be definable closure in $F$, let $B\subseteq F$, and for every $m\in\N$ let
\begin{equation}\llabel{tuples}
 I_m=\set{x\in F^m\colon
 \forall\,j\in\set{1,2,\dots,m}\colon x_j\notin\dcl_T\p{B\cup
 \set{y\in F\colon\exists\,i\in\N\cap\p{0,j}\colon x_i=y}}}\ifnocf.
\end{equation}
\cfload[.]
Then
\begin{enumerate}[label=(\roman*)]
\item\llabel{set} we denote by $\dim_T\p{\cdot/B}\colon\Power{F}\to\Nzero\cup\set{\infty}$
the function which satisfies for all $A\subseteq F$ that
$\dim_T\p{A/B}=\sup\p{\set{0}\cup\set{m\in\N\colon A^m\cap I_m\ne\varnothing}}$
and
\item\llabel{tuple} for every $m\in\N$ we denote by
$\dim_T\p{\cdot/B}\colon F^m\to\Nzero$ the function which satisfies for all
$x=\p{x_1,x_2,\dots,x_m}\in F^m$ that
$\dim_T\p{x/B}=\dim_T\p{\set{x_1,x_2,\dots,x_m}/B}$.
\end{enumerate}
\cfout
\end{athm}

\begin{athm}{lemma}{lem:interior}
Let $\mathcal S$ be a \PB, let $T$ be the theory of the real field with
names for all real constants and all \sdef{} functions, let $F$ be a
model of $T$, let $E$ be a definably closed subfield of $F$, let
$m\in\N$, $x\in F^m$ satisfy $\rankT\p{x/E}=m$, and let $A\subseteq F^m$
be $E$-definable with $x\in A$ \cfload.
Then $x\in\operatorname{int}\p{A}$ \cfout.
\end{athm}

\begin{aproof}
\argument{the cell decomposition theorem; the dimension theorem for definable closure;
 the assumption that $A$ is $E$-definable}{
 that $\forall\,y\in A\backslash\operatorname{int}\p{A}\colon\rankT\p{y/E}<m$\dott}
\argument{the assumption that $x\in A$; the assumption that $\rankT\p{x/E}=m$;
 the fact that $\forall\,y\in A\backslash\operatorname{int}\p{A}\colon\rankT\p{y/E}<m$}{
 that $x\in\operatorname{int}\p{A}$\dott}
\end{aproof}

\begin{athm}{lemma}{lem:types}
Assume \cref{set:formal} \cfload.
Then
\begin{enumerate}[label=(\roman*)]
\item\llabel{base} it holds that $\mathfrak R_K=\mathfrak J_K$ and $\#\mathfrak J_K=1$,
\item\llabel{type} it holds for all $E\in\mathfrak E$, $\jmath\in\mathfrak R_E$,
$m\in\N$, $x\in E^m$ and all \sdef{} $A\subseteq\R^m$ that
\begin{equation}\llabel{test}
 \p{x\in A\p{F}}\quad\Longleftrightarrow\quad
 \p{\p{\mathbf 1_A}^\#\p{\jmath\p{x}}=1},
\end{equation}
\item\llabel{term} for all $E\in\mathfrak E$, $\jmath\in\mathfrak R_E$,
$x\in E$, $s\in\Lambda$, $c\in\Bbbk$ with $v\p{x-cr^s}>s$
there exists $\epsilon\in\p{0,\infty}$ such that
$\jmath\p{x}-ct^s\in\mathcal O_{s+\epsilon}$, and
\item\llabel{jets} it holds for all $x\in F$, $c\in\Bbbk$,
$s\in\Lambda$, $j\in\N$ with $v\p{x-cr^s}>s$ that
$v\p{D^jx-s^jcr^s}>s$.
\end{enumerate}
\cfout
\end{athm}

\begin{aproof}
Throughout this proof let $m\in\N$, $b=\br{\p{b_i}_{i\in I}}\in\Bbbk^m$
and let $f\colon\R^m\times\R\to\R$ be \sdef{} \cfload.
\argument{the o-minimal monotonicity theorem; \L o\'s's theorem;
 the assumption that $\forall\,a\in\Bbbk_{>0}\colon0<r<a$}{
 that for all \sdef{} $P\subseteq\R^{m+1}$ it holds that
 \begin{equation}\llabel{tails}
 \p{\p{b,r}\in P\p{K}}\ \Longleftrightarrow\
 \p{\set{i\in I\colon\exists\,a\in\p{0,\infty}\colon
 \forall\,z\in\p{0,a}\colon \p{b_i,z}\in P}\in\mathcal U}\dott
 \end{equation}}
\argument{\lref{tails}; the definable choice theorem; the $C^1$ cell decomposition theorem;
 the chain rule; the fact that $Dr=r$; the assumption that $\ker D=\Bbbk$}{
 that $\mathfrak R_K=\mathfrak J_K$, that $\#\mathfrak J_K=1$, and that there exists $\iota\in\mathfrak J_K$
 such that $\iota\p{f\p{b,r}}=\br{\p{f\p{b_i,\cdot}}_{i\in I}}$\dott}
In the following let $E\in\mathfrak E$, $\jmath\in\mathfrak R_E$
and let $A\subseteq\R^m$ be \sdef{} \cfload.
\argument{the fact that $\jmath$ is a \realize{} of $E$;
 the fact that $\forall\,x\in E^m\colon\p{x\in A\p{F}}\Longleftrightarrow\p{\mathbf 1_A\p{x}=1}$;
 the fact that $\mathbf 1_A$ is \sdef{}}{\lref{test}\dott}
\argument{\lref{test}; the fact that for all $a,b\in\R$ with $a<b$ it holds that $\Q\cap\p{a,b}\ne\varnothing$;
 the fact that $\forall\,h\in F,\ d\in\Lambda\colon\p{v\p{h}>d}\Longrightarrow\p{\abs{h}\le r^d}$}{
 \lref{term}\dott}
\argument{the assumption that $\forall\,x\in F\colon v\p{Dx}\ge v\p{x}$;
 the chain rule; the fact that $\forall\,j\in\N,\ s\in\Lambda\colon D^j\p{r^s}=s^jr^s$}{
 \lref{jets}\dott}
\end{aproof}

\begin{athm}{lemma}{lem:generators}
Assume \cref{set:formal}, let $B\in\mathfrak H$, $m\in\N$,
$z=\p{z_1,z_2,\dots,z_m}\in F^m$, let $E=\dcl_T\p{B,z}$, and assume
$Dz\in E^m$ \cfload.
Then
\begin{enumerate}[label=(\roman*)]
\item\llabel{closed} it holds that $E\in\mathfrak H$ and
\item\llabel{commute} it holds for all $\jmath\in\mathfrak R_E$ with
$\jmath|_B\in\mathfrak J_B$, $\jmath\p{z}\in\p{\Dom\partial}^m$, and
$\partial\jmath\p{z}=\jmath\p{Dz}$ that $\jmath\in\mathfrak J_E$.
\end{enumerate}
\cfout
\end{athm}

\begin{aproof}
Throughout this proof let $x\in E$ and let $A=B\cup\set{z_1,z_2,\dots,z_m}$ \cfload.
\argument{the basis theorem for definable closure; the fact that $r\in B\backslash\R$;
 the fact that $x\in\dcl_T\p{A}$; \cref{lem:interior}; the $C^1$ cell decomposition theorem}{
 that there exist $d\in\N$, $u\in A^d$, an open \sdef{} $V\subseteq\R^d$,
 and an \sdef{} $\phi\in C^1\p{V,\R}$ such that
 $\rankT\p{u/\R}=d$, $u\in V\p{F}$, and $x=\phi\p{u}$\dott}
\argument{the fact that $u\in A^d$; the fact that $D\p{B}\subseteq B\subseteq E$;
 the assumption that $Dz\in E^m$}{
 that $Du\in E^d$\dott}
\argument{the chain rule; the fact that $x=\phi\p{u}$; the fact that $u\in V\p{F}\cap E^d$;
 the fact that $\phi$ is \sdef{}; the fact that $\phi\in C^1\p{V,\R}$;
 the fact that $Du\in E^d$; the fact that $\dcl_T\p{E}=E$}{
 that $Dx=\phi'\p{u}Du\in E$\dott}
\argument{the fact that $Dx\in E$}{
 that for all $w\in E$ it holds that $Dw\in E$\dott}
\argument{the fact that $\forall\,w\in E\colon Dw\in E$;
 the fact that $K\subseteq E=\dcl_T\p{E}$}{\lref{closed}\dott}
In the following let $\jmath\in\mathfrak R_E$ satisfy
$\jmath|_B\in\mathfrak J_B$, $\jmath\p{z}\in\p{\Dom\partial}^m$, and
$\partial\jmath\p{z}=\jmath\p{Dz}$ \cfload.
\argument{the fact that $u\in A^d$; the assumption that $\jmath|_B\in\mathfrak J_B$;
 the assumption that $\jmath\p{z}\in\p{\Dom\partial}^m$;
 the assumption that $\partial\jmath\p{z}=\jmath\p{Dz}$}{
 that $\jmath\p{u}\in\p{\Dom\partial}^d$ and $\partial\jmath\p{u}=\jmath\p{Du}$\dott}
\argument{\cref{lem:types.test}; the chain rule; the fact that $\phi$ is \sdef{};
 the fact that $\phi\in C^1\p{V,\R}$; the fact that $u\in V\p{F}$;
 the fact that $x=\phi\p{u}$; the fact that $Dx=\phi'\p{u}Du$;
 the fact that $\jmath\p{u}\in\p{\Dom\partial}^d$;
 the fact that $\partial\jmath\p{u}=\jmath\p{Du}$}{
 that for all $w\in E$ it holds that $\jmath\p{w}\in\Dom\partial$ and
 $\partial\jmath\p{w}=\jmath\p{Dw}$\dott}
\argument{\lref{closed}; the fact that for all $w\in E$ it holds that
 $\jmath\p{w}\in\Dom\partial$ and $\partial\jmath\p{w}=\jmath\p{Dw}$;
 the assumption that $\jmath\in\mathfrak R_E$}{
 \lref{commute}\dott}
\end{aproof}

\begin{athm}{lemma}{lem:euler-cut}
Assume \cref{set:formal}, let $E\in\mathfrak H$,
$\iota\in\mathfrak J_E$, let $q\in\Bbbk\br{X}$ be monic and irreducible,
and let $z\in F\backslash E$ satisfy $q\p{D}z\in E$ \cfload.
Then there exists $\jmath\in\mathfrak R_{\dcl_T\p{E,z}}$ with $\jmath|_E=\iota$ such that
$q\p{\partial}\jmath\p{z}=\iota\p{q\p{D}z}$ \cfout.
\end{athm}

\begin{aproof}
Throughout this proof let $g=q\p{D}z$, let $\alpha\in\Bbbk$ be the real
part of a root of $q$, and for every $h\in E$ let $\omega_h=v\p{z-h}$ \cfload.
\argument{the fundamental theorem of algebra over a real closed field;
 the assumption that $q$ is irreducible}{
 that $\deg q\in\set{1,2}$ and that for all $\rho\in\Bbbk\br{\mathrm i}$
 with $q\p{\rho}=0$ it holds that $\Re\rho=\alpha$\dott}
\argument{the assumption that $z\in F\backslash E$;
 the assumption that $v\p{F\backslash\set{0}}=\Lambda$;
 the fact that for all $h\in E$ it holds that $\omega_h=v\p{z-h}$}{
 that for all $h\in E$ it holds that $\omega_h\in\Lambda$ and
 $v\p{r^{-\omega_h}\p{z-h}}=0$\dott}
In the following for every $h\in E$ let $\kappa_h=\res\p{r^{-\omega_h}\p{z-h}}$ \cfload.
\argument{the assumption that $\res F=\Bbbk$; the fact that $\Bbbk\subseteq E$;
 the fact that for all $s\in\Lambda$ it holds that $r^s\in E$;
 the fact that for all $h\in E$ it holds that $\omega_h\in\Lambda$,
 $v\p{r^{-\omega_h}\p{z-h}}=0$, and $\kappa_h=\res\p{r^{-\omega_h}\p{z-h}}$}{
 that \llabel{approximation}for all $h\in E$ it holds that $h+\kappa_h r^{\omega_h}\in E$ and
 $v\p{z-\p{h+\kappa_h r^{\omega_h}}}>\omega_h$\dott}
\argument{\lref{approximation}; the fact that for all $h\in E$ it holds that $\omega_h=v\p{z-h}$}{
 that for all $h\in E$ there exists $k\in E$ such that $\omega_k>\omega_h$\dott}
\argument{the fact that $g=q\p{D}z$; the fact that $q\p{D}$ is $\Bbbk$-linear;
 the assumption that for all $x\in F$ it holds that $v\p{Dx}\ge v\p{x}$;
 the fact that for all $c\in\Bbbk$ it holds that $v\p{c}\ge0$; the ultrametric inequality}{
 that for all $h\in E$ it holds that
 \begin{equation}\llabel{residual-valuation}
 v\p{g-q\p{D}h}=v\p{q\p{D}\p{z-h}}\ge\omega_h\dott
 \end{equation}}
\argument{the assumption that $\iota\in\mathfrak J_E$; the fact that $D\p{E}\subseteq E$;
 the assumption that $q\in\Bbbk\br{X}$; the fact that $g\in E$}{
 that for all $h\in E$ it holds that
 \begin{equation}\llabel{residual-identity}
 \iota\p{g}-q\p{\partial}\iota\p{h}=\iota\p{g-q\p{D}h}\dott
 \end{equation}}
\argument{\lref{residual-valuation}; \lref{residual-identity}; \itref{lem:types}{term};
 the fact that $\res E=\Bbbk$; the fact that for all $s\in\Lambda$ it holds that $r^s\in E$}{
 that for all $h\in E$ it holds that
 \begin{equation}\llabel{residual}
 \iota\p{g}-q\p{\partial}\iota\p{h}\in\mathcal O_{\omega_h}\dott
 \end{equation}}

In the following let $\rho\in\mathbb C$, $s\in\R$, $a\in\p{0,\infty}$,
$u\in C\p{\oc{0,a},\mathbb C}$, $M\in\R$ satisfy $s\ne\Re\rho$ and
$M=\sup_{t\in\oc{0,a}}t^{-s}\abs{u\p{t}}$ and let
$b=\tfrac{a\p{1+\sgn\p{\Re\rho-s}}}{2}$ \cfload.
\argument{the fact that for all $t\in\oc{0,a}$ it holds that $\abs{u\p{t}}\le Mt^s$;
 the fact that for all $t\in\oc{0,a}$ it holds that $\abs{t^{-\rho-1}}=t^{-\Re\rho-1}$}{
 that for all $t\in\oc{0,a}$ it holds that
 \begin{equation}\llabel{kernel-majorant}
 \abs{t^{-\rho-1}u\p{t}}\le Mt^{s-\Re\rho-1}\dott
 \end{equation}}
\argument{\lref{kernel-majorant}; the fact that for all $x\in\oc{0,a}$ it holds that
 $\int_{\min\set{b,x}}^{\max\set{b,x}}t^{s-\Re\rho-1}\,\mathrm dt
 \le \frac{x^{s-\Re\rho}}{\abs{s-\Re\rho}}$}{
 that for all $x\in\oc{0,a}$ it holds that
 \begin{equation}\llabel{kernel-integrability}
 \int_{\min\set{b,x}}^{\max\set{b,x}}\abs{t^{-\rho-1}u\p{t}}\,\mathrm dt
 \le \frac{Mx^{s-\Re\rho}}{\abs{s-\Re\rho}}<\infty\dott
 \end{equation}}
In the following let $Y\colon\oc{0,a}\to\mathbb C$ satisfy for all
$x\in\oc{0,a}$ that
\begin{equation}\llabel{kernel}
 Y\p{x}=x^\rho\int_b^x t^{-\rho-1}u\p{t}\,\mathrm dt\ifnocf.
\end{equation}
\cfload[.]
\argument{\lref{kernel}; \lref{kernel-integrability};
 the fact that $u\in C\p{\oc{0,a},\mathbb C}$;
 the fundamental theorem of calculus; the product rule; the triangle inequality}{
 that for all $x\in\oc{0,a}$ it holds that
 \begin{equation}\llabel{kernel-bound}
 \textstyle xY'\p{x}-\rho Y\p{x}=u\p{x}\qquad\text{and}\qquad
 \abs{Y\p{x}}\le\frac{Mx^s}{\abs{s-\Re\rho}}\dott
 \end{equation}}
In the following let $\mathcal Z=\set{y\in\Dom\p{q\p{\partial}}\colon
 q\p{\partial}y=\iota\p{g}}$ and for every $h\in E$ let
$\mathcal Y_h=\set{y\in\mathcal Z\colon y-\iota\p{h}\in\mathcal O_{\omega_h}}$ \cfload.
\argument{\lref{residual}; \lref{kernel-bound}; the variation of constants formula;
 the fundamental theorem of algebra over a real closed field; \L o\'s's theorem;
 the fact that for all $\rho\in\Bbbk\br{\mathrm i}$ with $q\p{\rho}=0$ it holds that $\Re\rho=\alpha$}{
 that for all $h\in E$ with $\omega_h\ne\alpha$ it holds that
 $\mathcal Y_h\ne\varnothing$\dott}
\argument{the solution formula for homogeneous Euler--Cauchy equations;
 the assumption that $q$ is irreducible; \L o\'s's theorem}{
 that for all $w\in\ker q\p{\partial}\backslash\set{0}$, $s\in\R$ with $s\ne\alpha$
 it holds that
 \begin{equation}\llabel{homogeneous}
 \p{w\in\mathcal O_s}\Longleftrightarrow\p{s<\alpha}\dott
 \end{equation}}
\argument{\lref{homogeneous}; the fact that for all $h\in E$ there exists $k\in E$
 such that $\omega_k>\omega_h$; the fact that for all $h\in E$ with $\omega_h\ne\alpha$
 it holds that $\mathcal Y_h\ne\varnothing$;
 the fact that $\forall\,y\in\mathcal Z\colon\mathcal Z=y+\ker q\p{\partial}$}{
 that $\mathcal Z\ne\varnothing$ and that for all $h\in E$ it holds that
 \begin{equation}\llabel{alternatives}
 \p{\omega_h<\alpha}\Longrightarrow\p{\mathcal Y_h=\mathcal Z}
 \qquad\text{and}\qquad
 \p{\omega_h>\alpha}\Longrightarrow\p{\#\mathcal Y_h=1}\dott
 \end{equation}}
\argument{\lref{alternatives}; \itref{lem:types}{term};
 the fact that for all $h,k\in E$ with $\omega_k>\omega_h$ it holds that $v\p{k-h}=\omega_h$}{
 that for all $h,k\in E$ with $\omega_k>\omega_h$ it holds that $\mathcal Y_k\subseteq\mathcal Y_h$\dott}
\argument{\lref{alternatives}; the fact that for all $h\in E$ there exists $k\in E$
 such that $\omega_k>\omega_h$; the fact that $\mathcal Z\ne\varnothing$;
 the fact that for all $h,k\in E$ with $\omega_k>\omega_h$ it holds that $\mathcal Y_k\subseteq\mathcal Y_h$}{
 that there exists $y\in\mathcal Z$ such that for all $h\in E$
 it holds that $y-\iota\p{h}\in\mathcal O_{\omega_h}$\dott}
\argument{\itref{lem:types}{term}; the fact that for all $h\in E$ there exists
 $k\in E$ such that $\omega_k>\omega_h$ and $y-\iota\p{k}\in\mathcal O_{\omega_k}$}{
 that for all $h\in E$ it holds that
 \begin{equation}\llabel{sign}
 \sgn^\#\p{y-\iota\p{h}}=\sgn\p{z-h}\dott
 \end{equation}}
\argument{\lref{sign}; the unary cell decomposition theorem over $E$; \itref{lem:types}{type};
 the fact that $\dcl_T\p{E}=E$; the fact that $y\in\mathcal Z$;
 the fact that $q\p{\partial}y=\iota\p{g}$; the fact that $g=q\p{D}z$}{
 that there exists $\jmath\in\mathfrak R_{\dcl_T\p{E,z}}$ such that $\jmath|_E=\iota$,
 $\jmath\p{z}=y$, and $q\p{\partial}\jmath\p{z}=q\p{\partial}y=\iota\p{g}=\iota\p{q\p{D}z}$\dott}
\end{aproof}

\begin{athm}{lemma}{lem:euler-quadratic}
Assume \cref{set:formal}, let $E\in\mathfrak H$, $\gamma,a\in\Bbbk$, $g\in E$,
$z\in F\backslash E$ satisfy $4a>\gamma^2$ and
$D^2z+\gamma Dz+az=g$, let $S=\dcl_T\p{E,z}$,
let $\jmath\in\mathfrak R_S$
satisfy $\jmath|_E\in\mathfrak J_E$, let $y=\jmath\p{z}$,
and assume $\partial^2y+\gamma\partial y+ay=\jmath\p{g}$ \cfload.
Then it holds for all $b\in S$ that
\begin{equation}\llabel{threshold}
 \sgn^\#\p{\partial y-\jmath\p{b}}=\sgn\p{Dz-b}\ne0\ifnocf.
\end{equation}
\cfout[.]
\end{athm}

\begin{aproof}
Throughout this proof let $b\in S$ \cfload.
\argument{the exchange theorem for definable closure; the definable choice theorem;
 the fact that $r\in E\backslash\R$; the fact that $b\in\dcl_T\p{E,z}$; the fact that $z\notin\dcl_T\p{E}$}{
 that there exist $m\in\N$, $u\in E^m$ and an $\R$-definable
 $H\colon F^{m+1}\to F$ such that $\rankT\p{\p{u,z}/\R}=m+1$ and
 $H\p{u,z}=b$\dott}
\argument{\cref{lem:interior}; the $C^4$ cell decomposition theorem;
 the fact that $\rankT\p{\p{u,z}/\R}=m+1$}{
 that there exist an open $\R$-definable $V\subseteq F^{m+1}$ and an open
 $E$-definable interval $J\subseteq F$ with $z\in J$ such that
 $\set{u}\times J\subseteq V$ and $H|_V\in C^4\p{V,F}$\dott}
In the following let $f=H\p{u,\cdot}|_J$, let $P=f'$, let $A=\gamma+P$,
let $W=f''$, let $Z=Dz-b$, let $Y=\partial y-\jmath\p{b}$, let
$Q\colon J\to F$ satisfy for all $x\in J$ that
\begin{equation}\llabel{auxiliary}
 Q\p{x}=g-\gamma f\p{x}-ax-H_u\p{u,x}Du-P\p{x}f\p{x},
\end{equation}
and let $B=D\p{Q\p{z}}-Q'\p{z}Z$ \cfload.
\argument{\lref{auxiliary}; the chain rule; the product rule; the assumption that $D^2z+\gamma Dz+az=g$}{
 that
 \begin{equation}\llabel{formal}
 DZ+A\p{z}Z=Q\p{z},\quad
 D\p{P\p{z}}=W\p{z}Z-\p{P\p{z}}^2-\gamma P\p{z}-a-Q'\p{z},
 \quad\text{and}\quad B\in S\dott
 \end{equation}}
\argument{\lref{auxiliary}; \lref{formal}; \itref{lem:types}{type}; the chain rule; the fact that $\jmath|_E$ is a
 \drealize{} of $\p{E,D}$; the assumption that
 $\partial^2y+\gamma\partial y+ay=\jmath\p{g}$}{
 that
 \begin{equation}\llabel{real}
 \partial Y+\jmath\p{A\p{z}}Y=\jmath\p{Q\p{z}},\qquad
 \partial\jmath\p{P\p{z}}=-\jmath\p{\p{P\p{z}}^2+\gamma P\p{z}+a+Q'\p{z}}+\jmath\p{W\p{z}}Y,
 \end{equation}
 \begin{equation}\llabel{real-third}
 \text{and}\qquad
 \partial\jmath\p{Q\p{z}}=\jmath\p{B}+\jmath\p{Q'\p{z}}Y\dott
 \end{equation}}
\argument{\lref{formal}; \cref{lem:interior}; the fact that $Q$ is definable over $E$}{
 that $\p{Z=0}\Longrightarrow\p{Q'\p{z}=0}$\dott}
\argument{\lref{formal}; the assumption that $4a>\gamma^2$;
 the fact that $v\p{D\p{P\p{z}}}\ge v\p{P\p{z}}$;
 the fact that $\p{v\p{P\p{z}}\ge0}\Longrightarrow\p{v\p{D\p{P\p{z}}}>0}$;
 the fact that $\p{Z=0}\Longrightarrow\p{Q'\p{z}=0}$}{
 that $Z\ne0$\dott}

In the following let $s=v\p{Z}$ and for every $\nu\in\R$ let
$\mathcal P_\nu=\bigcup_{\epsilon\in\p{0,\infty}}\mathcal O_{\nu+\epsilon}$ \cfload.
\argument{\lref{real}; \itref{lem:types}{type}; the fact that $Y=\partial y-\jmath\p{b}$;
 the integrating factor formula for a scalar linear \DE}{
 that for all $h\in S$ it holds that
 \begin{equation}\llabel{first-derivative-sign}
 \sgn^\#\p{\partial y-\jmath\p{h}}\in\set{-1,0,1}\dott
 \end{equation}}
\argument{\lref{first-derivative-sign};
 the unary cell decomposition theorem; the chain rule; \lref{real}}{
 that for all $X\in\set{y,Y}\cup\jmath\p{S}$ it holds that
 $\sgn^\#\p{\partial^2X}\in\set{-1,0,1}$\dott}
\argument{the mean value theorem;
 the fact that $\forall\,x\in\p{0,\infty}\colon\log\p{2x}-\log x=\log x-\log\p{x/2}=\log 2$;
 the fact that for all $X\in\set{y,Y}\cup\jmath\p{S}$ it holds that
 $\sgn^\#\p{\partial^2X}\in\set{-1,0,1}$}{
 that for all $X=\br{\p{X_i}_{i\in I}}\in\set{y,Y}\cup\jmath\p{S}$ it holds that
 \begin{equation}\llabel{secant}
 \set{i\in I\colon\exists\,d\in\p{0,\infty}\colon\forall\,t\in\p{0,d}\colon
 \p{\log 2}\abs{\p{\partial X_i}\p{t}}
 \le\abs{X_i\p{t/2}}+2\abs{X_i\p{t}}+\abs{X_i\p{2t}}}\in\mathcal U\dott
 \end{equation}}
\argument{\lref{secant}; \itref{lem:types}{term}; the assumption that $\ker D=\Bbbk$}{
 that for all $X\in\set{y,Y}\cup\jmath\p{S}$, $\nu\in\R$ with $X\in\mathcal O_\nu$
 it holds that $\partial X\in\mathcal O_\nu$ and that for all $h\in S$,
 $\nu\in\Lambda$, $d\in\Bbbk$ with $v\p{h-dr^\nu}>\nu$ it holds that
 \begin{equation}\llabel{lead-derivative}
 \partial\jmath\p{h}-\nu dt^\nu\in\mathcal P_\nu\dott
 \end{equation}}
\argument{\lref{lead-derivative}; the ultrametric inequality;
 the fact that $P\p{z}=A\p{z}-\gamma$; the fact that $v\p{\gamma}\ge0$;
 the assumption that $\ker D=\Bbbk$;
 the assumption that $\forall\,h\in F\colon v\p{Dh}\ge v\p{h}$;
 the fact that for all $h\in S$ with $v\p{h}\ge0$ it holds that
 $\res h\in\Bbbk$ and $v\p{h-\res h}>0$}{
 that
 \begin{equation}\llabel{integral-derivatives}
 \p{v\p{A\p{z}}\ge0}\Longrightarrow
 \p{\p{v\p{D\p{P\p{z}}}>0}\land\p{\partial\jmath\p{P\p{z}}\in\mathcal P_0}}\dott
 \end{equation}}

\argument{the fact that $Z\ne0$; the fact that $s=v\p{Z}$;
 the assumption that $v\p{F\backslash\set{0}}=\Lambda$}{
 that $s\in\Lambda$ and $v\p{r^{-s}Z}=0$\dott}
In the following let $c=\res\p{r^{-s}Z}$ \cfload.
\argument{the fact that $v\p{r^{-s}Z}=0$; the fact that $c=\res\p{r^{-s}Z}$;
 the assumption that $\res F=\Bbbk$}{
 that $c\in\Bbbk\backslash\set{0}$ and $v\p{Z-cr^s}>s$\dott}
We claim that
\begin{equation}\llabel{goal}
 Y-ct^s\in\mathcal P_s.
\end{equation}
To prove \lref{goal}, we distinguish between the case $v\p{A\p{z}}<0$,
the case $\p{v\p{A\p{z}}\ge0}\land\p{v\p{W\p{z}}+s\le0}$, and the case
$\p{v\p{A\p{z}}\ge0}\land\p{v\p{W\p{z}}+s>0}$.
\argument{the law of trichotomy}{
 that $\p{v\p{A\p{z}}<0}\lor\p{\p{v\p{A\p{z}}\ge0}\land\p{v\p{W\p{z}}+s\le0}}
 \lor\p{\p{v\p{A\p{z}}\ge0}\land\p{v\p{W\p{z}}+s>0}}$\dott}
We first prove \lref{goal} in the case $v\p{A\p{z}}<0$.
In the following let $d=-v\p{A\p{z}}$ \cfload.
\argument{\lref{formal}; the fact that $v\p{Z}=s$; the fact that $v\p{DZ}\ge s$;
 the fact that $v\p{A\p{z}}=-d<0$; the ultrametric inequality}{
 that $v\p{Q\p{z}}=s-d$ and $v\p{\frac{Q\p{z}}{A\p{z}}-Z}\ge s+d$\dott}
\argument{\lref{real}; \lref{secant}; \itref{lem:types}{term};
 the fact that $v\p{A\p{z}}=-d$; the fact that $v\p{Q\p{z}}=s-d$}{
 that for all $\nu\in\R$ with $Y\in\mathcal O_\nu$ it holds that
 \begin{equation}\llabel{improve-order}
 Y\in\mathcal O_{\min\set{s,\nu+d}}\dott
 \end{equation}}
\argument{\lref{secant}; \itref{lem:types}{term};
 the fact that $Y=\partial y-\jmath\p{b}$}{
 that there exists $\nu\in\R$ such that $Y\in\mathcal O_\nu$\dott}
\argument{the fact that there exists $\nu\in\R$ such that $Y\in\mathcal O_\nu$; \lref{improve-order}; the Archimedean property of $\R$;
 the fact that $d>0$}{
 that $Y\in\mathcal O_s$\dott}
\argument{the fact that $Y\in\mathcal O_s$; \lref{real}; \lref{secant}; \itref{lem:types}{term};
 the fact that $v\p{A\p{z}}=-d$;
 the fact that $v\p{\frac{Q\p{z}}{A\p{z}}-Z}\ge s+d$; the fact that $d>0$;
 the fact that $v\p{Z-cr^s}>s$}{
 that $Y-\jmath\p{\frac{Q\p{z}}{A\p{z}}}\in\mathcal O_{s+d}$ and $Y-ct^s\in\mathcal P_s$\dott}
This proves \lref{goal} in the case $v\p{A\p{z}}<0$.

Next we prove \lref{goal} in the case $\p{v\p{A\p{z}}\ge0}\land\p{v\p{W\p{z}}+s\le0}$.
In the following let $U=\p{P\p{z}}^2+\gamma P\p{z}+a+Q'\p{z}$ \cfload.
\argument{\lref{integral-derivatives}; the assumption that $v\p{A\p{z}}\ge0$;
 \lref{formal}; \lref{real}; \itref{lem:types}{term};
 the assumption that $v\p{W\p{z}}+s\le0$; the fact that $v\p{Z-cr^s}>s$}{
 that $v\p{U-W\p{z}Z}>0$, $\jmath\p{U}-\jmath\p{W\p{z}}Y\in\mathcal P_0$,
 and $Y-ct^s\in\mathcal P_s$\dott}
This proves \lref{goal} in the case $\p{v\p{A\p{z}}\ge0}\land\p{v\p{W\p{z}}+s\le0}$.

Finally, we prove \lref{goal} in the case $\p{v\p{A\p{z}}\ge0}\land\p{v\p{W\p{z}}+s>0}$.
\argument{\lref{formal}; \lref{integral-derivatives}; the assumption that $4a>\gamma^2$;
 the assumption that $v\p{A\p{z}}\ge0$; the assumption that $v\p{W\p{z}}+s>0$; the fact that $v\p{DZ}\ge s$}{
 that $v\p{Q\p{z}}\ge s$ and $v\p{Q'\p{z}}=0$\dott}
In the following let $d=\res\p{r^{-s}Q\p{z}}$ \cfload.
\argument{the fact that $v\p{Q\p{z}}\ge s$; the fact that $d=\res\p{r^{-s}Q\p{z}}$;
 the assumption that $\res F=\Bbbk$}{
 that \llabel{residue}$d\in\Bbbk$ and $v\p{Q\p{z}-dr^s}>s$\dott}
\argument{\lref{residue}; \itref{lem:types}{jets}; \lref{lead-derivative};
 the fact that $B+Q'\p{z}Z=D\p{Q\p{z}}$;
 the fact that $Q\p{z}\in S$; the fact that $s\in\Lambda$}{
 that
 \begin{equation}\llabel{derivative-estimate}
 v\p{B+Q'\p{z}Z-sdr^s}>s\qquad\text{and}\qquad
 \partial\jmath\p{Q\p{z}}-sdt^s\in\mathcal P_s\dott
 \end{equation}}
\argument{\lref{derivative-estimate}; the ultrametric inequality;
 the fact that $v\p{Q'\p{z}}=0$; the fact that $v\p{Z-cr^s}>s$}{
 that $v\p{B+Q'\p{z}cr^s-sdr^s}>s$\dott}
\argument{\lref{real-third}; \lref{derivative-estimate}; \itref{lem:types}{term};
 the fact that $v\p{Q'\p{z}}=0$; the fact that $v\p{B+Q'\p{z}cr^s-sdr^s}>s$}{
 that $Y-ct^s\in\mathcal P_s$\dott}
This proves \lref{goal} in the case $\p{v\p{A\p{z}}\ge0}\land\p{v\p{W\p{z}}+s>0}$.
We have thus proved \lref{goal}.
\argument{\lref{goal}; the fact that $v\p{Z-cr^s}>s$; the fact that $c\ne0$}{
 \lref{threshold}\dott}
\end{aproof}

\begin{athm}{lemma}{lem:pb-adjoin}
\label{lem:lip-euler}%
Assume \cref{set:formal}, let $E\in\mathfrak H$,
$\iota\in\mathfrak J_E$, $m\in\N$, $z=\p{z_1,z_2,\dots,z_m}\in F^m$,
$q=\p{q_1,q_2,\dots,q_m}\in\p{\Bbbk\br{X}\backslash\set{0}}^m$ satisfy for all $j\in\set{1,2,\dots,m}$
that $q_j\p{D}z_j\in E$, and let
$L=\dcl_T\p{E,\bigcup_{k=0}^\infty\set{D^kz_1,D^kz_2,\dots,D^kz_m}}$ \cfload.
Then
\begin{enumerate}[label=(\roman*)]
\item\llabel{dimension} it holds that $D\p{L}\subseteq L$ and
$\rankT\p{L/E}\le\sum_{j=1}^m\deg\p{q_j}$ and
\item\llabel{extension} there exists $\jmath\in\mathfrak J_L$ such that $\jmath|_E=\iota$.
\end{enumerate}
\cfout
\end{athm}

\begin{aproof}
Throughout this proof let $\mathcal A=\set{\p{B,\eta}\in
 \bigcup_{H\in\mathfrak H}\p{\set{H}\times\mathfrak J_H}\colon
 \p{E\subseteq B\subseteq L}\land\p{\eta|_E=\iota}}$ \cfload.
\argument{the assumption that $\forall\,j\in\set{1,2,\dots,m}\colon q_j\p{D}z_j\in E$;
 the assumption that $\forall\,j\in\set{1,2,\dots,m}\colon q_j\ne0$;
 the fact that $\Bbbk\subseteq\ker D$; the fact that $D\p{E}\subseteq E$; the product rule}{
 that
 \begin{equation}\llabel{span}
 \textstyle L=\dcl_T\p{E,\bigcup_{j=1}^m
 \set{x\in F\colon\exists\,k\in\Nzero\cap\co{0,\deg\p{q_j}}\colon x=D^kz_j}}\dott
 \end{equation}}
\argument{\lref{span}; \itref{lem:generators}{closed}; the exchange theorem for definable closure;
 the fact that $D\p{E}\subseteq E$}{\lref{dimension}\dott}
\argument{\lref{dimension}; the fact that $\p{E,\iota}\in\mathcal A$; the well-ordering principle}{
 that there exists $\p{B,\eta}\in\mathcal A$ such that
 $\rankT\p{L/B}=\min_{\p{H,\xi}\in\mathcal A}\rankT\p{L/H}$\dott}
\argument{the well-ordering principle; the fact that $E\subseteq B$;
 the assumption that for all $j\in\set{1,2,\dots,m}$ it holds that $q_j\p{D}z_j\in E$;
 the assumption that for all $j\in\set{1,2,\dots,m}$ it holds that $q_j\ne0$}{
 that for all $j\in\set{1,2,\dots,m}$ with $z_j\notin B$ there exists
 $R\in\Bbbk\br{X}\backslash\set{0}$ with $R\p{D}z_j\in B$ such that
 for all $u\in\Bbbk\br{X}\backslash\set{0}$ with $\deg u<\deg R$ it holds that
 \begin{equation}\llabel{minimal-degree}
 u\p{D}z_j\notin B\dott
 \end{equation}}
\argument{\lref{minimal-degree}; the factorization theorem for polynomials over a real closed field;
 the fact that $\Bbbk\subseteq B\cap\ker D$;
 the fact that for all $p,u\in\Bbbk\br{X}$ it holds that $\p{pu}\p{D}=p\p{D}\circ u\p{D}$}{
 that for all $j\in\set{1,2,\dots,m}$ with $z_j\notin B$ there exist
 $u\in\Bbbk\br{X}$ and a monic irreducible $p\in\Bbbk\br{X}$ such that
 \begin{equation}\llabel{quotient}
 u\p{D}z_j\notin B\qquad\text{and}\qquad p\p{D}\p{u\p{D}z_j}\in B\dott
 \end{equation}}
\argument{\lref{quotient}; \lref{dimension}; the fact that $\Bbbk\subseteq L$;
 the fact that $z\in L^m$}{
 that for all $j\in\set{1,2,\dots,m}$ with $z_j\notin B$
 there exist $w\in L\backslash B$ and a monic irreducible
 $p\in\Bbbk\br{X}$ such that
 \begin{equation}\llabel{factor}
 p\p{D}w\in B\dott
 \end{equation}}
\argument{\cref{lem:euler-cut}; \cref{lem:euler-quadratic}; the unary cell decomposition theorem;
 \lref{dimension}; the fact that $\p{B,\eta}\in\mathcal A$;
 \cref{lem:generators}; the fact that for all $w\in L\backslash B$ and all monic irreducible
 $p\in\Bbbk\br{X}$ with $p\p{D}w\in B$ it holds that $D^2w\in\dcl_T\p{B,w,Dw}$}{
 that for all $w\in L\backslash B$ and all monic irreducible $p\in\Bbbk\br{X}$
 with $p\p{D}w\in B$ there exists $\p{H,\xi}\in\mathcal A$ such that
 \begin{equation}\llabel{adjunction}
 H=\dcl_T\p{B,w,Dw}\qquad\text{and}\qquad \xi|_B=\eta\dott
 \end{equation}}
\argument{\lref{dimension}; \lref{factor}; \lref{adjunction}; the exchange theorem for definable closure; the fact that
 $\rankT\p{L/B}=\min_{\p{H,\xi}\in\mathcal A}\rankT\p{L/H}$;
 the fact that for all $w\in L\backslash B$ it holds that $\rankT\p{w/B}=1$}{
 that $z\in B^m$\dott}
\argument{the fact that $z\in B^m$; the fact that $D\p{B}\subseteq B$}{
 that for all $j\in\set{1,2,\dots,m}$, $k\in\Nzero$ it holds that $D^kz_j\in B$\dott}
\argument{the fact that for all $j\in\set{1,2,\dots,m}$, $k\in\Nzero$ it holds that $D^kz_j\in B$; \lref{span}; the fact that $E\subseteq B\subseteq L$;
 the fact that $\dcl_T\p{B}=B$}{
 that $B=L$\dott}
\argument{the fact that $B=L$; the fact that $\p{B,\eta}\in\mathcal A$}{\lref{extension}\dott}
\end{aproof}

\subsection{The Riemannian Newton equation in phase space}

\label{sec:riemannian-newton}

\begin{athm}{definition}{def:ball}
Let $n\in\N$ \cfload. Then for every $r\in\p{0,\infty}$ we denote by
$\mathbb B_r\colon\R^n\to\Power{\R^n}$ the function which satisfies
for all $x\in\R^n$ that $\mathbb B_r\p{x}=\set{y\in\R^n\colon\abs{y-x}<r}$ \cfout.
\end{athm}

\begin{athm}{lemma}{lem:multilinear-maximum}
Let $F$ be a real closed field, let $\mathbb K\in\set{F,F\br{\mathrm i}}$,
$m,d,n_1,n_2,\dots,n_m\in\N$, let
$V=\prod_{j=1}^m\mathbb K^{n_j}$, let $A\colon V\to\mathbb K^d$ be
$\mathbb K$-multilinear, for every $k\in\N$ let
$L_k\colon\mathbb K^k\to F$ satisfy for all $u\in\mathbb K^k$ that
$L_k\p{u}=\sum_{i=1}^k\overline{u_i}u_i$, and let
$B=\set{x\in V\colon\max_{1\le j\le m}L_{n_j}\p{x_j}\le1}$ \cfload.
Then there exists $z\in B$ such that for all $x\in B$ it holds that
$L_d\p{A\p{x}}\le L_d\p{A\p{z}}$ \cfout.
\end{athm}

\begin{aproof}
Throughout this proof let $e=\dim_F\mathbb K$, for every $k\in\N$ let
$T_k\colon F^{k\times e}\to\mathbb K^k$ satisfy for all $a\in F^{k\times e}$,
$i\in\set{1,2,\dots,k}$ that
\begin{equation}\llabel{coordinates}
 \p{T_k\p{a}}_i=
 \begin{cases}
 a_{i1} &\colon e=1\\
 a_{i1}+\mathrm i a_{i2} &\colon e=2,
 \end{cases}
\end{equation}
let $W=\prod_{j=1}^m F^{n_j\times e}$, let $\Phi\colon W\to V$ satisfy
for all $a\in W$ that $\Phi\p{a}=\p{T_{n_j}\p{a_j}}_{j=1}^m$, let
$\widetilde{B}=\Phi^{-1}\p{B}$, and let $P=L_d\circ A\circ \Phi$ \cfload.
\argument{\lref{coordinates}; the assumption that $\mathbb K\in\set{F,F\br{\mathrm i}}$;
 the assumption that for all $k\in\N$, $u\in\mathbb K^k$ it holds that
 $L_k\p{u}=\sum_{i=1}^k\overline{u_i}u_i$}{
 that for all $k\in\N$ it holds that $T_k$ is $F$-linear and bijective
 and that for all $k\in\N$, $a\in F^{k\times e}$ it holds that
 \begin{equation}\llabel{squares}
 L_k\p{T_k\p{a}}=\sum_{i=1}^k\sum_{\ell=1}^e \p{a_{i\ell}}^2\dott
 \end{equation}}
\argument{the assumption that $A$ is $\mathbb K$-multilinear;
 the fact that for all $k\in\N$ it holds that $T_k$ is $F$-linear and bijective}{
 that $\p{T_d}^{-1}\circ A\circ \Phi$ is $F$-multilinear\dott}
\argument{\lref{squares}; the fact that $\p{T_d}^{-1}\circ A\circ \Phi$ is $F$-multilinear;
 the fact that $P=L_d\circ A\circ \Phi$}{
 that $P$ is polynomial\dott}
\argument{\lref{squares}; the fact that $\widetilde{B}=\Phi^{-1}\p{B}$;
 the fact that $B=\set{x\in V\colon\max_{1\le j\le m}L_{n_j}\p{x_j}\le1}$}{
 that $\widetilde{B}$ is nonempty, closed, bounded, and semialgebraic\dott}
\argument{the extreme value theorem for continuous semialgebraic functions over real closed fields;
 the fact that $\widetilde{B}$ is nonempty, closed, bounded, and semialgebraic;
 the fact that $P$ is polynomial}{
 that there exists $a\in \widetilde{B}$ such that for all $b\in \widetilde{B}$ it holds that $P\p{b}\le P\p{a}$\dott}
\argument{the fact that for all $b\in \widetilde{B}$ it holds that $P\p{b}\le P\p{a}$;
 the fact that $a\in \widetilde{B}$; the fact that $\Phi\p{\widetilde{B}}=B$; the fact that $P=L_d\circ A\circ \Phi$}{
 that there exists $z\in B$ such that for all $x\in B$ it holds that
 $L_d\p{A\p{x}}\le L_d\p{A\p{z}}$\dott}
\end{aproof}

\begin{athm}{definition}{def:norm}
Let $F$ be a real closed field, let $\mathbb K\in\set{F,F\br{\mathrm i}}$,
$m,d,n_1,n_2,\dots,n_m\in\N$, let
$V=\prod_{j=1}^m\mathbb K^{n_j}$, let $\mathcal L$ be the space
of $\mathbb K$-multilinear functions from $V$ to $\mathbb K^d$, and
for every nonempty finite $J$ let
$\p{\mathbb K^J,\ip{\cdot,\cdot}_J,\abs{\cdot}_J}$ be the inner product
space with
\begin{equation}\llabel{array}
 \textstyle \forall\,x,y\in\mathbb K^J\colon
 \p{\ip{x,y}_J=\ip{x,y}=\sum_{j\in J}\overline{x_j}y_j}\land
 \p{\abs{x}_J=\abs{x}=\p{\ip{x,x}_J}^{1/2}}\ifnocf.
\end{equation}
\cfload[.]
Then we denote by $\norm{\cdot}\colon\mathcal L\to F_{\ge0}$ the
function which satisfies for all $A\in\mathcal L$ that
\cfadd{lem:multilinear-maximum}
\begin{equation}\llabel{operator}
 \norm A=\max_{x=\p{x_1,x_2,\dots,x_m}\in V,\ \max_{1\le j\le m}\abs{x_j}\le1}
 \abs{A\p{x_1,x_2,\dots,x_m}}\ifnocf.
\end{equation}
\cfout[.]
\end{athm}

\begin{athm}{definition}{def:positive}
We denote by $\mathbb S\colon\N\to\bigcup_{n=1}^\infty\Power{\R^{n\times n}}$
the function which satisfies for all $n\in\N$ that
\begin{equation}\llabel{matrices}
 \mathbb S\p{n}=\set{A\in\R^{n\times n}\colon\p{A^\top=A}\land
 \p{\forall\,v\in\R^n\backslash\set{0}\colon\ip{v,Av}>0}}\ifnocf.
\end{equation}
\cfout[.]
\end{athm}

\begin{athm}{definition}{def:regularity}
Let $n\in\N$ \cfload.
Then
\begin{enumerate}[label=(\roman*)]
\item\llabel{partial} for every $m\in\N$, every open $O\subseteq\R^m\times\R^n$,
and every $U\in C^1\p{O,\R}$ we denote by $U_y\colon O\to\R^n$
the function which satisfies for all $\p{x,y}\in O$, $v\in\R^n$ that
$\ip{U_y\p{x,y},v}=\ip{\p{\nabla_y U}\p{x,y},v}=U'\p{x,y}\p{0,v}$ and
\item\llabel{space} for every $\mathcal A\subseteq\Power{\R^n}$ with
$\mathcal A=\set{\Omega\in\Power{\R^n}\colon\Omega\text{ is open}}$
we denote by $C^{1,1}_{\mathrm{loc}}\p{\cdot,\R}\colon
\mathcal A\to\Power{\bigcup_{\Omega\in\mathcal A}C^1\p{\Omega,\R}}$
the function which satisfies for all $\Omega\in\mathcal A$ that
\begin{equation}\llabel{class}
 C^{1,1}_{\mathrm{loc}}\p{\Omega,\R}
 =\set{U\in C^1\p{\Omega,\R}\colon\nabla U\text{ is locally Lipschitz continuous}}.
\end{equation}
\end{enumerate}
\cfout
\end{athm}

\begin{athm}{definition}{def:christoffel}
Let $n\in\N$, let $\Omega\subseteq\R^n$ be open, and let
$g\in C^1\p{\Omega,\Sym\p{n}}$ \cfload.
Then we denote by $\Gamma^g\colon\Omega\times\R^n\times\R^n\to\R^n$
the function which satisfies for all $x\in\Omega$, $a,b\in\R^n$ that
\begin{equation}\llabel{bilinear}
 \Gamma^g\p{x,a,b}=\tfrac12\p{g\p{x}}^{-1}
 \p{\p{g'\p{x}a}b+\p{g'\p{x}b}a-\nabla_x\ip{a,g\p{x}b}}\ifnocf.
\end{equation}
\cfout[.]
\end{athm}

\begin{athm}{definition}{def:covariant}
Let $n\in\N$, let $\Omega\subseteq\R^n$ be open, and let
$g\in C^1\p{\Omega,\Sym\p{n}}$ \cfload.
Then
\begin{enumerate}[label=(\roman*)]
\item\llabel{space} for every $X\in C^1\p{\Omega,\R^n}$, $Z\in C\p{\Omega,\R^n}$
we denote by $\nabla_Z^gX\colon\Omega\to\R^n$ the function which satisfies
for all $x\in\Omega$ that
$\p{\nabla_Z^gX}\p{x}=X'\p{x}Z\p{x}+\Christ^g\p{x,Z\p{x},X\p{x}}$
and
\item\llabel{time} for every interval with nonempty interior $I\subseteq\R$
and every $q\in C^1\p{I,\Omega}$, $Y\in C^1\p{I,\R^n}$ we denote by
$\nabla^g_{\dot q}Y\colon I\to\R^n$ the function which satisfies for
all $t\in I$ that
$\p{\nabla^g_{\dot q}Y}\p{t}=Y'\p{t}+\Christ^g\p{q\p{t},\dot q\p{t},Y\p{t}}$.
\end{enumerate}
\cfout
\end{athm}

\begin{athm}{definition}{def:mechanics}
Let $n\in\N$, let $\Omega\subseteq\R^n$ be open, and let
$g\in C^1\p{\Omega,\Sym\p{n}}$, $U\in C^1\p{\Omega,\R}$ \cfload.
Then
\begin{enumerate}[label=(\roman*)]
\item\llabel{gradient} we denote by $\operatorname{grad}_gU\colon\Omega\to\R^n$
the function which satisfies for all $x\in\Omega$ that
$\p{\operatorname{grad}_gU}\p{x}=\p{g\p{x}}^{-1}\p{\nabla U}\p{x}$,
\item\llabel{energy} we denote by $\mathcal E_{g,U}\colon\Omega\times\R^n\to\R$
the function which satisfies for all $x\in\Omega$, $y\in\R^n$ that
$\mathcal E_{g,U}\p{x,y}=U\p{x}+\tfrac12\ip{y,g\p{x}y}$, and
\item\llabel{field} we denote by $\mathcal F_{g,U}\colon\Omega\times\R^n\to\R^{2n}$
the function which satisfies for all $x\in\Omega$, $y\in\R^n$ that
\begin{equation}\llabel{vector-field}
 \mathcal F_{g,U}\p{x,y}=
 \p{y,\p{g\p{x}}^{-1}\p{\tfrac12\nabla_x\ip{y,g\p{x}y}-\p{g'\p{x}y}y-\p{\nabla U}\p{x}}}.
\end{equation}
\end{enumerate}
\cfout
\end{athm}

\begin{athm}{definition}{def:newton}
Let $n\in\N$, let $\Omega\subseteq\R^n$ be open, let $I\subseteq\R$ be
an interval with nonempty interior, and let $g\in C^1\p{\Omega,\Sym\p{n}}$,
$U\in C^1\p{\Omega,\R}$, $q\in C^2\p{I,\Omega}$ \cfload.
Then we say that $q$ is a Newton trajectory for $\p{g,U}$ if and only
if for all $t\in I$ it holds that
\begin{equation}\llabel{system}
 \p{\Cov^g_{\dot q}\dot q}\p{t}=-\p{\GR_gU}\p{q\p{t}}\ifnocf.
\end{equation}
\cfout[.]
\end{athm}

\begin{athm}{proposition}{prop:riemannian-newton}
Let $n\in\N$, let $\Omega\subseteq\R^n$ be open, let $I\subseteq\R$
be an interval with nonempty interior, and let
$g\in C^2\p{\Omega,\Sym\p{n}}$, $U\in\Cloc\p{\Omega,\R}$ \cfload.
Then
\begin{enumerate}[label=(\roman*)]
\item\llabel{metric} it holds for all $x\in\Omega$, $a\in\R^n$ that
$U'\p{x}a=\ip{\p{\GR_gU}\p{x},g\p{x}a}$,
\item\llabel{along} it holds for all $X\in C^1\p{\Omega,\R^n}$,
$q\in C^1\p{I,\Omega}$, $t\in I$ that
\begin{equation}\llabel{restriction}
 \p{\Cov^g_{\dot q}\p{X\circ q}}\p{t}
 =X'\p{q\p{t}}\dot q\p{t}+\Christ^g\p{q\p{t},\dot q\p{t},X\p{q\p{t}}},
\end{equation}
\item\llabel{compatibility} it holds for all $q\in C^1\p{I,\Omega}$,
$Y,Z\in C^1\p{I,\R^n}$, $t\in I$ that
\begin{equation}\llabel{metric-derivative}
 \frac{\mathrm d}{\mathrm dt}\ip{Y\p{t},g\p{q\p{t}}Z\p{t}}
 =\ip{\p{\Cov^g_{\dot q}Y}\p{t},g\p{q\p{t}}Z\p{t}}
 +\ip{Y\p{t},g\p{q\p{t}}\p{\Cov^g_{\dot q}Z}\p{t}},
\end{equation}
\item\llabel{regular} it holds that $\Newt_{g,U}$ is locally Lipschitz continuous,
\item\llabel{phase} it holds for all $q\in C^2\p{I,\Omega}$, $t\in I$
with the property that $q$ is a \orbit{} for $\p{g,U}$ that
$\p{\dot q\p{t},\ddot q\p{t}}=\Newt_{g,U}\p{q\p{t},\dot q\p{t}}$, and
\item\llabel{conserve} for all $q\in C^1\p{I,\Omega}$, $v\in C^1\p{I,\R^n}$ with
$\forall\,t\in I\colon\p{\dot q\p{t},\dot v\p{t}}=\Newt_{g,U}\p{q\p{t},v\p{t}}$
it holds that
\begin{enumerate}[label=(\alph*)]
\item\llabel{newton} it holds that $q\in C^2\p{I,\Omega}$, that $v=\dot q$,
and that $q$ is a \orbit{} for $\p{g,U}$ and
\item\llabel{energy} it holds that
$\forall\,s,t\in I\colon
 \En_{g,U}\p{q\p{t},v\p{t}}=\En_{g,U}\p{q\p{s},v\p{s}}$.
\end{enumerate}
\end{enumerate}
\cfout
\end{athm}

\begin{aproof}
Throughout this proof let $x\in\Omega$, $a,b\in\R^n$ \cfload.
\argument{the fact that $\p{g\p{x}}^\top=g\p{x}$; the fact that $\det\p{g\p{x}}>0$}{
 \lref{metric} \cfadd{def:mechanics}\dott}
\argument{the chain rule; the fact that for all $X\in C^1\p{\Omega,\R^n}$,
 $q\in C^1\p{I,\Omega}$, $t\in I$ it holds that
 $\p{X\circ q}'\p{t}=X'\p{q\p{t}}\dot q\p{t}$}{
 \lref{restriction} \cfadd{def:covariant}\dott}
\argument{the fact that for all $u\in\R^n$ it holds that
 $\p{\p{g'\p{x}}u}^\top=\p{g'\p{x}}u$; the fact that for all $u,w\in\R^n$ it holds that $\ip{u,w}=\ip{w,u}$}{
 that for all $u\in\R^n$ it holds that
 \begin{equation}\llabel{identity}
 \ip{\Christ^g\p{x,u,a},g\p{x}b}+\ip{a,g\p{x}\Christ^g\p{x,u,b}}
 =\ip{a,\p{g'\p{x}u}b}\dott
 \end{equation}}
\argument{\lref{identity}; the product rule; the chain rule}{\lref{metric-derivative}\dott}
\argument{the assumption that $g\in C^2\p{\Omega,\Sym\p{n}}$;
 the assumption that $\nabla U$ is locally Lipschitz continuous;
 the inverse matrix differentiation rule}{
 that $\Newt_{g,U}$ is locally Lipschitz continuous\dott}
\argument{the fact that $\Christ^g\p{x,a,a}=\p{g\p{x}}^{-1}
 \p{\p{g'\p{x}a}a-\tfrac12\nabla_x\ip{a,g\p{x}a}}$;
 the fact that $\p{\GR_gU}\p{x}=\p{g\p{x}}^{-1}\p{\nabla U}\p{x}$;
 the fact that $\Newt_{g,U}\p{x,a}=\p{a,\p{g\p{x}}^{-1}
 \p{\tfrac12\nabla_x\ip{a,g\p{x}a}-\p{g'\p{x}a}a-\p{\nabla U}\p{x}}}$}{
 that
 \begin{equation}\llabel{acceleration}
 \Newt_{g,U}\p{x,a}=\p{a,-\Christ^g\p{x,a,a}-\p{\GR_gU}\p{x}}\dott
 \end{equation}}
\argument{\lref{acceleration}; the fact that for all $q\in C^2\p{I,\Omega}$,
 $t\in I$ it holds that
 $\p{\Cov^g_{\dot q}\dot q}\p{t}=\ddot q\p{t}+\Christ^g\p{q\p{t},\dot q\p{t},\dot q\p{t}}$}{
 \lref{phase} \cfadd{def:newton}\dott}
In the following let $q\in C^1\p{I,\Omega}$, $v\in C^1\p{I,\R^n}$ satisfy for all
$t\in I$ that $\p{\dot q\p{t},\dot v\p{t}}=\Newt_{g,U}\p{q\p{t},v\p{t}}$ \cfload.
\argument{\lref{acceleration}; the assumption that for all $t\in I$ it holds that
 $\p{\dot q\p{t},\dot v\p{t}}=\Newt_{g,U}\p{q\p{t},v\p{t}}$;
 the assumption that $v\in C^1\p{I,\R^n}$}{
 that $v=\dot q$, $q\in C^2\p{I,\Omega}$, and
 $\Cov^g_{\dot q}v=-\p{\GR_gU}\circ q$\dott}
\argument{the fact that $v=\dot q$; the fact that $\Cov^g_{\dot q}v=-\p{\GR_gU}\circ q$}{
 \lref{newton}\dott}
\argument{\lref{metric}; \lref{metric-derivative}; the chain rule; \lref{newton};
 the fact that $\Cov^g_{\dot q}v=-\p{\GR_gU}\circ q$}{
 that for all $t\in I$ it holds that
 \begin{equation}\llabel{derivative}
 \frac{\mathrm d}{\mathrm dt}\En_{g,U}\p{q\p{t},v\p{t}}
 =U'\p{q\p{t}}v\p{t}+\ip{\p{\Cov^g_{\dot q}v}\p{t},g\p{q\p{t}}v\p{t}}
 =0\dott
 \end{equation}}
\argument{\lref{derivative}; the mean value theorem}{\lref{energy}\dott}
\end{aproof}

\begin{athm}{definition}{def:pullback}
Let $n\in\N$, let $D\subseteq\R^n$ be open, let $\Omega\subseteq\R^n$
be open, and let $\phi\in C^1\p{D,\R^n}$, $g\in C\p{\Omega,\R^{n\times n}}$ \cfload.
Then we denote by $\phi^*g\colon\phi^{-1}\p{\Omega}\to\R^{n\times n}$ the
function which satisfies for all $x\in\phi^{-1}\p{\Omega}$ that
$\p{\phi^*g}\p{x}=\p{\phi'\p{x}}^\top g\p{\phi\p{x}}\phi'\p{x}$ \cfout.
\end{athm}

\begin{athm}{lemma}{lem:coordinates}
Let $n\in\N$, let $D\subseteq\R^n$ be open, let $\Omega\subseteq\R^n$ be open,
let $g\in C^1\p{\Omega,\Sym\p{n}}$, $U\in C^1\p{\Omega,\R}$, $\phi\in C^2\p{D,\Omega}$,
$\alpha\in\p{0,\infty}$, $c\in\R$, let $h=\pull{\phi}g$,
assume $h\p{D}\subseteq\Sym\p{n}$, and let $W=\alpha^{-1}\p{U\circ\phi-c}$ \cfload.
Then
\begin{enumerate}[label=(\roman*)]
\item\llabel{connection} it holds for all $x\in D$, $u\in\R^n$ that
$\phi'\p{x}\Christ^h\p{x,u,u}
 =\phi''\p{x}\br{u,u}+\Christ^g\p{\phi\p{x},\phi'\p{x}u,\phi'\p{x}u}$,
\item\llabel{potential} it holds for all $x\in D$ that
$\alpha\phi'\p{x}\p{\GR_h W}\p{x}=\p{\GR_g U}\p{\phi\p{x}}$, and
\item\llabel{motion} it holds for every interval with nonempty interior
$I\subseteq\R$, every interval with nonempty interior $J\subseteq\R$,
and every $y\in C^2\p{I,D}$, $b\in\R$ with $b+\alpha^{1/2}J\subseteq I$
and with the property that $y$ is a \orbit{} for $\p{h,W}$ that
$\p{J\ni t\mapsto\phi\p{y\p{b+\alpha^{1/2}t}}\in\Omega}$ is a \orbit{} for $\p{g,U}$.
\end{enumerate}
\cfout
\end{athm}

\begin{aproof}
Throughout this proof let $x\in D$, $u,w\in\R^n$, let $L=\phi'\p{x}$,
let $A=g\p{\phi\p{x}}$, and let $H=\phi''\p{x}$ \cfload.
\argument{the product rule; the chain rule; the fact that $h=\pull{\phi}g$}{
 that
 \begin{equation}\llabel{product}
 \ip{u,\p{h'\p{x}w}u}
 =2\ip{H\br{w,u},ALu}+\ip{Lu,\p{g'\p{\phi\p{x}}Lw}Lu}\dott
 \end{equation}}
\argument{\lref{product}; the polarization identity; Schwarz's theorem;
 the fact that $h\p{x}=L^\top AL$}{
 that
 \begin{equation}\llabel{pairing}
 \ip{Lw,AL\Christ^h\p{x,u,u}}
 =\ip{Lw,A\p{H\br{u,u}+\Christ^g\p{\phi\p{x},Lu,Lu}}}\dott
 \end{equation}}
\argument{the assumption that $h\p{D}\subseteq\Sym\p{n}$;
 the fact that $\det h\p{x}=\det\p{L^\top AL}=\p{\det L}^2\det A$}{
 that $L\in\operatorname{GL}_n\p{\R}$\dott}
\argument{the fact that $L\in\operatorname{GL}_n\p{\R}$; \lref{pairing}; the fact that $A$ is positive definite}{
 \lref{connection}\dott}
\argument{the chain rule; the fact that $h\p{x}=L^\top AL$;
 the fact that $L\in\operatorname{GL}_n\p{\R}$;
 the fact that $\alpha W=U\circ\phi-c$}{
 \lref{potential}\dott}
\argument{\lref{connection}; \lref{potential}; the chain rule;
 the fact that $\p{\alpha^{1/2}}^2=\alpha$}{
 \lref{motion}\dott}
\end{aproof}

\begin{athm}{lemma}{lem:energy-stability}
\leavevmode\begingroup\raggedright
Let $n\in\N$, let $\Omega\subseteq\R^n$ be open,
let $g\in C^2\p{\Omega,\Sym\p{n}}$, $U\in\Cloc\p{\Omega,\R}$, let
$M=\set{o\in\Omega\colon o\text{ is a strict local minimum of }U}$, and let
$S=\set{z\in\Omega\times\R^n\colon z\text{ is a \stabeq{} of }\Newt_{g,U}}$ \cfload.
Then\par\endgroup
\begin{enumerate}[label=(\roman*)]
\item\llabel{minimum} it holds that $M\times\set{0}\subseteq S$,
\item\llabel{critical} it holds that $S\subseteq\p{\nabla U}^{-1}\p{\set{0}}\times\set{0}$, and
\item\llabel{endpoint} for all $o\in\Omega$, $\varepsilon\in\p{0,\infty}$ with
$\p{o,0}\in S$ there exists $\delta\in\p{0,\infty}$ such that for all
$a\in\p{0,\infty}$, $q\in C^2\p{\br{0,a},\Omega}$ with
$\abs{q\p{0}-o}+\abs{q'\p{0}}<\delta$ and with the property that
$q$ is a \orbit{} for $\p{g,U}$ it holds that $\abs{q\p{a}-o}<\varepsilon$.
\end{enumerate}
\cfout
\end{athm}

\begin{aproof}
Throughout this proof let $f=\Newt_{g,U}$ \cfload.
\argument{\itref{prop:riemannian-newton}{regular}; the Picard--Lindel\"of theorem;
 the fact that for all $z\in S$ it holds that $z$ is a \stabeq{} of $f$}{
 that for all $z\in S$ there exist $a\in\p{0,\infty}$, $X\in C^1\p{\co{0,a},\Omega\times\R^n}$
 with $X\p{0}=z$ and $X'=f\circ X$ such that for all $\varepsilon\in\p{0,\infty}$
 it holds that
 \begin{equation}\llabel{rest}
 X\p{\co{0,a}}\subseteq \ball_\varepsilon\p{z}\dott
 \end{equation}}
\argument{\lref{rest}; the fact that for all $z\in S$ it holds that
 $\bigcap_{\varepsilon\in\p{0,\infty}}\ball_\varepsilon\p{z}=\set{z}$}{
 that for all $z\in S$ it holds that $f\p{z}=0$\dott}
\argument{the fact that for all $z\in S$ it holds that $f\p{z}=0$; the fact that for all $x\in\Omega$, $y\in\R^n$ it holds that
 $f\p{x,y}\in\set{y}\times\R^n$}{
 that for all $\p{x,y}\in S$ it holds that $y=0$\dott}
\argument{the fact that for all $z\in S$ it holds that $f\p{z}=0$; the fact that for all $\p{x,y}\in S$ it holds that $y=0$; the fact that for all $x\in\Omega$ it holds that
 $f\p{x,0}=\p{0,-\p{g\p{x}}^{-1}\p{\nabla U}\p{x}}$}{\lref{critical}\dott}
\argument{\itref{prop:riemannian-newton}{phase}; the fact that
 for all $z\in S$ it holds that $z$ is a \stabeq{} of $f$;
 the fact that for all $a\in\p{0,\infty}$, $q\in C\p{\br{0,a},\Omega}$
 it holds that $q\p{a}\in\overline{q\p{\co{0,a}}}$;
 the fact that for all $o\in\Omega$, $\varepsilon\in\p{0,\infty}$ it holds that
 $\overline{\ball_{\varepsilon/2}\p{o}}\subseteq\ball_\varepsilon\p{o}$}{
 \lref{endpoint}\dott}
In the following let $o\in M$, $\varepsilon\in\p{0,\infty}$ and let $z=\p{o,0}$ \cfload.
\argument{the fact that $o\in M$; the assumption that $U$ is continuous;
 the extreme value theorem;
 the assumption that $g\in C^2\p{\Omega,\Sym\p{n}}$}{
 that there exist $r\in\p{0,\varepsilon/2}$, $\lambda,\eta\in\p{0,\infty}$ with
 $\overline{\ball_r\p{o}}\subseteq\Omega$ such that for all $x\in\overline{\ball_r\p{o}}$,
 $w\in\R^n$ it holds that
 \begin{equation}\llabel{barrier}
 U\p{x}\ge U\p{o},\qquad
 \p{\abs{x-o}=r}\Rightarrow\p{U\p{x}\ge U\p{o}+\eta},\qquad\text{and}\qquad
 \ip{w,g\p{x}w}\ge\lambda\abs w^2\dott
 \end{equation}}
\argument{\lref{barrier}; the fact that $\En_{g,U}$ is continuous at $z$;
 the fact that $\En_{g,U}\p{z}=U\p{o}$}{
 that there exists $\delta\in\p{0,r}$ such that for all $y\in\Omega\times\R^n$
 with $\abs{y-z}<\delta$ it holds that
 \begin{equation}\llabel{energy}
 \En_{g,U}\p{y}<U\p{o}+\min\set{\eta,\lambda\varepsilon^2/8}\dott
 \end{equation}}
\argument{\lref{barrier}; \lref{energy}; \itref{prop:riemannian-newton}{energy};
 the intermediate value theorem}{
 that for all $a\in\p{0,\infty}$, $Y=\p{x,w}\in C^1\p{\co{0,a},\Omega\times\R^n}$,
 $t\in\co{0,a}$ with $Y'=f\circ Y$ and $\abs{Y\p{0}-z}<\delta$ it holds that
 \begin{equation}\llabel{inside}
 \abs{x\p{t}-o}<r\qquad\text{and}\qquad
 \lambda\abs{w\p{t}}^2/2\le\En_{g,U}\p{Y\p{0}}-U\p{o}<\lambda\varepsilon^2/8\dott
 \end{equation}}
\argument{\lref{inside}; the fact that $\lambda>0$; the fact that $r<\varepsilon/2$;
 the triangle inequality; the fact that $z=\p{o,0}$}{
 that for all $a\in\p{0,\infty}$, $Y\in C^1\p{\co{0,a},\Omega\times\R^n}$
 with $Y'=f\circ Y$ and $\abs{Y\p{0}-z}<\delta$ it holds that
 \begin{equation}\llabel{confinement}
 Y\p{\co{0,a}}\subseteq\ball_\varepsilon\p{z}\dott
 \end{equation}}
\argument{\lref{confinement}; the fact that $\delta>0$; the fact that $z=\p{o,0}$}{
 \lref{minimum}\dott}
\end{aproof}

\section{Escape from non-strict local minima for a smooth kinetic metric}

\label{pbv:sec:minimum}

\begin{athm}{definition}{def:tangent}
Let $n\in\N$, let $Z\subseteq\R^n$, and let $o\in Z$,
$G\in\Sym\p{n}$, $e\in\R^n$ \cfload.
Then we say that $e$ is a unit tangent direction of $Z$ at $o$ for $G$
if and only if
\begin{enumerate}[label=(\roman*)]
\item\llabel{unit} it holds that $\ip{e,Ge}=1$ and
\item\llabel{sequence} there exists $x=\p{x_j}_{j\in\N}\in\p{Z\backslash\set{o}}^\N$
such that
\begin{equation}\llabel{secants}
 \limsup_{j\to\infty}\p{\abs{x_j-o}
 +\abs{\ip{x_j-o,G\p{x_j-o}}^{-1/2}\p{x_j-o}-e}}=0.
\end{equation}
\end{enumerate}
\cfout
\end{athm}

\begin{athm}{definition}{def:flat}
Let $m,l\in\N$ and let $u$ be a germ at $0^+$ of a function with values in $\mathbb C^{m\times l}$ \cfload.
Then we say that $u$ is flat if and only if for all $j\in\N$ it holds
that $\limsup_{t\to0}t^{-j}\abs{u\p{t}}=0$ \cfout.
\end{athm}

\subsection{Taylor evaluation and curvature support}\label{pbv:sec-formal}

\begin{athm}{lemma}{lem:valuation-closure}
Assume \cref{set:formal} and let $E\in\mathfrak E$ \cfload.
Then
\begin{enumerate}[label=(\roman*)]
\item\llabel{closed} it holds that $\dcl_T\p{\overline E}=\overline E$,
\item\llabel{differential} it holds that
$\p{DE\subseteq\overline E}\Longrightarrow\p{D\overline E\subseteq\overline E}$,
\item\llabel{generator} it holds for all $m\in\N$, $x\in F^m$ with
$E=\dcl_T\p{K,x}$ and $Dx\in\p{\overline E}^m$ that $DE\subseteq\overline E$, and
\item\llabel{rate} for all $m\in\N$, $x\in F^m$ there exists $c\in\p{0,\infty}$
such that $\abs{Dx}\le c\abs{x}$.
\end{enumerate}
\cfout
\end{athm}

\begin{aproof}
Throughout this proof let $m\in\N$, $u\in\p{\overline E}^m$ satisfy
$\rankT\p{u/E}=m$ and let $f\colon F^m\to F$ be $E$-definable \cfload.
\argument{\cref{lem:interior}; the continuous cell decomposition theorem;
 the fact that for all $b\in F_{>0}$ there exists $j\in\N$ such that $r^j<b$}{
 that \llabel{continuity}for all $k\in\N$ there exists $j\in\N$ such that for all $w\in F^m$
 with $\abs{u-w}<r^j$ it holds that $\abs{f\p{u}-f\p{w}}<r^k$\dott}
\argument{\lref{continuity}; the assumption that $u\in\p{\overline E}^m$; the fact that $f\p{E^m}\subseteq E$;
 the fact that $\forall\,j\in\N\colon\exists\,w\in E^m\colon\abs{u-w}<r^j$}{
 that $f\p{u}\in\overline E$\dott}
\argument{the exchange theorem for definable closure; the definable choice theorem;
 the fact that for all $k\in\N$, $x\in\p{\overline E}^k$ and all $E$-definable
 $h\colon F^k\to F$ with $\rankT\p{x/E}=k$ it holds that $h\p{x}\in\overline E$}{
 \lref{closed}\dott}
\argument{the assumption that for all $z\in F$ it holds that $v\p{Dz}\ge v\p{z}$;
 the ultrametric inequality}{\lref{differential}\dott}
\argument{the exchange theorem for definable closure; the $C^1$ cell decomposition theorem;
 the chain rule; the fact that $DK\subseteq K$}{\lref{generator}\dott}
\argument{the product rule; the assumption that $\ker D=\Bbbk$;
 \itref{lem:types}{jets}; the assumption that $\res F=\Bbbk$}{
 that for all $z\in F\backslash\set{0}$ it holds that
 $v\p{\p{Dz}/z-v\p{z}}>0$\dott}
\argument{the fact that $\Lambda\subseteq\R$;
 the fact that for all $z\in F\backslash\set{0}$ it holds that
 $\abs{Dz}\le\p{1+\abs{v\p{z}}}\abs z$}{\lref{rate}\dott}
\end{aproof}

\begin{athm}{definition}{def:taylor}
Let $\p{F,v}$ be a complete valued field of characteristic zero with
$v\p{F\backslash\set{0}}\subseteq\R$, let $k$ be a subfield of $F$ with
$v\p{k\backslash\set{0}}=\set{0}$, let $n\in\N$, let
$A=\set{x\in F^n\colon\min_{1\le i\le n}v\p{x_i}>0}$, and let
$m,l,h\in\N$, $V\in\set{k,k^{m\times l},k^{m\times l\times h}}$,
$a\in V^{\p{\Nzero}^n}$ \cfload.
Then we denote by $\mathscr T a\colon A\to\Span_F\p{V}$ the function which satisfies
for all $x\in A$ that
\begin{equation}\llabel{evaluation}
 \p{\mathscr T a}\p{x}={\textstyle \sum_{j=0}^\infty
 \sum_{\alpha\in\p{\Nzero}^n,\ \abs{\alpha}_1=j}a_\alpha x^\alpha}\ifnocf.
\end{equation}
\cfout[.]
\end{athm}

\begin{athm}{lemma}{lem:taylor}
Assume \cref{set:formal}, let $n\in\N$, $x\in F^n$, $a\in\Bbbk\br{\br{X_1,X_2,\dots,X_n}}$
satisfy $v\p{x}>0$, and for every $j\in\Nzero$ let
$A_j=\sum_{\alpha\in\p{\Nzero}^n,\ \abs{\alpha}_1\le j}a_\alpha X^\alpha$ \cfload.
Then
\begin{enumerate}[label=(\roman*)]
\item\llabel{error} it holds for all $j\in\Nzero$ that
$v\p{\p{\TE a}\p{x}-A_j\p{x}}\ge\p{j+1}v\p{x}$,
\item\llabel{difference} it holds for all $y\in F^n$ with $v\p{y}>0$ that
$v\p{\p{\TE a}\p{x}-\p{\TE a}\p{y}}\ge v\p{x-y}$,
\item\llabel{rule} it holds that
$D\p{\p{\TE a}\p{x}}=\sum_{i=1}^n\p{\TE\p{\partial_i a}}\p{x}Dx_i$,
\item\llabel{ring} it holds that $\p{\Bbbk\br{\br{X_1,X_2,\dots,X_n}}\ni b\mapsto\p{\TE b}\p{x}\in F}$ is a $\Bbbk$-algebra
homomorphism, and
\item\llabel{exact} it holds for all open $\Omega\subseteq\R^n$ and all
\sdef{} $f\in C^\infty\p{\Omega,\R}$ with $0\in\Omega$ and
$\forall\,\alpha\in\p{\Nzero}^n\colon a_\alpha=\tfrac{\p{\partial^\alpha f}\p{0}}{\alpha!}$
that $\p{\TE a}\p{x}=f\p{x}$.
\end{enumerate}
\cfout
\end{athm}

\begin{aproof}
\argument{the ultrametric inequality; the assumption that $v\p{x}>0$;
 the assumption that $F$ is spherically complete;
 the fact that $\forall\,j,k\in\Nzero\colon \p{k>j}\Longrightarrow\p{v\p{A_k\p{x}-A_j\p{x}}\ge\p{j+1}v\p{x}}$}{
 \lref{error}\dott}
\argument{the difference of powers formula; the ultrametric inequality;
 the assumption that $v\p{x}>0$}{
 that \llabel{finite}for all $y\in F^n$, $j\in\Nzero$ with $v\p{y}>0$ it holds that
 $v\p{A_j\p{x}-A_j\p{y}}\ge v\p{x-y}$\dott}
\argument{\lref{finite}; \lref{error}; the ultrametric inequality;
 the fact that $\sup_{j\in\N}j=\infty$}{\lref{difference}\dott}
\argument{\lref{error}; the Cauchy product formula}{\lref{ring}\dott}
\argument{the polynomial chain rule; the assumption that $\ker D=\Bbbk$;
 the assumption that for all $z\in F$ it holds that $v\p{Dz}\ge v\p{z}$; \lref{error}}{
 \lref{rule}\dott}
\argument{Taylor's theorem; the elementary transfer theorem}{
 that \llabel{remainder}for all open $\Omega\subseteq\R^n$, all \sdef{} $f\in C^\infty\p{\Omega,\R}$,
 and all $j\in\Nzero$ with $0\in\Omega$ and $\forall\,\alpha\in\p{\Nzero}^n\colon a_\alpha=\tfrac{\p{\partial^\alpha f}\p{0}}{\alpha!}$
 it holds that $v\p{f\p{x}-A_j\p{x}}\ge\p{j+1}v\p{x}$\dott}
\argument{\lref{remainder}; \lref{error}; the ultrametric inequality; the fact that for all $s\in\R$ there exists $j\in\N$ such that $s<j$}{
 \lref{exact}\dott}
\end{aproof}

\begin{athm}{setting}{set:contact}
Assume \cref{set:formal}, let $d\in\N$, let $S\subseteq F^d$ be nonempty
and definably compact with $S\subseteq\set{x\in F^d\colon v\p{x}\ge0}$, let $f\in C\p{S,F}$ be definable,
let $l\in F$, let $G=\set{x\in S\colon\p{v\p{x}>0}\land\p{v\p{f\p{x}-l}>0}}$,
let $A\colon G\to F^d$ satisfy for all $x\in G$ that $v\p{A\p{x}}>0$,
let $p\in C\p{\co{0,\infty},\co{0,\infty}}$ be strictly increasing,
assume for all $x,y\in G$, $a\in\p{0,\infty}$ with
$\min\set{v\p{y-x},v\p{f\p{y}-f\p{x}}}\ge a$ that
\begin{equation}\llabel{increment}
 v\p{A\p{y}-A\p{x}-p\p{a}\p{y-x}}>a,
\end{equation}
and for every $a\in\co{0,\infty}$, $b\in F^d$ let
$\Phi_{a,b}\colon S\to F$ satisfy for all $x\in S$ that
$\Phi_{a,b}\p{x}=f\p{x}+p\p{a}\abs{x}^2/2+\ip{b,x}$
(cf.\ the quadratic regularization of Yuan~\cite[Definition~3.3]{yuan}) \cfload.
\end{athm}

\begin{athm}{lemma}{lem:regularization}
Assume \cref{set:contact} and let $\beta\in\co{0,\infty}$, $\zeta\in F^d$, $\xi\in G$
satisfy $\xi\in\argmin_{x\in S}\Phi_{\beta,\zeta}\p{x}$ and
$v\p{A\p{\xi}-p\p{\beta}\xi-\zeta}>\beta$ \cfload.
Then there exist $c\in G$, $\lambda\in\p{0,\infty}$ such that for all
$y\in S$ it holds that
\begin{equation}\llabel{support}
 f\p{y}-f\p{c}+\ip{A\p{c},y-c}\ge-\lambda\abs{y-c}^2/2\ifnocf.
\end{equation}
\cfout[.]
\end{athm}

\begin{aproof}
Throughout this proof let $J=\co{0,\infty}\times F^d\times G$, let
$R\colon J\to F^d$ and $\nu\colon J\to\Lambda\cup\set{\infty}$ satisfy for
all $i=\p{a_i,b_i,u_i}\in J$ that
$R\p{i}=A\p{u_i}-p\p{a_i}u_i-b_i$ and $\nu\p{i}=v\p{R\p{i}}$, and let
\begin{equation}\llabel{states}
 \mathcal A=\set{i=\p{a_i,b_i,u_i}\in J\colon
 \p{u_i\in\argmin_{x\in S}\Phi_{a_i,b_i}\p{x}}\land\p{\nu\p{i}>a_i}}\ifnocf.
\end{equation}
\cfload[.]
In the following for every $i\in\mathcal A$, $h\in\co{0,\infty}$, $w\in F^d$
let $T_{i,h,w}=w-b_i+\p{p\p{h}-p\p{a_i}}u_i$ \cfload.
\argument{\lref{states}; the fact that for all $h\in\co{0,\infty}$, $w\in F^d$,
 $y\in\argmin_{x\in S}\Phi_{h,w}\p{x}$, $u\in S$ it holds that
 $\Phi_{h,w}\p{y}\le\Phi_{h,w}\p{u}$; the polarization identity;
 the Cauchy--Schwarz inequality}{
 that for all $i\in\mathcal A$, $h\in\p{a_i,\infty}$, $w\in F^d$,
 $y\in\argmin_{x\in S}\Phi_{h,w}\p{x}$ it holds that
 \begin{equation}\llabel{compare}
 0\le\Phi_{a_i,b_i}\p{y}-\Phi_{a_i,b_i}\p{u_i}
 \le\abs{T_{i,h,w}}\abs{y-u_i}
     -\tfrac12\p{p\p{h}-p\p{a_i}}\abs{y-u_i}^2\dott
 \end{equation}}
\argument{\lref{compare}; the fact that for all $i\in\mathcal A$ it holds that
 $v\p{b_i}>0$; the assumption that $p$ is strictly increasing}{
 that for all $i\in\mathcal A$, $h\in\p{a_i,\infty}$, $w\in F^d$,
 $y\in\argmin_{x\in S}\Phi_{h,w}\p{x}$ with $v\p{T_{i,h,w}}\ge\nu\p{i}$ it holds that
 \begin{equation}\llabel{displacement}
 y\in G\qquad\text{and}\qquad
 \min\set{v\p{y-u_i},v\p{f\p{y}-f\p{u_i}}}\ge\nu\p{i}\dott
 \end{equation}}
In the following let $\prec$ be a relation on $\mathcal A$ with
\begin{equation}\llabel{order}
 \forall\,i,j\in\mathcal A\colon
 \p{i\prec j}\Longleftrightarrow
 \p{\p{a_j\ge\nu\p{i}}\land\p{v\p{T_{i,a_j,b_j}}\ge\nu\p{i}}}\ifnocf.
\end{equation}
\cfload[.]
\argument{\lref{displacement}; \lref{order}; the fact that for all $i,j\in\mathcal A$,
 $h\in\co{0,\infty}$, $w\in F^d$ it holds that
 \begin{equation}\llabel{cocycle}
 T_{i,h,w}=T_{i,a_j,b_j}+T_{j,h,w}+\p{p\p{h}-p\p{a_j}}\p{u_i-u_j}
 \end{equation}}{
 that $\prec$ is a strict partial order on $\mathcal A$\dott}
\argument{the fact that $\p{\beta,\zeta,\xi}\in\mathcal A$; the Hausdorff maximal principle}{
 that there exists a maximal chain $B\subseteq\mathcal A$ such that $\p{\beta,\zeta,\xi}\in B$\dott}

\argument{\lref{displacement}; \cref{set:contact.increment}; the extreme value theorem for definably compact sets;
 the fact that for all $i\in B$ with $\nu\p{i}<\infty$ it holds that
 $T_{i,\nu\p{i},A\p{u_i}-p\p{\nu\p{i}}u_i}=R\p{i}$}{
 that for all $i\in B$ with $\nu\p{i}<\infty$ there exist $w\in F^d$, $y\in G$
 such that $w=A\p{u_i}-p\p{\nu\p{i}}u_i$,
 $y\in\argmin_{x\in S}\Phi_{\nu\p{i},w}\p{x}$, and
 \begin{equation}\llabel{successor}
 v\p{R\p{\nu\p{i},w,y}}=v\p{A\p{y}-A\p{u_i}-p\p{\nu\p{i}}\p{y-u_i}}>\nu\p{i}\dott
 \end{equation}}
\argument{\lref{successor}; \lref{order}; the fact that $B$ is a maximal chain in $\p{\mathcal A,\prec}$}{
 that for every maximal element $i\in B$ it holds that $\nu\p{i}=\infty$\dott}

In the following let $H\subseteq\mathcal A$ be a nonempty chain with
$\sup_{i\in H}\nu\p{i}<\infty$ and $\forall\,i\in H\colon\exists\,j\in H\colon i\prec j$
and let $\ell=\sup_{i\in H}\nu\p{i}$ \cfload.
\argument{\lref{order}; \lref{cocycle}; \lref{displacement};
 the fact that $\forall\,i\in H\colon\exists\,j\in H\colon i\prec j$;
 the assumption that $F$ is spherically complete}{
 that $\sup_{i\in H}a_i=\ell$ and that there exists $w\in F^d$
 such that for all $i\in H$ it holds that $v\p{T_{i,\ell,w}}\ge\nu\p{i}$\dott}
\argument{the extreme value theorem for definably compact sets; \lref{displacement}}{
 that there exists $y\in G$ such that $y\in\argmin_{x\in S}\Phi_{\ell,w}\p{x}$
 and $\forall\,i\in H\colon\min\set{v\p{y-u_i},v\p{f\p{y}-f\p{u_i}}}\ge\nu\p{i}$\dott}
\argument{\cref{set:contact.increment}; the ultrametric inequality;
 the fact that for all $i\in H$ it holds that
 $R\p{\ell,w,y}=R\p{i}+A\p{y}-A\p{u_i}-p\p{\ell}\p{y-u_i}-T_{i,\ell,w}$}{
 that $v\p{R\p{\ell,w,y}}\ge\ell$\dott}
In the following let $w'=w+R\p{\ell,w,y}$ \cfload.
\argument{\lref{displacement}; the extreme value theorem for definably compact sets;
 the fact that for all $i\in H$ it holds that $v\p{T_{i,\ell,w'}}\ge\nu\p{i}$}{
 that there exists $z\in G$ such that $z\in\argmin_{x\in S}\Phi_{\ell,w'}\p{x}$
 and $\min\set{v\p{z-y},v\p{f\p{z}-f\p{y}}}\ge\ell$\dott}
\argument{\cref{set:contact.increment}; the fact that $w'=A\p{y}-p\p{\ell}y$}{
 that $v\p{R\p{\ell,w',z}}=v\p{A\p{z}-A\p{y}-p\p{\ell}\p{z-y}}>\ell$\dott}
\argument{\lref{order}; \lref{states}; the fact that $\p{\ell,w',z}\in\mathcal A$;
 the fact that for all $i\in H$ it holds that $v\p{T_{i,\ell,w'}}\ge\nu\p{i}$}{
 that \llabel{increase}for every nonempty chain $Q\subseteq\mathcal A$ with
 $\sup_{i\in Q}\nu\p{i}<\infty$ and $\forall\,i\in Q\colon\exists\,j\in Q\colon i\prec j$
 there exists $k\in\mathcal A$ such that for all $i\in Q$ it holds that $i\prec k$\dott}
\argument{\lref{increase}; the fact that $B$ is a maximal chain in $\p{\mathcal A,\prec}$;
 the fact that for every maximal element $i\in B$ it holds that $\nu\p{i}=\infty$}{
 that
 \begin{equation}\llabel{unbounded}
 \textstyle\sup_{i\in B}\nu\p{i}=\infty\dott
 \end{equation}}

\argument{\lref{displacement}; \lref{unbounded}; the assumption that $F$ is spherically complete;
 the fact that $S$ is closed; the assumption that $f$ is continuous}{
 that there exists $c\in G$ such that for all $i\in B$ it holds that
 \begin{equation}\llabel{limit}
 \min\set{v\p{c-u_i},v\p{f\p{c}-f\p{u_i}}}\ge\nu\p{i}\dott
 \end{equation}}
\argument{\lref{states}; the polarization identity}{
 that for all $i\in B$, $y\in S$ it holds that
 \begin{equation}\llabel{feet}
 f\p{y}-f\p{u_i}+\ip{A\p{u_i},y-u_i}
 \ge-\tfrac12p\p{a_i}\abs{y-u_i}^2+\ip{R\p{i},y-u_i}\dott
 \end{equation}}
\argument{\lref{feet}; \lref{limit}; \cref{set:contact.increment};
 the assumption that for all $y\in S$ it holds that $v\p{y}\ge0$}{
 that for all $y\in S\backslash\set{c}$, $i\in B$ with
 $\nu\p{i}>2v\p{y-c}+1$ it holds that
 \begin{equation}\llabel{point-bound}
 -2\tfrac{f\p{y}-f\p{c}+\ip{A\p{c},y-c}}{\abs{y-c}^2}\le p\p{a_i}+1\dott
 \end{equation}}
In the following let
\begin{equation}\llabel{ratio}
 \mathcal R=\set{0}\cup\set{w\in F\colon\exists\,y\in S\backslash\set{c}\colon
 w\abs{y-c}^2=-2\p{f\p{y}-f\p{c}+\ip{A\p{c},y-c}}}\ifnocf.
\end{equation}
\cfload[.]
\argument{\lref{point-bound}; \lref{unbounded}; \lref{ratio};
 the fact that $\forall\,j\in\N\colon r^{-1}>j$}{
 that $r^{-1}$ is an upper bound of $\mathcal R$ and that for all $z\in \mathcal R$
 there exists $j\in\N$ such that $z<j$\dott}
\argument{\lref{ratio}; the definable completeness theorem;
 the fact that $\mathcal R$ is definable; the fact that $0\in \mathcal R$;
 the fact that $r^{-1}$ is an upper bound of $\mathcal R$}{
 that there exist $\mu\in F$, $z\in \mathcal R$ such that
 $\mu=\sup_{h\in \mathcal R}h$ and $\mu\le2z$\dott}
\argument{\lref{ratio}; the fact that $\forall\,h\in \mathcal R\colon h\le2z$;
 the fact that there exists $j\in\N$ such that $z<j$}{
 \lref{support}\dott}
\end{aproof}

\begin{athm}{setting}{set:axis}
Assume \cref{set:formal}, assume $I=\set{1}$, let $d\in\N$, let $n=d+1$,
let $\Omega\subseteq\R^n$ be an open ball about $0$, let
$g\in C^\infty\p{\Omega,\Sym\p{n}}$ satisfy $g\p{0}=\mathbb I_n$,
let $Z\subseteq\Omega$ be \sdef{} and closed in $\Omega$ with $0\in Z$,
let $e_1=\p{1,0,\dots,0}\in\R^n$ be a \tandir{} of $Z$ at $0$ for $\mathbb I_n$,
let $\pi\colon F^n\to F^d$ satisfy for all $x\in F$, $w\in F^d$ that
$\pi\p{x,w}=w$, let $B=\set{x\in F^n\colon\p{v\p{x}>0}\land\p{x_1=r}}$,
let $\mathbf G$ be the Taylor series of $g$ at $0$, let $\mathbf L$ be the Taylor
series of $\Christ^g\p{\cdot,\cdot,\cdot}$ in the first variable at $0$, let
$\mathsf G=\p{\TE\mathbf G}|_B$, let
$\mathsf L\colon B\times F^n\times F^n\to F^n$ satisfy for all
$x\in B$, $a,b\in F^n$ that $\mathsf L\p{x,a,b}=\p{\TE\mathbf L}\p{x}\br{a,b}$,
let $\mathfrak d=r^{-1}D$, and for every $x\in B$ let $\mathsf V_x=\mathfrak d x$,
let $\mathsf s_x=\ip{\mathsf V_x,\mathsf G\p{x}\mathsf V_x}$, let
$\mathsf C_x=\mathsf G\p{x}-\p{\mathsf s_x}^{-1}\p{\mathsf G\p{x}\mathsf V_x}\p{\mathsf G\p{x}\mathsf V_x}^\top$,
let $\mathsf E_x=\dcl_T\p{K,x,Dx}$, and let
\begin{equation}\llabel{curvature}
 \kappa_x=\p{\mathsf s_x}^{-1}\mathsf C_x\p{\mathfrak d^2x+\mathsf L\p{x,\mathsf V_x,\mathsf V_x}}\ifnocf.
\end{equation}
\cfload[.]
\end{athm}

\begin{athm}{proposition}{pbv:prop-formal}
Assume \cref{set:axis} \cfload.
Then there exist $M\in\Q\cap\p{1,2}$, $q\in B\cap Z\p{F}$, $c\in\p{0,\infty}$
such that
\begin{enumerate}[label=(\roman*)]
\item\llabel{direction} it holds that $v\p{\pi q}>M$, $\res \mathsf V_q=e_1$,
and $\ip{\kappa_q,\mathsf V_q}=0$,
\item\llabel{support} it holds for all $y\in Z\p{F}$ with $y_1=r$ and
$\abs{\pi y}\le r^M$ that
$\ip{\kappa_q,y-q}\ge-cr^{-2}\abs{y-q}^2$,
\item\llabel{field} it holds that $\rankT\p{\mathsf E_q/K}\le2n$
and $D\mathsf E_q\subseteq\overline{\mathsf E_q}$, and
\item\llabel{exact} it holds that
$\p{\operatorname{Graph}\p{g}\in\mathcal S_{n+n^2}}\Longrightarrow\p{D\mathsf E_q\subseteq \mathsf E_q}$.
\end{enumerate}
\cfout
\end{athm}

\begin{aproof}
\argument{the assumption that $e_1$ is a \tandir{} of $Z$ at $0$ for $\mathbb I_n$;
 the curve selection lemma; the o-minimal monotonicity theorem; \cref{lem:powers}}{
 that there exist $M\in\Q\cap\p{1,2}$, $w\in K^d$ such that
 $\p{r,w}\in Z\p{F}$ and $v\p{w}>M$\dott}
In the following let $X$ be an indeterminate, let $L=M\p{M-1}$, let
$p=L^{-1}\p{X+M}\p{X+M-1}$,
let $S=\set{z\in F^d\colon\p{\abs z\le1}\land\p{\p{r,r^M z}\in Z\p{F}}}$,
let $\mathscr X=\set{z\in F^d\colon v\p{z}\ge0}$,
and for every $z\in\mathscr X$ let $x_z=\p{r,r^Mz}$, let
$H_z=\p{\mathsf s_{x_z}}^{-1}\pi\mathsf C_{x_z}$, and let
$b_z=\mathsf L\p{x_z,\mathsf V_{x_z},\mathsf V_{x_z}}$ \cfload.
In the following let $A\colon\mathscr X\to F^d$ satisfy for all $z\in\mathscr X$ that
$A\p{z}=L^{-1}r^{2-M}\pi\kappa_{x_z}$ \cfload.
\argument{the product rule; \cref{set:axis.curvature};
 the fact that $\mathfrak d r=1$}{
 that for all $z\in F^d$ with $v\p{z}\ge0$ it holds that
 \begin{equation}\llabel{derivatives}
 \pi \mathsf V_{x_z}=r^{M-1}\p{D+M}z
 \qquad\text{and}\qquad
 \pi\mathfrak d^2x_z=Lr^{M-2}p\p{D}z\dott
 \end{equation}}
In the following let $\eta=\min\set{1,2M-2,2-M}$ \cfload.
\argument{\lref{derivatives}; \cref{set:axis.curvature};
 the fact that $\mathfrak d^2 r=0$}{
 that for all $z\in\mathscr X$ it holds that
 \begin{equation}\llabel{expansion}
 A\p{z}=H_z\pi^\top p\p{D}z+L^{-1}r^{2-M}H_z b_z\dott
 \end{equation}}
\argument{\lref{derivatives}; \itref{lem:taylor}{error};
 the assumption that $g\p{0}=\mathbb I_n$;
 the fact that $\forall\,z\in F^d\colon v\p{Dz}\ge v\p{z}$}{
 that for all $z\in\mathscr X$ it holds that
 \begin{equation}\llabel{blocks}
 v\p{H_z\pi^\top-\mathbb I_d}\ge\eta,\qquad
 v\p{H_z}\ge0,\qquad\text{and}\qquad v\p{b_z}\ge0\dott
 \end{equation}}
\argument{\lref{expansion}; \lref{blocks}; the fact that $p\p{0}=1$;
 the fact that $\forall\,z\in F^d\colon v\p{Dz}\ge v\p{z}$}{
 that for all $z\in\mathscr X$ with $v\p{z}>0$ it holds that $v\p{A\p{z}}>0$\dott}
\argument{\lref{derivatives}; \itref{lem:taylor}{difference};
 the fact that $M>1$; the fact that $\forall\,z\in F^d\colon v\p{Dz}\ge v\p{z}$}{
 that for all $z,u\in\mathscr X$, $a\in\p{0,\infty}$ with $v\p{u}\ge a$ it holds that
 \begin{equation}\llabel{coefficients}
 v\p{\mathsf V_{x_{z+u}}-\mathsf V_{x_z}}\ge M-1+a\qquad\text{and}\qquad
 \min\set{v\p{H_{z+u}-H_z},v\p{b_{z+u}-b_z}}>a\dott
 \end{equation}}
\argument{\itref{lem:types}{jets}; the assumption that $v\p{F\backslash\set{0}}=\Lambda$;
 the assumption that $\forall\,z\in F\colon v\p{Dz}\ge v\p{z}$}{
 that \llabel{indicial}for all $u\in\mathscr X$, $a\in\p{0,\infty}$ with $v\p{u}\ge a$ it holds that
 $v\p{p\p{D}u-p\p{a}u}>a$\dott}
\argument{\lref{indicial}; \lref{expansion}; \lref{blocks}; \lref{coefficients};
 the fact that $2-M>0$; the ultrametric inequality}{
 that for all $z,u\in\mathscr X$, $a\in\p{0,\infty}$ with $v\p{u}\ge a$ it holds that
 \begin{equation}\llabel{increment}
 v\p{A\p{z+u}-A\p{z}-p\p{a}u}>a\dott
 \end{equation}}
\argument{the assumption that $Z$ is closed in $\Omega$;
 the extreme value theorem for definably compact sets;
 the fact that $r^{-M}w\in S$}{
 that there exists $u\in\argmin_{z\in S}\abs z$ such that $v\p{u}>0$\dott}
\argument{\lref{increment}; the fact that for all $z\in\mathscr X$ with $v\p{z}>0$ it holds that $v\p{A\p{z}}>0$; the fact that $p\p{0}=1$;
 the fact that $p|_{\co{0,\infty}}$ is strictly increasing; \cref{lem:regularization}}{
 that there exist $z\in S$, $\lambda\in\p{0,\infty}$ with $v\p{z}>0$ such that
 for all $y\in S$ it holds that
 \begin{equation}\llabel{normal}
 \ip{A\p{z},y-z}\ge-\lambda\abs{y-z}^2/2\dott
 \end{equation}}
In the following let $q=x_z$ and let $c=L\lambda/2$ \cfload.
\argument{\lref{derivatives}; the fact that $\mathsf C_q\mathsf V_q=0$}{\lref{direction}\dott}
\argument{\lref{normal}; the fact that $A\p{z}=L^{-1}r^{2-M}\pi\kappa_q$;
 the fact that $c=L\lambda/2$}{\lref{support}\dott}

\argument{the cylindrical $C^2$ cell decomposition theorem over $\R$; the fact that
 $q_1=r\notin\R$}{
 that there exist $k\in\set{0,1,\dots,d}$, $\xi\in\p{\mathsf E_q}^k$,
 an open $\mathcal V\subseteq F^{1+k}$, and an $\R$-definable
 $\phi\in C^2\p{\mathcal V,F^n}$ such that
 $\p{r,\xi}\in\mathcal V$, $\phi\p{r,\xi}=q$, $\phi\p{\mathcal V}\subseteq Z\p{F}$,
 $\operatorname{rank}\p{\phi_\xi\p{r,\xi}}=k$, $\mathfrak d\xi\in\p{\mathsf E_q}^k$, and
 $\forall\,\p{x,h}\in\mathcal V\colon\p{\phi\p{x,h}}_1=x$\dott}
In the following let $Y=\phi_\xi\p{r,\xi}$, let $h=\mathfrak d\xi$, and let
$W=\phi_{rr}\p{r,\xi}+2\phi_{r\xi}\p{r,\xi}h+
\phi_{\xi\xi}\p{r,\xi}\br{h,h}+\mathsf L\p{q,\mathsf V_q,\mathsf V_q}$ \cfload.
\argument{\lref{support}; the fact that $\abs{\pi q}<r^M$;
 Fermat's theorem on stationary points}{
 that $Y^\top\kappa_q=0$\dott}
\argument{the chain rule; \cref{set:axis.curvature}; the fact that $Y^\top\kappa_q=0$;
 the fact that $\ker \mathsf C_q=F\mathsf V_q$; the fact that $\p{\mathsf V_q}_1=1$;
 the fact that $e_1^\top Y=0$; the fact that $\operatorname{rank}\p{Y}=k$}{
 that
 \begin{equation}\llabel{projected}
 \p{Y^\top \mathsf C_qY}\mathfrak d^2\xi=-Y^\top \mathsf C_qW
 \qquad\text{and}\qquad \det\p{Y^\top \mathsf C_qY}\ne0\dott
 \end{equation}}
\argument{\lref{projected}; \itref{lem:taylor}{error}; Cramer's rule;
 the fact that $D^2q=r^2\mathfrak d^2q+Dq$}{
 that $D^2q\in\p{\overline{\mathsf E_q}}^n$\dott}
\argument{\itref{lem:valuation-closure}{generator}; the fact that $\mathsf E_q=\dcl_T\p{K,q,Dq}$;
 the fact that $D^2q\in\p{\overline{\mathsf E_q}}^n$}{\lref{field}\dott}
\argument{\lref{projected}; \itref{lem:taylor}{exact}; Cramer's rule;
 the chain rule; \cref{lem:interior}; the fact that $\dcl_T\p{\mathsf E_q}=\mathsf E_q$}{
 \lref{exact}\dott}
\end{aproof}

\subsection{Realization of parameters and parameter jets}

\label{pbv:sec-realize}

\begin{athm}{lemma}{lem:cancel}
Assume \cref{set:formal} and let $p\in\Bbbk\br{X}\backslash\set{0}$,
$\tau\in\R$, $e\in F$ satisfy $v\p{e}\ge\tau$ \cfload.
Then there exists $w\in F$ such that $v\p{w}\ge\tau$ and $e-p\p{D}w\in K$ \cfout.
\end{athm}

\begin{aproof}
Throughout this proof let $A=\set{s\in\Lambda\cap\co{\tau,\infty}\colon p\p{s}=0}$,
let $H=\Span_{\Bbbk}\set{h\in F\colon\exists\,s\in A\colon h=r^s}$, let
$J=\set{\p{u,h}\in F\times H\colon v\p{u}\ge\tau}$, and let $R\colon J\to F$
satisfy for all $\p{u,h}\in J$ that $R\p{u,h}=e-p\p{D}u-h$ \cfload.
In the following let $\preceq$ be the relation on $J$ with
\begin{equation}\llabel{order}
 \forall\,x,y\in J\colon
 \p{x\preceq y}\Longleftrightarrow
 \p{\p{x=y}\lor\p{\p{v\p{Rx}<v\p{Ry}}\land\p{v\p{x-y}\ge v\p{Rx}}}}\ifnocf.
\end{equation}
\cfload[.]
\argument{the ultrametric inequality; \lref{order}}{
 that $\preceq$ is a partial order on $J$\dott}
\argument{the fact that $A$ is finite; the fact that for all $h\in H\backslash\set{0}$
 it holds that $v\p{h}\in A$; the assumption that $F$ is spherically complete}{
 that for every nonempty chain $B\subseteq J$ there exists $y\in J$
 such that for all $x\in B$ it holds that $v\p{x-y}\ge v\p{Rx}$\dott}
\argument{\lref{order}; the fact that for all $x,y\in J$ it holds that
 $v\p{Rx-Ry}\ge v\p{x-y}$; the ultrametric inequality}{
 that for every nonempty chain $B\subseteq J$ and every $y\in J$ with
 $\forall\,b\in B\colon\exists\,c\in B\colon b\prec c$ and $\forall\,z\in B\colon v\p{z-y}\ge v\p{Rz}$
 it holds that
 \begin{equation}\llabel{upper}
 \forall\,x\in B\colon v\p{Ry}>v\p{Rx}\dott
 \end{equation}}
\argument{\lref{upper}; Zorn's lemma; the fact that $\p{0,0}\in J$}{
 that there exists $x=\p{u,h}\in J$ such that $x$ is a maximal element of $\p{J,\preceq}$\dott}
\argument{the assumption that $\ker D=\Bbbk$; the fact that $Dr=r$;
 the fact that $\forall\,s\in\Lambda,\ c\in\Bbbk\colon p\p{D}\p{cr^s}=cp\p{s}r^s$}{
 that for all $s\in\Lambda$, $c\in\Bbbk$ with $s=v\p{Rx}$ and
 $v\p{Rx-cr^s}>s$ it holds that
 \begin{equation}\llabel{remove}
 \p{p\p{s}\ne0}\Longrightarrow\p{x\prec\p{u+\tfrac{cr^s}{p\p{s}},h}}
 \qquad\text{and}\qquad
 \p{p\p{s}=0}\Longrightarrow\p{x\prec\p{u,h+cr^s}}\dott
 \end{equation}}
\argument{\lref{remove}; the fact that $x$ is a maximal element of $\p{J,\preceq}$;
 the assumption that $v\p{F\backslash\set{0}}=\Lambda$;
 the assumption that $\res F=\Bbbk$; the fact that $H\subseteq K$}{
 that $Rx=0$ and $e-p\p{D}u=h\in K$\dott}
\end{aproof}

\begin{athm}{lemma}{lem:quotient}
Assume \cref{set:formal} and for every $\ell\in\R$ let
$\mathfrak m_\ell=\set{x\in F\colon v\p{x}>\ell}$ \cfload.
Then there exist $E\in\mathfrak H$, $\iota\in\mathfrak J_E$
such that for all $\ell\in\R$, $p\in\Bbbk\br{X}\backslash\set{0}$,
$x\in F$ with $p\p{D}x\in E+\mathfrak m_\ell$ it holds that
$x\in E+\mathfrak m_\ell$ \cfout.
\end{athm}

\begin{aproof}
\argument{\itref{lem:types}{base}; the elementary chain theorem;
 the definable choice theorem; Zorn's lemma;
 the fact that $\forall\,A\subseteq F\colon\dcl_T\p{A}=\bigcup_{B\subseteq A,\ \#B<\infty}\dcl_T\p{B}$}{
 that there exist $E\in\mathfrak H$, $\iota\in\mathfrak J_E$ such that
 for all $L\in\mathfrak H$, $\jmath\in\mathfrak J_L$
 with $E\subseteq L$ and $\jmath|_E=\iota$ it holds that $L=E$\dott}
In the following let $\ell\in\R$, $p\in\Bbbk\br{X}\backslash\set{0}$,
$x\in F$, $b\in E$, $e\in\mathfrak m_\ell$ satisfy $p\p{D}x=b+e$ \cfload.
\argument{\cref{lem:cancel}; the fact that $v\p{e}>\ell$}{
 that there exists $w\in\mathfrak m_\ell$ such that $e-p\p{D}w\in K$\dott}
\argument{\cref{lem:pb-adjoin}; the fact that $p\p{D}\p{x-w}\in E$;
 the fact that for all $L\in\mathfrak H$, $\jmath\in\mathfrak J_L$
 with $E\subseteq L$ and $\jmath|_E=\iota$ it holds that $L=E$}{
 that $x-w\in E$ and $x\in E+\mathfrak m_\ell$\dott}
\end{aproof}

\begin{athm}{lemma}{lem:small-image}
Let $\mathcal S$ be a \PB, let $F$ be an elementary extension of the
real field with names for all real constants and all \sdef{} functions,
let $H$ be an elementary subfield of $F$, let $d,k,m\in\N$,
$\rho,R\in F_{>0}$, let $V\subseteq F^d$ be open and $H$-definable,
let $\phi\in C^1\p{V,F^k}$, $\psi\in C^1\p{V,F^m}$ be $H$-definable, and assume
for all $x,y\in V$, $h\in F^d$ that
\begin{equation}\llabel{data}
 \abs{\phi'\p{x}h}\le\rho\abs{\psi'\p{x}h}
 \qquad\text{and}\qquad \abs{\psi\p{x}-\psi\p{y}}\le R\ifnocf.
\end{equation}
\cfload[.]
Then there exists $N\in\N$ such that for all $x\in V$ there exists
$z\in H^k$ such that $\abs{\phi\p{x}-z}\le N\rho R$ \cfout.
\end{athm}

\begin{aproof}
Throughout this proof let $j\in\set{1,2,\dots,k}$ and let
$J\subseteq\phi_j\p{V}$ be a nonempty open interval \cfload.
\argument{the definable choice theorem; the uniform monotonicity theorem;
 the $C^1$ cell decomposition theorem}{
 that there exist $n\in\N$, a definable $w\colon J\to V$, and a finite
 $A\subseteq J$ with $\#A\le n$ and $\phi_j\circ w=\id_J$
 such that for every nonempty open interval $B\subseteq J\backslash A$
 and every $i\in\set{1,2,\dots,m}$ it holds that $w|_B\in C^1\p{B,F^d}$
 and that $\p{\psi_i\circ w}|_B$ is monotone\dott}
In the following let $B\subseteq J\backslash A$ be a nonempty open interval and let $u=\psi\circ w$ \cfload.
\argument{\lref{data}; the chain rule; the fact that $\phi_j\circ w=\id_J$}{
 that for all $t\in B$ it holds that
 \begin{equation}\llabel{variation}
 1=\abs{\p{\phi_j\circ w}'\p{t}}\le\rho\abs{u'\p{t}}
 \le\rho{\textstyle \sum_{i=1}^m\abs{u_i'\p{t}}}\dott
 \end{equation}}
\argument{the fact that for all $i\in\set{1,2,\dots,m}$ it holds that $u_i|_B$ is monotone}{
 that there exists $\varepsilon\in\set{-1,1}^m$ such that for all $t\in B$
 it holds that $\ip{\varepsilon,u'\p{t}}=\sum_{i=1}^m\abs{u_i'\p{t}}$\dott}
\argument{\lref{variation}; \lref{data}; the mean value theorem for definable functions;
 the fact that $\forall\,t\in B\colon\ip{\varepsilon,u'\p{t}}=\sum_{i=1}^m\abs{u_i'\p{t}}$}{
 that $\operatorname{diam}\p{B}\le m\rho R$\dott}
\argument{the fact that $\#A\le n$; the fact that for every nonempty open interval
 $B\subseteq J\backslash A$ it holds that $\operatorname{diam}\p{B}\le m\rho R$}{
 that $\operatorname{diam}\p{J}\le\p{n+1}m\rho R$\dott}
\argument{the unary cell decomposition theorem; the assumption that $H\preccurlyeq F$;
 the fact that $\phi_j\p{V}$ is $H$-definable;
 the fact that for every nonempty open interval $J\subseteq\phi_j\p{V}$
 there exists $n\in\N$ such that $\operatorname{diam}\p{J}\le\p{n+1}m\rho R$}{
 that there exists $c\in\N$ such that for all $x\in V$ there exists
 $b\in H$ such that $\abs{\phi_j\p{x}-b}\le c\rho R$\dott}
\argument{the triangle inequality; the assumption that $k\in\N$;
 the fact that for all $j\in\set{1,2,\dots,k}$ there exists $c\in\N$
 such that for all $x\in V$ there exists $b\in H$ such that
 $\abs{\phi_j\p{x}-b}\le c\rho R$}{
 that there exists $N\in\N$ such that for all $x\in V$ there exists
 $z\in H^k$ such that $\abs{\phi\p{x}-z}\le N\rho R$\dott}
\end{aproof}

\begin{athm}{lemma}{pbv:lem-closure-cofinal}
Assume \cref{set:formal} and let $E\in\mathfrak E$ satisfy $\rankT\p{E/K}<\infty$ and $DE\subseteq\overline E$ \cfload.
Then there exist $H\in\mathfrak H$, $\iota\in\mathfrak J_H$
such that $\overline E\subseteq\overline H$ \cfout.
\end{athm}

\begin{aproof}
Throughout this proof for every $\ell\in\R$ let
$\mathfrak m_\ell=\set{x\in F\colon v\p{x}>\ell}$ \cfload.
\argument{\cref{lem:quotient}; the assumption that $F$ is spherically complete}{
 that there exist $H\in\mathfrak H$, $\iota\in\mathfrak J_H$ such
 that for all $\ell\in\R$, $p\in\Bbbk\br{X}\backslash\set{0}$, $x\in F$
 with $p\p{D}x\in H+\mathfrak m_\ell$ it holds that
 \begin{equation}\llabel{quotient}
 x\in H+\mathfrak m_\ell\dott
 \end{equation}}
In the following let $d=\rankT\p{E/K}$ \cfload.
We claim that
\begin{equation}\llabel{goal}
 \overline E\subseteq\overline H.
\end{equation}
To prove \lref{goal}, we distinguish between the case $E\subseteq\overline H$
and the case $E\not\subseteq\overline H$.
\argument{the law of excluded middle}{
 that $\p{E\subseteq\overline H}\lor\p{E\not\subseteq\overline H}$\dott}
We first prove \lref{goal} in the case $E\subseteq\overline H$.
\argument{the assumption that $E\subseteq\overline H$; the fact that
 $\overline{\overline H}=\overline H$}{\lref{goal}\dott}
This proves \lref{goal} in the case $E\subseteq\overline H$.
Finally, we prove \lref{goal} in the case $E\not\subseteq\overline H$.
\argument{\itref{lem:valuation-closure}{closed};
 the assumption that $E\not\subseteq\overline H$;
 the assumption that $d<\infty$; the exchange theorem for definable closure;
 the fact that $F^d\ni x\mapsto\p{1+\abs x}^{-1}x\in\set{z\in F^d\colon\abs z<1}$
 is a semialgebraic homeomorphism}{
 that $d\ge1$ and that there exists $a\in E^d$ with $\abs a<1$
 and $E=\dcl_T\p{K,a}$ such that $a\notin\p{\overline H}^d$\dott}
In the following let $\ell=\sup_{w\in H^d}v\p{a-w}$, let $m=\p{d+1}d$,
and let $J\colon F^d\to F^m$ satisfy for all $x\in F^d$ that
$J\p{x}=\p{x,Dx,\dots,D^dx}$ \cfload.
\argument{the assumption that $\res F=\Bbbk$; the fact that $\Bbbk\subseteq H$;
 the fact that $\abs a<1$; the fact that $a\notin\p{\overline H}^d$}{
 that $0<\ell<\infty$ and $\rankT\p{a/K}=d$\dott}
\argument{\itref{lem:valuation-closure}{differential}; \cref{lem:interior};
 the assumption that $DE\subseteq\overline E$; the $C^2$ cell decomposition theorem;
 the fact that $E=\dcl_T\p{K,a}$}{
 that there exist an open $K$-definable $V\subseteq F^d$ and
 a $K$-definable $\psi\in C^2\p{V,F^{d^2}}$ such that $a\in V$ and
 $v\p{\p{a,\psi\p{a}}-J\p{a}}>\ell+1$\dott}
In the following let $W\colon V\to F^m$ and $P\colon V\to F^{m\times m}$
satisfy for all $x\in V$ that $W\p{x}=\p{x,\psi\p{x}}$ and
$P\p{x}=W'\p{x}\p{\p{W'\p{x}}^\top W'\p{x}}^{-1}\p{W'\p{x}}^\top$,
let $A=\res\p{P\p{a}}$, and let $Q=\mathbb I_m-A$ \cfload.
\argument{the orthogonal projection formula; the trace formula for idempotents;
 the fact that for all $a,b\in\R$ with $a<b$ it holds that $\Q\cap\p{a,b}\ne\varnothing$; the fact that $\ell=\sup_{w\in H^d}v\p{a-w}$}{
 that $A^2=A=A^\top$, that $\operatorname{rank}\p{A}=d$,
 and that there exist $\zeta,\beta\in\Q$, $w\in H^d$ such that
 \begin{equation}\llabel{parameters}
 0<\zeta<1,\qquad 0<\beta<\ell<\beta+\zeta,\qquad
 \opnorm{P\p{a}-A}<r^\zeta,\qquad\text{and}\qquad v\p{a-w}>\beta\dott
 \end{equation}}
In the following let
$U=\set{x\in V\colon\p{\abs{W\p{x}-J\p{w}}<r^\beta}\land\p{\opnorm{P\p{x}-A}<r^\zeta}}$ \cfload.
\argument{\lref{parameters}; the fact that $v\p{J\p{a}-J\p{w}}\ge v\p{a-w}$;
 the fact that $v\p{W\p{a}-J\p{a}}>\ell+1$; the fact that $J\p{w}\in H^m$}{
 that $a\in U$ and that $U$ is open and $H$-definable\dott}
\argument{the fact that $\forall\,x\in V\colon P\p{x}W'\p{x}=W'\p{x}$;
 the fact that $Q A=0$; the triangle inequality}{
 that for all $x,y\in U$, $h\in F^d$ it holds that
 \begin{equation}\llabel{variation}
 \abs{QW'\p{x}h}\le r^\zeta\abs{W'\p{x}h}
 \qquad\text{and}\qquad \abs{W\p{x}-W\p{y}}\le2r^\beta\dott
 \end{equation}}
\argument{\lref{variation}; \cref{lem:small-image}; the fact that $a\in U$;
 the fact that $Q\in\Bbbk^{m\times m}$; the fact that $v\p{W\p{a}-J\p{a}}>\ell+1$}{
 that there exists $b\in H^m$ such that
 \begin{equation}\llabel{projection}
 v\p{QJ\p{a}-b}\ge\beta+\zeta\dott
 \end{equation}}
In the following let $\mathsf V\in\Bbbk\br{X}^{m\times d}$ satisfy for all
$s\in\Bbbk$, $x\in\Bbbk^d$ that $\mathsf V\p{s}x=\p{x,sx,\dots,s^dx}$ \cfload.
\argument{the Vandermonde determinant formula; the fact that $\dim\ker Q=d$}{
 that for all $s\in\Bbbk^{d+1}$, $x\in\p{\Bbbk^d\backslash\set{0}}^{d+1}$
 with $\#\set{s_1,s_2,\dots,s_{d+1}}=d+1$ it holds that
 \begin{equation}\llabel{rank}
 \dim\Span_{\Bbbk}\set{\mathsf V\p{s_1}x_1,\mathsf V\p{s_2}x_2,\dots,\mathsf V\p{s_{d+1}}x_{d+1}}=d+1>\dim\ker Q\dott
 \end{equation}}
\argument{\lref{rank}; the rank theorem for matrices; the adjugate identity}{
 that there exist $p\in\Bbbk\br{X}\backslash\set{0}$,
 $B\in\Bbbk\br{X}^{d\times m}$ such that $BQ\mathsf V=p\mathbb I_d$\dott}
\argument{\lref{projection}; the assumption that $\ker D=\Bbbk$;
 the fact that $DH\subseteq H$; the assumption that $\forall\,x\in F\colon v\p{Dx}\ge v\p{x}$}{
 that $v\p{p\p{D}a-B\p{D}b}\ge\beta+\zeta$ and $B\p{D}b\in H^d$\dott}
\argument{\lref{quotient}; \lref{parameters};
 the fact that $v\p{p\p{D}a-B\p{D}b}\ge\beta+\zeta$; the fact that $B\p{D}b\in H^d$}{
 that there exists $u\in H^d$ such that $v\p{a-u}>\ell$\dott}
\argument{the fact that $\ell=\sup_{w\in H^d}v\p{a-w}$;
 the fact that $\exists\,u\in H^d\colon v\p{a-u}>\ell$}{\lref{goal}\dott}
This proves \lref{goal} in the case $E\not\subseteq\overline H$.
We have thus proved \lref{goal}.
\end{aproof}

\begin{athm}{definition}{def:jets}
Let $\mathcal S$ be a \PB, let $L$ be an elementary extension of the real
field with names for all real constants and all \sdef{} functions,
let $r\in L$ satisfy for all $x\in\p{0,\infty}$ that $0<r<x$,
let $D$ be a derivation of $L$ with $Dr=r$, let $\mathcal G$ be the ring of real
germs at $0^+$, let $\partial$ be the Euler operator
$t\tfrac{\mathrm d}{\mathrm dt}$ on differentiable germs, and let
$\iota\colon L\to\mathcal G$ be a \realize{} of $L$ \cfload.
Then we say that $\iota$ is a differential realization of $\p{L,D}$ up to flat errors
if and only if for all $x\in L$, $j\in\Nzero$ it holds that
$\iota\p{x}$ is a $C^j$ germ and that
$\partial^j\iota\p{x}-\iota\p{D^jx}$ is \flatg{} \cfout.
\end{athm}

\begin{athm}{lemma}{lem:basis}
Assume \cref{set:formal}, assume $I=\set{1}$, and let $H\in\mathfrak H$,
$\eta\in\mathfrak J_H$, $u\in\overline H$ \cfload.
Then there exists $Y\in\mathcal G$ such that for all $j\in\Nzero$,
$N\in\N$, $h\in H$ with $v\p{u-h}>N$ it holds that $Y$ is a $C^j$ germ
and that $\partial^jY-\eta\p{D^jh}\in\mathcal O_N$ \cfout.
\end{athm}

\begin{aproof}
Throughout this proof let $\chi\in C^\infty\p{\R,\br{0,1}}$ satisfy
$\chi|_{\oc{-\infty,1/2}}=1$ and $\chi|_{\co{1,\infty}}=0$ \cfload.
\argument{the assumption that $u\in\overline H$; the axiom of countable choice}{
 that there exists $a\in H^\N$ such that for all $n\in\N$ it holds that
 $v\p{u-a_n}>n+1$\dott}
In the following for every $n\in\N$ let $f_n\colon\p{0,\infty}\to\R$ be a representative of
$\eta\p{a_n}$ \cfload.
\argument{\itref{lem:types}{term}; the ultrametric inequality;
 the assumption that $\eta\in\mathfrak J_H$;
 the fact that for all $n\in\N$ it holds that $v\p{u-a_n}>n+1$;
 the fact that for all $j\in\Nzero$, $x\in F$ it holds that $v\p{D^jx}\ge v\p{x}$}{
 that \llabel{differences}for all $n\in\N$, $j\in\Nzero$ it holds that
 $\partial^j\p{f_{n+1}-f_n}\in\mathcal O_{n+1}$\dott}
\argument{\lref{differences}; the Leibniz rule;
 the fact that $\chi|_{\co{1,\infty}}=0$;
 the fact that for all $j\in\Nzero$ it holds that
 $\sup_{x\in\br{0,1}}\abs{\p{\partial^j\chi}\p{x}}<\infty$;
 the fact that for all $j\in\Nzero$, $\rho,t\in\p{0,\infty}$
 it holds that $\partial^j\p{\chi\p{\cdot/\rho}}\p{t}=\p{\partial^j\chi}\p{t/\rho}$}{
 that there exist $\rho\in\p{0,1}^\N$, $g\in\p{\R^{\p{0,\infty}}}^\N$
 with $\forall\,n\in\N\colon \p{\rho_n<2^{-n}}\land\p{g_n\in C^n\p{\p{0,\infty},\R}}$
 such that for all $n\in\N$, $j\in\set{0,1,\dots,n}$, $t\in\p{0,\infty}$
 it holds that
 \begin{equation}\llabel{cutoff}
 g_n\p{t}=\begin{cases}
 \chi\p{\p{\rho_n}^{-1}t}\p{f_{n+1}\p{t}-f_n\p{t}}&\colon t<\rho_n\\
 0&\colon t\ge\rho_n
 \end{cases}
 \qquad\text{and}\qquad
 \abs{\p{\partial^jg_n}\p{t}}\le2^{-n}t^n\dott
 \end{equation}}
In the following let $Y=\br{f_1+\sum_{n=1}^\infty g_n}$ \cfload.
\argument{\lref{cutoff}; the fact that $\chi|_{\p{0,1/2}}=1$;
 the telescoping sum formula; the geometric series formula}{
 that \llabel{approximation}for all $j\in\Nzero$, $n\in\N$ with $n>j$ it holds that
 $Y$ is a $C^j$ germ and that $\partial^jY-\eta\p{D^ja_n}\in\mathcal O_n$\dott}
\argument{\lref{approximation}; \itref{lem:types}{term}; the ultrametric inequality;
 the fact that for all $n\in\N$ it holds that $v\p{u-a_n}>n+1$;
 the fact that for all $j\in\Nzero$, $x\in F$ it holds that $v\p{D^jx}\ge v\p{x}$}{
 that for all $h\in H$, $N\in\N$, $j\in\Nzero$ with $v\p{u-h}>N$
 it holds that
 \begin{equation}\llabel{basis}
 \partial^jY-\eta\p{D^jh}\in\mathcal O_N\dott
 \end{equation}}
\end{aproof}

\begin{athm}{proposition}{pbv:prop-closure-jets}
Assume \cref{set:formal}, assume $I=\set{1}$, and let $H\in\mathfrak H$,
$\eta\in\mathfrak J_H$ \cfload.
Then there exists $\iota\in\mathfrak R_{\overline H}$ with
$\iota|_H=\eta$ such that $\iota$ is a \loss{(\overline H,D)} \cfout.
\end{athm}

\begin{aproof}
Throughout this proof let $B$ be a basis of $\overline H$ over $H$ for
definable closure \cfload.
\argument{\cref{lem:basis}; the axiom of choice; the fact that $B\subseteq\overline H$}{
 that there exists $Y\in\mathcal G^B$ such that for all $u\in B$,
 $h\in H$, $N\in\N$, $j\in\Nzero$ with $v\p{u-h}>N$ it holds that
 $Y_u$ is a $C^j$ germ and that
 \begin{equation}\llabel{basis}
 \partial^jY_u-\eta\p{D^jh}\in\mathcal O_N\dott
 \end{equation}}
In the following let $A=H\cup B$, let $\xi=\eta\cup Y$, let $m\in\N$,
$b\in A^m$ satisfy $\rankT\p{b/\R}=m$, and let $P\subseteq\R^m$ be
\sdef{} with $b\in P\p{F}$ \cfload.
\argument{\cref{lem:interior}; the fact that $b\in\p{\overline H}^m$;
 the triangle inequality}{
 that there exist $l\in\N$, $w\in H^m$ such that
 $v\p{b-w}>l+1$ and
 $\forall\,z\in F^m\colon\p{\abs{z-w}<3r^l}\Longrightarrow\p{z\in P\p{F}}$\dott}
\argument{\lref{basis}; \cref{lem:types.test}; \itref{lem:types}{term};
 the fact that $\xi|_H=\eta$; the fact that $v\p{b-w}>l+1$;
 the fact that $\forall\,z\in F^m\colon\p{\abs{z-w}<3r^l}\Longrightarrow\p{z\in P\p{F}}$}{
 that \llabel{positive}$\abs{\xi\p{b}-\eta\p{w}}<3t^l$ and $\p{\mathbf 1_P}^\#\p{\xi\p{b}}=1$\dott}
\argument{\lref{positive}; the fact that $\forall\,P\in\mathcal S_m\colon\R^m\backslash P\in\mathcal S_m$}{
 that for all $d\in\N$, $u\in A^d$, $S\in\mathcal S_d$ with $\rankT\p{u/\R}=d$
 it holds that
 \begin{equation}\llabel{tests}
 \p{u\in S\p{F}}\Longleftrightarrow\p{\p{\mathbf 1_S}^\#\p{\xi\p{u}}=1}\dott
 \end{equation}}
\argument{\lref{tests}; the exchange theorem for definable closure;
 the definable choice theorem; \itref{lem:valuation-closure}{closed};
 the fact that $\dcl_T\p{A}=\overline H$; the fact that $\xi|_H=\eta$;
 the fact that $\forall\,u\in B\colon u\notin\dcl_T\p{H,B\backslash\set{u}}$}{
 that there exists $\iota\in\mathfrak R_{\overline H}$ such that $\iota|_A=\xi$\dott}
\argument{\lref{basis}; \itref{lem:types}{term}; the fact that $\iota|_H=\eta$;
 the assumption that $\eta\in\mathfrak J_H$;
 the fact that for all $j\in\Nzero$, $u\in B$, $h\in H$ it holds that
 $v\p{D^ju-D^jh}\ge v\p{u-h}$}{
 that for all $j\in\Nzero$, $u\in A$ it holds that
 $\iota\p{u}$ is a $C^j$ germ and that
 $\partial^j\iota\p{u}-\iota\p{D^ju}$ is \flatg{}\dott}

In the following let $x\in\overline H$, $j\in\Nzero$ \cfload.
\argument{the exchange theorem for definable closure; \cref{lem:interior};
 the fact that $r\in A\backslash\R$; the $C^j$ cell decomposition theorem}{
 that there exist $d\in\N$, $z\in A^d$,
 an open \sdef{} $V\subseteq\R^d$, and an \sdef{} $\Phi\in C^j\p{V,\R}$
 such that $z\in V\p{F}$, $\rankT\p{z/\R}=d$, and $x=\Phi\p{z}$\dott}
\argument{the higher order chain rule; \itref{lem:types}{term};
 the fact that for all $u\in A$, $k\in\Nzero$ it holds that
 $\partial^k\iota\p{u}-\iota\p{D^ku}$ is \flatg{};
 the fact that for all $a\in\overline H$ there exists $N\in\N$
 such that $\iota\p{a}\in\mathcal O_{-N}$}{
 that $\iota\p{x}$ is a $C^j$ germ and that
 $\partial^j\iota\p{x}-\iota\p{D^jx}$ is \flatg{}\dott}
\end{aproof}

\subsection{The real tube and the curvature height}\label{pbv:sec-tube}

\begin{athm}{setting}{set:realization}
Assume \cref{set:axis}, let $M\in\Q\cap\p{1,2}$, $q\in B\cap Z\p{F}$,
$\lambda\in\p{0,\infty}$ satisfy $v\p{\pi q}>M$ and $D\mathsf E_q\subseteq\overline{\mathsf E_q}$,
assume for all $y\in Z\p{F}$ with $y_1=r$ and $\abs{\pi y}\le r^M$ that
$\ip{\kappa_q,y-q}\ge-\lambda r^{-2}\abs{y-q}^2$,
let $L\in\mathfrak H$ satisfy $\mathsf E_q\subseteq L$, $\kappa_q\in L^n$, $\mathsf G\p{q}\in L^{n\times n}$,
and $\mathsf L\p{q,\cdot,\cdot}\in L^{n\times n\times n}$,
let $\iota\colon L\to\mathcal G$ be a \loss{(L,D)},
let $\varepsilon\in\set{0,1}$ satisfy
\begin{equation}\llabel{choice}
 \p{\varepsilon=1}\Longrightarrow\p{\overline{\mathsf E_q}\subseteq L}
 \qquad\text{and}\qquad
 \p{\varepsilon=0}\Longrightarrow
 \p{\p{\operatorname{Graph}\p{g}\in\mathcal S_{n+n^2}}\land\p{\partial\circ\iota=\iota\circ D}},
\end{equation}
let $W\in L^{n\times d}$ be the last $d$ columns of the Gram--Schmidt
orthonormalization of $\p{\mathsf V_q,e_2,\dots,e_n}$ for $\mathsf G\p{q}$,
let $A\colon L^d\times L^d\to L^n$ satisfy for all $u,v\in L^d$ that
$A\br{u,v}=-\mathsf L\p{q,Wu,Wv}/2$, let $\varrho\in\p{0,1}$,
$c\in C^4\p{\p{0,\varrho},Z}$, $N\in C^4\p{\p{0,\varrho},\R^{n\times d}}$,
$J\in C^4\p{\p{0,\varrho},\R^{n\times d\times d}}$,
$k\in C^4\p{\p{0,\varrho},\R^n}$ satisfy $\br{c}=\iota\p{q}$, $\br{N}=\iota\p{W}$,
$\br{J}=\iota\p{A}$, $\br{k}=\iota\p{\kappa_q}$, and $c_1=\id_{\p{0,\varrho}}$,
and let $\p{\Psi,h}\colon\p{0,\varrho}\times\R^d\to\R^n\times\R$
satisfy for all $t\in\p{0,\varrho}$, $z\in\R^d$ that
\begin{equation}\llabel{tube}
 \Psi\p{t,z}=c\p{t}+N\p{t}z+J\p{t}\br{z,z}
 \qquad\text{and}\qquad h\p{t,z}=\ip{k\p{t},N\p{t}z}\ifnocf.
\end{equation}
\cfload[.]
\end{athm}

\begin{athm}{lemma}{lem:tube}
Assume \cref{set:realization}, let $\chi\colon\p{0,\varrho}\to\p{0,\infty}$
satisfy for all $t\in\p{0,\varrho}$ that
$\chi\p{t}=\ip{c'\p{t},g\p{c\p{t}}c'\p{t}}^{1/2}$, let
$s\colon\p{0,\varrho}\to\br{0,\infty}$ satisfy for all $t\in\p{0,\varrho}$ that
$s\p{t}=\int_0^t\chi\p{x}\dd x$, let $\widehat N$ be the last $d$ columns
of the Gram--Schmidt orthonormalization of $\p{c',e_2,\dots,e_n}$ for
$g\circ c$, let $\widehat J=-\Christ^g\p{c,\widehat N\,\cdot,\widehat N\,\cdot}/2$,
and let $\widehat k=\chi^{-1}\p{g\circ c}\Cov^g_{\dot c}\p{c'/\chi}$ \cfload.
Then there exist $a\in\p{0,\varrho}$, $\beta\in\p{0,\infty}$, $m\in\N\cap\p{2,\infty}$ such that
\begin{enumerate}[label=(\roman*)]
\item\llabel{arc} it holds that $s|_{\p{0,a}}\in C^4\p{\p{0,a},\R}$, $\inf_{t\in\p{0,a}}s'\p{t}>0$, and
\begin{equation}\llabel{limit}
 \limsup_{t\to0}\p{t^{-M}\abs{\pi c\p{t}}+\abs{c'\p{t}-e_1}
       +\abs{\chi\p{t}-1}+\abs{s\p{t}/t-1}}=0,
\end{equation}
\item\llabel{bounds} it holds for all $j\in\set{0,1,2}$ that
\begin{equation}\llabel{scaled}
 \sup_{t\in\p{0,a}}
 \p{t^{-1}\abs{\p{\partial^jc}\p{t}}+\abs{\p{\partial^jN}\p{t}}+
 \abs{\p{\partial^jJ}\p{t}}+t\abs{\p{\partial^jk}\p{t}}
 +\abs{\p{\partial^j\chi}\p{t}}}<\infty,
\end{equation}
\item\llabel{jets} for all $l\in\N$, $j\in\set{0,1,2}$ there exists
$b\in\p{0,\infty}$ such that for all $t\in\p{0,a}$ it holds that
\begin{equation}\llabel{difference}
 \abs{\p{\partial^j\p{N-\widehat N}}\p{t}}+\abs{\p{\partial^j\p{J-\widehat J}}\p{t}}
 +\abs{\p{\partial^j\p{k-\widehat k}}\p{t}}\le\varepsilon bt^l,
\end{equation}
\item\llabel{height} for all $l\in\N$ there exists $b\in\p{0,\infty}$ such that for all
$t\in\p{0,a}$, $z\in\R^d$ with $\abs z\le t^m$ and $\Psi\p{t,z}\in Z$
it holds that
$h\p{t,z}\ge-\beta t^{-2}\abs z^2-\varepsilon bt^l$,
and
\item\llabel{neighbor} for all $l\in\N$ there exists $b\in\p{0,\infty}$ such that
for all $t\in\p{0,a}$, $y\in Z$ with $\abs{y-c\p{t}}\le t^m$ it holds that
$\ip{k\p{t},y-c\p{t}}\ge-\beta t^{-2}\abs{y-c\p{t}}^2-\varepsilon bt^l$.
\end{enumerate}
\cfout
\end{athm}

\begin{aproof}
\argument{\itref{lem:types}{type}; \itref{lem:types}{term}; the fact that
 $q_1=r$; the assumption that $v\p{\pi q}>M$; the product rule}{
 that there exists $\rho\in\p{0,\varrho}$ such that for all $t\in\p{0,\rho}$
 it holds that $c\p{t}\in Z$, $c_1\p{t}=t$, and
 \begin{equation}\llabel{section}
 \forall\,y\in Z\colon
 \p{\p{y_1=t}\land\p{\abs{\pi y}\le t^M}}
 \Longrightarrow\p{\ip{k\p{t},y-c\p{t}}\ge-\lambda t^{-2}\abs{y-c\p{t}}^2}\dott
 \end{equation}}
\argument{\cref{set:axis.curvature}; \itref{lem:valuation-closure}{rate};
 the assumption that $g\p{0}=\mathbb I_n$; the Gram--Schmidt theorem}{
 that $v\p{q}=1$, $\res \mathsf V_q=e_1$, and
 $\min\set{v\p{W},v\p{A},v\p{r\kappa_q}}\ge0$\dott}
\argument{\itref{lem:types}{term}; the assumption that $\iota$ is a \loss{(L,D)}; the chain rule; the fundamental theorem of calculus}{
 \lref{arc,scaled}\dott}
In the following let $u\in C^\infty\p{\Omega,\R}$ be a coefficient of $g$
or of the Christoffel term, let $\alpha\in\p{\Nzero}^n$, let $f=\partial_x^\alpha u$,
and let $P$ be the Taylor series of $f$ at $0$ \cfload.
\argument{\cref{set:realization.choice}; \itref{lem:taylor}{error,exact};
 the fact that $q\in\p{\mathsf E_q}^n$; the assumption that $\mathsf E_q\subseteq L$}{
 that $\p{\TE P}\p{q}\in L$\dott}
\argument{\itref{lem:taylor}{error}; Taylor's theorem; \itref{lem:types}{term};
 the fact that $\iota$ is a \realize{} of $L$}{
 that \llabel{flat}$f\circ c-\iota\p{\p{\TE P}\p{q}}$ is \flatg{}\dott}
\argument{\lref{flat}; \itref{lem:taylor}{rule}; \cref{set:realization.choice};
 the higher order chain rule;
 the fact that for all $j\in\Nzero$ it holds that
 $\partial^jc-\iota\p{D^jq}$ is \flatg{}; \itref{lem:taylor}{exact}}{
 that for all $j\in\Nzero$, $l\in\N$ there exist $b\in\p{0,\infty}$, $\delta\in\p{0,\varrho}$
 such that for all $t\in\p{0,\delta}$ it holds that
 \begin{equation}\llabel{coefficient}
 \abs{\p{\partial^j\p{f\circ c}}\p{t}-\p{\iota\p{D^j\p{\p{\TE P}\p{q}}}}\p{t}}
 \le\varepsilon bt^l\dott
 \end{equation}}
\argument{\lref{coefficient}; \lref{scaled}; \cref{set:axis.curvature};
 the chain rule; the Gram--Schmidt theorem; the extreme value theorem;
 the fact that for every $j\in\N$ and every \flatg{} germ $u$ it holds that
 $t^{-j}u$ is \flatg{}}{\lref{difference}\dott}

\argument{\lref{limit}; \lref{section}; the triangle inequality; the mean value theorem}{
 that there exist $\tau\in\p{0,\min\set{a,\rho}/2}$, $\varsigma\in\p{0,\infty}$
 such that for all $t\in\p{0,\tau}$,
 $y\in Z$ with $\abs{y-c\p{t}}\le t^3$ it holds that
 \begin{equation}\llabel{shift}
 t/2<y_1<2t,\qquad\abs{\pi y}\le\p{y_1}^M,\qquad\text{and}\qquad
 \abs{y-c\p{y_1}}\le \varsigma\abs{y-c\p{t}}\dott
 \end{equation}}
\argument{\lref{scaled}; \lref{difference}; the mean value theorem; Taylor's theorem;
 the fact that $\ip{\widehat k,c'}=0$}{
 that there exists $\zeta\in\p{0,\infty}$ such that for all $l\in\N$
 there exists $\gamma_l\in\p{0,\infty}$ such that for all $t\in\p{0,\tau}$,
 $x\in\p{t/2,2t}$ it holds that
 \begin{equation}\llabel{mixed}
 \abs{k\p{x}-k\p{t}}\le \zeta t^{-2}\abs{x-t}\qquad\text{and}\qquad
 \abs{\ip{k\p{t},c\p{x}-c\p{t}}}\le \zeta t^{-2}\abs{x-t}^2+\varepsilon \gamma_lt^l\dott
 \end{equation}}
\argument{\lref{section}; \lref{shift}; \lref{mixed}; the Cauchy--Schwarz inequality;
 the fact that for all $t\in\p{0,\tau}$, $y\in Z$ it holds that $\abs{y_1-t}\le\abs{y-c\p{t}}$}{
 that there exists $R\in\p{0,\infty}$ such that for all $l\in\N$
 there exists $b\in\p{0,\infty}$ such that for all $t\in\p{0,\tau}$, $y\in Z$
 with $\abs{y-c\p{t}}\le t^3$ it holds that
 \begin{equation}\llabel{shifted}
 \ip{k\p{t},y-c\p{t}}\ge-Rt^{-2}\abs{y-c\p{t}}^2-\varepsilon bt^l\dott
 \end{equation}}
\argument{\lref{scaled}; \cref{set:realization.tube}; the triangle inequality}{
 that there exist $\omega\in\p{0,\tau}$, $\sigma\in\p{0,\infty}$ such that for all
 $t\in\p{0,\omega}$, $z\in\R^d$ with $\abs z\le t^4$ it holds that
 \begin{equation}\llabel{width}
 \abs{\Psi\p{t,z}-c\p{t}}\le \sigma\abs z\le t^3\qquad\text{and}\qquad
 \abs{\ip{k\p{t},J\p{t}\br{z,z}}}\le \sigma t^{-1}\abs z^2\dott
 \end{equation}}
\argument{\lref{shifted}; \lref{width}; \cref{set:realization.tube};
 the fact that $\omega<1$}{\lref{height,neighbor}\dott}
\end{aproof}

\subsection{Logarithmic transport at the scale of the inlet}

\label{pbv:sec-transport}

\begin{athm}{lemma}{pbv:lem-pr-family}
Let $\mathcal S$ be a \PB, let $m\in\N$, and let $N=2^{m+1}$
(see \cite{pbv-hy,par} for background on Lipschitz stratifications) \cfload.
Then there exists $k\in\p{0,\infty}$ such that for all $d,n\in\N$,
$c,R\in\p{0,\infty}$, all \sdef{} $P\subseteq\R^d$,
all \sdef{} $X\subseteq P\times\R^n$, all $\p{X_p}_{p\in P}\in\p{\Power{\R^n}}^P$,
all \sdef{} $a\colon P\to\R^n$, every \sdef{} family of metrics
$\p{\rho_p\colon \p{X_p}^2\to\co{0,\infty}}_{p\in P}$,
and every \sdef{} family of affine subspaces $\p{L_{p,x}\subseteq\R^m}_{\p{p,x}\in X}$
with $\forall\,p\in P\colon X_p=\set{x\in\R^n\colon\p{p,x}\in X}$,
$\forall\,p\in P\colon \p{a\p{p}\in X_p}\land\p{L_{p,a\p{p}}=\set{0}}\land
\p{\operatorname{diam}_{\rho_p}\p{X_p}\le R}$, and
\begin{equation}\llabel{test}
 \forall\,p\in P\colon\forall\,Y\subseteq X_p\colon
 \p{\#Y\le N+1}\Longrightarrow
 \p{\exists\,h\in\prod_{x\in Y}L_{p,x}\colon
 \forall\,x,y\in Y\colon\abs{h\p{x}-h\p{y}}\le c\rho_p\p{x,y}}
\end{equation}
there exists an \sdef{} $J\colon X\to\R^m$ such that for all
$p\in P$, $x,y\in X_p$ it holds that
\begin{equation}\llabel{selection}
 J\p{p,x}\in L_{p,x}\qquad\text{and}\qquad
 \abs{J\p{p,x}-J\p{p,y}}\le kc\rho_p\p{x,y}\ifnocf.
\end{equation}
\cfout[.]
\end{athm}

\begin{aproof}
Throughout this proof let $\delta\colon X\times X\to\co{0,\infty}$ satisfy
for all $\p{p,x},\p{b,y}\in X$ that
\begin{equation}\llabel{metric}
 \delta\p{\p{p,x},\p{b,y}}=
 \begin{cases}
 \rho_p\p{x,y}&\colon p=b\\
 2R&\colon p\ne b\ifnocf.
 \end{cases}
\end{equation}
\cfload[.]
\argument{\lref{metric}; the assumption that for all $p\in P$
 it holds that $\operatorname{diam}_{\rho_p}\p{X_p}\le R$}{
 that $\delta$ is an \sdef{} metric on $X$\dott}
\argument{\lref{test}; the assumption that for all $p\in P$ it holds that
 $a\p{p}\in X_p$, $L_{p,a\p{p}}=\set{0}$, and $\operatorname{diam}_{\rho_p}\p{X_p}\le R$}{
 that \llabel{fiber}for all $p\in P$ and all $Y\subseteq X_p$ with $\#Y\le N$ there exists
 $h\in\prod_{x\in Y\cup\set{a\p{p}}}L_{p,x}$ such that for all $x,y\in Y$ it holds that
 $\abs{h\p{x}}\le cR$ and $\abs{h\p{x}-h\p{y}}\le c\rho_p\p{x,y}$\dott}
\argument{\lref{fiber}; \lref{metric}; the triangle inequality; the axiom of finite choice}{
 that \llabel{finite}for all $Y\subseteq X$ with $\#Y\le N$
 there exists $h\in\prod_{\p{p,x}\in Y}L_{p,x}$ such that for all $u,v\in Y$
 it holds that $\abs{h\p{u}-h\p{v}}\le c\delta\p{u,v}$\dott}
\argument{\lref{finite}; \cite[Remark~3.2 and Theorem~3.3]{pbv-pr};
 the fact that $\delta$ is an \sdef{} metric on $X$;
 the fact that for all $u,v\in X$, $k\in\N$, $x\in X^{k+1}$ with
 $x_1=u$ and $x_{k+1}=v$ it holds that $\delta\p{u,v}\le\sum_{j=1}^k\delta\p{x_j,x_{j+1}}$;
 the assumption that $c\in\p{0,\infty}$}{\lref{selection}\dott}
\end{aproof}

\begin{athm}{lemma}{pbv:lem-pr-base}
Let $\mathcal S$ be a \PB, let $d,m,n\in\N$, $a,L\in\p{0,\infty}$, let
$P\subseteq\R^d$ be open and \sdef{}, let $Q=\p{-a,a}^n$, let
$J\colon P\times Q\to\R^m$ be \sdef{}, and assume for all
$b\in P$, $z,w\in Q$ that $J\p{b,0}=0$ and
$\abs{J\p{b,z}-J\p{b,w}}\le L\abs{z-w}$ \cfload.
Then there exist an open \sdef{} $\mathcal P\subseteq P$,
an open \sdef{} $O\subseteq \mathcal P\times Q$, an \sdef{} $K\in C\p{\mathcal P,\p{0,\infty}}$, and an \sdef{} $\delta\in C\p{\mathcal P,\p{0,a}}$ such that
\begin{enumerate}[label=(\roman*)]
\item\llabel{locus} it holds that $\dim\p{P\backslash \mathcal P}<d$,
$J|_O\in C^1\p{O,\R^m}$, and
$\forall\,b\in \mathcal P\colon\dim\set{z\in Q\colon\p{b,z}\notin O}<n$,
\item\llabel{joint} it holds that $J|_{\mathcal P\times Q}$ is locally Lipschitz continuous,
\item\llabel{directional} it holds for all $b\in\mathcal P$, $z\in Q$, $w\in\R^d$
with $\abs z<\delta\p{b}$ that
$\limsup_{t\searrow0}t^{-1}\abs{J\p{b+tw,z}-J\p{b,z}}\le K\p{b}\abs z\abs w$, and
\item\llabel{bound} it holds for all $b\in \mathcal P$, $z\in Q$ with
$\abs z<\delta\p{b}$ and $\p{b,z}\in\Dom\p{J'}$ that
$\abs{J_b\p{b,z}}\le K\p{b}\abs z$.
\end{enumerate}
\cfout
\end{athm}

\begin{aproof}
Throughout this proof let $\mathcal L^1$ be Lebesgue measure on $\R$,
let $\mathcal V$ be the open $C^1$ locus of $J$,
let $A\subseteq P\times Q$ be the discontinuity set of $J$, and let
$\pi\colon P\times Q\to P$ satisfy for all $\p{b,z}\in P\times Q$
that $\pi\p{b,z}=b$ \cfload.
\argument{the assumption that for all $b\in P$, $z,w\in Q$ it holds that
 $\abs{J\p{b,z}-J\p{b,w}}\le L\abs{z-w}$; the triangle inequality}{
 that for all $b\in\pi\p{A}$ it holds that $\set{z\in Q\colon\p{b,z}\in A}$ is open\dott}
\argument{the fiber dimension theorem; the $C^1$ cell decomposition theorem}{
 that $\dim\pi\p{A}<d$ and
 $\dim\set{b\in P\colon\dim\set{z\in Q\colon\p{b,z}\notin \mathcal V}=n}<d$\dott}

In the following let $i\in\set{1,2,\dots,d}$, $j\in\set{1,2,\dots,m}$,
let $f=J_j$, and let $D_i f$ be the derivative of $f$ in the
$i$-th parameter coordinate on $\mathcal V$ \cfload.
In the following let $I\subseteq\R$ be a bounded nonempty open interval,
let $b\colon I\to P$ be affine with $b'=e_i$, and for
every $u,t\in\p{0,\infty}$ let
\begin{equation}\llabel{bad}
 B_{u,t}=\set{x\in I\colon\exists\,z\in Q\colon
 \p{\p{b\p{x},z}\in \mathcal V}\land\p{\abs z\le t}\land\p{\abs{D_i f\p{b\p{x},z}}>u}}\ifnocf.
\end{equation}
\cfload[.]
\argument{the definable choice theorem; \lref{bad}}{
 that there exists an \sdef{} family
 $\p{z_{u,t}\colon B_{u,t}\to Q}_{u,t\in\p{0,\infty}}$ such that for all
 $u,t\in\p{0,\infty}$, $x\in B_{u,t}$ it holds that
 \begin{equation}\llabel{choice}
 \abs{z_{u,t}\p{x}}\le t,\qquad\p{b\p{x},z_{u,t}\p{x}}\in\mathcal V,\qquad\text{and}\qquad
 \abs{D_i f\p{b\p{x},z_{u,t}\p{x}}}>u\dott
 \end{equation}}
In the following for every $u,t\in\p{0,\infty}$ let
$h_{u,t}=\p{B_{u,t}\ni x\mapsto f\p{b\p{x},z_{u,t}\p{x}}\in\R}$ \cfload.
\argument{\lref{choice}; the uniform monotonicity theorem; the $C^1$ cell decomposition theorem}{
 that there exists $N\in\N$ such that for all $u,t\in\p{0,\infty}$
 there exists $T\subseteq I$ with $\#T\le N$ and
 $\partial B_{u,t}\cap I\subseteq T$ such that for every nonempty open interval
 $\mathcal J\subseteq B_{u,t}\backslash T$ and every $l\in\set{1,2,\dots,n}$ it holds that
 $h_{u,t}|_{\mathcal J}$ and $\p{z_{u,t}}_l|_{\mathcal J}$ are continuously differentiable
 and monotone\dott}
\argument{the chain rule; the fundamental theorem of calculus;
 the fact that for all $\p{b,z}\in\mathcal V$ it holds that $\opnorm{J_z\p{b,z}}\le L$;
 the fact that for all $u,t\in\p{0,\infty}$, $x\in B_{u,t}$ it holds that
 $\abs{h_{u,t}\p{x}}\le Lt$ and $\abs{z_{u,t}\p{x}}\le t$}{
 that there exists $c\in\p{0,\infty}$ such that for all $u,t\in\p{0,\infty}$
 it holds that
 \begin{equation}\llabel{integral}
 u\mathcal L^1\p{B_{u,t}}\le
 {\textstyle \int_{B_{u,t}}\p{\abs{h_{u,t}'\p{x}}+L\abs{z_{u,t}'\p{x}}}\dd x\le ct}\dott
 \end{equation}}
\argument{\lref{integral}; the fact that $Q\subseteq\set{z\in\R^n\colon\abs z\le\sqrt n a}$;
 the o-minimal dimension theorem}{
 that
 \begin{equation}\llabel{bounded}
 \dim\set{b\in P\colon\sup_{z\in Q,\ \p{b,z}\in \mathcal V}\abs{D_if\p{b,z}}=\infty}<d\dott
 \end{equation}}
\argument{\lref{bounded}; the continuous cell decomposition theorem; the mean value theorem;
 Fubini's theorem; the fact that $J|_{\p{P\backslash\pi\p{A}}\times Q}$ is continuous}{
 that there exists an open \sdef{} $P'\subseteq P$ with $\dim\p{P\backslash P'}<d$
 such that $J|_{P'\times Q}$ is locally Lipschitz continuous\dott}

In the following for every $k,t\in\p{0,\infty}$ let
$E_{k,t}=\set{x\in I\colon\exists\,z\in Q\colon
 \p{\p{b\p{x},z}\in \mathcal V}\land\p{\abs z=t}\land\p{\abs{D_if\p{b\p{x},z}}>kt}}$ \cfload.
\argument{\lref{integral}; the fact that for all $k,t\in\p{0,\infty}$ it holds that
 $E_{k,t}\subseteq B_{kt,t}$}{
 that for all $k,t\in\p{0,\infty}$ it holds that $k\mathcal L^1\p{E_{k,t}}\le c$\dott}
\argument{the unary cell decomposition theorem; the bounded convergence theorem;
 the fact that for all $k,t\in\p{0,\infty}$ it holds that $k\mathcal L^1\p{E_{k,t}}\le c$}{
 that
 \begin{equation}\llabel{weighted}
 \dim\set{b\in P\colon
 \limsup_{\substack{z\to0\\\p{b,z}\in \mathcal V,\ z\ne0}}
 \abs z^{-1}\abs{D_if\p{b,z}}=\infty}<d\dott
 \end{equation}}
\argument{\lref{bounded}; \lref{weighted}; the fiber dimension theorem;
 the definable choice theorem; the continuous cell decomposition theorem}{
 that there exist a dense open \sdef{} $\mathcal P\subseteq P'$, an \sdef{} $K\in C\p{\mathcal P,\p{0,\infty}}$, and an \sdef{} $\delta\in C\p{\mathcal P,\p{0,a}}$ with
 $\forall\,b\in\mathcal P\colon\dim\set{z\in Q\colon\p{b,z}\notin\mathcal V}<n$
 such that for all $\p{b,z}\in\mathcal V$ with $b\in\mathcal P$ and $\abs z<\delta\p{b}$
 it holds that $\sqrt d\abs{J_b\p{b,z}}\le K\p{b}\abs z$\dott}
In the following let $O=\mathcal V\cap\p{\mathcal P\times Q}$ \cfload.
\argument{the fact that $J|_{P'\times Q}$ is locally Lipschitz continuous;
 the fact that $\mathcal P\subseteq P'$; the fact that $\dim\p{P\backslash P'}<d$;
 the fact that $\mathcal P$ is dense in $P'$;
 the fact that $\forall\,b\in\mathcal P\colon\dim\set{z\in Q\colon\p{b,z}\notin\mathcal V}<n$}{
 \lref{locus,joint}\dott}
\argument{Fubini's theorem; the fundamental theorem of calculus; \lref{locus,joint};
 the fact that $K$ and $\delta$ are continuous;
 the fact that for all $\p{b,z}\in O$ with $\abs z<\delta\p{b}$
 it holds that $\sqrt d\abs{J_b\p{b,z}}\le K\p{b}\abs z$}{
 that for all $b\in\mathcal P$, $w\in\R^d$, $z\in Q$ with
 $b+\br{0,1}w\subseteq\mathcal P$ and $\abs z<\min_{s\in\br{0,1}}\delta\p{b+sw}$ it holds that
 \begin{equation}\llabel{segment}
 \sqrt d\abs{J\p{b+w,z}-J\p{b,z}}\le
 \abs z\abs w{\textstyle\int_0^1 K\p{b+sw}\dd s}\dott
 \end{equation}}
\argument{\lref{segment}; the fact that $K$ and $\delta$ are continuous;
 the fact that $\mathcal P$ is open; the assumption that $d\in\N$;
 the fact that for all $M\in\R^{m\times d}$ it holds that
 $\abs M\le\sqrt d\opnorm M$}{\lref{directional,bound}\dott}
\end{aproof}

\begin{athm}{setting}{set:graph}
Let $\mathcal S$ be a \PB, let $m,n,d\in\N$, $a,L\in\p{0,\infty}$,
let $Q=\p{-a,a}^n$, let $V\subseteq\R^d$ be open and \sdef{},
let $P\subseteq V$ be \sdef{}, let $W\in C^1\p{V\times Q,\R^m}$
be \sdef{}, assume for all $p\in P$, $z,y\in Q$ that
$W\p{p,0}=0$ and $\abs{W\p{p,z}-W\p{p,y}}\le L\abs{z-y}$,
let $R=1+\sqrt n aL$, let $N=2^{n+m+1}+1$,
for every $p\in P$ let
\begin{equation}\llabel{space}
 \textstyle X_p=\set{\p{z,u}\in Q\times\br{-R,R}^m\colon
 \p{u=W\p{p,z}}\lor\p{\prod_{j=1}^m u_j=0}},
\end{equation}
for every $p\in P$, $v\in\R^d$, $\p{z,u}\in X_p$ let
\begin{equation}\llabel{velocities}
 A_{p,v,z,u}=\set*{\begin{aligned}
 \p{h,k}\in\R^{n+m}\colon{}
 &\p{\p{u=W\p{p,z}}\Rightarrow\p{k=W'\p{p,z}\p{v,h}}}\\
 &{}\land\p{\forall\,j\in\set{1,2,\dots,m}\colon\p{u_j=0}\Rightarrow\p{k_j=0}}\\
 &{}\land\p{\p{\p{z,u}=0}\Rightarrow\p{\p{h,k}=0}}
 \end{aligned}},
\end{equation}
and for every $c\in\p{0,\infty}$ let
\begin{equation}\llabel{test}
 \mathsf T_c=\set*{\begin{aligned}
 \p{p,v}\in P\times\R^d\colon{}&
 \forall\,Y\subseteq X_p\colon\p{\#Y\le N}\Longrightarrow\\
 &\p{\exists\,h\in\prod_{\p{z,u}\in Y}A_{p,v,z,u}\colon
 \forall\,x,y\in Y\colon\abs{h\p{x}-h\p{y}}\le c\abs{x-y}}
 \end{aligned}}\ifnocf.
\end{equation}
\cfload[.]
\end{athm}

\begin{athm}{lemma}{lem:graph}
Assume \cref{set:graph} and let $c\in\p{0,\infty}$ \cfload.
Then there exist $k\in\p{0,\infty}$ and an \sdef{}
$J\colon \mathsf T_c\times Q\to\R^n$ such that for all $\p{p,v}\in \mathsf T_c$,
$z,y\in Q$, $j\in\set{1,2,\dots,m}$ it holds that
\begin{equation}\llabel{vertical}
 J\p{p,v,0}=0,\qquad
 \abs{J\p{p,v,z}-J\p{p,v,y}}\le k\abs{z-y},
\end{equation}
\begin{equation}\llabel{relative}
 \text{and}\qquad
 \abs{\ip{\p{\nabla_p W_j}\p{p,z},v}+\ip{\p{\nabla_z W_j}\p{p,z},J\p{p,v,z}}}
 \le k\abs{W_j\p{p,z}}\ifnocf.
\end{equation}
\cfout[.]
\end{athm}

\begin{aproof}
\argument{\cref{set:graph.velocities}; \cref{set:graph.test};
 the assumption that $W$ is \sdef{}}{
 that $\mathsf T_c$ is \sdef{} and that for all $\p{p,v}\in \mathsf T_c$, $\p{z,u}\in X_p$
 it holds that $A_{p,v,z,u}$ is a nonempty affine subspace of $\R^{n+m}$
 and that $A_{p,v,0,0}=\set{0}$\dott}
\argument{\cref{pbv:lem-pr-family}; the fact that for all $p\in P$ it holds that
 $\operatorname{diam}\p{X_p}\le2\p{\sqrt n a+\sqrt m R}$}{
 that there exist $b\in\p{0,\infty}$ and an \sdef{} family
 $\p{Y_{p,v}\colon X_p\to\R^{n+m}}_{\p{p,v}\in \mathsf T_c}$
 such that for all $\p{p,v}\in \mathsf T_c$, $x=\p{z,u}$, $y\in X_p$ it holds that
 \begin{equation}\llabel{full}
 Y_{p,v}\p{x}\in A_{p,v,z,u}\qquad\text{and}\qquad
 \abs{Y_{p,v}\p{x}-Y_{p,v}\p{y}}\le b\abs{x-y}\dott
 \end{equation}}
In the following let $\pi\colon\R^{n+m}\to\R^n$ be the projection onto
the first $n$ coordinates, let $J\colon \mathsf T_c\times Q\to\R^n$ satisfy for
all $\p{p,v}\in \mathsf T_c$, $z\in Q$ that $J\p{p,v,z}=\pi Y_{p,v}\p{z,W\p{p,z}}$,
and let $k=b\p{1+L}$ \cfload.
\argument{\lref{full}; the assumption that for all $p\in P$, $z,y\in Q$
 it holds that $\abs{W\p{p,z}-W\p{p,y}}\le L\abs{z-y}$}{\lref{vertical}\dott}
\argument{\lref{full}; \cref{set:graph.velocities};
 the fact that for all $p\in P$, $z\in Q$, $j\in\set{1,2,\dots,m}$
 it holds that $\p{z,W\p{p,z}-W_j\p{p,z}e_j}\in X_p$}{\lref{relative}\dott}
\end{aproof}

\begin{athm}{lemma}{lem:coordinate-test}
Assume \cref{set:graph}, assume $P=V$, let $i\in\set{1,2,\dots,d}$,
and let $A=\set{p\in V\colon\forall\,c\in\p{0,\infty}\colon\p{p,e_i}\notin \mathsf T_c}$ \cfload.
Then $\dim A<d$ \cfout.
\end{athm}

\begin{aproof}
Throughout this proof let $\alpha\in\R$, $\beta\in\co{\alpha,\infty}$,
let $I=\p{\alpha,\beta}$, let $\mathcal L^1$ be Lebesgue measure on $\R$,
and let $p\colon I\to A$ be affine with $p'=e_i$ \cfload.
\argument{\cref{set:graph.test}; the definable choice theorem;
 the fact that $\forall\,s\in I,\ t\in\p{0,1}\colon\p{p\p{s},e_i}\notin \mathsf T_{1/t}$}{
 that there exists an \sdef{} $x\colon\p{0,1}\times I\to\p{\R^{n+m}}^N$
 such that for all $t\in\p{0,1}$, $s\in I$ it holds that $x\p{t,s}\in\p{X_{p\p{s}}}^N$ and
 \begin{equation}\llabel{failure}
 \forall\,h\in\prod_{j=1}^N A_{p\p{s},e_i,x_j\p{t,s}}\colon
 \max_{1\le j,k\le N}\p{t\abs{h_j-h_k}-\abs{x_j\p{t,s}-x_k\p{t,s}}}>0\dott
 \end{equation}}
In the following let $J=\set{1,2,\dots,N}$, let $M=\set{1,2,\dots,n+m}$,
and for every $j,k\in J$, $l\in M$ let $f_{j,k,l}\colon\R^2\to\R$
satisfy for all $t,s\in\R$ that
\begin{equation}\llabel{extension}
 f_{j,k,l}\p{t,s}=\begin{cases}
 \p{x_j\p{t,s}-x_k\p{t,s}}_l&\colon \p{t,s}\in\p{0,1}\times I\\
 0&\colon\p{t,s}\notin\p{0,1}\times I\ifnocf.
 \end{cases}
\end{equation}
\cfload[.]
\argument{the cylindrical $C^1$ cell decomposition theorem;
 \cref{set:graph.velocities}; the chain rule; the assumption that $p'=e_i$}{
 that there exists $b\in\N$ such that for all $t\in\p{0,1}$ there
 exists $B\subseteq I$ with $\#B\le b$ such that for all
 $s\in I\backslash B$, $j\in J$ it holds that
 \begin{equation}\llabel{tangent}
 \partial_s x_j\p{t,s}\in A_{p\p{s},e_i,x_j\p{t,s}}\dott
 \end{equation}}
\argument{\lref{tangent}; \lref{extension}; \itref{lem:distortion}{partition,log};
 the fact that $J^2\times M$ is finite; the fact that for all $j,k\in J$,
 $l\in M$ it holds that $f_{j,k,l}$ is \sdef{}}{
 that there exist $c\in\p{0,\infty}$, $q\in\N$ such that for all
 $t\in\p{0,1}$ there exists $E\subseteq\R$ with $\#E\le q$
 such that for all $s\in I\backslash E$, $j,k\in J$ it holds that
 \begin{equation}\llabel{variation}
 \partial_s x_j\p{t,s}\in A_{p\p{s},e_i,x_j\p{t,s}}
 \quad\text{and}\quad
 \dist\p{s,E}\abs{\partial_s x_j\p{t,s}-\partial_s x_k\p{t,s}}
 \le c\abs{x_j\p{t,s}-x_k\p{t,s}}\dott
 \end{equation}}
\argument{\lref{failure}; \lref{variation}; the fact that for all $B\subseteq\R$ and all $s\in\p{0,\infty}$ with $\#B<\infty$ it holds that
 $\mathcal L^1\p{\bigcup_{y\in B}\p{y-s,y+s}}\le2s\#B$}{
 that for all $t\in\p{0,1}$ there exists $E\subseteq\R$ with
 $\#E\le q$ such that
 \begin{equation}\llabel{cover}
 I\subseteq{\textstyle \bigcup_{s\in E}\p{s-ct,s+ct}
 \qquad\text{and}\qquad \beta-\alpha\le 2qct}\dott
 \end{equation}}
\argument{\lref{cover}; the squeeze theorem; the o-minimal dimension theorem;
 the fact that $A$ is \sdef{}}{
 that $\operatorname{int}\p{A}=\varnothing$ and $\dim A<d$\dott}
\end{aproof}

\begin{athm}{lemma}{lem:coordinate}
Assume \cref{set:graph} and assume $P=V$ \cfload.
Then there exist a dense open \sdef{} $\mathcal P\subseteq V$, an \sdef{} $K\in C\p{\mathcal P,\p{0,\infty}}$, an \sdef{} $\rho\in C\p{\mathcal P,\p{0,a}}$, and a locally Lipschitz continuous
\sdef{} $B\colon\mathcal P\times Q\to\R^{n\times d}$
such that for all $p\in\mathcal P$, $z,y\in Q$, $j\in\set{1,2,\dots,m}$
with $\max\set{\abs z,\abs y}<\rho\p{p}$ it holds that
\begin{enumerate}[label=(\roman*)]
\item\llabel{vertical} it holds that $B\p{p,0}=0$ and
$\abs{B\p{p,z}-B\p{p,y}}\le K\p{p}\abs{z-y}$,
\item\llabel{relative} it holds that
$\abs{\p{\nabla_p W_j}\p{p,z}+\p{B\p{p,z}}^\top\p{\nabla_z W_j}\p{p,z}}
\le K\p{p}\abs{W_j\p{p,z}}$, and
\item\llabel{horizontal} it holds for all $w\in\R^d$ that
$\limsup_{t\searrow0}
 t^{-1}\abs{B\p{p+tw,z}-B\p{p,z}}\le K\p{p}\abs z\abs w$.
\end{enumerate}
\cfout
\end{athm}

\begin{aproof}
\argument{\cref{lem:coordinate-test}; \cref{set:graph.velocities};
 the definable choice theorem; the $C^1$ cell decomposition theorem}{
 that there exist a dense open \sdef{} $U\subseteq V$ and an \sdef{}
 $M\in C^1\p{U,\co{1,\infty}}$ such that for all $p\in U$,
 $i\in\set{1,2,\dots,d}$ it holds that $\p{p,\p{M\p{p}}^{-1}e_i}\in \mathsf T_1$\dott}
\argument{\cref{lem:graph}; the fact that
 $\forall\,p\in U,\ i\in\set{1,2,\dots,d}\colon \p{p,\p{M\p{p}}^{-1}e_i}\in \mathsf T_1$}{
 that there exist $b\in\p{0,\infty}$ and an \sdef{}
 $\mathcal J\colon U\times Q\to\R^{n\times d}$ such that for all $p\in U$,
 $z,y\in Q$, $j\in\set{1,2,\dots,m}$ it holds that
 $\mathcal J\p{p,0}=0$, $\abs{\mathcal J\p{p,z}-\mathcal J\p{p,y}}\le b\abs{z-y}$, and
 \begin{equation}\llabel{normalized}
 \abs{\p{M\p{p}}^{-1}\p{\nabla_p W_j}\p{p,z}+\p{\mathcal J\p{p,z}}^\top\p{\nabla_z W_j}\p{p,z}}
 \le b\abs{W_j\p{p,z}}\dott
 \end{equation}}
\argument{\cref{pbv:lem-pr-base}; the fact that $\mathcal J$ is \sdef{};
 the fact that $\forall\,p\in U,\ z,y\in Q\colon
 \abs{\mathcal J\p{p,z}-\mathcal J\p{p,y}}\le b\abs{z-y}$}{
 that there exist a dense open \sdef{} $\mathcal P\subseteq U$,
 an \sdef{} $\kappa\in C\p{\mathcal P,\p{0,\infty}}$, and
 an \sdef{} $\rho\in C\p{\mathcal P,\p{0,a}}$ such that
 $\mathcal J|_{\mathcal P\times Q}$ is locally Lipschitz continuous and that
 for all $p\in\mathcal P$, $z\in Q$, $w\in\R^d$ with $\abs z<\rho\p{p}$
 it holds that
 \begin{equation}\llabel{increment}
 \limsup_{t\searrow0}t^{-1}\abs{\mathcal J\p{p+tw,z}-\mathcal J\p{p,z}}
 \le\kappa\p{p}\abs z\abs w\dott
 \end{equation}}
In the following let $B\colon\mathcal P\times Q\to\R^{n\times d}$
satisfy for all $p\in\mathcal P$, $z\in Q$ that $B\p{p,z}=M\p{p}\mathcal J\p{p,z}$ and let
$K\colon\mathcal P\to\p{0,\infty}$ satisfy for all $p\in\mathcal P$ that
$K\p{p}=M\p{p}\p{\kappa\p{p}+b}+b\opnorm{M'\p{p}}$ \cfload.
\argument{\lref{normalized}; the fact that
 $\forall\,p\in\mathcal P\colon K\p{p}\ge bM\p{p}$}{\lref{vertical,relative}\dott}
\argument{\lref{increment}; the triangle inequality; the fact that $M\in C^1\p{U,\co{1,\infty}}$;
 the fact that $\forall\,p\in\mathcal P,\ z\in Q\colon\abs{\mathcal J\p{p,z}}\le b\abs z$}{
 \lref{horizontal}\dott}
\end{aproof}

\begin{athm}{lemma}{lem:real-bound}
Let $\mathcal S$ be a \PB, let $F$ be a proper elementary extension of
the real field with names for all real constants and all \sdef{} functions,
and let $A\subseteq F$ be definable with
$\forall\,x\in A\colon\exists\,b\in\R\colon x<b$ \cfload.
Then there exists $b\in\p{0,\infty}$ such that for all $x\in A$ it holds that
$x<b$ \cfout.
\end{athm}

\begin{aproof}
\argument{the Dedekind completeness theorem; the assumption that $F\ne\R$}{
 that there exists $u\in F$ such that for all $b\in\R$ it holds that $b<u$\dott}
\argument{the definable completeness theorem; the fact that
 $\forall\,x\in A\cup\set{0}\colon x<u$; the assumption that $A$ is definable}{
 that there exist $s\in F$, $x\in A\cup\set{0}$ such that
 $s=\sup_{y\in A\cup\set{0}}y$ and $s<x+1$\dott}
\argument{the fact that $\forall\,y\in A\colon y<x+1$;
 the fact that $x\in A\cup\set{0}$;
 the assumption that $\forall\,z\in A\colon\exists\,c\in\R\colon z<c$}{
 that there exists $b\in\p{0,\infty}$ such that for all $y\in A$ it holds that $y<b$\dott}
\end{aproof}

\begin{athm}{lemma}{lem:formal-selection}
Assume \cref{set:graph}, let $T$ be the theory of the real field with
names for all real constants and all \sdef{} functions,
let $F$ be a proper elementary extension of this structure,
let $D$ be a \Tder{} on $F$,
assume for all $x\in F$ that $\exists\,b\in\R\colon\abs{Dx}\le b\abs x$, let $p\in P\p{F}$, $k\in\N$, $\xi\in F^k$
satisfy $\rankT\p{\xi/\R}=k$, let $U\subseteq\R^k$ be open and \sdef{}
with $\xi\in U\p{F}$, and let $\phi,\psi\in C^1\p{U,\R^d}$ be \sdef{}
with $\phi\p{\xi}=p$ and $\psi\p{\xi}=Dp$ \cfload.
Then there exist $c\in\p{0,\infty}$, an open \sdef{} $\mathcal U\subseteq U$,
a locally Lipschitz continuous \sdef{} $J\colon\mathcal U\times Q\to\R^n$,
and an open \sdef{} $O\subseteq\mathcal U\times Q$ with $\xi\in\mathcal U\p{F}$
and $\phi\p{\mathcal U}\subseteq P$ such that
\begin{enumerate}[label=(\roman*)]
\item\llabel{vertical} it holds for all $b\in\mathcal U$, $z,y\in Q$ that
$J\p{b,0}=0$ and $\abs{J\p{b,z}-J\p{b,y}}\le c\abs{z-y}$,
\item\llabel{transport} it holds for all $b\in\mathcal U$, $z\in Q$,
$j\in\set{1,2,\dots,m}$ that
\begin{equation}\llabel{selection}
 \abs{\ip{\p{\nabla_p W_j}\p{\phi\p{b},z},\psi\p{b}}+\ip{\p{\nabla_z W_j}\p{\phi\p{b},z},J\p{b,z}}}
 \le c\abs{W_j\p{\phi\p{b},z}},
\end{equation}
\item\llabel{smooth} it holds that $J|_O\in C^1\p{O,\R^n}$ and
$\forall\,b\in\mathcal U\colon\dim\set{z\in Q\colon\p{b,z}\notin O}<n$,
\item\llabel{base} there exist an \sdef{} $K\in C\p{\mathcal U,\p{0,\infty}}$
and an \sdef{} $\delta\in C\p{\mathcal U,\p{0,a}}$ such that for all
$\p{b,z}\in O$ with $\abs z<\delta\p{b}$ it holds that $\opnorm{J_b\p{b,z}}\le K\p{b}\abs z$, and
\item\llabel{variation} it holds for all $z\in Q\p{F}$ with $\p{\xi,z}\in O\p{F}$ that
$\abs{J_b\p{\xi,z}D\xi}\le c\abs z$.
\end{enumerate}
\cfout
\end{athm}

\begin{aproof}
\argument{\cref{set:graph.velocities}; the chain rule; the fact that $D0=0$}{
 that for all $\p{z,u}\in X_p\p{F}$ it holds that $\p{Dz,Du}\in A_{p,Dp,z,u}\p{F}$\dott}
\argument{the assumption that for all $x\in F$ there exists $b\in\R$
 such that $\abs{Dx}\le b\abs x$; the triangle inequality}{
 that for all $Y\subseteq X_p\p{F}$ with $\#Y\le N$ there exists $b\in\p{0,\infty}$
 such that for all $x,y\in Y$ it holds that $\abs{Dx-Dy}\le b\abs{x-y}$\dott}
In the following let $I=\set{1,2,\dots,N}$ and for every $x\in\p{X_p\p{F}}^N$ let
\begin{equation}\llabel{minimal}
 l_x=\inf\set{b\in F_{>0}\colon\exists\,h\in\prod_{j\in I}A_{p,Dp,x_j}\p{F}\colon
 \forall\,j,k\in I\colon \abs{h_j-h_k}\le b\abs{x_j-x_k}}\ifnocf.
\end{equation}
\cfload[.]
\argument{\lref{minimal}; \cref{lem:real-bound}; \cref{set:graph.test};
 the fact that for all $x\in\p{X_p\p{F}}^N$ there exists $b\in\p{0,\infty}$
 such that $l_x<b$; the fact that $\set{t\in F\colon\exists\,x\in\p{X_p\p{F}}^N\colon t=l_x}$ is definable}{
 that there exists $b\in\p{0,\infty}$ such that $\p{p,Dp}\in \mathsf T_b\p{F}$\dott}
In the following let $U'=\operatorname{int}\set{x\in U\colon\p{\phi\p{x},\psi\p{x}}\in \mathsf T_b}$ \cfload.
\argument{\cref{lem:interior}; the fact that $\p{p,Dp}\in \mathsf T_b\p{F}$;
 the assumption that $\rankT\p{\xi/\R}=k$; \cref{lem:graph}}{
 that $\xi\in U'\p{F}$ and that there exist $\gamma\in\p{0,\infty}$ and
 an \sdef{} $\widetilde J\colon U'\times Q\to\R^n$ such that for all
 $x\in U'$, $z,y\in Q$, $j\in\set{1,2,\dots,m}$ it holds that
 $\widetilde J\p{x,0}=0$, $\abs{\widetilde J\p{x,z}-\widetilde J\p{x,y}}\le \gamma\abs{z-y}$, and
 \begin{equation}\llabel{restricted}
 \abs{\ip{\p{\nabla_p W_j}\p{\phi\p{x},z},\psi\p{x}}+\ip{\p{\nabla_z W_j}\p{\phi\p{x},z},\widetilde J\p{x,z}}}
 \le \gamma\abs{W_j\p{\phi\p{x},z}}\dott
 \end{equation}}
\argument{\cref{pbv:lem-pr-base}; \cref{lem:interior};
 the fact that $\xi\in U'\p{F}$; the assumption that $\rankT\p{\xi/\R}=k$}{
 that there exist an open \sdef{} $\mathcal U\subseteq U'$ and an open
 \sdef{} $O\subseteq\mathcal U\times Q$ with $\xi\in\mathcal U\p{F}$
 such that $\widetilde J|_{\mathcal U\times Q}$ is locally Lipschitz continuous,
 that $\widetilde J|_O\in C^1\p{O,\R^n}$, and that
 $\forall\,x\in\mathcal U\colon\dim\set{z\in Q\colon\p{x,z}\notin O}<n$\dott}
In the following let $J=\widetilde J|_{\mathcal U\times Q}$ \cfload.
\argument{\itref{pbv:lem-pr-base}{bound}; the fact that $J|_O\in C^1\p{O,\R^n}$}{
 \lref{base}\dott}
\argument{the chain rule; the fact that $J|_O\in C^1\p{O,\R^n}$}{
 that for all $z\in Q\p{F}$ with $\p{\xi,z}\in O\p{F}$ it holds that
 \begin{equation}\llabel{difference}
 J_b\p{\xi,z}D\xi=D\p{J\p{\xi,z}}-J_z\p{\xi,z}Dz\dott
 \end{equation}}
\argument{\lref{difference}; \cref{lem:real-bound}; the fact that
 $\forall\,z\in Q\p{F}\colon\abs{J\p{\xi,z}}\le \gamma\abs z$;
 the assumption that for all $x\in F$ there exists $b\in\R$
 such that $\abs{Dx}\le b\abs x$; the fact that for all $z\in Q\p{F}$
 with $\p{\xi,z}\in O\p{F}$ it holds that $\opnorm{J_z\p{\xi,z}}\le \gamma$}{
 that there exists $c\in\co{\gamma,\infty}$ such that for all $z\in Q\p{F}$ with
 $\p{\xi,z}\in O\p{F}$ it holds that $\abs{J_b\p{\xi,z}D\xi}\le c\abs z$\dott}
\argument{\lref{restricted}; the fact that $c\ge \gamma$;
 the fact that $J=\widetilde J|_{\mathcal U\times Q}$}{\lref{vertical,transport}\dott}
\end{aproof}

\begin{athm}{lemma}{lem:path}
Let $d,m\in\N$, $c,a,\rho,\alpha\in\p{0,\infty}$, let
$Q=\set{\p{t,z}\in\p{0,a}\times\R^d\colon\abs z<\rho t^\alpha}$,
let $J\colon Q\to\R^m$ be locally Lipschitz continuous,
assume for all $\p{t,z},\p{t,y}\in Q$ that
$\abs{J\p{t,z}-J\p{t,y}}\le c\abs{z-y}$, and assume for Lebesgue almost all
$\p{t,z}\in Q$ that $\abs{tJ_t\p{t,z}}\le c\abs z$ \cfload.
Then it holds for every $b\in\p{0,\infty}$, every absolutely continuous
$x=\p{t,z}\colon\br{0,b}\to Q$, and Lebesgue almost all $u\in\p{0,b}$ that
\begin{equation}\llabel{path}
 \abs{\p{J\circ x}'\p{u}}\le c\p{\abs{z'\p{u}}+
 \p{t\p{u}}^{-1}\abs{z\p{u}}\abs{t'\p{u}}}\ifnocf.
\end{equation}
\cfout[.]
\end{athm}

\begin{aproof}
\argument{Fubini's theorem; the fundamental theorem of calculus for absolutely
 continuous functions; the assumption that $J$ is locally Lipschitz continuous;
 the assumption that for Lebesgue almost all $\p{t,z}\in Q$ it holds that
 $\abs{tJ_t\p{t,z}}\le c\abs z$}{
 that for all $\p{r,y},\p{s,y}\in Q$ it holds that
 \begin{equation}\llabel{log}
 \abs{J\p{r,y}-J\p{s,y}}\le c\abs y\abs{\log r-\log s}\dott
 \end{equation}}
\argument{\lref{log}; the triangle inequality;
 the assumption that for all $\p{t,z},\p{t,y}\in Q$ it holds that
 $\abs{J\p{t,z}-J\p{t,y}}\le c\abs{z-y}$;
 the almost everywhere differentiability theorem for absolutely continuous functions}{
 \lref{path}\dott}
\end{aproof}

\begin{athm}{proposition}{pbv:prop-uniform-radial-lift}
Assume \cref{set:realization}, let $U\in\Cloc\p{\Omega,\R}$ be \sdef{}
with $U\p{\Omega}\subseteq\co{0,\infty}$ and $U^{-1}\p{\set{0}}=Z$,
let $V=U\circ\Psi$, and for every $a\in\p{0,\varrho}$, $m\in\N$ let
$Q_{a,m}=\set{\p{t,z}\in\p{0,a}\times\R^d\colon\abs z<t^m}$ \cfload.
Then there exist $a\in\p{0,\varrho}$, $b\in\p{0,\infty}$, $m\in\N\cap\p{2,\infty}$
and a locally Lipschitz continuous $Y\colon Q_{a,m}\to\R^d$
with $\Psi\p{Q_{a,m}}\subseteq\Omega$ such that
\begin{enumerate}[label=(\roman*)]
\item\llabel{transport} it holds for all $x=\p{t,z}\in Q_{a,m}$ that
\begin{equation}\llabel{lift}
 t\abs{V'\p{x}\p{1,Y\p{x}}}\le bV\p{x},\qquad
 t\abs{h'\p{x}\p{1,Y\p{x}}}\le b\abs{h\p{x}},\qquad\text{and}\qquad
 t\abs{Y\p{x}}\le b\abs z
\end{equation}
and
\item\llabel{paths} it holds for every $l\in\p{0,\infty}$, every absolutely
continuous $x=\p{t,z}\colon\br{0,l}\to Q_{a,m}$, and Lebesgue almost all
$u\in\p{0,l}$ that
$t\p{u}\abs{\p{Y\circ x}'\p{u}}\le b\p{\abs{z'\p{u}}
       +\p{t\p{u}}^{-1}\abs{z\p{u}}\abs{t'\p{u}}}$.
\end{enumerate}
\cfout
\end{athm}

\begin{aproof}
Throughout this proof let $p$ be a basis of $\p{r,q,W,A,r\kappa_q}$
over $\R$ for definable closure with $p_1=r$, let $\xi$ be an
extension of $p$ to a basis of $\p{p,Dp}$ over $\R$, let
$j=\rankT\p{p/\R}$, and let $l=\rankT\p{\xi/\R}$ \cfload.
\argument{the assumption that $\iota$ is a \loss{(L,D)};
 the fact that $p\in L^j$; the fact that $\xi\in L^l$}{
 that there exist $\tau\in\p{0,\varrho}$, $u,w\in C^2\p{\p{0,\tau},\R^j}$,
 $y,\zeta\in C^2\p{\p{0,\tau},\R^l}$ such that
 $\br{u}=\iota\p{p}$, $\br{w}=\iota\p{Dp}$, $\br{y}=\iota\p{\xi}$, and $\br{\zeta}=\iota\p{D\xi}$\dott}
In the following let $\mathfrak e=\partial u-w$ \cfload.
\argument{\cref{lem:interior}; the $C^2$ cell decomposition theorem;
 the assumption that $U$ is \sdef{}; \cref{set:realization.tube};
 the fact that $\min\set{v\p{q},v\p{W},v\p{A},v\p{r\kappa_q}}\ge0$}{
 that there exist $\delta\in\p{0,\infty}$, an open \sdef{}
 $P\subseteq\R^j$, an open \sdef{} $T'\subseteq\R^l$,
 \sdef{} $\phi,\psi\in C^1\p{T',\R^j}$, and an \sdef{}
 $G\in C^1\p{P\times\p{-\delta,\delta}^d,\R^2}$ with $p\in P\p{F}$,
 $\xi\in T'\p{F}$, $\phi\p{\xi}=p$, and $\psi\p{\xi}=Dp$ such that for all
 $z\in\p{-\delta,\delta}^d\p{F}$ it holds that
 \begin{equation}\llabel{graph}
 G\p{p,z}=\p{U\p{q+Wz+A\br{z,z}},\ip{r\kappa_q,Wz}}\dott
 \end{equation}}
In the following let $\mathcal B=\p{-\delta,\delta}^d$ \cfload.
\argument{\lref{graph}; the mean value theorem; \cref{lem:interior};
 the fact that $G\p{p,0}=0$; the fact that $\nabla U$ is continuous at $0$;
 the fact that $\min\set{v\p{W},v\p{A},v\p{r\kappa_q}}\ge0$}{
 that there exist $R\in\p{0,\infty}$ and an open \sdef{} $P'\subseteq P$
 with $p\in P'\p{F}$ such that for all $b\in P'$, $z,z'\in\mathcal B$ it holds that
 $G\p{b,0}=0$ and $\abs{G\p{b,z}-G\p{b,z'}}\le R\abs{z-z'}$\dott}
\argument{\cref{lem:formal-selection}; \itref{lem:valuation-closure}{rate};
 the fact that $\rankT\p{\xi/\R}=l$; the fact that $\psi\p{\xi}=Dp$}{
 that there exist $\beta\in\p{0,\infty}$, an open \sdef{} $D'\subseteq T'$,
 an open \sdef{} $O\subseteq D'\times\mathcal B$, and a locally Lipschitz
 continuous \sdef{} $H\colon D'\times\mathcal B\to\R^d$ with
 $\xi\in D'\p{F}$, $H|_O\in C^1\p{O,\R^d}$, and
 $\forall\,b\in D'\colon\dim\set{z\in\mathcal B\colon \p{b,z}\notin O}<d$
 such that for all $z,z'\in\mathcal B\p{F}$, $i\in\set{1,2}$ it holds that
 \begin{equation}\llabel{selection}
 H\p{\xi,0}=0,\qquad\abs{H\p{\xi,z}-H\p{\xi,z'}}\le\beta\abs{z-z'},
 \end{equation}
 \begin{equation}\llabel{relative}
 \text{and}\qquad
 \abs{\ip{\p{\nabla_p G_i}\p{p,z},Dp}+\ip{\p{\nabla_z G_i}\p{p,z},H\p{\xi,z}}}
 \le\beta\abs{G_i\p{p,z}}\dott
 \end{equation}}
\argument{\itref{lem:formal-selection}{base,variation}; \cref{lem:coordinate};
 \cref{lem:interior}; \cref{lem:types.test}; \lref{graph};
 the fact that $\forall\,x\in F_{>0}\colon\exists\,j\in\N\colon r^j<x$}{
 that there exist $\ell\in\N$, $m\in\N\cap\p{2,\infty}$, $a\in\p{0,\tau}$,
 an open \sdef{}
 $\mathcal P\subseteq P'$, and a locally Lipschitz continuous \sdef{}
 $\mathcal J\colon\mathcal P\times\mathcal B\to\R^{d\times j}$ with
 $a^m<\delta$, $u\p{\p{0,a}}\subseteq\mathcal P$, and
 $y\p{\p{0,a}}\subseteq D'$ such that for all $\p{t,z},\p{t,z'}\in Q_{a,m}$,
 $i\in\set{1,2}$, $v\in\R^j$ it holds that
 \begin{equation}\llabel{realization}
 \Psi\p{t,z}\in\Omega,\qquad G\p{u\p{t},z}=\p{V\p{t,z},th\p{t,z}},\qquad
 \mathcal J\p{u\p{t},0}=0,
 \end{equation}
 \begin{equation}\llabel{correction}
 \abs{\p{\nabla_p G_i}\p{u\p{t},z}+\p{\mathcal J\p{u\p{t},z}}^\top\p{\nabla_z G_i}\p{u\p{t},z}}
 \le t^{-\ell}\abs{G_i\p{u\p{t},z}},
 \end{equation}
 \begin{equation}\llabel{vertical}
 \abs{\mathcal J\p{u\p{t},z}-\mathcal J\p{u\p{t},z'}}\le t^{-\ell}\abs{z-z'},\qquad
 \limsup_{\rho\searrow0}\rho^{-1}\abs{\mathcal J\p{u\p{t}+\rho v,z}-\mathcal J\p{u\p{t},z}}
 \le t^{-\ell}\abs z\abs v,
 \end{equation}
 \begin{equation}\llabel{base}
 \text{and}\qquad
 \p{\p{y\p{t},z}\in O}\Longrightarrow
 \p{\p{\abs{H_y\p{y\p{t},z}\zeta\p{t}}\le\beta\abs z}
 \land\p{\opnorm{H_y\p{y\p{t},z}}\le t^{-\ell}\abs z}}\dott
 \end{equation}}
In the following let $Y\colon Q_{a,m}\to\R^d$ satisfy for all
$\p{t,z}\in Q_{a,m}$ that
\begin{equation}\llabel{actual}
 tY\p{t,z}=H\p{y\p{t},z}+\mathcal J\p{u\p{t},z}\mathfrak e\p{t}\ifnocf.
\end{equation}
\cfload[.]
\argument{the assumption that $\iota$ is a \loss{(L,D)};
 the fact that $\br{w}=\iota\p{Dp}$; the fact that $\br{\zeta}=\iota\p{D\xi}$}{
 that $\mathfrak e$, $\partial \mathfrak e$, and $\partial y-\zeta$ are \flatg{}\dott}
\argument{\lref{base}; \cref{lem:types.test}; \lref{selection}; Fubini's theorem;
 the fact that $\partial y-\zeta$ is \flatg{}; the fact that for all $b\in D'$
 it holds that $\dim\set{z\in\mathcal B\colon\p{b,z}\notin O}<d$}{
 that there exists $\alpha\in\p{0,a}$ such that for Lebesgue almost all
 $\p{t,z}\in Q_{\alpha,m}$ it holds that
 \begin{equation}\llabel{specialize}
 \p{y\p{t},z}\in O\qquad\text{and}\qquad
 \abs{H_y\p{y\p{t},z}ty'\p{t}}\le\p{\beta+1}\abs z\dott
 \end{equation}}
\argument{\lref{selection}; \lref{actual}; \lref{specialize}; \lref{vertical};
 Rademacher's theorem; the chain rule; the product rule; \itref{lem:types}{term};
 the fact that $\mathfrak e$ and $\partial \mathfrak e$ are \flatg{};
 the fact that $\limsup_{t\to0}t\abs{u'\p{t}}<\infty$}{
 that there exist $a'\in\p{0,\alpha}$, $b\in\p{0,\infty}$ with
 \begin{equation}\llabel{lipschitz}
 \forall\,\p{t,z},\p{t,z'}\in Q_{a',m}\colon
 \p{Y\p{t,0}=0}\land\p{t\abs{Y\p{t,z}-Y\p{t,z'}}\le b\abs{z-z'}}
 \end{equation}
 such that for Lebesgue almost all $\p{t,z}\in Q_{a',m}$ it holds that
 $t\abs{\partial_t\p{tY\p{t,z}}}\le b\abs z$\dott}
\argument{\cref{lem:path}; \lref{lipschitz}; the product rule;
 the fact that $Q_{a',m}\subseteq Q_{a,m}$}{\lref{paths}\dott}
\argument{\lref{realization}; \lref{relative}; \lref{correction}; \lref{actual};
 \cref{lem:types.test}; the chain rule; the fact that $\mathfrak e$ is \flatg{};
 the fact that $\br{\phi\circ y}=\br{u}$; the fact that $\br{\psi\circ y}=\br{w}$;
 the fact that $\forall\,t\in\p{0,a'}\colon tu'\p{t}=w\p{t}+\mathfrak e\p{t}$}{\lref{lift}\dott}
\end{aproof}

\subsection{Propagation from a variable inlet to a fixed outlet}

\label{pbv:sec-propagate}

\begin{athm}{setting}{set:propagation}
Assume \cref{set:realization}, let $U\in\Cloc\p{\Omega,\R}$ be \sdef{}
with $U\p{\Omega}\subseteq\co{0,\infty}$ and $U^{-1}\p{\set{0}}=Z$,
let $\widetilde g\in C^\infty\p{\Omega,\Sym\p{n}}$ satisfy
$\widetilde g|_Z=g|_Z$, let $a\in\p{0,\varrho}$,
let $\ell\colon\p{0,a}\to\R$ satisfy for all $t\in\p{0,a}$ that
$\ell\p{t}=\int_0^t\ip{c'\p{x},g\p{c\p{x}}c'\p{x}}^{1/2}\dd x$,
let $\mathcal I=\ell\p{\p{0,a}}$, let $\rho=\ell^{-1}$, let
$\gamma=c\circ\rho$, let $\mathcal T=\gamma'$,
let $\mathcal N$ be the last $d$ columns of the Gram--Schmidt
orthonormalization of $\p{\mathcal T,e_2,\dots,e_n}$ for $g\circ\gamma$,
let $\omega\colon\mathcal I\to\R^{d\times d}$ satisfy for all
$s\in\mathcal I$, $z\in\R^d$ that
$\omega\p{s}z=\p{\mathcal N\p{s}}^\top g\p{\gamma\p{s}}
\p{\Cov^g_{\mathcal T}\p{\mathcal N z}}\p{s}$,
let $\p{\Phi,H,\nu}\colon\mathcal I\times\R^d\to\R^n\times\R\times\R$
satisfy for all $s\in\mathcal I$, $z\in\R^d$ that
\begin{equation}\llabel{tube}
 \Phi\p{s,z}=\Psi\p{\rho\p{s},z},\qquad
 H\p{s,z}=h\p{\rho\p{s},z},\qquad\text{and}\qquad \nu\p{s,z}=\abs z/s,
\end{equation}
let $\mathcal V=U\circ\Phi$, let $G=\pull{\Phi}g$,
let $\widetilde G=\pull{\Phi}\widetilde g$, let $\Delta=\widetilde G-G$,
let $\mathfrak G\colon\mathcal I\times\R^d\to\R^{n\times n}$ be
symmetric with
\begin{equation}\llabel{model}
 \forall\,s\in\mathcal I,\ z\in\R^d,\ w=\p{p,\zeta}\in\R^n\colon
 \ip{w,\mathfrak G\p{s,z}w}=\p{1-H\p{s,z}}^2p^2+\abs{\zeta+\omega\p{s}zp}^2,
\end{equation}
let $Q=G-\mathfrak G|_{\Phi^{-1}\p{\Omega}}$, and for every
$b\in\p{0,\infty}$, $m\in\N$ let
$\mathcal Q_{b,m}=\set{\p{s,z}\in\p{0,b}\times\R^d\colon\abs z<s^m}$ \cfload.
\end{athm}

\begin{athm}{lemma}{pbv:lem-geom-scale}
Assume \cref{set:propagation} \cfload.
Then there exist $b\in\p{0,1}$, $\beta\in\p{0,\infty}$, $m\in\N\cap\p{2,\infty}$
and a locally Lipschitz continuous $X=\p{1,Y}\colon\mathcal Q_{b,m}\to\R^n$
with $\mathcal Q_{b,m}\subseteq\Phi^{-1}\p{\Omega}$ such that
\begin{enumerate}[label=(\roman*)]
\item\llabel{metric} it holds that $\Phi|_{\mathcal Q_{b,m}}\in C^4\p{\mathcal Q_{b,m},\Omega}$,
$G|_{\mathcal Q_{b,m}},\widetilde G|_{\mathcal Q_{b,m}}\in C^3\p{\mathcal Q_{b,m},\Sym\p{n}}$, and
$\sup_{x\in\mathcal Q_{b,m}}\p{\abs{\widetilde G\p{x}}+\abs{\p{\widetilde G\p{x}}^{-1}}}\le\beta$,
\item\llabel{scale} it holds for all $\p{s,z}\in\mathcal Q_{b,m}$ that
$\omega\p{s}^\top=-\omega\p{s}$,
$s\abs{\omega\p{s}}+s^2\abs{\omega'\p{s}}\le\beta$,
$\abs{H\p{s,z}}+\abs{Y\p{s,z}}\le\beta\nu\p{s,z}$,
$s\abs{\mathcal V'\p{s,z}X\p{s,z}}\le\beta\mathcal V\p{s,z}$, and $s\abs{H'\p{s,z}X\p{s,z}}\le\beta\abs{H\p{s,z}}$,
\item\llabel{derivative} it holds for every $l\in\p{0,\infty}$, every absolutely
continuous $x=\p{s,z}\colon\br{0,l}\to\mathcal Q_{b,m}$, and Lebesgue almost all
$\tau\in\p{0,l}$ that
$s\p{\tau}\abs{\p{Y\circ x}'\p{\tau}}
 \le\beta\p{\nu\p{x\p{\tau}}\abs{s'\p{\tau}}+\abs{z'\p{\tau}}}$,
and
\item\llabel{errors} for all $j\in\N$ there exists $\zeta\in\p{0,\infty}$
such that for all $x=\p{s,z}\in\mathcal Q_{b,m}$ it holds that
\begin{equation}\llabel{remainder}
 \abs{Q\p{x}}+s\abs{Q_s\p{x}}+\abs z\abs{Q_z\p{x}}
 \le\beta\p{\nu\p{x}}^2+\varepsilon \zeta s^j
\end{equation}
\begin{equation}\llabel{support}
 \text{and}\qquad
 \p{\mathcal V\p{x}=0}\ \Longrightarrow\
 \p{H\p{x}\ge-\beta\p{\nu\p{x}}^2-\varepsilon \zeta s^j}.
\end{equation}
\end{enumerate}
\cfout
\end{athm}

\begin{aproof}
\argument{\itref{lem:tube}{arc,bounds}; the inverse function theorem;
 the chain rule}{
 that $\limsup_{s\to0}\p{\abs{\rho\p{s}/s-1}+\abs{\rho'\p{s}-1}}=0$
 and that $\limsup_{s\to0}s\abs{\rho''\p{s}}<\infty$\dott}
\argument{\itref{lem:tube}{height}; \cref{set:propagation.tube};
 the fact that $\lim_{s\to0}\rho\p{s}/s=1$;
 the assumption that $U^{-1}\p{\set{0}}=Z$}{\lref{support}\dott}
\argument{\cref{lem:tube.scaled,lem:tube.difference};
 the chain rule; the fact that
 $\mathcal N^\top\p{g\circ\gamma}\mathcal N=\mathbb I_d$;
 \cref{prop:riemannian-newton.metric-derivative}}{
 that there exists $\sigma\in\p{0,1}$ with $\p{0,\sigma}\subseteq\mathcal I$
 such that for all $s\in\p{0,\sigma}$ it holds that
 \begin{equation}\llabel{connection}
 \omega\p{s}^\top=-\omega\p{s}\qquad\text{and}\qquad
 s\abs{\omega\p{s}}+s^2\abs{\omega'\p{s}}+
 s\abs{k\p{\rho\p{s}}}\abs{N\p{\rho\p{s}}}\le\sigma^{-1}\dott
 \end{equation}}
In the following let $\mathscr F\colon\mathcal I\times\R^d\to\R^n$
satisfy for all $s\in\mathcal I$, $z\in\R^d$ that
$\mathscr F\p{s,z}=\p{\rho\p{s},z}$ \cfload.
\argument{\cref{pbv:prop-uniform-radial-lift}; \lref{connection};
 \cref{set:propagation.tube};
 the fact that for all $x=\p{s,z}\in\mathcal I\times\R^d$,
 $y\in\R^d$ it holds that
 $\mathscr F'\p{x}\p{1,\rho'\p{s}y}=\rho'\p{s}\p{1,y}$; the fact that
 $\limsup_{s\to0}\p{\rho\p{s}/s+\frac{s}{\rho\p{s}}+\abs{\rho'\p{s}}+s\abs{\rho''\p{s}}}<\infty$;
 the chain rule; the product rule}{
 that there exist $b\in\p{0,\sigma}$, $m\in\N\cap\p{2,\infty}$,
 $\beta\in\p{0,\infty}$ and a locally Lipschitz continuous
 $Y\colon\mathcal Q_{b,m}\to\R^d$ with
 $\mathcal Q_{b,m}\subseteq\Phi^{-1}\p{\Omega}$,
 $\forall\,x\in\mathcal Q_{b,m}\colon\abs{H\p{x}}+\abs{Y\p{x}}\le\beta\nu\p{x}$,
 and
 \begin{equation}\llabel{pull}
 \forall\,x=\p{s,z}\in\mathcal Q_{b,m}\colon
 \p{s\abs{\mathcal V'\p{x}\p{1,Y\p{x}}}\le\beta\mathcal V\p{x}}
 \land\p{s\abs{H'\p{x}\p{1,Y\p{x}}}\le\beta\abs{H\p{x}}}
 \end{equation}
 such that for every $l\in\p{0,\infty}$, every absolutely continuous
 $x=\p{s,z}\colon\br{0,l}\to\mathcal Q_{b,m}$, and Lebesgue almost all
 $\tau\in\p{0,l}$ it holds that
 \begin{equation}\llabel{pullpath}
 s\p{\tau}\abs{\p{Y\circ x}'\p{\tau}}\le
 \beta\p{\nu\p{x\p{\tau}}\abs{s'\p{\tau}}+\abs{z'\p{\tau}}}\dott
 \end{equation}}
In the following let $\widehat\Phi\colon\mathcal I\times\R^d\to\R^n$
and $\widehat H\colon\mathcal I\times\R^d\to\R$ satisfy for all
$s\in\mathcal I$, $z\in\R^d$ that
\begin{equation}\llabel{actual}
 \widehat\Phi\p{s,z}=\gamma\p{s}+\mathcal N\p{s}z
 -\Christ^g\p{\gamma\p{s},\mathcal N\p{s}z,\mathcal N\p{s}z}/2
 \end{equation}
 \begin{equation}\llabel{height}
 \text{and}\qquad
 \widehat H\p{s,z}=\ip{\p{\Cov^g_{\mathcal T}\mathcal T}\p{s},g\p{\gamma\p{s}}\mathcal N\p{s}z},
 \end{equation}
let $\widehat G=\pull{\widehat\Phi}g$, and let
$\widehat{\mathfrak G}=\mathfrak G+
 \p{\p{1-\widehat H}^2-\p{1-H}^2}e_1e_1^\top$ \cfload.
\argument{\lref{actual,height}; the product rule; the fact that
 $\mathcal N^\top\p{g\circ\gamma}\mathcal T=0$; \cref{prop:riemannian-newton.metric-derivative}}{
 that for all $s\in\p{0,b}$, $z\in\R^d$ it holds that
 \begin{equation}\llabel{variation}
 \p{\Cov^g_{\mathcal T}\p{\mathcal N z}}\p{s}
 =-\widehat H\p{s,z}\mathcal T\p{s}+\mathcal N\p{s}\omega\p{s}z\dott
 \end{equation}}
\argument{\lref{actual,height}; \lref{variation}; \cref{set:propagation.model};
 the fact that for all $s\in\p{0,b}$, $z\in\R^d$ it holds that
 $\widehat\Phi_{zz}\p{s,0}\br{z,z}=-\Christ^g\p{\gamma\p{s},\mathcal N\p{s}z,\mathcal N\p{s}z}$;
 the product rule}{
 that for all $s\in\p{0,b}$ it holds that
 \begin{equation}\llabel{jet}
 \widehat G\p{s,0}=\widehat{\mathfrak G}\p{s,0}=\mathbb I_n
 \qquad\text{and}\qquad \widehat G_z\p{s,0}=\widehat{\mathfrak G}_z\p{s,0}\dott
 \end{equation}}
In the following for every $\mu\in\p{0,b/3}$ let
$\mathscr P_\mu=\mu^{-1}\Phi\p{\mu\,\cdot}$, let
$\mathscr G_\mu=g\p{\mu\,\cdot}$, and let
$\mathscr Q_\mu=Q\p{\mu\,\cdot}$ \cfload.
\argument{\cref{lem:tube.scaled}; \lref{connection}; the chain rule;
 the assumption that $g\in C^\infty\p{\Omega,\Sym\p{n}}$;
 the fact that for all $\mu\in\p{0,b/3}$ it holds that
 $\pull{\mathscr P_\mu}\mathscr G_\mu=G\p{\mu\,\cdot}$}{
 that there exist $\eta,\alpha\in\p{0,\infty}$ such that for all
 $\mu\in\p{0,b/3}$, $u\in\br{1,2}$, $v'\in\R^d$ with
 $\abs{v'}\le\eta$ it holds that $\p{\mu u,\mu v'}\in\Phi^{-1}\p{\Omega}$ and
 \begin{equation}\llabel{uniform}
 \abs{\partial_2^2\mathscr Q_\mu\p{u,v'}}
 +\abs{\partial_1\partial_2^2\mathscr Q_\mu\p{u,v'}}\le\alpha\dott
 \end{equation}}
\argument{\lref{jet}; \cref{lem:tube.difference}; the product rule}{
 that for all $j\in\N$ there exists $\xi\in\p{0,\infty}$ such that for all
 $\mu\in\p{0,b/3}$, $u\in\br{1,2}$ it holds that
 \begin{equation}\llabel{axis}
 {\textstyle \sum_{i,h'=0}^1\abs{\partial_1^i\partial_2^{h'}\mathscr Q_\mu\p{u,0}}
 \le\varepsilon\xi\mu^j}\dott
 \end{equation}}
\argument{\lref{uniform}; \lref{axis}; Taylor's theorem;
 the fact that for all $\mu\in\p{0,b/3}$, $v'\in\R^d$ it holds that
 $\abs{v'}=\nu\p{\mu,\mu v'}$}{\lref{remainder}\dott}
\argument{\lref{connection}; \lref{pull}; \lref{pullpath};
 \lref{remainder}; \lref{support}; \cref{set:propagation.model};
 the fact that $\widetilde g\p{0}=g\p{0}=\mathbb I_n$;
 the fact that $\limsup_{s\to0}\sup_{z\in\R^d,\ \abs z<s^m}\nu\p{s,z}=0$}{
 \lref{metric,scale,derivative,errors}\dott}
\end{aproof}

\begin{athm}{setting}{set:balance}
Assume \cref{set:propagation}, let $b\in\p{0,1}$, $\beta\in\p{0,\infty}$,
$m\in\N\cap\p{2,\infty}$, let $\mathcal A=\mathcal Q_{b,m}$,
assume $\mathcal A\subseteq\Phi^{-1}\p{\Omega}$,
$\Phi|_{\mathcal A}\in C^4\p{\mathcal A,\Omega}$,
$G|_{\mathcal A},\widetilde G|_{\mathcal A}\in C^3\p{\mathcal A,\Sym\p{n}}$, and
$\sup_{x\in\mathcal A}\p{\abs{\widetilde G\p{x}}+\abs{\p{\widetilde G\p{x}}^{-1}}}\le\beta$,
let $X=\p{1,Y}\colon\mathcal A\to\R^n$ be locally Lipschitz continuous,
assume for all $x=\p{s,z}\in\mathcal A$ that
\begin{equation}\llabel{coefficients}
 \omega\p{s}^\top=-\omega\p{s},\qquad
 s\abs{\omega\p{s}}+s^2\abs{\omega'\p{s}}\le\beta,\qquad
 \abs{H\p{x}}+\abs{Y\p{x}}\le\beta\nu\p{x},
\end{equation}
\begin{equation}\llabel{growth}
 s\abs{\mathcal V'\p{x}X\p{x}}\le\beta\mathcal V\p{x}
 ,\qquad\text{and}\qquad s\abs{H'\p{x}X\p{x}}\le\beta\abs{H\p{x}},
\end{equation}
assume for every $l\in\p{0,\infty}$, every absolutely continuous
$x=\p{s,z}\colon\br{0,l}\to\mathcal A$, and Lebesgue almost all $\tau\in\p{0,l}$ that
\begin{equation}\llabel{derivative}
 s\p{\tau}\abs{\p{Y\circ x}'\p{\tau}}
 \le\beta\p{\nu\p{x\p{\tau}}\abs{s'\p{\tau}}+\abs{z'\p{\tau}}},
\end{equation}
let $\mathscr R\colon\mathcal A\to\co{0,\infty}$ and $R\colon\mathcal A\to\co{0,\infty}$ satisfy for all $x=\p{s,z}\in\mathcal A$ that
\begin{equation}\llabel{error}
 \mathscr R\p{x}=\max\set{0,\max\set{-H\p{x},\abs{Q\p{x}}+s\abs{Q_s\p{x}}
                 +\abs z\abs{Q_z\p{x}}}-\beta\p{\nu\p{x}}^2}
\end{equation}
\begin{equation}\llabel{discrepancy}
 \text{and}\qquad
 R\p{x}=\mathscr R\p{x}+\abs{\Delta\p{x}}+s\abs{\Delta'\p{x}X\p{x}},
\end{equation}
let $\mathcal P\colon\mathcal A\times\R^n\to\R$ satisfy for all
$x\in\mathcal A$, $w\in\R^n$ that
$\mathcal P\p{x,w}=\ip{w,\widetilde G\p{x}X\p{x}}$, and let
$\mathcal B\colon\mathcal A\times\R^n\times\R^d\times\p{0,\infty}\to\R$
satisfy for all $x\in\mathcal A$, $w\in\R^n$, $y\in\R^d$, $E\in\p{0,\infty}$ that
\begin{equation}\llabel{momentum}
 \mathcal B\p{x,w,y,E}=\tfrac12\ip{w,\p{\widetilde G'\p{x}X\p{x}}w}
 +\ip{w,\widetilde G\p{x}\p{0,y}}-\p{2E}^{-1}\mathcal V'\p{x}X\p{x}\ifnocf.
\end{equation}
\cfload[.]
\end{athm}

\begin{athm}{lemma}{lem:momentum}
Assume \cref{set:balance} and for every $\chi\in\p{0,\infty}$ let
$\mathscr D_\chi\colon\mathcal A\times\R^n\to\R$ satisfy for all
$x\in\mathcal A$, $w\in\R^n$ that
$\mathscr D_\chi\p{x,w}=1-\mathcal P\p{x,w}+\chi\p{\nu\p{x}}^2$ \cfload.
Then there exist $\chi,\mathfrak{l}\in\p{0,\infty}$, $\eta\in\p{0,b}$ such that for all
$x=\p{s,z}\in\mathcal A$, $w=\p{p,\zeta}\in\R^n$, $y\in\R^d$, $E\in\p{0,\infty}$
with $s+R\p{x}<\eta$, $\mathcal P\p{x,w}\ge1/2$,
$\ip{w,\widetilde G\p{x}w}+\mathcal V\p{x}/E=1$, and
$s\abs y\le\beta\p{\nu\p{x}\abs p+\abs\zeta}$ it holds that
\begin{enumerate}[label=(\roman*)]
\item\llabel{coercive} it holds that $1/4\le p\le3$ and
$\abs{w-e_1}^2+\p{\nu\p{x}}^2
 \le \mathfrak{l}\p{\mathscr D_\chi\p{x,w}+\mathfrak{l} R\p{x}}$
and
\item\llabel{derivative} it holds that
$-s\mathcal B\p{x,w,y,E}+2\chi\p{\ip{z,\zeta}/s-\p{\nu\p{x}}^2p}
 \le p\mathfrak{l}\p{\mathscr D_\chi\p{x,w}+\mathfrak{l} R\p{x}}$.
\end{enumerate}
\cfout
\end{athm}

\begin{aproof}
Throughout this proof let $\chi=\p{2+\beta}^{10}$, let
$\eta=\min\set{b,\p{2+\beta}^{-12}}/2$, let
$x=\p{s,z}\in\mathcal A$, $w=\p{p,\zeta}\in\R^n$,
$y\in\R^d$, $E\in\p{0,\infty}$ satisfy $s+R\p{x}<\eta$, $\mathcal P\p{x,w}\ge1/2$,
$\ip{w,\widetilde G\p{x}w}+\mathcal V\p{x}/E=1$, and
$s\abs y\le\beta\p{\nu\p{x}\abs p+\abs\zeta}$, let $\alpha=1-H\p{x}$,
let $\vartheta=\alpha p$, let $\xi=\zeta+\omega\p{s}zp$,
let $\mathsf{R}=\p{\nu\p{x}}^2+R\p{x}$, let $\mathsf P=\mathcal P\p{x,w}$, let
$\mathsf{D}=\abs{H\p{x}}+\abs\xi^2+\mathcal V\p{x}/E+\mathsf{R}$,
and let $\mathsf{B}=\mathcal B\p{x,w,y,E}$ \cfload.
\argument{\cref{set:balance.coefficients,set:balance.growth,set:balance.error,set:balance.discrepancy};
 the assumption that $\ip{w,\widetilde G\p{x}w}+\mathcal V\p{x}/E=1$;
 the fact that $\mathcal V\p{x}\ge0$;
 the assumption that $\sup_{a'\in\mathcal A}
 \p{\abs{\widetilde G\p{a'}}+\abs{\p{\widetilde G\p{a'}}^{-1}}}\le\beta$}{
 that $\abs w\le\sqrt{\beta}$, $s\abs y\le2\beta^{3/2}$, and
 \begin{equation}\llabel{sizes}
 \abs{\widetilde G\p{x}-\mathfrak G\p{x}}
 +s\abs{\p{\widetilde G'\p{x}-\mathfrak G'\p{x}}X\p{x}}
 \le\p{2+\beta}^2\mathsf{R}\dott
 \end{equation}}
\argument{\lref{sizes}; \cref{set:propagation.model,set:balance.coefficients,set:balance.growth};
 the assumption that $\ip{w,\widetilde G\p{x}w}+\mathcal V\p{x}/E=1$}{
 that
 \begin{equation}\llabel{two}
 \abs{\vartheta^2+\abs\xi^2+\mathcal V\p{x}/E-1}
 +\abs{\mathsf P-\alpha\vartheta-\ip{\omega\p{s}z+Y\p{x},\xi}}
 \le\p{2+\beta}^5\mathsf{R}\dott
 \end{equation}}
\argument{\lref{sizes}; \lref{two}; \cref{set:balance.coefficients,set:balance.growth};
 the assumption that $s+R\p{x}<\eta$; the assumption that $\mathcal P\p{x,w}\ge1/2$;
 the fact that $\nu\p{x}\le s^{m-1}$}{
 that
 \begin{equation}\llabel{monotone}
 1/3\le\vartheta\le2\qquad\text{and}\qquad 1/4\le p\le3\dott
 \end{equation}}
\argument{\cref{set:propagation.model}; the product rule}{
 that
 \begin{equation}\llabel{main}
 \begin{split}
 \tfrac12\ip{w,\p{\mathfrak G'\p{x}X\p{x}}w}+\ip{w,\mathfrak G\p{x}\p{0,y}}
 ={}&-\vartheta p H'\p{x}X\p{x}+\ip{\xi,y}\\
 &+p\ip{\xi,\omega'\p{s}z+\omega\p{s}Y\p{x}}\dott
 \end{split}
 \end{equation}}
\argument{\lref{sizes}; \lref{main}; \cref{set:balance.coefficients,set:balance.growth,set:balance.momentum};
 the assumption that $s\abs y\le\beta\p{\nu\p{x}\abs p+\abs\zeta}$;
 the fact that $\abs\zeta\le\abs\xi+\beta\nu\p{x}\abs p$; Young's inequality}{
 that
 \begin{equation}\llabel{loss}
 -s \mathsf{B} \le\p{2+\beta}^{10}\mathsf{D}\dott
 \end{equation}}
\argument{\lref{monotone}; \lref{two}; \cref{set:balance.coefficients,set:balance.growth,set:balance.error,set:balance.discrepancy};
 the fact that $1-\vartheta\ge\p{1-\vartheta^2}/2$;
 the fact that $\vartheta H\p{x}\ge\abs{H\p{x}}/3-3\max\set{0,-H\p{x}}$;
 Young's inequality}{
 that
 \begin{equation}\llabel{deficit}
 \mathscr D_\chi\p{x,w}+\chi R\p{x}\ge \mathsf{D}/8\dott
 \end{equation}}
\argument{\lref{monotone}; \lref{two}; \lref{deficit}; \lref{loss};
 \cref{set:balance.coefficients,set:balance.growth}; the fact that $\abs{\vartheta-1}\le\abs{\vartheta^2-1}$;
 the fact that $\abs{\ip{z,\zeta}}\le\abs z\abs\xi$; Young's inequality}{
 that for all $\mathfrak{l}\in\co{100\chi^2,\infty}$ it holds that
 \begin{equation}\llabel{both}
 \max\set{\abs{w-e_1}^2+\p{\nu\p{x}}^2,
 -s\mathsf{B}/p+2\chi\p{\p{sp}^{-1}\ip{z,\zeta}-\p{\nu\p{x}}^2}}
 \le \mathfrak{l}\p{\mathscr D_\chi\p{x,w}+\mathfrak{l} R\p{x}}\dott
 \end{equation}}
\end{aproof}

\begin{athm}{proposition}{prop:segment}
Assume \cref{set:balance} and assume for all $j\in\N$ that
\begin{equation}\llabel{flat}
 \exists\,\alpha\in\p{0,\infty}\colon
 \forall\,x=\p{s,z}\in\mathcal A\colon
 \p{\mathcal V\p{x}=0}\Longrightarrow\p{\mathscr R\p{x}\le\varepsilon\alpha s^j}\ifnocf.
\end{equation}
\cfload[.]
Then there exist $\varpi\in\p{0,b/2}$, $\mathfrak{c}\in\p{0,\infty}$ such that for all
$u\in\p{0,\varpi}$, $\upsilon\in\p{u,\varpi}$ there exist $\epsilon\in\p{0,\infty}$
and $\theta\colon\p{0,\epsilon}\to\co{0,\infty}$ with $\limsup_{E\to0}\theta\p{E}=0$
such that for all $E\in\p{0,\epsilon}$ there exist $l\in\oc{0,4\p{\upsilon-u}}$,
$x=\p{s,z}\in C^2\p{\br{0,l},\mathcal A}$ such that
\begin{enumerate}[label=(\roman*)]
\item\llabel{orbit} it holds that $\Phi\circ x$ is a \orbit{} for $\p{\widetilde g,\p{2E}^{-1}U}$,
\item\llabel{inlet} it holds that $x\p{0}=\p{u,0}$, $x'\p{0}=e_1$, and $s\p{l}=\upsilon$, and
\item\llabel{estimate} it holds for all $\tau\in\br{0,l}$ that $s'\p{\tau}\ge1/4$ and
$\abs{x'\p{\tau}-e_1}+\nu\p{x\p{\tau}}
 \le\theta\p{E}+\varepsilon \mathfrak{c}\p{s\p{\tau}}^m$.
\end{enumerate}
\cfout
\end{athm}

\begin{aproof}
\argument{\cref{lem:momentum}}{
 that there exist $\chi,\mathfrak{l}\in\p{0,\infty}$, $\eta\in\p{0,b}$ such that for all
 $x=\p{s,z}\in\mathcal A$, $w=\p{p,\zeta}\in\R^n$, $y\in\R^d$, $E\in\p{0,\infty}$
 with $s+R\p{x}<\eta$, $\mathcal P\p{x,w}\ge1/2$,
 $\ip{w,\widetilde G\p{x}w}+\mathcal V\p{x}/E=1$, and
 $s\abs y\le\beta\p{\nu\p{x}\abs p+\abs\zeta}$ it holds that $1/4\le p\le3$ and
 \begin{equation}\llabel{initial}
 \begin{split}
 &\max\set{\abs{w-e_1}^2+\p{\nu\p{x}}^2,
 -s\mathcal B\p{x,w,y,E}/p+2\chi\p{\p{sp}^{-1}\ip{z,\zeta}-\p{\nu\p{x}}^2}}\\
 &\qquad\le\mathfrak{l}\p{1-\mathcal P\p{x,w}+\chi\p{\nu\p{x}}^2+\mathfrak{l} R\p{x}}\dott
 \end{split}
 \end{equation}}
In the following let $j\in\N$ satisfy $j>\max\set{\mathfrak{l},2m}$ \cfload.
\argument{\cref{set:balance.coefficients,set:balance.growth}; the Picard--Lindel\"of theorem;
 Gronwall's inequality; the assumption that $\widetilde g|_Z=g|_Z$;
 the assumption that $U^{-1}\p{\set{0}}=Z$}{
 that for all $x\in\mathcal A$ with $\mathcal V\p{x}=0$ there exist
 $\sigma\in\p{0,\infty}$, $y\in C^1\p{\p{-\sigma,\sigma},\mathcal A}$ such that
 $y\p{0}=x$, $y'=X\circ y$, $\mathcal V\circ y=0$, and $\Delta\circ y=0$\dott}
\argument{the chain rule; the fact that for all $x\in\mathcal A$ with
 $\mathcal V\p{x}=0$ there exist $\sigma\in\p{0,\infty}$,
 $y\in C^1\p{\p{-\sigma,\sigma},\mathcal A}$ with $y\p{0}=x$ and $y'\p{0}=X\p{x}$
 such that $\Delta\circ y=0$}{
 that for all $x\in\mathcal A$ with $\mathcal V\p{x}=0$ it holds that
 \begin{equation}\llabel{zero}
 \Delta\p{x}=0\qquad\text{and}\qquad \Delta'\p{x}X\p{x}=0\dott
 \end{equation}}
\argument{\lref{flat}; \lref{zero}; \cref{set:balance.error,set:balance.discrepancy}; the fact that $j\in\N$}{
 that there exists $\alpha\in\p{0,\infty}$ such that for all
 $x=\p{s,z}\in\mathcal A$ with $\mathcal V\p{x}=0$ it holds that
 $R\p{x}\le\varepsilon\alpha s^j$\dott}
In the following let $\mathfrak{m}=\p{1+\mathfrak{l}}^3\p{1+\alpha}\p{1+\p{j-\mathfrak{l}}^{-1}}$,
let $\mathfrak{c}=\p{2\mathfrak{m}}^{1/2}$,
let $\varpi\in\p{0,\min\set{b/2,\eta/4}}$ satisfy
$\alpha\varpi^j<\eta/4$ and $16\mathfrak{m}\p{\varpi}^{j-2m}<1$,
let $u\in\p{0,\varpi}$, $\upsilon\in\p{u,\varpi}$, let
$\mathcal K=\set{\p{s,z}\in\br{u/2,2\upsilon}\times\R^d\colon\abs z\le3s^m/4}$,
and let $\mu\colon\p{0,\infty}\to\R$ satisfy for all $E\in\p{0,\infty}$ that
\begin{equation}\llabel{modulus}
 \mu\p{E}=\sup_{x=\p{s,z}\in\mathcal K,\ \mathcal V\p{x}\le E}
 \max\set{0,R\p{x}-\varepsilon\alpha s^j}\ifnocf.
\end{equation}
\cfload[.]
\argument{\lref{modulus}; the fact that $\mathcal K$ is compact;
 the fact that $R$ and $\mathcal V$ are continuous on $\mathcal K$;
 the fact that for all $x=\p{s,z}\in\mathcal K$ with $\mathcal V\p{x}=0$
 it holds that $R\p{x}\le\varepsilon\alpha s^j$; the extreme value theorem}{
 that $\limsup_{E\to0}\mu\p{E}=0$\dott}
\argument{the fact that $\limsup_{E\to0}\mu\p{E}=0$;
 the fact that $u>0$}{
 that there exists $\epsilon\in\p{0,\infty}$ such that for all $E\in\p{0,\epsilon}$ it holds that
 \begin{equation}\llabel{small}
 \mu\p{E}<\eta/4\qquad\text{and}\qquad
 16\mathfrak{m}\mu\p{E}\p{\upsilon/u}^\mathfrak{l}<u^{2m}\dott
 \end{equation}}
In the following let $\theta\colon\p{0,\epsilon}\to\co{0,\infty}$
satisfy for all $\xi\in\p{0,\epsilon}$ that
$\theta\p{\xi}=\mathfrak{c}\p{\mu\p{\xi}\p{\upsilon/u}^\mathfrak{l}}^{1/2}$ \cfload.
\argument{\lref{modulus}; the fact that $\limsup_{E\to0}\mu\p{E}=0$;
 the fact that $\p{\co{0,\infty}\ni t\mapsto t^{1/2}\in\R}$ is continuous}{
 that $\limsup_{E\to0}\theta\p{E}=0$\dott}
In the following let $E\in\p{0,\epsilon}$ \cfload.
\argument{\hyperref[prop:riemannian-newton.regular]{items~\ref*{prop:riemannian-newton.regular}},
 \ref{prop:riemannian-newton.phase}, and
 \hyperref[prop:riemannian-newton.newton]{\ref*{prop:riemannian-newton.conserve}\ref*{prop:riemannian-newton.newton}}
 in~\cref{prop:riemannian-newton};
 the fact that $\mathcal V|_{\mathcal A}\in\Cloc\p{\mathcal A,\R}$;
 the assumption that $\widetilde G|_{\mathcal A}\in C^3\p{\mathcal A,\Sym\p{n}}$;
 the Picard--Lindel\"of theorem; the inverse function theorem;
 \itref{lem:coordinates}{motion}}{
 that there exist $t_*\in\oc{0,\infty}$, $x=\p{s,z}\in C^2\p{\co{0,t_*},\mathcal A}$
 with $x\p{0}=\p{u,0}$ and $x'\p{0}=e_1$ such that $x$ is a maximal forward
 \orbit{} for $\p{\widetilde G|_{\mathcal A},\p{2E}^{-1}\mathcal V|_{\mathcal A}}$
 and that $\Phi\circ x$ is a \orbit{} for $\p{\widetilde g,\p{2E}^{-1}U}$\dott}
In the following let $w=x'$, let
$\Pi\colon\co{0,t_*}\to\R$ satisfy for all $\tau\in\co{0,t_*}$ that
$\Pi\p{\tau}=\mathcal P\p{x\p{\tau},w\p{\tau}}$,
let $\dc=1-\Pi+\chi\p{\nu\circ x}^2$, and let
\begin{equation}\llabel{interval}
 \mathscr I=\set{\tau\in\co{0,t_*}\colon
 \p{x\p{\br{0,\tau}}\subseteq\mathcal K}\land
 \p{s\p{\br{0,\tau}}\subseteq\br{u/2,\upsilon}}\land\p{\Pi\p{\br{0,\tau}}\subseteq\co{1/2,\infty}}}\ifnocf.
\end{equation}
\cfload[.]
\argument{\hyperref[prop:riemannian-newton.energy]{\cref*{prop:riemannian-newton.conserve}\ref*{prop:riemannian-newton.energy}}
 in~\cref{prop:riemannian-newton}; \cref{set:balance.coefficients,set:balance.growth};
 the assumption that $\widetilde g|_Z=g|_Z$;
 the fact that for all $t\in\p{0,b}$ it holds that
 $\ip{\gamma'\p{t},g\p{\gamma\p{t}}\gamma'\p{t}}=1$;
 the fact that $\p{x\p{0},w\p{0}}=\p{\p{u,0},e_1}$}{
 that $\Pi\p{0}=1$, that $\dc\p{0}=0$, that $0\in \mathscr I$, and that for all $\tau\in \mathscr I$
 it holds that
 \begin{equation}\llabel{energy}
 \ip{w\p{\tau},\widetilde G\p{x\p{\tau}}w\p{\tau}}
 +\mathcal V\p{x\p{\tau}}/E=1\qquad\text{and}\qquad \mathcal V\p{x\p{\tau}}\le E\dott
 \end{equation}}
\argument{\lref{interval}; \lref{modulus}; \lref{energy}; \lref{small};
 the fact that $\max\set{\varpi,\alpha\varpi^j}<\eta/4$}{
 that for all $\tau\in \mathscr I$ it holds that
 \begin{equation}\llabel{buffer}
 R\p{x\p{\tau}}\le\mu\p{E}+\varepsilon\alpha\p{s\p{\tau}}^j
 \qquad\text{and}\qquad s\p{\tau}+R\p{x\p{\tau}}<\eta\dott
 \end{equation}}
\argument{\itref{prop:riemannian-newton}{phase};
 \cref{set:balance.momentum}; the product rule;
 the fact that $Y\circ x$ is locally Lipschitz continuous}{
 that $\Pi$ is locally absolutely continuous and that for Lebesgue almost all
 $\tau\in \mathscr I$ it holds that
 \begin{equation}\llabel{momentum}
 \dot \Pi\p{\tau}=\mathcal B\p{x\p{\tau},w\p{\tau},\p{Y\circ x}'\p{\tau},E}\dott
 \end{equation}}
\argument{\lref{initial}; \lref{energy}; \lref{interval}; \lref{buffer};
 \lref{momentum}; \cref{set:balance.derivative}; the quotient rule}{
 that for all $\tau\in \mathscr I$ it holds that $1/4\le s'\p{\tau}\le3$ and
 \begin{equation}\llabel{state}
 \abs{w\p{\tau}-e_1}^2+\p{\nu\p{x\p{\tau}}}^2
 \le\mathfrak{l}\p{\dc\p{\tau}+\mathfrak{l} R\p{x\p{\tau}}}
 \end{equation}
 and that for Lebesgue almost all $\tau\in \mathscr I$ it holds that
 \begin{equation}\llabel{linear}
 s\p{\tau}\dc'\p{\tau}\le s'\p{\tau}\mathfrak{l}
 \p{\dc\p{\tau}+\mathfrak{l} R\p{x\p{\tau}}}\dott
 \end{equation}}
\argument{\lref{linear}; \lref{buffer}; the fact that $\dc\p{0}=0$;
 the fact that $j>\mathfrak{l}$; the product rule;
 the fundamental theorem of calculus}{
 that for all $\tau\in \mathscr I$ it holds that
 \begin{equation}\llabel{bound}
 \tfrac{\dc\p{\tau}}{\p{s\p{\tau}}^\mathfrak{l}}
 \le\mathfrak{l}\mu\p{E}u^{-\mathfrak{l}}
 +\tfrac{\varepsilon\mathfrak{l}^2\alpha}{j-\mathfrak{l}}\p{s\p{\tau}}^{j-\mathfrak{l}}\dott
 \end{equation}}
\argument{\lref{bound}; \lref{state}; \lref{buffer}; \lref{small};
 the fact that $16\mathfrak{m}\p{\varpi}^{j-2m}<1$; the fact that $j>2m$}{
 that for all $\tau\in \mathscr I$ it holds that $\Pi\p{\tau}>3/4$,
 $\abs{z\p{\tau}}<\p{s\p{\tau}}^m/2$, and
 \begin{equation}\llabel{continuation}
 \abs{w\p{\tau}-e_1}^2+\p{\nu\p{x\p{\tau}}}^2
 \le \mathfrak{m}\p{\mu\p{E}\p{\upsilon/u}^\mathfrak{l}+\varepsilon\p{s\p{\tau}}^j}\dott
 \end{equation}}
\argument{\lref{interval}; \lref{state}; \lref{continuation};
 the continuation theorem for ordinary \DEs;
 the fact that $\mathcal K$ is compact}{
 that there exists $l\in\oc{0,4\p{\upsilon-u}}$ such that $\mathscr I=\br{0,l}$ and $s\p{l}=\upsilon$\dott}
\argument{\lref{state}; \lref{continuation}; the fact that $j>2m$;
 the fact that $\mathscr I=\br{0,l}$; the Cauchy--Schwarz inequality}{
 \lref{estimate}\dott}
\end{aproof}

\begin{athm}{definition}{def:distance}
Let $n\in\N$, let $\Omega\subseteq\R^n$ be open,
let $g\in C\p{\Omega,\Sym\p{n}}$, and for every $x,y\in\Omega$ let
$\mathcal P_{x,y}=\set{u\in C^1\p{\br{0,1},\Omega}\colon\p{u\p{0}=x}\land\p{u\p{1}=y}}$ \cfload.
Then we denote by $d_g\colon\Omega\times\Omega\to\br{0,\infty}$ the
function which satisfies for all $x,y\in\Omega$ that
\begin{equation}\llabel{length}
 d_g\p{x,y}=\inf_{u\in\mathcal P_{x,y}}\int_0^1
 \ip{u'\p{t},g\p{u\p{t}}u'\p{t}}^{1/2}\dd t\ifnocf.
\end{equation}
\cfout[.]
\end{athm}

\begin{athm}{lemma}{lem:outlet}
Assume \cref{set:axis} and let $U\in\Cloc\p{\Omega,\R}$ be \sdef{} with
$U\p{\Omega}\subseteq\co{0,\infty}$ and $U^{-1}\p{\set{0}}=Z$ \cfload.
Then there exist $a\in\p{0,\infty}$, $\gamma\in C^2\p{\p{0,a},Z}$ such that
\begin{enumerate}[label=(\roman*)]
\item\llabel{guide} it holds that
$\limsup_{s\to0}\p{\abs{\gamma\p{s}}+\abs{\gamma'\p{s}-e_1}}=0$ and
$\forall\,s\in\p{0,a}\colon\ip{\gamma'\p{s},g\p{\gamma\p{s}}\gamma'\p{s}}=1$ and
\item\llabel{exit} for all $u\in\p{0,a}$ there exists $\delta\in\p{0,\infty}$
such that for all $E\in\p{0,\delta}$ there exist $l\in\oc{0,4a}$,
$y\in C^2\p{\br{0,l},\Omega}$ with $\p{y\p{0},y'\p{0}}=\p{\gamma\p{u},\gamma'\p{u}}$
such that $y$ is a \orbit{} for $\p{g,\p{2E}^{-1}U}$
and that
$\abs{y\p{l}}\ge a/2$.
\end{enumerate}
\cfout
\end{athm}

\begin{aproof}
\argument{\cref{pbv:prop-formal}}{
 that there exist $M\in\Q\cap\p{1,2}$, $q\in B\cap Z\p{F}$, $\lambda\in\p{0,\infty}$
 with $v\p{\pi q}>M$, $\rankT\p{\mathsf E_q/K}\le2n$, and $D\mathsf E_q\subseteq\overline{\mathsf E_q}$
 such that for all $y\in Z\p{F}$ with $y_1=r$ and $\abs{\pi y}\le r^M$
 it holds that
 \begin{equation}\llabel{support}
 \ip{\kappa_q,y-q}\ge-\lambda r^{-2}\abs{y-q}^2\dott
 \end{equation}}
\argument{\lref{support}; \cref{pbv:lem-closure-cofinal};
 \cref{pbv:prop-closure-jets}; \itref{lem:valuation-closure}{closed,differential};
 the assumption that $I=\set{1}$}{
 that there exist $L\in\mathfrak H$, $\iota\in\mathfrak R_L$ with
 $\overline{\mathsf E_q}\subseteq L$ such that $\iota$ is a \loss{(L,D)}\dott}
\argument{\itref{lem:taylor}{error}; \cref{set:axis.curvature};
 the fact that $Dq\in\p{\mathsf E_q}^n$; the fact that $D^2q\in\p{\overline{\mathsf E_q}}^n$}{
 that $\mathsf G\p{q}\in L^{n\times n}$, $\mathsf L\p{q,\cdot,\cdot}\in L^{n\times n\times n}$,
 and $\kappa_q\in L^n$\dott}
In the following let $W$ be the last $d$ columns of the Gram--Schmidt
orthonormalization of $\p{\mathsf V_q,e_2,\dots,e_n}$ for $\mathsf G\p{q}$ and let
$A\colon L^d\times L^d\to L^n$ satisfy for all $u,v'\in L^d$ that
$A\br{u,v'}=-\mathsf L\p{q,Wu,Wv'}/2$ \cfload.
\argument{the fact that $\iota$ is a \loss{(L,D)};
 the fact that $q\in Z\p{F}$; the fact that $q_1=r$}{
 that there exist $\xi\in\p{0,1}$, $c\in C^4\p{\p{0,\xi},Z}$,
 $N\in C^4\p{\p{0,\xi},\R^{n\times d}}$, $J\in C^4\p{\p{0,\xi},\R^{n\times d\times d}}$,
 $k\in C^4\p{\p{0,\xi},\R^n}$ such that
 \begin{equation}\llabel{representatives}
 \br{c}=\iota\p{q},\qquad \br{N}=\iota\p{W},\qquad \br{J}=\iota\p{A},\qquad
 \br{k}=\iota\p{\kappa_q},\qquad\text{and}\qquad c_1=\id_{\p{0,\xi}}\dott
 \end{equation}}
In the following let $\varepsilon=1$ and let $\widetilde g=g$ \cfload.
\argument{\lref{support}; \lref{representatives}; \itref{lem:tube}{arc,bounds};
 the inverse function theorem; the chain rule}{
 that there exist $b\in\p{0,1}$, $\rho\in C^4\p{\p{0,b},\p{0,\xi}}$,
 $\gamma\in C^4\p{\p{0,b},Z}$ with $\gamma=c\circ\rho$,
 $\limsup_{s\to0}\p{\abs{\gamma\p{s}}+\abs{\gamma'\p{s}-e_1}+\abs{\rho\p{s}/s-1}}=0$,
 and $\sup_{s\in\p{0,b}}\p{\abs{N\p{\rho\p{s}}}+\abs{J\p{\rho\p{s}}}}<\infty$
 such that for all $s\in\p{0,b}$ it holds that
 \begin{equation}\llabel{arc}
 {\textstyle \int_0^{\rho\p{s}}\ip{c'\p{x},g\p{c\p{x}}c'\p{x}}^{1/2}\dd x}=s
 \qquad\text{and}\qquad \ip{\gamma'\p{s},g\p{\gamma\p{s}}\gamma'\p{s}}=1\dott
 \end{equation}}
In the following let $\Phi\colon\p{0,b}\times\R^d\to\R^n$ satisfy for all
$s\in\p{0,b}$, $z\in\R^d$ that
$\Phi\p{s,z}=\gamma\p{s}+N\p{\rho\p{s}}z+J\p{\rho\p{s}}\br{z,z}$ \cfload.
\argument{\lref{support}; \lref{representatives}; \lref{arc};
 \cref{pbv:lem-geom-scale}; \cref{prop:segment}; the chain rule;
 the fact that $\widetilde g=g$}{
 that there exist $\eta\in\p{0,b}$, $m\in\N\cap\p{2,\infty}$ such that
 for all $a\in\p{0,\eta}$, $u\in\p{0,a}$ there exists $\delta\in\p{0,\infty}$
 such that for all $E\in\p{0,\delta}$ there exist $l\in\oc{0,4a}$,
 $y\in C^2\p{\br{0,l},\Omega}$, $z\in\R^d$ with $\abs z<a^m$ and $\p{y\p{0},y'\p{0}}=\p{\gamma\p{u},\gamma'\p{u}}$
such that
 $y$ is a \orbit{} for $\p{g,\p{2E}^{-1}U}$ and that
\begin{equation}\llabel{outlet}
 y\p{l}=\Phi\p{a,z}\dott
\end{equation}}
\argument{\lref{arc}; the fact that $m>2$; the fact that $\gamma_1=\rho$;
 the triangle inequality}{
 that there exists $a\in\p{0,\eta}$ such that
 $\inf_{z\in\R^d,\ \abs z<a^m}\abs{\Phi\p{a,z}}\ge a/2$\dott}
\argument{\lref{arc}; \lref{outlet};
 the fact that $\inf_{z\in\R^d,\ \abs z<a^m}\abs{\Phi\p{a,z}}\ge a/2$}{
 \lref{guide,exit}\dott}
\end{aproof}

\begin{athm}{proposition}{pbv:prop-geom-outlet}
Let $n\in\N$, let $\Omega\subseteq\R^n$ be an open ball about $0$,
let $g\in C^\infty\p{\Omega,\Sym\p{n}}$ satisfy $g\p{0}=\mathbb I_n$,
let $\mathcal S$ be a \PB, let $U\in\Cloc\p{\Omega,\R}$ be \sdef{}
with $U\p{\Omega}\subseteq\co{0,\infty}$ and $U\p{0}=0$, let $Z=U^{-1}\p{\set{0}}$,
and let $e_1=\p{1,0,\dots,0}\in\R^n$ be a \tandir{} of $Z$ at $0$ for $\mathbb I_n$ \cfload.
Then there exist $a,R,L\in\p{0,\infty}$, $\gamma\in C^2\p{\p{0,a},Z}$ such that
\begin{enumerate}[label=(\roman*)]
\item\llabel{guide} it holds that
$\limsup_{s\to0}\p{\abs{\gamma\p{s}}+\abs{\gamma'\p{s}-e_1}}=0$ and
$\forall\,s\in\p{0,a}\colon\ip{\gamma'\p{s},g\p{\gamma\p{s}}\gamma'\p{s}}=1$ and
\item\llabel{reach} for all $u\in\p{0,a}$ there exists $\delta\in\p{0,\infty}$
such that for all $E\in\p{0,\delta}$ there exist $l\in\oc{0,L}$,
$y\in C^2\p{\br{0,l},\Omega}$ with $\p{y\p{0},y'\p{0}}=\p{\gamma\p{u},\gamma'\p{u}}$
such that $y$ is a \orbit{} for $\p{g,\p{2E}^{-1}U}$
and that
$\abs{y\p{l}}\ge R$.
\end{enumerate}
\cfout
\end{athm}

\begin{aproof}
We claim that there exist $a,R,L\in\p{0,\infty}$, $\gamma\in C^2\p{\p{0,a},Z}$
with $\limsup_{s\to0}\p{\abs{\gamma\p{s}}+\abs{\gamma'\p{s}-e_1}}=0$ and
$\forall\,s\in\p{0,a}\colon\ip{\gamma'\p{s},g\p{\gamma\p{s}}\gamma'\p{s}}=1$
such that for all $u\in\p{0,a}$ there exists $\delta\in\p{0,\infty}$ such that
for all $E\in\p{0,\delta}$ there exist $l\in\oc{0,L}$, $y\in C^2\p{\br{0,l},\Omega}$
with $\p{y\p{0},y'\p{0}}=\p{\gamma\p{u},\gamma'\p{u}}$
such that $y$ is a \orbit{} for $\p{g,\p{2E}^{-1}U}$ and that
\begin{equation}\llabel{target}
 \abs{y\p{l}}\ge R\ifnocf.
\end{equation}
\cfload[.]
To prove \lref{target}, we distinguish between the case $n=1$ and the case $n\ge2$.
\argument{the assumption that $n\in\N$}{that $\p{n=1}\lor\p{n\ge2}$\dott}
We first prove \lref{target} in the case $n=1$.
\argument{the assumption that $e_1$ is a \tandir{} of $Z$ at $0$ for $\mathbb I_1$;
 the fact that $Z$ is \sdef{}; the assumption that $\mathcal S$ is a \PB;
 Fermat's theorem}{
 that there exists $R\in\p{0,\infty}$ such that $\br{0,2R}\subseteq Z$
 and $U'\p{\br{0,2R}}=\set{0}$\dott}
In the following let $\ell\colon\br{0,2R}\to\R$ satisfy for all $x\in\br{0,2R}$
that $\ell\p{x}=\int_0^x\p{g\p{y}}^{1/2}\dd y$, let $\gamma=\ell^{-1}$,
and let $a=\ell\p{R}$ \cfload.
\argument{the inverse function theorem; the chain rule; the assumption that $g\p{0}=1$}{
 that $\gamma\p{0}=0$, $\gamma'\p{0}=1$,
 $\p{g\circ\gamma}\p{\gamma'}^2=1$, and
 $\gamma''+\frac{\p{g'\circ\gamma}\p{\gamma'}^2}{2\p{g\circ\gamma}}=0$\dott}
\argument{the fact that $U'\p{\br{0,R}}=\set{0}$; the fact that $\gamma\p{a}=R$;
 the fact that $\Cov^g_{\dot\gamma}\dot\gamma=0$}{
 that for all $u\in\p{0,a}$, $E\in\p{0,\infty}$ it holds that
 $\p{\br{0,a-u}\ni t\mapsto\gamma\p{u+t}\in\Omega}$ is a \orbit{} for $\p{g,\p{2E}^{-1}U}$\dott}
This proves \lref{target} in the case $n=1$.
Finally, we prove \lref{target} in the case $n\ge2$.
In the following let $d=n-1$, let $I=\set{1}$, and let $\mathcal U=\set{I}$ \cfload.
\argument{the compactness theorem for first-order logic; \cref{lem:pb-germ-extension};
 the fact that $\R^I/\mathcal U\cong\R$; \cref{lem:outlet};
 the fact that $Z$ is \sdef{} and closed in $\Omega$;
 the assumption that $e_1$ is a \tandir{} of $Z$ at $0$ for $\mathbb I_n$}{
 \lref{target}\dott}
This proves \lref{target} in the case $n\ge2$.
We have thus proved \lref{target}.
\end{aproof}

\begin{athm}{theorem}{th:pb-smooth-min}
Let $n\in\N$, let $\Omega\subseteq\R^n$ be open, let $o\in\Omega$,
$g\in C^\infty\p{\Omega,\Sym\p{n}}$, let $\mathcal S$ be a \PB,
let $U\in\Cloc\p{\Omega,\R}$ be \localdef{} with $U\p{\Omega}\subseteq\co{0,\infty}$
and $U\p{o}=0$, let $Z=U^{-1}\p{\set{0}}$, and let $e\in\R^n$ be a
\tandir{} of $Z$ at $o$ for $g\p{o}$ \cfload.
Then there exist $R,\Delta,c_0,c_1\in\p{0,\infty}$,
$\p{T_E}_{E\in\p{0,\Delta}}\in\p{0,\infty}^{\p{0,\Delta}}$, and
$q_E\in C^2\p{\br{0,T_E},\Omega}$, $E\in\p{0,\Delta}$, such that
\begin{enumerate}[label=(\roman*)]
\item\llabel{motion} it holds for all $E\in\p{0,\Delta}$ that $q_E$ is a
\orbit{} for $\p{g,U}$, that $q_E\p{0}\in Z$, and that
$\ip{q_E'\p{0},g\p{q_E\p{0}}q_E'\p{0}}=2E$,
\item\llabel{direction} it holds that
$\limsup_{E\to0}
 \p{\abs{q_E\p{0}-o}+\abs{\p{2E}^{-1/2}q_E'\p{0}-e}}=0$,
and
\item\llabel{time} it holds for all $E\in\p{0,\Delta}$, $t\in\co{0,T_E}$ that
\begin{equation}\llabel{hit}
 \dg_g\p{o,q_E\p{t}}<R=\dg_g\p{o,q_E\p{T_E}}
 \qquad\text{and}\qquad c_0\le E^{1/2}T_E\le c_1.
\end{equation}
\end{enumerate}
\cfout
\end{athm}

\begin{aproof}
\argument{the Gram--Schmidt theorem; the assumption that $e$ is a \tandir{}
 of $Z$ at $o$ for $g\p{o}$;
 the assumption that $U$ is \localdef{}}{
 that there exist $B\in\operatorname{GL}_n\p{\R}$ and an open ball
 $D\subseteq\R^n$ with $D=-D$, $B^\top g\p{o}B=\mathbb I_n$, $Be_1=e$, and
 $o+B\overline D\subseteq\Omega$ such that
 $\p{D\ni x\mapsto U\p{o+Bx}\in\R}$ is \sdef{}\dott}
In the following let $\phi\colon\overline D\to\Omega$ satisfy for all
$x\in\overline D$ that $\phi\p{x}=o+Bx$, let $h=\pull{\p{\phi|_D}}g$, and let
$W=U\circ\phi|_D$ \cfload.
\argument{\cref{pbv:prop-geom-outlet};
 the fact that $B^{-1}e=e_1$; the fact that $h\p{0}=\mathbb I_n$;
 the assumption that $e$ is a \tandir{} of $Z$ at $o$ for $g\p{o}$}{
 that there exist $a,\rho,L\in\p{0,\infty}$, $\gamma\in C^2\p{\p{0,a},W^{-1}\p{\set{0}}}$
 with $\limsup_{s\to0}\p{\abs{\gamma\p{s}}+\abs{\gamma'\p{s}-e_1}}=0$ and
 $\forall\,s\in\p{0,a}\colon\ip{\gamma'\p{s},h\p{\gamma\p{s}}\gamma'\p{s}}=1$
 such that for all $u\in\p{0,a}$ there exists $\delta\in\p{0,\infty}$ such
 that for all $E\in\p{0,\delta}$ there exist $l\in\oc{0,L}$, $y\in C^2\p{\br{0,l},D}$
 with $\p{y\p{0},y'\p{0}}=\p{\gamma\p{u},\gamma'\p{u}}$
such that $y$ is a \orbit{} for $\p{h,\p{2E}^{-1}W}$ and that
\begin{equation}\llabel{outlet}
 \abs{y\p{l}}\ge\rho\dott
\end{equation}}
\argument{\lref{outlet}; the extreme value theorem;
 the fact that $\phi$ is injective;
 the fact that $\dg_g\p{o,\cdot}$ is continuous on $\phi\p{\overline D}$}{
 that there exist $R\in\p{0,\infty}$, $\sigma\in\p{0,a}$ such that
 \begin{equation}\llabel{separation}
 \sup_{s\in\p{0,\sigma}}\dg_g\p{o,\phi\p{\gamma\p{s}}}<R/2<R
 \le\inf_{x\in\overline D,\ \abs x\ge\rho}\dg_g\p{o,\phi\p{x}}\dott
 \end{equation}}
In the following for every $i\in\N$ let $\xi_i=\p{i+1}^{-1}\sigma$ \cfload.
\argument{\lref{outlet}; \lref{separation}; the axiom of dependent choice}{
 that there exists $\p{\epsilon_i}_{i\in\N}\in\p{0,\infty}^\N$ with
 $\forall\,i\in\N\colon\epsilon_{i+1}\le\epsilon_i/2$ such that for all
 $i\in\N$, $E\in\p{0,\epsilon_i}$ there exist $l\in\oc{0,L}$,
 $y\in C^2\p{\br{0,l},D}$ with $\p{y\p{0},y'\p{0}}=\p{\gamma\p{\xi_i},\gamma'\p{\xi_i}}$
such that $y$ is a \orbit{} for $\p{h,\p{2E}^{-1}W}$ and that
\begin{equation}\llabel{diagonal}
 \dg_g\p{o,\phi\p{y\p{l}}}\ge R\dott
\end{equation}}
In the following let $\Delta=\epsilon_1$ and for every $E\in\p{0,\Delta}$ let
$j_E=\max\set{i\in\N\colon E<\epsilon_i}$ \cfload.
\argument{\lref{diagonal}; \lref{separation}; the chain rule;
 the fact that $h=B^\top\p{g\circ\phi|_D}B$;
 \itref{lem:coordinates}{motion};
 the intermediate value theorem; the axiom of choice}{
 that there exist $\p{T_E}_{E\in\p{0,\Delta}}\in\p{0,\infty}^{\p{0,\Delta}}$ and
 $q_E\in C^2\p{\br{0,T_E},\Omega}$, $E\in\p{0,\Delta}$, such that for all
 $E\in\p{0,\Delta}$, $t\in\co{0,T_E}$ it holds that $q_E$ is a \orbit{} for
 $\p{g,U}$, that $\p{2E}^{1/2}T_E\le L$, that
 \begin{equation}\llabel{velocity}
 \p{q_E\p{0},q_E'\p{0}}=\p{\phi\p{\gamma\p{\xi_{j_E}}},\p{2E}^{1/2}B\gamma'\p{\xi_{j_E}}},
 \end{equation}
 and that
 \begin{equation}\llabel{first}
 \dg_g\p{o,q_E\p{t}}<R=\dg_g\p{o,q_E\p{T_E}}\dott
 \end{equation}}
\argument{\lref{velocity}; \lref{outlet}; the fact that $Be_1=e$;
 the fact that $\liminf_{E\to0}j_E=\infty$}{
 \lref{motion,direction}\dott}
\argument{\hyperref[prop:riemannian-newton.energy]{\cref*{prop:riemannian-newton.conserve}\ref*{prop:riemannian-newton.energy}}
 in~\cref{prop:riemannian-newton}; \lref{motion};
 \lref{separation}; \lref{first}; the assumption that $U\p{\Omega}\subseteq\co{0,\infty}$;
 the triangle inequality}{
 that for all $E\in\p{0,\Delta}$ it holds that
 \begin{equation}\llabel{lower}
 R/2\le\dg_g\p{q_E\p{0},q_E\p{T_E}}
 \le{\textstyle \int_0^{T_E}\ip{q_E'\p{t},g\p{q_E\p{t}}q_E'\p{t}}^{1/2}\dd t
 \le\p{2E}^{1/2}T_E}\dott
 \end{equation}}
\argument{\lref{lower}; \lref{first}}{\lref{time}\dott}
\end{aproof}

\begin{athm}{example}{ex:horns}
Let $\Omega=\p{-1,1}^3$, let $f\in C\p{\p{-1,1},\R}$ satisfy
for all $x\in\p{-1,1}\backslash\set{0}$ that
$f\p{x}=\exp\p{-x^{-2}}\sin\p{1/x}$, let $F_1,F_2\in C\p{\Omega,\R}$,
$g\in C\p{\Omega,\R^{3\times3}}$ satisfy for all $\p{x,y,z}\in\Omega$ that
\begin{equation}\llabel{data}
 F_1\p{x,y,z}=y^2+z^2-x^4,\qquad F_2\p{x,y,z}=\p{y-x^2}^2+z^2-x^4,
\end{equation}
\begin{equation}\llabel{metric-data}
 \text{and}\qquad g\p{x,y,z}=\p*{\begin{matrix}1&f\p{x}&0\\f\p{x}&1&0\\0&0&1\end{matrix}},
\end{equation}
let $U=\p{F_1F_2}^2$, let $Z=U^{-1}\p{\set{0}}$, and let $e=\p{1,0,0}$ \cfload.
Then
\begin{enumerate}[label=(\roman*)]
\item\llabel{metric} it holds that $g\in C^\infty\p{\Omega,\Sym\p{3}}$ and
$\forall\,r\in\p{0,1}\colon\sup_{q\in Z,\ \abs q<r}\abs{g\p{q}-\mathbb I_3}>0$,
\item\llabel{sections} it holds for all $x\in\p{0,1/2}$ that
\begin{equation}\llabel{curves}
 \set{\p{y,z}\in\p{-1,1}^2\colon F_1\p{x,y,z}=F_2\p{x,y,z}=0}
 =\set{\p{x^2/2,\sqrt{3}x^2/2},\p{x^2/2,-\sqrt{3}x^2/2}},
\end{equation}
\item\llabel{sheets} it holds for all $q=\p{x,y,z}\in Z$ with $0<x<1/2$
that $\dim_q Z=2$ and
$q\in\overline{\set{p\in Z\colon F_1\p{p}\ne F_2\p{p}}}$,
\item\llabel{directions} it holds that
$\set{v\in\R^3\colon v\text{ is a \tandir{} of }Z
\text{ at }0\text{ for }\mathbb I_3}=\set{e,-e}$,
\item\llabel{geodesic} it holds for every $a\in\p{0,\infty}$ and every
$g$-geodesic $q\in C^2\p{\br{0,a},\Omega}$ with $q\p{0}=0$ and $q'\p{0}=e$
that $q\p{\br{0,a}}\nsubseteq Z$, and
\item\llabel{escape} there exist $R,\Delta\in\p{0,\infty}$ such that for all
$E\in\p{0,\Delta}$ there exist $t\in\p{0,\infty}$, $q\in C^2\p{\br{0,t},\Omega}$
such that $q$ is a \orbit{} for $\p{g,U}$, that $q\p{0}\in Z$, that
$\En_{g,U}\p{q\p{0},q'\p{0}}=E$, and that $\dg_g\p{0,q\p{t}}=R$.
\end{enumerate}
\cfout
\end{athm}

\begin{aproof}
\argument{\lref{metric-data}; the fact that $f\p{0}=0$; the fact that for all
 $j\in\Nzero$ it holds that $\br{f^{\p{j}}}$ is \flatg{};
 the fact that for all $r\in\p{0,1}$ it holds that
 $\sup_{x\in\p{0,r}}\abs{f\p{x}}>0$;
 the fact that $\sup_{x\in\p{-1,1}}\abs{f\p{x}}\le\exp\p{-1}$;
 the fact that $\forall\,x\in\p{-1,1}\colon\p{x,0,0}\in Z$}{
 \lref{metric}\dott}
\argument{\lref{data}; the fact that for all $\p{x,y,z}\in\Omega$ it holds that $F_1\p{x,y,z}-F_2\p{x,y,z}=2x^2y-x^4$}{
 \lref{curves}\dott}
\argument{\lref{data}; the fact that $U=\p{F_1F_2}^2$}{
 that for all $x\in\p{0,1/2}$ it holds that
 \begin{equation}\llabel{circles}
 \set{\p{y,z}\in\p{-1,1}^2\colon\p{x,y,z}\in Z}
 ={\textstyle \bigcup_{i=0}^1\set{\p{y,z}\in\R^2\colon\p{y-ix^2}^2+z^2=x^4}}\dott
 \end{equation}}
\argument{\lref{circles}; \lref{curves}; the implicit function theorem}{
 \lref{sheets}\dott}
\argument{\lref{data}; the fact that for all $\p{x,y,z}\in Z$ it holds that
 $y^2+z^2\le4x^4$; the fact that $\p{-1,1}\times\set{0}^2\subseteq Z$}{
 \lref{directions}\dott}
In the following let $a\in\p{0,\infty}$ and let $q=\p{x,y,z}\in C^2\p{\br{0,a},\Omega}$
be a $g$-geodesic with $q\p{0}=0$ and $q'\p{0}=e$ \cfload.
\argument{\lref{data,metric-data}; the Euler--Lagrange equations;
 the fact that $\partial_y g=\partial_z g=0$}{
 that $z=0$ and $y'=-\p{f\circ x}x'$\dott}
\argument{\lref{data,metric-data}; the intermediate value theorem; the fact that $z=0$;
 the fact that $x'\p{0}=1$}{
 that there exists $b\in\p{0,a}$ with $\inf_{t\in\br{0,b}}x'\p{t}>0$ such that
 \begin{equation}\llabel{graphs}
 \p{q\p{\br{0,a}}\subseteq Z}\Rightarrow
 \p{\exists\,c\in\set{-1,0,1,2}\colon\forall\,t\in\p{0,b}\colon y\p{t}=c\p{x\p{t}}^2}\dott
 \end{equation}}
\argument{\lref{graphs}; the fact that $y'=-\p{f\circ x}x'$; the fact that
 $\forall\,c\in\R\colon\forall\,b\in\p{0,1}\colon
 \sup_{u\in\p{0,b}}\abs{2cu+f\p{u}}>0$}{
 \lref{geodesic}\dott}
\argument{\lref{metric}; \lref{directions}; the Tarski--Seidenberg theorem;
 \cref{th:pb-smooth-min}}{\lref{escape}\dott}
\end{aproof}

\section{Tracking a prescribed curve in the minimum set}

\label{pbt:section}

\subsection{Reduction of the linearized equation}

\begin{athm}{setting}{set:complex}
Assume \cref{set:formal}, assume $I=\set{1}$, let $L\in\mathfrak H$ satisfy $\overline L=L$,
let $\mathbb L=L\br{\mathrm i}$, let $D$ be the complex linear extension
of the derivation to $\mathbb L$, assume for all
$x,y\in L$ that $v\p{x+\mathrm i y}=\min\set{v\p{x},v\p{y}}$,
let $\mathfrak O=\set{x\in\mathbb L\colon v\p{x}\ge0}$,
and for every $d\in\N$ let
$\mathcal B_d=\set{A\in\mathbb L^{d\times d}\colon
 \exists\,\lambda\in\mathbb L\colon A-\lambda\mathbb I_d\in\mathfrak O^{d\times d}}$,
let $\mathcal T_d$ be the set of block lower triangular matrices in
$\mathbb L^{d\times d}$ with diagonal blocks in
$\bigcup_{j=1}^d\mathcal B_j$, and let
\begin{equation}\llabel{class}
 \mathcal A_d=\set{M\in\mathbb L^{d\times d}\colon
 \exists\,P\in\operatorname{GL}_d\p{\mathbb L}\colon
 P^{-1}\p{MP-DP}\in\mathcal T_d}\ifnocf.
\end{equation}
\cfload[.]
\end{athm}

\begin{athm}{lemma}{lem:split}
Assume \cref{set:complex} and let $d\in\N\cap\co{2,\infty}$,
$M\in\mathbb L^{d\times d}\backslash\mathcal A_d$ \cfload.
Then there exist $k\in\set{1,2,\dots,d-1}$, $P\in\operatorname{GL}_d\p{\mathbb L}$,
$A\in\mathbb L^{k\times k}$, $B\in\mathbb L^{\p{d-k}\times k}$,
$E\in\mathbb L^{\p{d-k}\times\p{d-k}}$ such that
\begin{equation}\llabel{split}
 P^{-1}\p{MP-DP}=\p*{\begin{matrix}A&0\\B&E\end{matrix}}\ifnocf.
\end{equation}
\cfout[.]
\end{athm}

\begin{aproof}
Throughout this proof let $X$ be an indeterminate, let
$\mathfrak D\colon\mathbb L\br{X}\to\mathbb L\br{X}$ be a derivation with
$\mathfrak D|_{\mathbb L}=D$ and $\mathfrak D X=r$,
let $\mathfrak A\colon\mathbb L\br{X}^d\to\mathbb L\br{X}^d$ satisfy for all
$u\in\mathbb L\br{X}^d$ that $\mathfrak A u=Mu-\mathfrak D u$,
let $e_0,e_1,\dots,e_{d-1}$ be the standard basis vectors of $\mathbb L^d$,
let $\mathfrak C\colon\mathbb L^d\to\mathbb L^{d\times d}$ satisfy for all
$y\in\mathbb L^d$ that $\mathfrak C\p{y}=\p{e_1,e_2,\dots,e_{d-1},y}$,
and let $\mathfrak P\colon\mathbb L^{d\times d}\times\operatorname{GL}_d\p{\mathbb L}
\to\mathbb L^{d\times d}$ satisfy for all $N\in\mathbb L^{d\times d}$,
$S\in\operatorname{GL}_d\p{\mathbb L}$ that $\mathfrak P\p{N,S}=S^{-1}\p{NS-DS}$ \cfload.
\argument{Leibniz's formula; the assumption that $\mathfrak D X=r$}{
 that for all $i,j\in\set{0,1,\dots,d-1}$, $w\in\mathbb L^d$ with $i\le j$
 it holds that
 \begin{equation}\llabel{triangular}
 \p{\mathfrak A^i\p{wX^j}}\p{0}=\mathbf1_{\set{j}}\p{i}j!\p{-r}^jw\dott
 \end{equation}}
\argument{\lref{triangular}; the fact that for all $j\in\set{0,1,\dots,d-1}$
 it holds that $j!\p{-r}^j\ne0$; Gaussian elimination}{
 that there exists $w\in\mathbb L\br{X}^d$ such that for all
 $j\in\set{0,1,\dots,d-1}$ it holds that $\p{\mathfrak A^jw}\p{0}=e_j$\dott}
\argument{the fact that $\det\p{w,\mathfrak Aw,\dots,\mathfrak A^{d-1}w}\p{0}=1$;
 the factor theorem for polynomials; the fact that $\forall\,j\in\N\colon D\p{r+j}=r$}{
 that there exist $u,a=\p{a_0,a_1,\dots,a_{d-1}}\in\mathbb L^d$ such that
 \begin{equation}\llabel{cyclic}
 \textstyle \det\p{u,\mathfrak Au,\dots,\mathfrak A^{d-1}u}\ne0
 \qquad\text{and}\qquad
 \mathfrak A^du=\sum_{j=0}^{d-1}a_j\mathfrak A^ju\dott
 \end{equation}}
In the following let $c=a_{d-1}/d$, let $\mathfrak B=\mathfrak A-c\mathbb I_d$,
and let $J=\p{u,\mathfrak Bu,\dots,\mathfrak B^{d-1}u}$ \cfload.
\argument{the product rule; the fact that for all $x\in\mathbb L^d$ it holds that
 $\mathfrak A\p{cx}=c\mathfrak A x-\p{Dc}x$}{
 that for all $j\in\set{1,2,\dots,d}$ it holds that
 \begin{equation}\llabel{center}
 \mathfrak B^ju-\mathfrak A^ju+jc\mathfrak A^{j-1}u
 \in\Span_{\mathbb L}\set{x\in\mathbb L^d\colon\exists\,i\in\Nzero\cap\co{0,j-1}\colon x=\mathfrak A^iu}\dott
 \end{equation}}
\argument{\lref{cyclic}; \lref{center}; the assumption that $M\notin\mathcal A_d$}{
 that there exists $y=\p{y_0,y_1,\dots,y_{d-1}}\in\mathbb L^d$ such that $J\in\operatorname{GL}_d\p{\mathbb L}$,
 $\mathfrak P\p{M,J}=c\mathbb I_d+\mathfrak C\p{y}$, $y_{d-1}=0$, and $v\p{y}<0$\dott}
In the following let $\gamma=\max_{0\le j<d,\ y_j\ne0}\frac{-v\p{y_j}}{d-j}$,
let $h=r^\gamma$, let $S=\diag\p{1,h,\dots,h^{d-1}}$, and let
$z=\p{\res\p{h^{d-j}y_j}}_{j=0}^{d-1}$ \cfload.
\argument{the fact that $\gamma\in\Lambda\cap\p{0,\infty}$;
 the fact that $S^{-1}DS=\diag\p{0,\gamma,\dots,\p{d-1}\gamma}$}{
 that $v\p{h\mathfrak P\p{\mathfrak C\p{y},S}}\ge0$,
 $\res\p{h\mathfrak P\p{\mathfrak C\p{y},S}}=\mathfrak C\p{z}$, $z_{d-1}=0$, and $z\ne0$\dott}
\argument{the Cayley--Hamilton theorem; the fact that $\tr\p{\mathfrak C\p{z}}=0$;
 the fact that $\p{\mathfrak C\p{z}}^de_0=z\ne0$}{
 that $\#\operatorname{spec}\p{\mathfrak C\p{z}}\ge2$\dott}
\argument{the primary decomposition theorem; the fact that $\res\mathfrak O=\mathbb C$;
 the fact that $\#\operatorname{spec}\p{\mathfrak C\p{z}}\ge2$}{
 that there exist $k\in\set{1,2,\dots,d-1}$, $R\in\operatorname{GL}_d\p{\mathbb C}$,
 $\mathsf{A}\in\mathbb C^{k\times k}$, $\mathsf{E}\in\mathbb C^{\p{d-k}\times\p{d-k}}$
 such that
 \begin{equation}\llabel{spectra}
 R^{-1}\mathfrak C\p{z}R=\diag\p{\mathsf{A},\mathsf{E}}
 \qquad\text{and}\qquad
 \operatorname{spec}\p{\mathsf{A}}\cap\operatorname{spec}\p{\mathsf{E}}=\varnothing\dott
 \end{equation}}
In the following let $U\in\mathbb L^{k\times k}$,
$V\in\mathbb L^{k\times\p{d-k}}$, $W\in\mathbb L^{\p{d-k}\times k}$,
$Z\in\mathbb L^{\p{d-k}\times\p{d-k}}$ satisfy
\begin{equation}\llabel{blocks}
 \p*{\begin{matrix}U&V\\W&Z\end{matrix}}
 =h\mathfrak P\p{\mathfrak C\p{y},SR},
\end{equation}
let $\mathcal W=\mathbb L^{k\times\p{d-k}}$,
let $\delta=\min\set{\gamma,v\p{U-\mathsf{A}},v\p{V},v\p{W},v\p{Z-\mathsf{E}}}$,
and let $\mathfrak L\colon\mathcal W\to\mathcal W$ and
$\mathfrak F\colon\mathcal W\to\mathcal W$ satisfy for all $Y\in\mathcal W$
that $\mathfrak L\p{Y}=\mathsf{A}Y-Y\mathsf{E}$ and
$\mathfrak F\p{Y}=hDY-V-\p{U-\mathsf{A}}Y+Y\p{Z-\mathsf{E}}+YWY$ \cfload.
\argument{\lref{spectra}; \lref{blocks}; Sylvester's theorem}{
 that $\mathfrak L$ is a linear isomorphism and that $\delta>0$\dott}
\argument{Cramer's rule; the fact that $\mathfrak L$ is a linear isomorphism;
 the fact that $\mathsf A\in\mathbb C^{k\times k}$;
 the fact that $\mathsf E\in\mathbb C^{\p{d-k}\times\p{d-k}}$}{
 that \llabel{gap}for all $Y\in\mathcal W$ it holds that $v\p{\mathfrak L^{-1}\p{Y}}\ge v\p{Y}$\dott}
\argument{\lref{gap}; the fact that $\delta>0$; the fact that $\forall\,x\in\mathbb L\colon v\p{Dx}\ge v\p{x}$}{
 that for all $Y,\widetilde Y\in\mathcal W$ with $\min\set{v\p{Y},v\p{\widetilde Y}}\ge0$ it holds that
 \begin{equation}\llabel{contraction}
 v\p{\mathfrak L^{-1}\mathfrak F\p{Y}}\ge\delta
 \qquad\text{and}\qquad
 v\p{\mathfrak L^{-1}\p{\mathfrak F\p{Y}-\mathfrak F\p{\widetilde Y}}}\ge v\p{Y-\widetilde Y}+\delta\dott
 \end{equation}}
\argument{\lref{contraction}; the assumption that $\overline L=L$;
 the assumption that $F$ is spherically complete;
 the fact that $\p{\mathcal W,\p{\p{Y,\widetilde Y}\mapsto\exp\p{-v\p{Y-\widetilde Y}}}}$
 is a complete metric space;
 the Banach fixed point theorem}{
 that there exists $Y\in\mathcal W$ such that $v\p{Y}\ge0$ and
 $hDY=UY+V-Y\p{WY+Z}$\dott}
In the following let
\begin{equation}\llabel{change}
 P=JSR\p*{\begin{matrix}\mathbb I_k&Y\\0&\mathbb I_{d-k}\end{matrix}}\ifnocf.
\end{equation}
\cfload[.]
\argument{\lref{change}; \lref{blocks}; the fact that $hDY=UY+V-Y\p{WY+Z}$;
 the product rule}{
 \lref{split}\dott}
\end{aproof}

\begin{athm}{lemma}{lem:reduction}
Assume \cref{set:complex} \cfload.
Then it holds for all $d\in\N$ that $\mathcal A_d=\mathbb L^{d\times d}$ \cfout.
\end{athm}

\begin{aproof}
Throughout this proof let
$J=\set{d\in\N\colon\forall\,m\in\set{1,2,\dots,d}\colon
\mathcal A_m=\mathbb L^{m\times m}}$ \cfload.
We claim that for all $d\in\N$ it holds that
\begin{equation}\llabel{target}
 d\in J\ifnocf.
\end{equation}
\cfload[.]
We now prove \lref{target} by induction on $d\in\N$.
For the base case $d=1$:
\argument{the fact that $\mathcal B_1=\mathbb L^{1\times1}$;
 the fact that $\mathcal B_1\subseteq\mathcal A_1$}{
 that
 \begin{equation}\llabel{base}
 1\in J\dott
 \end{equation}}
This proves \lref{target} in the base case $d=1$.
For the induction step:
In the following let $k\in\N$ and assume $k\in J$ \cfload.
\argument{\cref{lem:split}; the assumption that $k\in J$; the product rule;
 the fact that for all $i\in\set{1,2,\dots,k}$,
 $A\in\operatorname{GL}_i\p{\mathbb L}$,
 $B\in\operatorname{GL}_{k+1-i}\p{\mathbb L}$ it holds that
 $\p{\diag\p{A,B}}^{-1}=\diag\p{A^{-1},B^{-1}}$}{
 that for all $M\in\mathbb L^{\p{k+1}\times\p{k+1}}\backslash\mathcal A_{k+1}$
 there exists $P\in\operatorname{GL}_{k+1}\p{\mathbb L}$ such that
 $P^{-1}\p{MP-DP}\in\mathcal T_{k+1}$\dott}
\argument{the fact that $\mathcal A_{k+1}=\mathbb L^{\p{k+1}\times\p{k+1}}$;
 the assumption that $k\in J$}{
 that for all $j\in\N$ it holds that
 \begin{equation}\llabel{step}
 \p{j\in J}\Longrightarrow\p{j+1\in J}\dott
 \end{equation}}
\argument{\lref{base}; \lref{step}; the induction theorem for consecutive integer intervals}{
 \lref{target}\dott}
\end{aproof}

\subsection{An inverse with a finite loss of powers}

\begin{athm}{definition}{def:power-norm}
For every $\rho\in\p{0,\infty}$, $p\in\R$ we denote by $\mathfrak n_{\rho,p}\colon\bigcup_{d=1}^\infty C\p{\oc{0,\rho},\mathbb C^d}\to\br{0,\infty}$
the function which satisfies for all $d\in\N$, $u\in C\p{\oc{0,\rho},\mathbb C^d}$ that
$\mathfrak n_{\rho,p}\p{u}=\sup_{t\in\oc{0,\rho}}t^{-p}\abs{u\p{t}}$ \cfout.
\end{athm}

\begin{athm}{lemma}{lem:one-block}
Let $d\in\N$, $a\in\p{0,\infty}$, $\lambda\in C\p{\oc{0,a},\mathbb C}$,
$R\in C\p{\oc{0,a},\mathbb C^{d\times d}}$ satisfy
$\sup_{t\in\oc{0,a}}\opnorm{R\p{t}}<\infty$ and
\begin{equation}\llabel{dichotomy}
 \p{\sup_{t\in\oc{0,a}}\operatorname{Re}\lambda\p{t}<\infty}
 \lor\p{\liminf_{t\to0}\operatorname{Re}\lambda\p{t}=\infty},
\end{equation}
let $A=\lambda\mathbb I_d+R$, and for every $\rho\in\oc{0,a}$, $p\in\R$ let
$X_{\rho,p}=\set{u\in C\p{\oc{0,\rho},\mathbb C^d}\colon\wn_{\rho,p}\p{u}<\infty}$ \cfload.
Then there exists $\mu\in\p{0,\infty}$ such that for all $m\in\co{\mu,\infty}$
there exists $\delta\in\oc{0,a}$ such that for all $\rho\in\oc{0,\delta}$
there exists a linear $G\colon X_{\rho,m}\to C^1\p{\oc{0,\rho},\mathbb C^d}$
such that
\begin{enumerate}[label=(\roman*)]
\item\llabel{inverse} it holds for all $u\in X_{\rho,m}$, $t\in\oc{0,\rho}$ that
$t\p{Gu}'\p{t}-A\p{t}\p{Gu}\p{t}=u\p{t}$ and $\wn_{\rho,m}\p{Gu}\le\wn_{\rho,m}\p{u}$ and
\item\llabel{orders} it holds for all $p\in\co{m,\infty}$ that $G\p{X_{\rho,p}}\subseteq X_{\rho,p}$.
\end{enumerate}
\cfout
\end{athm}

\begin{aproof}
Let $S\in C^1\p{\oc{0,a}^2,\mathbb C^{d\times d}}$
satisfy for all $t,s\in\oc{0,a}$ that $S\p{s,s}=\mathbb I_d$ and
$t\partial_1 S\p{t,s}=A\p{t}S\p{t,s}$, let $B=\sup_{t\in\oc{0,a}}\opnorm{R\p{t}}$, and let
$\sigma=2\mathbf1_{\set{\infty}}\p{\liminf_{t\to0}\operatorname{Re}\lambda\p{t}}-1$ \cfload.
\argument{\lref{dichotomy}; the assumption that $B<\infty$}{
 that there exist $\mu\in\p{0,\infty}$, $\p{\eta_p}_{p\in\co{\mu,\infty}}
 \in\oc{0,a}^{\co{\mu,\infty}}$ such that for all $p\in\co{\mu,\infty}$, $t\in\oc{0,\eta_p}$
 it holds that $\sigma\p{\operatorname{Re}\lambda\p{t}-p}\ge1+B$\dott}
\argument{the product rule; the Cauchy--Schwarz inequality;
 the fact that for all $t,s\in\oc{0,a}$ it holds that
 $t\partial_1 S\p{t,s}=A\p{t}S\p{t,s}$; the fact that for all
 $p\in\co{\mu,\infty}$, $t\in\oc{0,\eta_p}$ it holds that
 $\sigma\p{\operatorname{Re}\lambda\p{t}-p}\ge1+B$; Gronwall's inequality}{
 that for all $p\in\co{\mu,\infty}$, $t,s\in\oc{0,\eta_p}$ with
 $\sigma\p{t-s}\le0$ it holds that
 \begin{equation}\llabel{growth}
 \opnorm{S\p{t,s}}\le\p{t/s}^{p+\sigma}\dott
 \end{equation}}
In the following let $m\in\co{\mu,\infty}$, $\rho\in\oc{0,\eta_m}$,
let $b=\p{1+\sigma}\rho/2$, and let $G\colon X_{\rho,m}\to C\p{\oc{0,\rho},\mathbb C^d}$ satisfy for all
$u\in X_{\rho,m}$, $t\in\oc{0,\rho}$ that
\begin{equation}\llabel{inverse-formula}
 \p{Gu}\p{t}={\textstyle \int_b^t S\p{t,s}u\p{s}\,s^{-1}\dd s}\ifnocf.
\end{equation}
\cfload[.]
\argument{\lref{growth}; \lref{inverse-formula}; the variation of constants formula;
 the fact that for all $t\in\oc{0,\rho}$ it holds that
 $\abs{\int_b^t\p{t/s}^\sigma s^{-1}\dd s}\le1$}{
 \lref{inverse}\dott}
In the following let $p\in\co{m,\infty}$, $u\in X_{\rho,p}$ and let
$r_0=\min\set{\eta_p,\rho}$ \cfload.
\argument{\lref{growth}; \lref{inverse-formula}; the fact that for all $t,s\in\oc{0,\rho}$ it holds that
 $S\p{t,r_0}S\p{r_0,s}=S\p{t,s}$}{
 that for all $t\in\oc{0,r_0}$ it holds that
 \begin{equation}\llabel{higher}
 t^{-p}\abs{\p{Gu}\p{t}}\le\wn_{\rho,p}\p{u}
 +\mathbf1_{\set{1}}\p{\sigma}\p{r_0}^{-p}\abs{\p{Gu}\p{r_0}}\dott
 \end{equation}}
\argument{\lref{higher}; the extreme value theorem}{\lref{orders}\dott}
\end{aproof}

\begin{athm}{lemma}{lem:triangular}
Let $k\in\N$, $j\in\Nzero$, $a,c\in\p{0,\infty}$,
$\p{n_i}_{i=1}^k\in\N^k$, let $d=\sum_{i=1}^k n_i$,
let $B=\p{B_{ih}}_{1\le i,h\le k}\in C\p{\oc{0,a},\mathbb C^{d\times d}}$
be block lower triangular with
$\forall\,i,h\in\set{1,2,\dots,k}\colon B_{ih}\in C\p{\oc{0,a},\mathbb C^{n_i\times n_h}}$
and $\sup_{t\in\oc{0,a}}t^j\opnorm{B\p{t}}\le c$,
for every $i\in\set{1,2,\dots,k}$ let $\lambda_i\in C\p{\oc{0,a},\mathbb C}$
satisfy
\begin{equation}\llabel{diagonal}
 \begin{gathered}
 \sup_{t\in\oc{0,a}}\opnorm{B_{ii}\p{t}-\lambda_i\p{t}\mathbb I_{n_i}}<\infty\\
 \text{and}\qquad
 \br*{\p*{\sup_{t\in\oc{0,a}}\operatorname{Re}\lambda_i\p{t}<\infty}
 \lor\p*{\liminf_{t\searrow0}\operatorname{Re}\lambda_i\p{t}=\infty}},
 \end{gathered}
\end{equation}
and for every $\rho\in\oc{0,a}$, $p\in\R$, $l\in\N$ let
$X_{\rho,p,l}=\set{u\in C\p{\oc{0,\rho},\mathbb C^l}\colon\wn_{\rho,p}\p{u}<\infty}$ \cfload.
Then there exist $\alpha,\beta\in\p{0,\infty}$ such that for all $m\in\co{\alpha,\infty}$
there exists $\delta\in\oc{0,a}$ such that for all $\rho\in\oc{0,\delta}$
there exists a linear $G\colon X_{\rho,m+\p{k-1}j,d}\to C^1\p{\oc{0,\rho},\mathbb C^d}$
such that for all $p\in\co{m,\infty}$, $u\in X_{\rho,p+\p{k-1}j,d}$,
$t\in\oc{0,\rho}$ it holds that
\begin{equation}\llabel{right}
 t\p{Gu}'\p{t}-B\p{t}\p{Gu}\p{t}=u\p{t},\qquad
 \wn_{\rho,m}\p{Gu}\le\beta\wn_{\rho,m+\p{k-1}j}\p{u},\qquad\text{and}\qquad
 \wn_{\rho,p}\p{Gu}<\infty\ifnocf.
\end{equation}
\cfout[.]
\end{athm}

\begin{aproof}
Throughout this proof let $\beta=k\p{1+kc}^k$,
let $H=\diag\p{B_{11},B_{22},\dots,B_{kk}}$, let $T=B-H$,
and for every $p\in\R$, $i\in\set{1,2,\dots,k}$ let
$\nu_{p,i}=p+\p{k-i}j$ \cfload.
\argument{\lref{diagonal}; \cref{lem:one-block}; the assumption that $k\in\N$}{
 that there exists $\alpha\in\p{0,\infty}$ such that for all $m\in\co{\alpha,\infty}$
 there exists $\delta\in\oc{0,\min\set{a,1}}$ such that for all $\rho\in\oc{0,\delta}$,
 $i\in\set{1,2,\dots,k}$ there exists a linear
 $\mathscr J_i\colon X_{\rho,\nu_{m,i},n_i}\to C^1\p{\oc{0,\rho},\mathbb C^{n_i}}$
 such that for all $p\in\co{m,\infty}$, $u\in X_{\rho,\nu_{p,i},n_i}$,
 $t\in\oc{0,\rho}$ it holds that
 \begin{equation}\llabel{block}
 t\p{\mathscr J_i u}'\p{t}-B_{ii}\p{t}\p{\mathscr J_i u}\p{t}=u\p{t},\quad
 \wn_{\rho,\nu_{m,i}}\p{\mathscr J_i u}\le\wn_{\rho,\nu_{m,i}}\p{u},
 \quad\text{and}\quad \wn_{\rho,\nu_{p,i}}\p{\mathscr J_i u}<\infty\dott
 \end{equation}}
In the following let $m\in\co{\alpha,\infty}$, $\rho\in\oc{0,\delta}$,
let $J=\diag\p{\mathscr J_1,\mathscr J_2,\dots,\mathscr J_k}$, and for every $p\in\co{m,\infty}$
let $W_p=\prod_{i=1}^k X_{\rho,\nu_{p,i},n_i}$ and let
$N_p\colon W_p\to\co{0,\infty}$ satisfy for all $w=\p{w_1,w_2,\dots,w_k}\in W_p$
that $N_p\p{w}=\max_{1\le i\le k}\wn_{\rho,\nu_{p,i}}\p{w_i}$ \cfload.
\argument{\lref{block}; the assumption that $\sup_{t\in\oc{0,a}}t^j\opnorm{B\p{t}}\le c$;
 the fact that for all $h,i\in\set{1,2,\dots,k}$, $p\in\co{m,\infty}$ with $h<i$ it holds that
 $\nu_{p,h}\ge\nu_{p,i}+j$}{
 that for all $p\in\co{m,\infty}$, $w\in W_p$ it holds that
 \begin{equation}\llabel{bound}
 Tw,Jw\in W_p,\qquad
 N_m\p{Tw}\le kcN_m\p{w},\qquad\text{and}\qquad N_m\p{Jw}\le N_m\p{w}\dott
 \end{equation}}
\argument{the fact that $T$ is strictly block lower triangular;
 the fact that $J$ is block diagonal; the geometric sum formula}{
 that $\p{JT}^k=0$ and
 $\p{\id_{W_m}-JT}^{-1}=\sum_{i=0}^{k-1}\p{JT}^i$\dott}
In the following let $G=\p{\p{\id_{W_m}-JT}^{-1}J}|_{X_{\rho,m+\p{k-1}j,d}}$ \cfload.
\argument{\lref{bound}; the fact that
 $\p{\id_{W_m}-JT}^{-1}=\sum_{i=0}^{k-1}\p{JT}^i$;
 the fact that for all $p\in\co{m,\infty}$ it holds that
 $X_{\rho,p+\p{k-1}j,d}\subseteq W_p\subseteq X_{\rho,p,d}$}{
 that for all $p\in\co{m,\infty}$, $u\in X_{\rho,p+\p{k-1}j,d}$ it holds that
 \begin{equation}\llabel{sum}
 Gu=J\p{u+TGu},\qquad Gu\in W_p,\qquad\text{and}\qquad
 N_m\p{Gu}\le\p{1+kc}^k N_m\p{u}\dott
 \end{equation}}
\argument{\lref{block}; \lref{sum}; the fact that $B=H+T$;
 the fact that for all $w\in W_m$ it holds that $\wn_{\rho,m}\p{w}\le kN_m\p{w}$;
 the fact that $\rho\le1$}{\lref{right}\dott}
\end{aproof}

\begin{athm}{setting}{set:correction}
Assume \cref{set:complex}, let $\iota\in\mathfrak R_L$ be a \loss{(L,D)}, and let
$\widehat\iota\colon\mathbb L\to\mathcal G\br{\mathrm i}$ satisfy for all
$x,y\in L$ that $\widehat\iota\p{x+\mathrm i y}=\iota\p{x}+\mathrm i\iota\p{y}$ \cfload.
\end{athm}

\begin{athm}{lemma}{lem:inverse}
Assume \cref{set:correction}, let $d\in\N$, $a\in\p{0,\infty}$,
$M\in L^{d\times d}$, $A\in C\p{\oc{0,a},\R^{d\times d}}$,
assume that $\br{A}-\iota\p{M}$ is \flatg{}, and for every $\rho\in\oc{0,a}$,
$p\in\R$, $\mathbb K\in\set{\R,\mathbb C}$ let
$X_{\rho,p}^{\mathbb K}=\set{u\in C\p{\oc{0,\rho},\mathbb K^d}\colon
 \wn_{\rho,p}\p{u}<\infty}$ \cfload.
Then there exist $\ell\in\Nzero$, $\sigma\in\p{0,\infty}$ such that for all
$m\in\co{\sigma,\infty}$ there exist $\delta\in\oc{0,a}$, $c\in\p{0,\infty}$
such that for all $\rho\in\oc{0,\delta}$ there exists a linear
$G\colon X_{\rho,m+\ell}^\R\to C^1\p{\oc{0,\rho},\R^d}$ such that for all
$p\in\co{m,\infty}$, $u\in X_{\rho,p+\ell}^\R$, $t\in\oc{0,\rho}$ it holds that
\begin{equation}\llabel{inverse}
 t\p{Gu}'\p{t}-A\p{t}\p{Gu}\p{t}=u\p{t},\qquad
 \wn_{\rho,m}\p{Gu}\le c\wn_{\rho,m+\ell}\p{u},\qquad\text{and}\qquad
 \wn_{\rho,p}\p{Gu}<\infty\ifnocf.
\end{equation}
\cfout[.]
\end{athm}

\begin{aproof}
\argument{\cref{lem:reduction}; the assumption that $M\in L^{d\times d}$}{
 that there exists $P\in\operatorname{GL}_d\p{\mathbb L}$ such that
 $P^{-1}\p{MP-DP}\in\mathcal T_d$\dott}
In the following let $N=P^{-1}\p{MP-DP}$ \cfload.
\argument{the fact that $N\in\mathcal T_d$; \itref{lem:types}{term};
 the fact that $\widehat\iota\p{P^{-1}}=\p{\widehat\iota\p{P}}^{-1}$;
 the assumption that $\iota$ is a \loss{(L,D)}}{
 that there exist $b\in\oc{0,\min\set{a,1}}$, $\alpha\in\p{0,\infty}$, $j\in\Nzero$,
 $k\in\N$, $\p{n_i}_{i=1}^k\in\N^k$,
 $S\in C^1\p{\oc{0,b},\operatorname{GL}_d\p{\mathbb C}}$,
 a block lower triangular $B=\p{B_{ih}}_{1\le i,h\le k}\in C\p{\oc{0,b},\mathbb C^{d\times d}}$,
 and $\p{\lambda_i}_{i=1}^k\in C\p{\oc{0,b},\mathbb C}^k$ with
 $\br{S}=\widehat\iota\p{P}$, $\br{B}=\widehat\iota\p{N}$,
 $\sum_{i=1}^k n_i=d$, and
 $\forall\,i,h\in\set{1,2,\dots,k}\colon B_{ih}\in C\p{\oc{0,b},\mathbb C^{n_i\times n_h}}$
 such that for all $t\in\oc{0,b}$, $i\in\set{1,2,\dots,k}$ it holds that
 \begin{equation}\llabel{cost}
 \opnorm{B_{ii}\p{t}-\lambda_i\p{t}\mathbb I_{n_i}}+
 t^j\p{\opnorm{S\p{t}}+\opnorm{\p{S\p{t}}^{-1}}+\opnorm{B\p{t}}}\le\alpha
 \end{equation}
 \begin{equation}\llabel{real}
 \text{and}\qquad
 \p{\sup_{s\in\oc{0,b}}\operatorname{Re}\lambda_i\p{s}<\infty}
 \lor\p{\liminf_{s\to0}\operatorname{Re}\lambda_i\p{s}=\infty}\dott
 \end{equation}}
In the following let $\ell=\p{k+1}j$, let
$\widetilde A\colon\oc{0,b}\to\mathbb C^{d\times d}$ satisfy for all $t\in\oc{0,b}$
that $\widetilde A\p{t}=\p{tS'\p{t}+S\p{t}B\p{t}}\p{S\p{t}}^{-1}$,
and let $\Delta=A|_{\oc{0,b}}-\widetilde A$ \cfload.
\argument{\lref{cost}; the assumption that $\br{A}-\iota\p{M}$ is \flatg{};
 the assumption that $\iota$ is a \loss{(L,D)};
 the fact that $DP+PN=MP$}{
 that $\br{\Delta}$ is \flatg{}\dott}
\argument{\lref{cost}; \lref{real}; \cref{lem:triangular}}{
 that there exist $\sigma,\beta\in\p{0,\infty}$ such that for all
 $m\in\co{\sigma,\infty}$ there exists $\eta\in\oc{0,b}$ such that for all
 $\rho\in\oc{0,\eta}$ there exists a linear
 $J\colon X_{\rho,m+kj}^{\mathbb C}\to C^1\p{\oc{0,\rho},\mathbb C^d}$
 such that for all $p\in\co{m,\infty}$, $u\in X_{\rho,p+kj}^{\mathbb C}$,
 $t\in\oc{0,\rho}$ it holds that
 \begin{equation}\llabel{block}
 t\p{Ju}'\p{t}-B\p{t}\p{Ju}\p{t}=u\p{t},\qquad
 \wn_{\rho,m+j}\p{Ju}\le\beta\wn_{\rho,m+kj}\p{u},\qquad\text{and}\qquad
 \wn_{\rho,p+j}\p{Ju}<\infty\dott
 \end{equation}}
In the following let $m\in\co{\sigma,\infty}$ and let $c=2\alpha^2\beta$ \cfload.
\argument{the fact that $\br{\Delta}$ is \flatg{}; the fact that $\ell\in\Nzero$}{
 that there exists $\delta\in\oc{0,\eta}$ such that
 $\sup_{t\in\oc{0,\delta}}ct^{-\ell}\opnorm{\Delta\p{t}}\le1$\dott}
In the following let $\rho\in\oc{0,\delta}$ and let
$H\colon X_{\rho,m+\ell}^{\mathbb C}\to C^1\p{\oc{0,\rho},\mathbb C^d}$
satisfy for all $u\in X_{\rho,m+\ell}^{\mathbb C}$ that $Hu=SJ\p{S^{-1}u}$ \cfload.
\argument{\lref{block}; \lref{cost}; the product rule; the fact that $\ell=\p{k+1}j$}{
 that for all $p\in\co{m,\infty}$, $u\in X_{\rho,p+\ell}^{\mathbb C}$, $t\in\oc{0,\rho}$
 it holds that
 \begin{equation}\llabel{right}
 t\p{Hu}'\p{t}-\widetilde A\p{t}\p{Hu}\p{t}=u\p{t},\qquad
 \wn_{\rho,m}\p{Hu}\le c\wn_{\rho,m+\ell}\p{u}/2,\qquad\text{and}\qquad
 \wn_{\rho,p}\p{Hu}<\infty\dott
 \end{equation}}
\argument{\lref{right}; the fact that $\br{\Delta}$ is \flatg{};
 the fact that $\sup_{t\in\oc{0,\delta}}ct^{-\ell}\opnorm{\Delta\p{t}}\le1$}{
 that for all $z\in X_{\rho,m}^{\mathbb C}$, $p\in\co{m,\infty}$ it holds that
 \begin{equation}\llabel{perturbation}
 \Delta z\in X_{\rho,p+\ell}^{\mathbb C}
 \qquad\text{and}\qquad \wn_{\rho,m}\p{H\p{\Delta z}}\le\wn_{\rho,m}\p{z}/2\dott
 \end{equation}}
\argument{\lref{perturbation}; \lref{right}; the Neumann series theorem;
 the fact that $\p{X_{\rho,m}^{\mathbb C},\wn_{\rho,m}}$ is a Banach space}{
 that there exists a linear
 $\mathscr J\colon X_{\rho,m+\ell}^{\mathbb C}\to X_{\rho,m}^{\mathbb C}$
 such that for all $u\in X_{\rho,m+\ell}^{\mathbb C}$ it holds that
 \begin{equation}\llabel{perturbed}
 \mathscr Ju=H\p{u+\Delta \mathscr Ju}\qquad\text{and}\qquad
 \wn_{\rho,m}\p{\mathscr Ju}\le c\wn_{\rho,m+\ell}\p{u}\dott
 \end{equation}}
In the following let $G\colon X_{\rho,m+\ell}^\R\to C^1\p{\oc{0,\rho},\R^d}$
satisfy for all $u\in X_{\rho,m+\ell}^\R$ that $Gu=\operatorname{Re}\p{\mathscr Ju}$ \cfload.
\argument{\lref{perturbed}; \lref{perturbation}; \lref{right};
 the fact that $\widetilde A+\Delta=A|_{\oc{0,b}}$;
 the assumption that $A\in C\p{\oc{0,a},\R^{d\times d}}$}{\lref{inverse}\dott}
\end{aproof}

\begin{athm}{lemma}{pbt:flat}
Assume \cref{set:correction}, let $d\in\N$, $a,s,c\in\p{0,\infty}$,
$J\in\R$, $M\in L^{d\times d}$, $b\in C^1\p{\oc{0,a},\R^d}$, let
$Q=\set{\p{t,y}\in\oc{0,a}\times\R^d\colon\abs{y-b\p{t}}\le t^s}$,
let $O\subseteq\p{0,\infty}\times\R^d$ be open with $Q\subseteq O$,
let $f\in C\p{O,\R^d}$ satisfy $f_y\in C\p{O,\R^{d\times d}}$,
$f_{yy}\in C\p{O,\R^{d\times d\times d}}$, and
$\sup_{\p{t,y}\in Q}t^J\opnorm{f_{yy}\p{t,y}}\le c$,
let $A\colon\oc{0,a}\to\R^{d\times d}$ and $e\colon\oc{0,a}\to\R^d$ satisfy
for all $t\in\oc{0,a}$ that $A\p{t}=f_y\p{t,b\p{t}}$ and $e\p{t}=f\p{t,b\p{t}}-tb'\p{t}$,
and assume that $\br{e}$ and $\br{A}-\iota\p{M}$ are \flatg{} \cfload.
Then there exist $\rho\in\oc{0,a}$, $y\in C^1\p{\oc{0,\rho},\R^d}$ such that
$\br{y}-\br{b}$ is \flatg{} and that $\forall\,t\in\oc{0,\rho}\colon ty'\p{t}=f\p{t,y\p{t}}$ \cfout.
\end{athm}

\begin{aproof}
Throughout this proof let $R\colon\set{\p{t,z}\in\oc{0,a}\times\R^d\colon\abs z\le t^s}\to\R^d$
satisfy for all $t\in\oc{0,a}$, $z\in\R^d$ with $\abs z\le t^s$ that
$R\p{t,z}=f\p{t,b\p{t}+z}-f\p{t,b\p{t}}-A\p{t}z$ and for every
$\rho\in\oc{0,a}$, $p\in\R$ let
$X_{\rho,p}=\set{u\in C\p{\oc{0,\rho},\R^d}\colon\wn_{\rho,p}\p{u}<\infty}$ \cfload.
\argument{the assumption that $\sup_{\p{t,y}\in Q}t^J\opnorm{f_{yy}\p{t,y}}\le c$;
 the mean value theorem}{
 that for all $t\in\oc{0,a}$, $z,w\in\R^d$ with $\max\set{\abs z,\abs w}\le t^s$
 it holds that
 \begin{equation}\llabel{quadratic}
 \abs{R\p{t,z}-R\p{t,w}}\le ct^{-J}\p{\abs z+\abs w}\abs{z-w}\dott
 \end{equation}}
\argument{\cref{lem:inverse}; the assumption that $\br{A}-\iota\p{M}$ is \flatg{}}{
 that there exist $\ell\in\Nzero$, $m\in\p{\max\set{s,J+\ell},\infty}$,
 $\delta\in\oc{0,\min\set{a,1}}$, $\beta\in\p{0,\infty}$ such that for all
 $\rho\in\oc{0,\delta}$ there exists a linear $G\colon X_{\rho,m+\ell}\to C^1\p{\oc{0,\rho},\R^d}$
 such that for all $p\in\co{m,\infty}$, $u\in X_{\rho,p+\ell}$, $t\in\oc{0,\rho}$
 it holds that
 \begin{equation}\llabel{inverse}
 t\p{Gu}'\p{t}-A\p{t}\p{Gu}\p{t}=u\p{t},\qquad
 \wn_{\rho,m}\p{Gu}\le \beta\wn_{\rho,m+\ell}\p{u},
 \qquad\text{and}\qquad \wn_{\rho,p}\p{Gu}<\infty\dott
 \end{equation}}
\argument{the assumption that $\br{e}$ is \flatg{}; the fact that $m>J+\ell$}{
 that there exists $\rho\in\oc{0,\delta}$ such that
 $\beta\wn_{\rho,m+\ell}\p{e|_{\oc{0,\rho}}}+2c\beta\rho^{m-J-\ell}\le1/2$\dott}
In the following let $B=\set{z\in C\p{\oc{0,\rho},\R^d}\colon\wn_{\rho,m}\p{z}\le1}$, let
$\widehat e=e|_{\oc{0,\rho}}$, and for every $z\in B$ let
$\mathscr R_z\colon\oc{0,\rho}\to\R^d$ satisfy for all $t\in\oc{0,\rho}$
that $\mathscr R_z\p{t}=R\p{t,z\p{t}}$ \cfload.
\argument{\lref{quadratic}; \lref{inverse}; the fact that $\mathscr R_0=0$;
 the fact that $m>s$; the fact that
 $\beta\wn_{\rho,m+\ell}\p{e|_{\oc{0,\rho}}}+2c\beta\rho^{m-J-\ell}\le1/2$}{
 that for all $z,w\in B$ it holds that $G\p{\widehat e+\mathscr R_z}\in B$ and
 \begin{equation}\llabel{contraction}
 \wn_{\rho,m}\p{G\p{\mathscr R_z-\mathscr R_w}}\le\wn_{\rho,m}\p{z-w}/2\dott
 \end{equation}}
\argument{\lref{contraction}; the Banach fixed point theorem;
 the fact that $B$ is closed in $\p{X_{\rho,m},\wn_{\rho,m}}$;
 the fact that $\p{X_{\rho,m},\wn_{\rho,m}}$ is a Banach space}{
 that there exists $z\in B$ such that $z=G\p{\widehat e+\mathscr R_z}$\dott}
\argument{\lref{quadratic}; \lref{inverse}; the fact that $z=G\p{\widehat e+\mathscr R_z}$;
 the assumption that $\br{e}$ is \flatg{}}{
 that for all $p\in\co{m,\infty}$ it holds that
 \begin{equation}\llabel{gain}
 \p{\wn_{\rho,p}\p{z}<\infty}\Rightarrow\p{\wn_{\rho,2p-J-\ell}\p{z}<\infty}\dott
 \end{equation}}
\argument{\lref{gain}; the well-ordering theorem for $\Nzero$;
 the fact that $\wn_{\rho,m}\p{z}\le1$;
 the fact that $\liminf_{k\to\infty}\p{J+\ell+2^k\p{m-J-\ell}}=\infty$}{
 that $\set{k\in\Nzero\colon\wn_{\rho,J+\ell+2^k\p{m-J-\ell}}\p{z}=\infty}
 =\varnothing$ and that $\br{z}$ is \flatg{}\dott}
In the following let $y=b|_{\oc{0,\rho}}+z$ \cfload.
\argument{\lref{inverse}; the fact that $z=G\p{\widehat e+\mathscr R_z}$;
 the fact that $\br{z}$ is \flatg{}; the fact that $z\in B$}{
 that $\br{y}-\br{b}$ is \flatg{} and that for all $t\in\oc{0,\rho}$ it holds that
 $ty'\p{t}=f\p{t,y\p{t}}$\dott}
\end{aproof}

\subsection{Exact differentiation of realized germs}

\begin{athm}{lemma}{pbt:exact}
Assume \cref{set:formal}, assume $I=\set{1}$, and let $E\in\mathfrak H$ satisfy $\rankT\p{E/K}<\infty$ \cfload.
Then $\mathfrak J_E\ne\varnothing$ \cfout.
\end{athm}

\begin{aproof}
\argument{\cref{pbv:lem-closure-cofinal}; \cref{pbv:prop-closure-jets};
 \cref{lem:valuation-closure}; the fact that $DE\subseteq E$}{
 that there exist $L\in\mathfrak H$, $\iota\in\mathfrak R_L$
 with $E\subseteq L$ and $\overline L=L$ such that $\iota$ is a \loss{(L,D)}\dott}
\argument{the basis extension theorem for definable closure;
 the fact that $K=\dcl_T\p{\R,r}$; the assumption that $\rankT\p{E/K}<\infty$}{
 that there exist $d\in\N$, $u\in E^d$ such that
 $u_1=r$, $E=\dcl_T\p{\R,u}$, and $\rankT\p{u/\R}=d$\dott}
\argument{the fact that $DE\subseteq E$; the $C^2$ cell decomposition theorem;
 the fact that $\rankT\p{u/\R}=d$}{
 that there exist an open \sdef{} $O\subseteq\R^d$ and an \sdef{}
 $f\in C^2\p{O,\R^d}$ such that $u\in O\p{F}$, $Du=f\p{u}$, and
 $\forall\,x\in O\colon f_1\p{x}=x_1$\dott}
In the following let $M=f'\p{u}$ \cfload.
\argument{\cref{lem:types.test}; the fact that $u\in O\p{F}$;
 the fact that $\iota$ is a \loss{(L,D)}}{
 that there exist $\xi\in\p{0,\infty}$, $b\in C^1\p{\p{0,\xi},O}$ such that
 $\br{b}=\iota\p{u}$ and $b_1=\id_{\p{0,\xi}}$\dott}
\argument{\cref{lem:types.test}; the fact that $Du=f\p{u}$;
 the fact that $\iota$ is a \loss{(L,D)}}{
 that $\br{f\circ b}-\partial\br{b}$ is \flatg{} and that $\br{f'\circ b}=\iota\p{M}$\dott}
\argument{the fact that $f''$ is continuous; the fact that
 $\forall\,x\in F_{>0}\colon\exists\,k\in\N\colon r^k<x$;
 \cref{lem:types.test}}{
 that there exist $J,s\in\N$, $a\in\p{0,\xi}$ such that for all
 $t\in\oc{0,a}$, $x\in\R^d$ with $\abs{x-b\p{t}}\le t^s$ it holds that
 $x\in O$ and $\opnorm{f''\p{x}}\le t^{-J}$\dott}
In the following let $\widetilde f\colon\p{0,\infty}\times O\to\R^d$ satisfy
for all $t\in\p{0,\infty}$, $x\in O$ that $\widetilde f\p{t,x}=f\p{x}$ \cfload.
\argument{\cref{pbt:flat}; the fact that $\br{f'\circ b}=\iota\p{M}$;
 the fact that for all $t\in\p{0,\infty}$ it holds that
 $\widetilde f\p{t,\cdot}=f$, $\widetilde f_y\p{t,\cdot}=f'$, and $\widetilde f_{yy}\p{t,\cdot}=f''$;
 the fact that $\br{f\circ b}-\partial\br{b}$ is \flatg{};
 the fact that for all $t\in\oc{0,a}$, $x\in\R^d$ with $\abs{x-b\p{t}}\le t^s$
 it holds that $x\in O$ and $\opnorm{f''\p{x}}\le t^{-J}$}{
 that there exists $y\in\mathcal G^d$ such that $\partial y=f\circ y$
 and that $y-\br{b}$ is \flatg{}\dott}
\argument{the fact that $\partial y_1=y_1$; the fact that $\br{b_1}=t$;
 the fact that $y_1-\br{b_1}$ is \flatg{}; the quotient rule;
 the mean value theorem}{
 that $y_1=t$\dott}
\argument{\cref{lem:interior}; the fact that $\rankT\p{u/\R}=d$;
 the fact that $v\p{F\backslash\set{0}}=\Lambda$; \cref{lem:types.test}}{
 that for all \sdef{} $A\subseteq\R^d$ with $u\in A\p{F}$ there exist
 $k\in\N$, $\delta\in\p{0,\xi}$ such that for all $t\in\p{0,\delta}$
 it holds that
 \begin{equation}\llabel{interior}
 \set{x\in\R^d\colon\abs{x-b\p{t}}<t^k}\subseteq A\dott
 \end{equation}}
\argument{\lref{interior}; the fact that $y-\br{b}$ is \flatg{};
 the fact that $\forall\,A\in\mathcal S_d\colon\R^d\backslash A\in\mathcal S_d$}{
 that for all $A\in\mathcal S_d$ it holds that
 $\p{u\in A\p{F}}\Longleftrightarrow\p{\mathbf1_A\circ y=1}$\dott}
\argument{the fact that $E=\dcl_T\p{\R,u}$; the fact that $y_1=t$;
 the fact that $\forall\,A\in\mathcal S_d\colon
 \p{\p{u\in A\p{F}}\Leftrightarrow\p{\mathbf1_A\circ y=1}}$}{
 that there exists $\jmath\in\mathfrak R_E$
 such that for all \sdef{} $\phi\colon\R^d\to\R$ it holds that
 $\jmath\p{\phi\p{u}}=\phi\circ y$\dott}
\argument{\itref{lem:generators}{commute}; \itref{lem:types}{base};
 the fact that $E=\dcl_T\p{K,u}$; the fact that $\jmath|_K\in\mathfrak R_K$;
 the fact that $\partial y=f\circ y=\jmath\p{Du}$}{
 that $\jmath\in\mathfrak J_E$\dott}
\end{aproof}

\begin{athm}{lemma}{lem:analytic-realization}
Assume \cref{set:formal}, assume $I=\set{1}$ and $\mathcal S=\R_{\mathrm{an}}$,
and let $E\in\mathfrak H$, $\jmath\in\mathfrak J_E$
satisfy $\rankT\p{E/K}<\infty$ \cfload.
Then it holds for all $x\in E$ that $\jmath\p{x}$ is an analytic germ \cfout.
\end{athm}

\begin{aproof}
Throughout this proof let $x\in E$ \cfload.
\argument{the basis extension theorem for definable closure;
 the fact that $DE\subseteq E$; \cite[Fact~3.1(1)]{vdm}}{
 that there exist $d\in\N$, $u\in E^d$, an open \sdef{} $O\subseteq\R^d$,
 an analytic \sdef{} $f\colon O\to\R^d$, and an analytic \sdef{} $\phi\colon O\to\R$
 such that $u\in O\p{F}$, $Du=f\p{u}$, $x=\phi\p{u}$, and $\rankT\p{u/\R}=d$\dott}
\argument{\cref{lem:types.test}; the fact that $\jmath$ is a
 \drealize{} of $\p{E,D}$; the fact that $Du=f\p{u}$}{
 that there exist $a\in\p{0,\infty}$, $y\in C^1\p{\p{0,a},O}$ such that
 $\br{y}=\jmath\p{u}$, $\jmath\p{x}=\br{\phi\circ y}$, and
 $\forall\,t\in\p{0,a}\colon y'\p{t}=f\p{y\p{t}}/t$\dott}
\argument{the analytic existence theorem for ordinary \DEs;
 the fact that $f$ and $\phi$ are analytic;
 the fact that for all $t\in\p{0,a}$ it holds that $ty'\p{t}=f\p{y\p{t}}$}{
 that $y$ is analytic and that $\jmath\p{x}$ is an analytic germ\dott}
\end{aproof}

\subsection{Quadratic support and tracking on compact intervals}

\begin{athm}{definition}{def:guide}
Let $n\in\N$, let $\Omega\subseteq\R^n$ be open, let $Z\subseteq\Omega$,
let $o\in Z$, $e\in\R^n$, $g\in C^1\p{\Omega,\Sym\p{n}}$, $S\in\p{0,\infty}$,
$c\in C^4\p{\p{0,S},\Omega}$, and let
$k=\p{g\circ c}\Cov^g_{\dot c}\dot c$ \cfload.
Then we say that $c$ is a supported guide for $\p{Z,o,e,g}$ if and only if
\begin{enumerate}[label=(\roman*)]
\item\llabel{curve} it holds that $c$ is an embedding and that $c\p{\p{0,S}}\subseteq Z$,
\item\llabel{tangent} it holds that
$\limsup_{s\to0}\p{\abs{c\p{s}-o}+\abs{c'\p{s}-e}}=0$,
\item\llabel{speed} it holds for all $s\in\p{0,S}$ that $\ip{c'\p{s},g\p{c\p{s}}c'\p{s}}=1$, and
\item\llabel{quadratic} for all $a\in\p{0,S}$, $b\in\p{a,S}$ there exist
$\beta,\delta\in\p{0,\infty}$
such that for all $s\in\br{a,b}$, $x\in Z$ with $\abs{x-c\p{s}}<\delta$
it holds that
$\ip{k\p{s},x-c\p{s}}\ge-\beta\abs{x-c\p{s}}^2$.
\end{enumerate}
\cfout
\end{athm}

\begin{athm}{definition}{def:tracking}
Let $n\in\N$, let $\Omega\subseteq\R^n$ be open, let
$g\in C^2\p{\Omega,\Sym\p{n}}$, $U\in\Cloc\p{\Omega,\R}$, $S\in\p{0,\infty}$,
$c\in C^1\p{\p{0,S},\Omega}$, $a\in\p{0,S}$, $b\in\p{a,S}$, and for every
$E\in\p{0,\infty}$ let $\sigma_E=\p{2E}^{-1/2}$ and let $T_E=\p{b-a}\sigma_E$ \cfload.
Then we say that $c$ is tracked by $\p{g,U}$ on $\br{a,b}$ if and only if
there exist $\delta\in\p{0,\infty}$ and $q_E\in C^2\p{\br{0,T_E},\Omega}$,
$E\in\p{0,\delta}$, with
\begin{equation}\llabel{limit}
 \limsup_{E\to0}\sup_{\tau\in\br{0,b-a}}
 \p{\abs{q_E\p{\sigma_E\tau}-c\p{a+\tau}}
    +\abs{\sigma_E q_E'\p{\sigma_E\tau}-c'\p{a+\tau}}}=0
\end{equation}
such that for all $E\in\p{0,\delta}$ it holds that $q_E$ is a \orbit{}
for $\p{g,U}$, that $q_E\p{0}=c\p{a}$, and that
$q_E'\p{0}=\p{2E}^{1/2}c'\p{a}$ \cfout.
\end{athm}

\begin{athm}{lemma}{lem:exact-guide}
Assume \cref{set:propagation} and assume $\varepsilon=0$ \cfload.
Then there exists $S\in\mathcal I$ such that
\begin{enumerate}[label=(\roman*)]
\item\llabel{support} it holds that $\gamma|_{\p{0,S}}$ is a \guide{}
for $\p{Z,0,e_1,g}$ and
\item\llabel{tracking} it holds for all $u\in\p{0,S}$, $\upsilon\in\p{u,S}$
that $\gamma$ is \tracked{} by $\p{\widetilde g,U}$ on $\br{u,\upsilon}$.
\end{enumerate}
\cfout
\end{athm}

\begin{aproof}
\argument{\cref{lem:tube.limit,lem:tube.difference}; \itref{lem:tube}{neighbor};
 the assumption that $\varepsilon=0$; the chain rule;
 the fact that $\gamma_1=\rho$; the extreme value theorem}{
 that there exists $\sigma\in\mathcal I$ such that $\gamma|_{\p{0,\sigma}}$ is
 a \guide{} for $\p{Z,0,e_1,g}$ and that
 $\forall\,s\in\p{0,\sigma}\colon
 k\p{\rho\p{s}}=g\p{\gamma\p{s}}\p{\Cov^g_{\dot\gamma}\dot\gamma}\p{s}$\dott}
\argument{\cref{pbv:lem-geom-scale}; \cref{prop:segment};
 the assumption that $\varepsilon=0$; the axiom of choice}{
 that there exists $S\in\p{0,\sigma}$ such that for all $u\in\p{0,S}$, $w\in\p{u,S}$ there exist $\epsilon\in\p{0,\infty}$,
 $\p{l_E}_{E\in\p{0,\epsilon}}\in\oc{0,4\p{w-u}}^{\p{0,\epsilon}}$, and
 $x_E=\p{s_E,z_E}\in C^2\p{\br{0,l_E},\Phi^{-1}\p{\Omega}}$, $E\in\p{0,\epsilon}$, with
 $\limsup_{E\to0}\sup_{\tau\in\br{0,l_E}}\abs{x_E'\p{\tau}-e_1}=0$
 such that for all $E\in\p{0,\epsilon}$ it holds that $\Phi\circ x_E$ is a \orbit{}
 for $\p{\widetilde g,\p{2E}^{-1}U}$, that $x_E\p{0}=\p{u,0}$, that $x_E'\p{0}=e_1$,
 and that $s_E\p{l_E}=w$\dott}
\argument{the fact that $\gamma|_{\p{0,\sigma}}$ is a \guide{} for $\p{Z,0,e_1,g}$;
 the fact that $0<S<\sigma$}{\lref{support}\dott}
In the following let $u\in\p{0,S}$, $\upsilon\in\p{u,S}$ and let
$w=\p{\upsilon+S}/2$ \cfload.
\argument{the fundamental theorem of calculus;
 the fact that for all $E\in\p{0,\epsilon}$ it holds that $s_E\p{0}=u$,
 $s_E\p{l_E}=w$, and $l_E\le4\p{w-u}$;
 the fact that $\limsup_{E\to0}\sup_{\tau\in\br{0,l_E}}
 \abs{x_E'\p{\tau}-e_1}=0$}{
 that $\limsup_{E\to0}\abs{l_E-\p{w-u}}=0$ and that there exists
 $\eta\in\p{0,\epsilon}$ such that for all $E\in\p{0,\eta}$ it holds that $l_E>\upsilon-u$ and
 \begin{equation}\llabel{segment}
 \textstyle \sup_{\tau\in\br{0,\upsilon-u}}\abs{x_E\p{\tau}-\p{u+\tau,0}}
 \le\p{\upsilon-u}\p[\big]{\sup_{\tau\in\br{0,l_E}}\abs{x_E'\p{\tau}-e_1}}\dott
 \end{equation}}
In the following for every $E\in\p{0,\eta}$ let $\zeta_E=\p{2E}^{-1/2}$ and let
$y_E\colon\br{0,\p{\upsilon-u}\zeta_E}\to\Omega$ satisfy for all $\tau\in\br{0,\upsilon-u}$
that $y_E\p{\zeta_E\tau}=\Phi\p{x_E\p{\tau}}$ \cfload.
\argument{\lref{segment}; the chain rule;
 the fact that $\Phi\p{\cdot,0}=\gamma$;
 the fact that for all $E\in\p{0,\eta}$ it holds that $\Phi\circ x_E$ is
 a \orbit{} for $\p{\widetilde g,\p{2E}^{-1}U}$}{
 that for all $E\in\p{0,\eta}$ it holds that $y_E$ is a \orbit{} for
 $\p{\widetilde g,U}$ and that
 \begin{equation}\llabel{launch}
 \p{y_E\p{0},\zeta_E y_E'\p{0}}=\p{\gamma\p{u},\gamma'\p{u}}\dott
 \end{equation}}
\argument{\lref{segment}; \lref{launch}; the chain rule;
 the fact that $\limsup_{E\to0}\sup_{\tau\in\br{0,l_E}}
 \abs{x_E'\p{\tau}-e_1}=0$; the fact that $\Phi\p{\cdot,0}=\gamma$;
 the Heine--Cantor theorem}{\lref{tracking}\dott}
\end{aproof}

\begin{athm}{lemma}{lem:axis-guide}
Assume \cref{set:axis} and assume that $g$ is \sdef{} \cfload.
Then there exist $S\in\p{0,\infty}$, $\gamma\in C^4\p{\p{0,S},Z}$ such that
\begin{enumerate}[label=(\roman*)]
\item\llabel{support} it holds that $\gamma$ is a \guide{} for $\p{Z,0,e_1,g}$,
\item\llabel{analytic} it holds that
$\p{\p{\mathcal S=\R_{\mathrm{an}}}\land\p{g\in C^\omega\p{\Omega,\Sym\p{n}}}}
\Rightarrow\p{\gamma\in C^\omega\p{\p{0,S},\R^n}}$, and
\item\llabel{track} for all $\widetilde g\in C^\infty\p{\Omega,\Sym\p{n}}$,
$U\in\Cloc\p{\Omega,\R}$ and all open \sdef{} $O\subseteq\Omega$
with $0\in O$, $\widetilde g|_{Z\cap O}=g|_{Z\cap O}$, $U\p{O}\subseteq\co{0,\infty}$,
$U^{-1}\p{\set{0}}\cap O=Z\cap O$, and $\operatorname{Graph}\p{U|_O}\in\mathcal S_{n+1}$
there exists $\eta\in\oc{0,S}$ such that for all $a\in\p{0,\eta}$, $b\in\p{a,\eta}$
it holds that $\gamma$ is \tracked{} by $\p{\widetilde g,U}$ on $\br{a,b}$.
\end{enumerate}
\cfout
\end{athm}

\begin{aproof}
\argument{\cref{pbv:prop-formal}; the assumption that $g$ is \sdef{}}{
 that there exist $M\in\Q\cap\p{1,2}$, $q\in B\cap Z\p{F}$, $\lambda\in\p{0,\infty}$
 with $v\p{\pi q}>M$, $\rankT\p{\mathsf E_q/K}\le2n$, and $D\mathsf E_q\subseteq \mathsf E_q$
 such that for all $x\in Z\p{F}$ with $x_1=r$ and $\abs{\pi x}\le r^M$
 it holds that
 \begin{equation}\llabel{section}
 \ip{\kappa_q,x-q}\ge-\lambda r^{-2}\abs{x-q}^2\dott
 \end{equation}}
\argument{\lref{section}; \itref{lem:taylor}{exact}; \cref{set:axis.curvature};
 \cref{pbt:exact}; the assumption that $g$ is \sdef{}}{
 that $\mathsf G\p{q}=g\p{q}$, that $\mathsf L\p{q,\cdot,\cdot}=\Christ^g\p{q,\cdot,\cdot}$,
 that $\kappa_q\in\p{\mathsf E_q}^n$, and that $\mathfrak J_{\mathsf E_q}\ne\varnothing$\dott}
In the following let $L=\mathsf E_q$, let $\iota\in\mathfrak J_L$, let $\varepsilon=0$,
let $W$ be the last $d$ columns of the Gram--Schmidt
orthonormalization of $\p{\mathsf V_q,e_2,\dots,e_n}$ for $\mathsf G\p{q}$, and let
$A\colon L^d\times L^d\to L^n$ satisfy for all $x,y\in L^d$ that
$A\br{x,y}=-\mathsf L\p{q,Wx,Wy}/2$ \cfload.
\argument{the fact that $\partial\circ\iota=\iota\circ D$;
 the fact that $\iota\p{r}=t$; \cref{lem:types.test};
 the fact that $q\in Z\p{F}$; \cref{lem:analytic-realization};
 the fact that $\forall\,j\in\N\colon D^jL\subseteq L$}{
 that there exist $\xi\in\p{0,1}$, $c\in C^4\p{\p{0,\xi},Z}$,
 $N\in C^4\p{\p{0,\xi},\R^{n\times d}}$, $J\in C^4\p{\p{0,\xi},\R^{n\times d\times d}}$,
 $k\in C^4\p{\p{0,\xi},\R^n}$ with $c_1=\id_{\p{0,\xi}}$ and
 $\p{\mathcal S=\R_{\mathrm{an}}}\Rightarrow\p{c\in C^\omega\p{\p{0,\xi},\R^n}}$
 such that
 \begin{equation}\llabel{representatives}
 \br{c}=\iota\p{q},\qquad \br{N}=\iota\p{W},\qquad \br{J}=\iota\p{A},
 \qquad\text{and}\qquad \br{k}=\iota\p{\kappa_q}\dott
 \end{equation}}
In the following let $\ell\colon\p{0,\xi}\to\R$ satisfy for all
$u\in\p{0,\xi}$ that $\ell\p{u}=\int_0^u\ip{c'\p{x},g\p{c\p{x}}c'\p{x}}^{1/2}\dd x$,
let $\rho=\ell^{-1}$, and let $\gamma=c\circ\rho$ \cfload.
\argument{\lref{section}; \lref{representatives};
 \itref{lem:tube}{arc,jets,neighbor}; the fact that $\varepsilon=0$;
 the chain rule; the fact that $c_1=\id_{\p{0,\xi}}$;
 the extreme value theorem; the analytic inverse function theorem}{
 that there exists $S\in\ell\p{\p{0,\xi}}$ such that $\gamma|_{\p{0,S}}$
 is a \guide{} for $\p{Z,0,e_1,g}$ and that
 \begin{equation}\llabel{analyticity}
 \p{\p{\mathcal S=\R_{\mathrm{an}}}\land\p{g\in C^\omega\p{\Omega,\Sym\p{n}}}}
 \Rightarrow\p{\gamma|_{\p{0,S}}\in C^\omega\p{\p{0,S},\R^n}}\dott
 \end{equation}}
In the following let $\widetilde g\in C^\infty\p{\Omega,\Sym\p{n}}$,
$U\in\Cloc\p{\Omega,\R}$, let $O\subseteq\Omega$ be an open \sdef{}
neighborhood of $0$ with $\widetilde g|_{Z\cap O}=g|_{Z\cap O}$,
$U\p{O}\subseteq\co{0,\infty}$, $U^{-1}\p{\set{0}}\cap O=Z\cap O$, and
$\operatorname{Graph}\p{U|_O}\in\mathcal S_{n+1}$, and let $\mathcal B\subseteq O$
be an open ball about $0$ \cfload.
\argument{\lref{representatives}; \itref{lem:tube}{arc};
 the fact that $v\p{q}>0$; the fact that $0\in\mathcal B$}{
 that $q\in\p{Z\cap\mathcal B}\p{F}$ and that there exists $\zeta\in\p{0,\xi}$
 such that $c\p{\p{0,\zeta}}\subseteq Z\cap\mathcal B$\dott}
\argument{\lref{section}; \lref{representatives}; \lref{analyticity};
 \cref{lem:exact-guide}; the fact that $c\p{\p{0,\zeta}}\subseteq Z\cap\mathcal B$;
 the fact that $U|_{\mathcal B}$ is \sdef{};
 the fact that $\widetilde g|_{Z\cap\mathcal B}=g|_{Z\cap\mathcal B}$;
 the fact that $\varepsilon=0$}{\lref{track}\dott}
\end{aproof}

\begin{athm}{theorem}{th:pb-tracking}
Let $n\in\N$, let $\Omega\subseteq\R^n$ be open, let
$\mathcal S$ be a \PB, let $Z\subseteq\Omega$ be closed in $\Omega$,
let $o\in Z$, $g\in C^\infty\p{\Omega,\Sym\p{n}}$, let $D\subseteq\Omega$
be an open \sdef{} neighborhood of $o$, assume that $Z\cap D$ and
$g|_D$ are \sdef{}, and let $e\in\R^n$ be a \tandir{} of $Z$ at $o$ for $g\p{o}$ \cfload.
Then there exist $S\in\p{0,\infty}$, $c\in C^4\p{\p{0,S},Z}$ such that
\begin{enumerate}[label=(\roman*)]
\item\llabel{support} it holds that $c$ is a \guide{} for $\p{Z,o,e,g}$,
\item\llabel{analytic} it holds that
$\p{\p{\mathcal S=\R_{\mathrm{an}}}\land\p{g|_D\in C^\omega\p{D,\Sym\p{n}}}}
 \ \Longrightarrow\ \p{c\in C^\omega\p{\p{0,S},\R^n}}$,
and
\item\llabel{tracking} for all $\widetilde g\in C^\infty\p{\Omega,\Sym\p{n}}$,
$U\in\Cloc\p{\Omega,\R}$ and all open \sdef{} $O\subseteq D$
with $o\in O$, $\widetilde g|_{Z\cap O}=g|_{Z\cap O}$,
$U\p{O}\subseteq\co{0,\infty}$, $U^{-1}\p{\set{0}}\cap O=Z\cap O$,
and $\operatorname{Graph}\p{U|_{O}}\in\mathcal S_{n+1}$ there exists
$\eta\in\oc{0,S}$ such that for all $a\in\p{0,\eta}$, $b\in\p{a,\eta}$ it holds that
$c$ is \tracked{} by $\p{\widetilde g,U}$ on $\br{a,b}$.
\end{enumerate}
\cfout
\end{athm}

\begin{aproof}
Throughout this proof let $B\in\operatorname{GL}_n\p{\R}$ satisfy
$B^\top g\p{o}B=\mathbb I_n$ and $Be_1=e$, let
$\psi\colon\R^n\to\R^n$ satisfy for all $x\in\R^n$ that $\psi\p{x}=o+Bx$,
let $\mathcal B\subseteq\psi^{-1}\p{D}$ be an open ball about $0$,
let $\phi=\psi|_{\mathcal B}$, let $\mathcal Z=\phi^{-1}\p{Z}$, let $h=\pull{\phi}g$,
let $\mathcal F=C^\infty\p{\mathcal B,\Sym\p{n}}\times\Cloc\p{\mathcal B,\R}$, and let
\begin{equation}\llabel{pairs}
 \mathcal P=\set*{\begin{aligned}
 \p{G,V}\in\mathcal F\colon{}
 &\exists\,r\in\p{0,\infty}\colon\p{\ball_r\p{0}\subseteq \mathcal B}\land\p{G|_{\mathcal Z\cap \ball_r\p{0}}=h|_{\mathcal Z\cap \ball_r\p{0}}}\\
 &{}\land\p{V\p{\ball_r\p{0}}\subseteq\co{0,\infty}}\land\p{V^{-1}\p{\set{0}}\cap \ball_r\p{0}=\mathcal Z\cap \ball_r\p{0}}\\
 &{}\land\p{\operatorname{Graph}\p{V|_{\ball_r\p{0}}}\in\mathcal S_{n+1}}
 \end{aligned}}\ifnocf.
\end{equation}
\cfload[.]
We claim that there exist $S\in\p{0,\infty}$, $\gamma\in C^4\p{\p{0,S},\mathcal Z}$
such that $\gamma$ is a \guide{} for $\p{\mathcal Z,0,e_1,h}$, that
\begin{equation}\llabel{claim}
 \p{\p{\mathcal S=\R_{\mathrm{an}}}\land\p{h\in C^\omega\p{\mathcal B,\Sym\p{n}}}}
 \ \Longrightarrow\ \p{\gamma\in C^\omega\p{\p{0,S},\R^n}},
\end{equation}
and that for all $\p{G,V}\in\mathcal P$ there exists $\eta\in\oc{0,S}$ such
that for all $a\in\p{0,\eta}$, $b\in\p{a,\eta}$ it holds that $\gamma$ is
\tracked{} by $\p{G,V}$ on $\br{a,b}$ \cfload.
To prove \lref{claim}, we distinguish between the case $n=1$ and the case $n\ge2$.
\argument{the assumption that $n\in\N$}{that $\p{n=1}\lor\p{n\ge2}$\dott}
We first prove \lref{claim} in the case $n=1$.
\argument{the fact that $1$ is a \tandir{} of $\mathcal Z$ at $0$ for $\mathbb I_1$;
 the fact that $\mathcal Z$ is \sdef{}}{
 that there exists $r\in\p{0,\infty}$ such that $\br{0,r}\subseteq \mathcal Z$\dott}
In the following let $\ell\colon\br{0,r}\to\R$ satisfy for all $x\in\br{0,r}$
that $\ell\p{x}=\int_0^x\p{h\p{y}}^{1/2}\dd y$,
let $S=\ell\p{r}$, and let $\gamma=\p{\ell|_{\p{0,r}}}^{-1}$ \cfload.
\argument{the inverse function theorem; the fundamental theorem of calculus;
 the fact that $h\p{0}=1$}{
 that $\gamma$ is a \guide{} for $\p{\mathcal Z,0,1,h}$, that
 $\Cov^h_{\dot\gamma}\dot\gamma=0$, and that
 $\p{h\in C^\omega\p{\mathcal B,\Sym\p{1}}}\Rightarrow\p{\gamma\in C^\omega\p{\p{0,S},\R}}$\dott}
\argument{\lref{pairs}; the chain rule; the fact that
 $\Cov^h_{\dot\gamma}\dot\gamma=0$}{
 that for all $\p{G,V}\in\mathcal P$ there exists $\eta\in\oc{0,S}$ such that
 for all $a\in\p{0,\eta}$, $b\in\p{a,\eta}$, $E\in\p{0,\infty}$ it holds that
 $\p{\br{0,\p{b-a}\p{2E}^{-1/2}}\ni t\mapsto\gamma\p{a+\p{2E}^{1/2}t}\in\mathcal B}$
 is a \orbit{} for $\p{G,V}$\dott}
This proves \lref{claim} in the case $n=1$.
Finally, we prove \lref{claim} in the case $n\ge2$.
In the following let $d=n-1$, let $I=\set{1}$, and let $\mathcal U=\set{I}$ \cfload.
\argument{\lref{pairs}; the compactness theorem for first-order logic;
 \cref{lem:pb-germ-extension}; the fact that $\R^I/\mathcal U\cong\R$;
 \cref{lem:axis-guide}; the fact that $h\p{0}=\mathbb I_n$;
 the fact that $e_1$ is a \tandir{} of $\mathcal Z$ at $0$ for $\mathbb I_n$;
 the fact that $\mathcal Z$ and $h$ are \sdef{}}{\lref{claim}\dott}
This proves \lref{claim} in the case $n\ge2$.
We have thus proved \lref{claim}.
In the following let $c=\phi\circ\gamma$ \cfload.
\argument{\lref{claim}; \itref{lem:coordinates}{connection}; the fact that $h=B^\top\p{g\circ\phi}B$;
 the chain rule; the fact that $Be_1=e$}{
 that $c$ is an embedding, that $\limsup_{s\to0}\abs{c'\p{s}-e}=0$,
 and that
 \begin{equation}\llabel{transform}
 \p{h\circ\gamma}\Cov^h_{\dot\gamma}\dot\gamma
 =B^\top\p{g\circ c}\Cov^g_{\dot c}\dot c\dott
 \end{equation}}
\argument{\lref{transform}; \lref{claim}; the fact that for all $x\in\R^n$
 it holds that $\abs{B^{-1}x}\le\opnorm{B^{-1}}\abs x$}{
 \lref{support,analytic}\dott}
\argument{\lref{pairs}; \lref{claim}; the chain rule;
 the fact that $\psi$ is an affine isomorphism;
 \itref{lem:coordinates}{motion}}{
 \lref{tracking}\dott}
\end{aproof}

\begin{athm}{corollary}{pbt:trace}
Let $n\in\N$, let $\Omega\subseteq\R^n$ be open, let $o\in\Omega$,
$g,h\in C^\infty\p{\Omega,\Sym\p{n}}$, let $\mathcal S$ be a \PB,
let $U\in\Cloc\p{\Omega,\R}$ be \localdef{} with
$U\p{\Omega}\subseteq\co{0,\infty}$ and $U\p{o}=0$, let $Z=U^{-1}\p{\set{0}}$,
assume that $h$ is \localdef{}, assume $g|_Z=h|_Z$, and let
$e\in\R^n$ be a \tandir{} of $Z$ at $o$ for $g\p{o}$ \cfload.
Then there exist $S\in\p{0,\infty}$, $c\in C^4\p{\p{0,S},Z}$ such that
\begin{enumerate}[label=(\roman*)]
\item\llabel{support} it holds that $c$ is a \guide{} for $\p{Z,o,e,h}$ and
\item\llabel{tracking} it holds for all $a\in\p{0,S}$, $b\in\p{a,S}$, $G\in\set{g,h}$
that $c$ is \tracked{} by $\p{G,U}$ on $\br{a,b}$.
\end{enumerate}
\cfout
\end{athm}

\begin{aproof}
\argument{the assumption that $U$ and $h$ are \localdef{};
 the fact that $Z=U^{-1}\p{\set{0}}$}{
 that there exists an open ball $D\subseteq\Omega$ with $o\in D$ such that
 $U|_D$, $h|_D$, and $Z\cap D$ are \sdef{}\dott}
\argument{\cref{th:pb-tracking}; the assumption that $g|_Z=h|_Z$;
 the fact that $g\p{o}=h\p{o}$; the fact that $U|_D$, $h|_D$, and $Z\cap D$ are \sdef{}}{
 that there exist $\sigma\in\p{0,\infty}$, $c\in C^4\p{\p{0,\sigma},Z}$ such
 that for all $G\in\set{g,h}$ there exists $\eta_G\in\oc{0,\sigma}$ such that
 for all $a\in\p{0,\eta_G}$, $b\in\p{a,\eta_G}$ it holds that $c$ is a \guide{}
 for $\p{Z,o,e,h}$ and that $c$ is \tracked{} by $\p{G,U}$ on $\br{a,b}$\dott}
In the following let $S=\min\set{\eta_g,\eta_h}$ \cfload.
\argument{the fact that $c|_{\p{0,S}}$ is a \guide{} for $\p{Z,o,e,h}$;
 the fact that for all $G\in\set{g,h}$, $a\in\p{0,\eta_G}$, $b\in\p{a,\eta_G}$
 it holds that $c$ is \tracked{} by $\p{G,U}$ on $\br{a,b}$;
 the fact that $\p{0,S}\subseteq\p{0,\eta_g}\cap\p{0,\eta_h}$}{
 \lref{support,tracking}\dott}
\end{aproof}

\begin{athm}{example}{ex:trace}
Let $f\in C\p{\R,\R}$ satisfy for all $x\in\R\backslash\set{0}$
that $f\p{x}=\exp\p{-x^{-2}}\sin\p{1/x}$, let $U\in C^\infty\p{\R^3,\R}$,
$g,h\in C^\infty\p{\R^3,\Sym\p{3}}$ satisfy for all $\p{x,y,z}\in\R^3$ that
\begin{equation}\llabel{data}
 U\p{x,y,z}=z^2,\qquad
 g\p{x,y,z}=\diag\p{\exp\p{2yf\p{x}},\exp\p{2yf\p{x}},1},\qquad\text{and}\qquad
 h\p{x,y,z}=\mathbb I_3,
\end{equation}
let $c\colon\p{0,1}\to\R^3$ satisfy for all $s\in\p{0,1}$ that
$c\p{s}=\p{s,0,0}$, and let $a\in\p{0,1}$ satisfy $f\p{a}\ne0$ \cfload.
Then
\begin{enumerate}[label=(\roman*)]
\item\llabel{jets} it holds for all $\alpha\in\p{\Nzero}^3$ that
$\p{\partial^\alpha g}\p{0}=\p{\partial^\alpha h}\p{0}$,
\item\llabel{line} it holds for all $b\in\p{a,1}$ that $c$ is \tracked{}
by $\p{h,U}$ on $\br{a,b}$,
\item\llabel{failure} it holds for all $b\in\p{a,1}$ that $c$ is not
\tracked{} by $\p{g,U}$ on $\br{a,b}$, and
\item\llabel{escape} for all $G\in\set{g,h}$ there exist $R,\eta\in\p{0,\infty}$
such that for all $E\in\p{0,\eta}$ there exist $T\in\p{0,\infty}$,
$q\in C^2\p{\br{0,T},\R^3}$ such that $q$ is a \orbit{} for $\p{G,U}$,
that $U\p{q\p{0}}=0$, that $\En_{G,U}\p{q\p{0},q'\p{0}}=E$, and that $\dg_G\p{0,q\p{T}}=R$.
\end{enumerate}
\cfout
\end{athm}

\begin{aproof}
\argument{\lref{data}; the fact that $\forall\,k\in\Nzero\colon f^{\p{k}}\p{0}=0$;
 the chain rule}{\lref{jets}\dott}
\argument{\lref{data}; the fact that $\nabla U\circ c=0$;
 the fact that $c''=0$}{\lref{line}\dott}
\argument{\lref{data}; the Picard--Lindel\"of theorem;
 the fact that $\forall\,q\in\R^3,\ w\in\R^3\colon\p{\Christ^g\p{q,w,w}}_3=0$;
 the fact that $\Christ^g\p{c\p{a},c'\p{a},c'\p{a}}=\p{0,-f\p{a},0}$}{
 that there exist $\delta\in\p{0,1-a}$ and a $g$-geodesic
 $y=\p{y_1,y_2,y_3}\in C^2\p{\br{0,\delta},\R^3}$ such that
 \begin{equation}\llabel{bend}
 y\p{0}=c\p{a},\qquad y'\p{0}=c'\p{a},\qquad y_3=0,\qquad\text{and}\qquad
 y_2''\p{0}=f\p{a}\dott
 \end{equation}}
\argument{\lref{bend}; the chain rule; the fact that $\nabla U\circ y=0$;
 the Picard--Lindel\"of theorem}{
 that for all $E,T\in\p{0,\infty}$, $q\in C^2\p{\br{0,T},\R^3}$
 with $q\p{0}=c\p{a}$ and $q'\p{0}=\p{2E}^{1/2}c'\p{a}$ and with the property
 that $q$ is a \orbit{} for $\p{g,U}$ it holds that
 \begin{equation}\llabel{rescale}
 \forall\,t\in\br{0,\min\set{\p{2E}^{1/2}T,\delta}}\colon q\p{\p{2E}^{-1/2}t}=y\p{t}\dott
 \end{equation}}
\argument{\lref{bend}; \lref{rescale}; the assumption that $f\p{a}\ne0$;
 Taylor's theorem}{\lref{failure}\dott}
\argument{\lref{data}; \cref{th:pb-smooth-min}; the Tarski--Seidenberg theorem;
 the fact that $c'\p{a}$ is a \tandir{} of $U^{-1}\p{\set{0}}$ at $0$ for $\mathbb I_3$}{
 \lref{escape}\dott}
\end{aproof}

\section{Directional escape for a smooth kinetic metric}

\label{sec:pbm-negative}

\subsection{Spherical depth and admissible directions}\label{sec:lip-depth}

\begin{athm}{definition}{def:normal}
Let $n\in\N$, let $\Omega\subseteq\R^n$ be open, let $o\in\Omega$,
$g\in C^2\p{\Omega,\Sym\p{n}}$, $\rho\in\p{0,\infty}$, let
$B=\set{v\in\R^n\colon\ip{v,g\p{o}v}<\rho^2}$,
and let $D=\set{x\in\Omega\colon\dg_g\p{o,x}<\rho}$ \cfload.
Then we say that $\rho$ is a normal radius for $\p{g,o}$ if and only if
\begin{enumerate}[label=(\roman*)]
\item\llabel{domain} it holds that $B\subseteq\Dom\p{\exp_o^g}$,
\item\llabel{chart} it holds that $\exp_o^g|_B$ is a $C^1$-diffeomorphism
from $B$ to $D$, and
\item\llabel{distance} it holds for all $v\in B$ that
$\dg_g\p{o,\exp_o^g\p{v}}=\ip{v,g\p{o}v}^{1/2}$.
\end{enumerate}
\cfout
\end{athm}

\begin{athm}{lemma}{lem:normal-ball}
Let $n\in\N$, let $\Omega\subseteq\R^n$ be open, let $o\in\Omega$,
$g\in C^2\p{\Omega,\Sym\p{n}}$, and let
$\mathcal I=\set{r\in\p{0,\infty}\colon r\text{ is a \normalrad{} for }\p{g,o}}$ \cfload.
Then
\begin{enumerate}[label=(\roman*)]
\item\llabel{radius} it holds that $\mathcal I\ne\varnothing$,
\item\llabel{smaller} it holds for all $r\in\mathcal I$ that $\oc{0,r}\subseteq\mathcal I$, and
\item\llabel{compact} it holds for all $r\in\mathcal I$, $s\in\p{0,r}$ that
$\set{x\in\Omega\colon\dg_g\p{o,x}=s}$ is nonempty and compact.
\end{enumerate}
\cfout
\end{athm}

\begin{aproof}
\argument{the normal neighborhood theorem; the Gauss lemma}{\lref{radius}\dott}
\argument{the fact that for all $r\in\mathcal I$, $v\in\R^n$ with
 $\ip{v,g\p{o}v}<r^2$ it holds that $\dg_g\p{o,\exp_o^g\p{v}}=\ip{v,g\p{o}v}^{1/2}$;
 the fact that for all $r\in\mathcal I$ it holds that $r$ is a \normalrad{}
 for $\p{g,o}$}{
 \lref{smaller}\dott}
\argument{the fact that for all $r\in\mathcal I$ it holds that $r$ is
 a \normalrad{} for $\p{g,o}$; the Heine--Borel theorem;
 the continuous image theorem for compact sets}{
 \lref{compact}\dott}
\end{aproof}

\begin{athm}{definition}{def:profile}
Let $n\in\N$, let $\Omega\subseteq\R^n$ be open, let $o\in\Omega$,
$g\in C^2\p{\Omega,\Sym\p{n}}$, and let
$\rho=\sup\set{r\in\p{0,\infty}\colon r\text{ is a \normalrad{} for }\p{g,o}}$
\cfadd{lem:normal-ball} \cfload.
Then
\begin{enumerate}[label=(\roman*)]
\item\llabel{position} we denote by $X_{g,o}\colon
\set{x\in\Omega\colon\dg_g\p{o,x}<\rho}\to\R^n$ the function which
satisfies for all $v\in\R^n$ with $\ip{v,g\p{o}v}^{1/2}<\rho$ that
$X_{g,o}\p{\exp_o^g\p{v}}=v$ and
\item\llabel{depth} for every $U\in C\p{\Omega,\R}$ we denote by
$a_{g,U,o}\colon\p{0,\rho}\to\R$ the function which satisfies for all
$s\in\p{0,\rho}$ that
$a_{g,U,o}\p{s}=U\p{o}-\min_{x\in\Omega,\ \dg_g\p{o,x}=s}U\p{x}$.
\end{enumerate}
\cfout
\end{athm}

\begin{athm}{definition}{def:admissible}
Let $n\in\N$, let $\Omega\subseteq\R^n$ be open, and let
$o\in\Omega$, $g\in C^2\p{\Omega,\Sym\p{n}}$, $U\in C\p{\Omega,\R}$, $e\in\R^n$ \cfload.
Then we say that $e$ is an admissible direction for $\p{g,U,o}$ if and
only if there exist $\p{x_j}_{j\in\N}\in\Omega^\N$,
$\p{s_j}_{j\in\N}\in\p{\Dom\p{\depth_{g,U,o}}}^\N$ with
$\forall\,j\in\N\colon s_j=\dg_g\p{o,x_j}$ and
$\forall\,j\in\N\colon\depth_{g,U,o}\p{s_j}>0$ such that
\begin{equation}\llabel{sequence}
 \textstyle \limsup_{j\to\infty}\p{s_j+\abs{\p{s_j}^{-1}\normalx_{g,o}\p{x_j}-e}
 +\abs{\frac{U\p{o}-U\p{x_j}}{\depth_{g,U,o}\p{s_j}}-1}}=0\ifnocf.
\end{equation}
\cfout[.]
\end{athm}

\begin{athm}{definition}{def:escape}
Let $n\in\N$, let $\Omega\subseteq\R^n$ be open, let
$o\in\Omega$, $g\in C^2\p{\Omega,\Sym\p{n}}$, $U\in\Cloc\p{\Omega,\R}$,
$e\in\R^n$, $q\in C^2\p{\oc{-\infty,0},\Omega}$, and let
$s=\dg_g\p{o,q\p{\cdot}}$ \cfload.
Then we say that $q$ is a directional escape trajectory for $\p{g,U,o,e}$
if and only if
\begin{enumerate}[label=(\roman*)]
\item\llabel{motion} it holds that $q$ is a \orbit{} for $\p{g,U}$,
\item\llabel{speed} it holds for all $t\in\oc{-\infty,0}$ that
$s\p{t}\in\Dom\p{\depth_{g,U,o}}$, $s'\p{t}>0$,
$\depth_{g,U,o}\p{s\p{t}}>0$, and $\En_{g,U}\p{q\p{t},q'\p{t}}=U\p{o}$,
\item\llabel{phase} it holds that
$\limsup_{t\to-\infty}\p{\abs{q\p{t}-o}+\abs{q'\p{t}}}=0$,
\item\llabel{direction} it holds that
$\limsup_{t\to-\infty}\p{\abs{\frac{\normalx_{g,o}\p{q\p{t}}}{s\p{t}}-e}
 +\abs{\frac{\p{\normalx_{g,o}\circ q}'\p{t}}{\p{2\p{U\p{o}-U\p{q\p{t}}}}^{1/2}}-e}}=0$,
and
\item\llabel{ratios} it holds that
$\limsup_{t\to-\infty}\p{\abs{\frac{U\p{o}-U\p{q\p{t}}}{\depth_{g,U,o}\p{s\p{t}}}-1}
 +\abs{\frac{s'\p{t}}{\p{2\depth_{g,U,o}\p{s\p{t}}}^{1/2}}-1}}=0$.
\end{enumerate}
\cfout
\end{athm}

\begin{athm}{setting}{set:lower}
Let $n\in\N$, let $\Omega\subseteq\R^n$ be open, let $o\in\Omega$,
let $\mathcal S$ be a \PB, let $U\in\Cloc\p{\Omega,\R}$ be \localdef{},
assume $\p{\nabla U}\p{o}=0$, and assume
$o\in\overline{\set{x\in\Omega\colon U\p{x}<U\p{o}}}$ \cfload.
\end{athm}

\begin{athm}{lemma}{lem:pbm-depth}
Assume \cref{set:lower}, let $\mathfrak L=\operatorname{GL}_n\p{\R}$,
let $D\subseteq\Omega$ be an open ball about $o$, assume that $U|_D$
is \sdef{}, let $\mathcal R=\set{\p{L,r}\in\mathfrak L\times\p{0,\infty}\colon
 \forall\,x\in\R^n\colon\p{\abs x\le r}\Rightarrow\p{o+Lx\in D}}$, and let
$A\colon\mathcal R\to\R$ satisfy for all $\p{L,r}\in\mathcal R$ that
\begin{equation}\llabel{depth}
 A\p{L,r}=U\p{o}-\min_{x\in\R^n,\ \abs x=r}U\p{o+Lx}\ifnocf.
\end{equation}
\cfload[.]
Then there exist $p\in\co{2,\infty}$ and an \sdef{}
$\alpha\colon\mathfrak L\to\p{0,\infty}$ such that
\begin{enumerate}[label=(\roman*)]
\item\llabel{power} it holds that $\p{\,\p{0,\infty}\ni r\mapsto r^p\in\R\,}$
is \sdef{},
\item\llabel{affine} it holds for all $L\in\mathfrak L$ that
$\limsup_{r\to0}\abs{r^{-p}A\p{L,r}-\alpha\p{L}}=0$,
\item\llabel{normal} it holds for all $g\in C^2\p{\Omega,\Sym\p{n}}$,
$L\in\mathfrak L$ with $L^\top g\p{o}L=\mathbb I_n$ that
\begin{equation}\llabel{asymptotic}
 \limsup_{s\to0}\abs{s^{-p}\depth_{g,U,o}\p{s}-\alpha\p{L}}=0
 \qquad\text{and}\qquad
 \limsup_{x\to0,\ x\ne0}\abs{\frac{\dg_g\p{o,o+Lx}}{\abs x}-1}=0,
\end{equation}
and
\item\llabel{existence} for all $g\in C^2\p{\Omega,\Sym\p{n}}$ there exists
$e\in\R^n$ such that $e$ is an \admissible{} for $\p{g,U,o}$.
\end{enumerate}
\cfout
\end{athm}

\begin{aproof}
\argument{the extreme value theorem; the assumption that $U|_D$ is \sdef{};
 the assumption that $o\in\overline{\set{x\in\Omega\colon U\p{x}<U\p{o}}}$;
 the o-minimal monotonicity theorem}{
 that $A$ is \sdef{} and that for all $L\in\mathfrak L$ there exists
 $\delta\in\p{0,\infty}$ such that for all $r\in\p{0,\delta}$ it holds that
 \begin{equation}\llabel{ball}
 \p{L,r}\in\mathcal R\qquad\text{and}\qquad
 A\p{L,r}=U\p{o}-\min_{x\in\R^n,\ \abs x\le r}U\p{o+Lx}>0\dott
 \end{equation}}
\argument{the assumption that $\p{\nabla U}\p{o}=0$; the assumption that
 $U\in\Cloc\p{\Omega,\R}$; the fundamental theorem of calculus}{
 that $\limsup_{x\to0,\ x\ne0}\abs{U\p{o+x}-U\p{o}}\abs x^{-2}<\infty$\dott}
\argument{\lref{ball}; the fact that $\limsup_{r\to0}r^{-2}A\p{\mathbb I_n,r}<\infty$;
 \cref{lem:power-law}}{
 that there exist $p\in\co{2,\infty}$, $\beta\in\p{0,\infty}$ such that
 $\p{\p{0,\infty}\ni r\mapsto r^p\in\R}$ is \sdef{} and that
 $\limsup_{r\to0}\abs{r^{-p}A\p{\mathbb I_n,r}-\beta}=0$\dott}
\argument{\lref{ball}; the fact that for all $L\in\mathfrak L$, $x\in\R^n$
 it holds that $\opnorm{L^{-1}}^{-1}\abs x\le\abs{Lx}\le\opnorm L\abs x$}{
 that for all $L\in\mathfrak L$ there exists $b\in\p{0,\infty}$ such that
 for all $r\in\p{0,b}$ it holds that
 \begin{equation}\llabel{sandwich}
 A\p{\mathbb I_n,\opnorm{L^{-1}}^{-1}r}\le A\p{L,r}
 \le A\p{\mathbb I_n,r\opnorm L}\dott
 \end{equation}}
\argument{\lref{sandwich}; the fact that
 $\limsup_{r\to0}\abs{r^{-p}A\p{\mathbb I_n,r}-\beta}=0$;
 the fact that $A$ and $\p{\p{0,\infty}\ni r\mapsto r^p\in\R}$ are \sdef{};
 the o-minimal monotonicity theorem}{
 that there exists an \sdef{} $\alpha\colon\mathfrak L\to\p{0,\infty}$
 such that for all $L\in\mathfrak L$ it holds that
 \begin{equation}\llabel{coefficient}
 \limsup_{r\to0}\abs{r^{-p}A\p{L,r}-\alpha\p{L}}=0\dott
 \end{equation}}
In the following let $g\in C^2\p{\Omega,\Sym\p{n}}$, $L\in\mathfrak L$ satisfy
$L^\top g\p{o}L=\mathbb I_n$ \cfload.
\argument{\cref{lem:normal-ball}; the inverse function theorem;
 the fact that $\p{\exp_o^g}'\p{0}=\mathbb I_n$;
 the assumption that $L^\top g\p{o}L=\mathbb I_n$}{
 that
 \begin{equation}\llabel{geometry}
 \limsup_{x\to0,\ x\ne0}
 \p{\abs{\frac{\dg_g\p{o,o+Lx}}{\abs x}-1}
 +\frac{\abs{\normalx_{g,o}\p{o+Lx}-Lx}}{\abs x}}=0\dott
 \end{equation}}
\argument{the fact that $\limsup_{s\to0}\sup_{x\in\Omega,\ \dg_g\p{o,x}=s}\abs{x-o}=0$;
 \lref{geometry}; \lref{depth}; \lref{coefficient}}{
 that $\limsup_{s\to0}s^{-p}\depth_{g,U,o}\p{s}\le\alpha\p{L}$\dott}
\argument{\lref{depth}; \lref{geometry}; the definable choice theorem;
 the o-minimal monotonicity theorem}{
 that there exist $a\in\p{0,\infty}$ and an \sdef{} $x\in C\p{\p{0,a},\R^n}$ such
 that for all $r\in\p{0,a}$ it holds that
 \begin{equation}\llabel{minimizer}
 \abs{x\p{r}}=r,\qquad U\p{o+Lx\p{r}}=U\p{o}-A\p{L,r},\qquad\text{and}\qquad
 \dg_g\p{o,o+Lx\p{r}}\in\Dom\p{\depth_{g,U,o}}\dott
 \end{equation}}
In the following let $\sigma\colon\p{0,a}\to\p{0,\infty}$ satisfy for all
$r\in\p{0,a}$ that $\sigma\p{r}=\dg_g\p{o,o+Lx\p{r}}$ \cfload.
\argument{\lref{geometry}; \lref{minimizer}; the intermediate value theorem}{
 that $\limsup_{r\to0}\abs{\sigma\p{r}/r-1}=0$ and that there exists
 $\eta\in\p{0,\infty}$ such that for all $s\in\p{0,\eta}$ there exists
 $r\in\p{s/2,2s}\cap\p{0,a}$ such that
 \begin{equation}\llabel{preimage}
 s=\sigma\p{r}\qquad\text{and}\qquad \depth_{g,U,o}\p{s}\ge A\p{L,r}\dott
 \end{equation}}
\argument{\lref{preimage}; \lref{coefficient}; \lref{geometry};
 the fact that $\limsup_{r\to0}\abs{\sigma\p{r}/r-1}=0$;
 the fact that $\limsup_{s\to0}s^{-p}\depth_{g,U,o}\p{s}\le\alpha\p{L}$}{
 \lref{asymptotic}\dott}
\argument{\lref{asymptotic}; \cref{lem:normal-ball}; the Gram--Schmidt theorem;
 the extreme value theorem; the Bolzano--Weierstrass theorem;
 the fact that $\alpha\p{L}>0$}{\lref{existence}\dott}
\end{aproof}

\begin{athm}{corollary}{cor:pbm-directions}
Assume \cref{set:lower}, let $g,h\in C^2\p{\Omega,\Sym\p{n}}$ satisfy $g\p{o}=h\p{o}$,
and for every $G\in\set{g,h}$ let
$\mathcal A_G=\set{e\in\R^n\colon e\text{ is an \admissible{} for }\p{G,U,o}}$ \cfload.
Then $\mathcal A_g=\mathcal A_h$ \cfout.
\end{athm}

\begin{aproof}
Throughout this proof let $L\in\operatorname{GL}_n\p{\R}$ satisfy
$L^\top g\p{o}L=\mathbb I_n$, let $s=\dg_g\p{o,\cdot}$, and let $t=\dg_h\p{o,\cdot}$ \cfload.
\argument{\cref{lem:pbm-depth}; the assumption that $g\p{o}=h\p{o}$;
 the fact that $\p{\normalx_{g,o}}'\p{o}=\p{\normalx_{h,o}}'\p{o}=\mathbb I_n$}{
 that
 \begin{equation}\llabel{compare}
 \limsup_{x\to o,\ x\ne o}\p{\abs{\frac{\normalx_{g,o}\p{x}}{s\p{x}}
 -\frac{\normalx_{h,o}\p{x}}{t\p{x}}}+
 \abs{\frac{\depth_{g,U,o}\p{s\p{x}}}{\depth_{h,U,o}\p{t\p{x}}}-1}}=0\dott
 \end{equation}}
\argument{\lref{compare}; the fact that $\limsup_{x\to o}t\p{x}=\limsup_{x\to o}s\p{x}=0$}{
 that $\mathcal A_g=\mathcal A_h$\dott}
\end{aproof}

\begin{athm}{lemma}{lem:line}
Assume \cref{set:lower}, assume $n=1$, let $g\in C^2\p{\Omega,\Sym\p{1}}$,
and let $e\in\R$ be an \admissible{} for $\p{g,U,o}$ \cfload.
Then there exists $q\in C^2\p{\oc{-\infty,0},\Omega}$ such that $q$ is a \escape{} for $\p{g,U,o,e}$ \cfout.
\end{athm}

\begin{aproof}
\argument{\cref{lem:pbm-depth}; the assumption that $e$ is an \admissible{}
 for $\p{g,U,o}$; the fact that $\p{\exp_o^g}'\p{0}=1$}{
 that $g\p{o}e^2=1$ and that there exist $\alpha\in\p{0,\infty}$,
 $p\in\co{2,\infty}$, $\p{r_j}_{j\in\N}\in\p{0,\infty}^\N$ with
 $\forall\,j\in\N\colon o+r_je\in\Omega$ such that
 \begin{equation}\llabel{sequence}
 \textstyle \limsup_{j\to\infty}\p{r_j+
 \abs{\frac{U\p{o}-U\p{o+r_je}}{\alpha\p{r_j}^p}-1}}=0
 \qquad\text{and}\qquad
 \limsup_{s\to0}\abs{s^{-p}\depth_{g,U,o}\p{s}-\alpha}=0\dott
 \end{equation}}
\argument{\lref{sequence}; \itref{lem:pbm-depth}{power};
 the o-minimal monotonicity theorem; the assumption that $U$ is \localdef{}}{
 that $\limsup_{r\searrow0}\abs{r^{-p}\p{U\p{o}-U\p{o+re}}-\alpha}=0$\dott}
\argument{\cref{lem:normal-ball}; the fact that $g\p{o}e^2=1$;
 the geodesic equation; the fact that $\p{\exp_o^g}'\p{0}=1$}{
 that there exist $\rho\in\p{0,\infty}$, $x\in C^2\p{\br{0,\rho},\Omega}$
 with $\oc{0,\rho}\subseteq\Dom\p{\depth_{g,U,o}}$ such that for all $s\in\br{0,\rho}$
 it holds that
 \begin{equation}\llabel{arc}
 x\p{s}=\exp_o^g\p{se},\qquad g\p{x\p{s}}\p{x'\p{s}}^2=1,
 \qquad\text{and}\qquad\p{\Cov^g_{\dot x}\dot x}\p{s}=0\dott
 \end{equation}}
\argument{\lref{arc}; the fact that $\limsup_{s\to0}\abs{\p{se}^{-1}\p{x\p{s}-o}-1}=0$;
 the fact that $\limsup_{r\searrow0}\abs{r^{-p}\p{U\p{o}-U\p{o+re}}-\alpha}=0$}{
 that
 \begin{equation}\llabel{profile}
 \limsup_{s\to0}\abs{s^{-p}\p{U\p{o}-U\p{x\p{s}}}-\alpha}=0
 \end{equation}
 and that there exists $a\in\p{0,\rho}$ such that
 $\inf_{s\in\oc{0,a}}s^{-p}\p{U\p{o}-U\p{x\p{s}}}>0$\dott}
In the following let $T\colon\oc{0,a}\to\R$ satisfy for all $s\in\oc{0,a}$ that
\begin{equation}\llabel{time}
 T\p{s}=-{\textstyle \int_s^a \p{2\p{U\p{o}-U\p{x\p{v}}}}^{-1/2}\dd v}\ifnocf.
\end{equation}
\cfload[.]
\argument{\lref{time}; the integral comparison test; the fact that $p\ge2$;
 \lref{profile}; the inverse function theorem}{
 that $T\p{\oc{0,a}}=\oc{-\infty,0}$ and that $T$ is strictly increasing\dott}
In the following let $s=T^{-1}$ and let $q=x\circ s$ \cfload.
\argument{\lref{time}; the fundamental theorem of calculus; the chain rule}{
 that for all $t\in\oc{-\infty,0}$ it holds that
 \begin{equation}\llabel{speed}
 s'\p{t}=\p{2\p{U\p{o}-U\p{q\p{t}}}}^{1/2}
 \qquad\text{and}\qquad s''\p{t}=-U'\p{q\p{t}}x'\p{s\p{t}}\dott
 \end{equation}}
\argument{\lref{arc}; \lref{speed}; the chain rule}{
 that $q$ is a \orbit{} for $\p{g,U}$ and that for all $t\in\oc{-\infty,0}$
 it holds that $\En_{g,U}\p{q\p{t},q'\p{t}}=U\p{o}$, $\normalx_{g,o}\p{q\p{t}}=s\p{t}e$,
 and $\dg_g\p{o,q\p{t}}=s\p{t}$\dott}
\argument{\lref{sequence}; \lref{speed}; \lref{arc};
 the fact that $\limsup_{t\to-\infty}s\p{t}=0$; the fact that
 $\limsup_{r\to0}\abs{r^{-p}\p{U\p{o}-U\p{x\p{r}}}-\alpha}=0$}{
 that $q$ is a \escape{} for $\p{g,U,o,e}$\dott}
\end{aproof}

\begin{athm}{lemma}{lem:change}
Let $n\in\N$, let $\Omega\subseteq\R^n$ be open, let $D\subseteq\R^n$ be open
with $0\in D$, let $o\in\Omega$, $g\in C^2\p{\Omega,\Sym\p{n}}$,
$U\in\Cloc\p{\Omega,\R}$, $\alpha\in\p{0,\infty}$, $e\in\R^n$, let
$\phi\in C^3\p{D,\Omega}$ be a diffeomorphism onto an open neighborhood
of $o$ with $\phi\p{0}=o$, let $h=\pull{\phi}g$, let
$W=\p{U\circ\phi-U\p{o}}/\alpha$, let $v=\p{\phi'\p{0}}^{-1}e$, let
$\mathcal A=\set{x\in\R^n\colon x\text{ is an \admissible{} for }\p{g,U,o}}$,
and let $\mathcal B=\set{x\in\R^n\colon x\text{ is an \admissible{} for }\p{h,W,0}}$ \cfload.
Then
\begin{enumerate}[label=(\roman*)]
\item\llabel{geometry} there exists $\rho\in\p{0,\infty}$ such that for all
$x\in D$, $s\in\p{0,\rho}$ with $\dg_h\p{0,x}<\rho$ it holds that
\begin{equation}\llabel{invariance}
 \dg_g\p{o,\phi\p{x}}=\dg_h\p{0,x},\qquad
 \normalx_{g,o}\p{\phi\p{x}}=\phi'\p{0}\normalx_{h,0}\p{x},\qquad\text{and}\qquad
 \depth_{g,U,o}\p{s}=\alpha\depth_{h,W,0}\p{s},
\end{equation}
\item\llabel{direction} it holds that $\mathcal A=\phi'\p{0}\mathcal B$, and
\item\llabel{motion} for all $y\in C^2\p{\oc{-\infty,0},D}$ with the property that $y$ is a \escape{} for $\p{h,W,0,v}$ there exists
$b\in\oc{-\infty,0}$ such that
$\p{\oc{-\infty,0}\ni t\mapsto\phi\p{y\p{b+\alpha^{1/2}t}}\in\Omega}$ is a \escape{}
for $\p{g,U,o,e}$.
\end{enumerate}
\cfout
\end{athm}

\begin{aproof}
\argument{the normal neighborhood theorem; \itref{lem:coordinates}{connection};
 the Picard--Lindel\"of theorem; the fact that $h=\pull{\phi}g$}{
 that there exists $\rho\in\p{0,\infty}$ with
 $\p{0,\rho}\subseteq\Dom\p{\depth_{g,U,o}}\cap\Dom\p{\depth_{h,W,0}}$ such
 that for all $u\in\R^n$ with
 $\ip{u,h\p{0}u}<\rho^2$ it holds that
 \begin{equation}\llabel{exponential}
 \phi\p{\exp_0^h\p{u}}=\exp_o^g\p{\phi'\p{0}u}\dott
 \end{equation}}
\argument{\lref{exponential}; the fact that $U\circ\phi=U\p{o}+\alpha W$;
 the assumption that $\alpha>0$}{\lref{invariance}\dott}
\argument{\lref{invariance}; the fact that $\phi'\p{0}\in\operatorname{GL}_n\p{\R}$}{\lref{direction}\dott}
\argument{\lref{invariance}; the chain rule; \itref{lem:coordinates}{motion}; the fact that $U\circ\phi=U\p{o}+\alpha W$}{
 \lref{motion}\dott}
\end{aproof}

\subsection{Angular dynamics in the original coordinates}\label{sec:lip-angular}

\begin{athm}{definition}{def:stereo}
For every $d\in\N$ we denote by $\Theta_d\colon\R^d\to\R^{d+1}$ the
function which satisfies for all $u\in\R^d$ that
$\Theta_d\p{u}=\p{4+\abs u^2}^{-1}\p{4-\abs u^2,4u}$ \cfout.
\end{athm}

\begin{athm}{definition}{def:euler}
Let $m,l\in\N$, $V\in\set{\R,\R^m,\R^{m\times l}}$ \cfload.
Then
\begin{enumerate}[label=(\roman*)]
\item\llabel{total} for every interval with nonempty interior $I\subseteq\p{0,\infty}$
and every $f\in C^1\p{I,V}$ we denote by
$Df\colon I\to V$ the function which satisfies for all $r\in I$
that $\p{Df}\p{r}=rf'\p{r}$ and
\item\llabel{partial} for every $d\in\N$, every open $O\subseteq\R\times\R^d$,
and every $f\in C^1\p{O,V}$ we denote by
$\partial_0f\colon O\to V$ the function which satisfies
for all $\p{r,u}\in O$ that $\p{\partial_0 f}\p{r,u}=r\p{\partial_r f}\p{r,u}$.
\end{enumerate}
\cfout
\end{athm}

\begin{athm}{definition}{def:polynomial}
Let $n,d,l\in\N$, $m\in\Nzero$, $V\in\set{\R,\R^d,\R^{d\times l}}$, let $\Omega\subseteq\R^n$ be open, and let
$x\in\Omega$, $f\in C^m\p{\Omega,V}$ \cfload.
Then we denote by $\operatorname{J}_x^m f\colon\R^n\to V$
the function which satisfies for all $y\in\R^n$ that
\begin{equation}\llabel{polynomial}
 \textstyle \p{\operatorname{J}_x^m f}\p{y}=\sum_{\alpha\in\p{\Nzero}^n,\ \abs\alpha_1\le m}
 \frac{\p{\partial^\alpha f}\p{x}}{\alpha!}\p{y-x}^\alpha\ifnocf.
\end{equation}
\cfout[.]
\end{athm}

\begin{athm}{definition}{def:speed}
Let $d\in\N$, $a\in\p{0,\infty}$, let $n=d+1$, let
$\Omega=\set{x\in\R^n\colon\abs x<a}$, let $g\in C^2\p{\Omega,\Sym\p{n}}$,
and let $\theta=\stereo_d$ \cfload.
Then we denote by $H_g\colon\p{-a,a}\times\R^d\times\R^d\to\p{0,\infty}$
the function which satisfies for all $r\in\p{-a,a}$, $u,y\in\R^d$ that
\begin{equation}\llabel{factor}
 H_g\p{r,u,y}=
 \ip{\theta\p{u}+\theta'\p{u}y,g\p{r\theta\p{u}}\p{\theta\p{u}+\theta'\p{u}y}}^{1/2}\ifnocf.
\end{equation}
\cfout[.]
\end{athm}

\begin{athm}{definition}{def:inertia}
Let $d\in\N$, $a\in\p{0,\infty}$, let $n=d+1$,
let $\Omega=\set{x\in\R^n\colon\abs x<a}$, let $g\in C^2\p{\Omega,\Sym\p{n}}$,
let $H=\factorH_g$, and let $Q=\p{-a,a}\times\R^d\times\R^d$ \cfload.
Then
\begin{enumerate}[label=(\roman*)]
\item\llabel{matrix} we denote by $\mathcal L_g\colon Q\times\R\to\R^{d\times d}$
the function which satisfies for all $x=\p{r,u,y}\in Q$, $A\in\R$ that
$\mathcal L_g\p{x,A}=-2A\p{H\p{x}}^{-1}\p{\Hess_y H}\p{x}$ and
\item\llabel{inertia} for every $p\in\co{2,\infty}$ we denote by
$\mathcal J_{g,p}\colon Q\times\R^d\times\R^2\to\R^d$ the function
which satisfies for all $x=\p{r,u,y}\in Q$, $z\in\R^d$, $A,F\in\R$ that
\begin{equation}\llabel{formula}
 \begin{split}
 \mathcal J_{g,p}\p{x,z,A,F}
 ={}&\mathcal L_g\p{x,A}z-\p{\p{2+p}A+F}\p{H\p{x}}^{-1}H_y\p{x}\\
 &{}-2A\p{H\p{x}}^{-1}\p{\p{\partial_u H_y}\p{x}y+\p{\radial H_y}\p{x}-H_u\p{x}}.
 \end{split}
\end{equation}
\end{enumerate}
\cfout
\end{athm}

\begin{athm}{definition}{def:residual}
Let $d\in\N$, $a\in\p{0,\infty}$, $p\in\co{2,\infty}$, let $n=d+1$,
let $\Omega=\set{x\in\R^n\colon\abs x<a}$, let $g\in C^2\p{\Omega,\Sym\p{n}}$,
let $O\subseteq\p{0,\infty}\times\R^d$ be open, let $P\in C^1\p{O,\R}$,
let $I\subseteq\p{0,a}$ be an interval with nonempty interior, let
$u\in C^2\p{I,\R^d}$ satisfy for all $r\in I$ that $\p{r,u\p{r}}\in O$, and let
$A\colon I\to\R$ satisfy for all $r\in I$ that $A\p{r}=P\p{r,u\p{r}}$ \cfload.
Then we denote by $\mathcal R_{g,p,P}\br{u}\colon I\to\R^d$ the
function which satisfies for all $r\in I$ that
\begin{equation}\llabel{residual}
 \mathcal R_{g,p,P}\br{u}\p{r}
 =P_u\p{r,u\p{r}}+\inertia_{g,p}\p{r,u\p{r},\p{\Euler u}\p{r},\p{\Euler^2u}\p{r},A\p{r},\p{\Euler A}\p{r}}\ifnocf.
\end{equation}
\cfout[.]
\end{athm}

\begin{athm}{setting}{set:polar}
Let $d\in\N$, $a\in\p{0,\infty}$, $p\in\co{2,\infty}$, let $n=d+1$,
let $\Omega=\set{x\in\R^n\colon\abs x<a}$, let $\mathcal S$ be a \PB,
assume that $\p{\p{0,\infty}\ni r\mapsto r^p\in\R}$ is \sdef{},
let $U\in\Cloc\p{\Omega,\R}$ be \sdef{} with $U\p{0}=0$ and $\p{\nabla U}\p{0}=0$,
let $\theta=\stereo_d$, let $\mathcal B=\set{u\in\R^d\colon\abs u\le1/4}$,
let $b=p-2$, let $\gamma=1+p/2$, let
$P\colon\p{0,a}\times\R^d\to\R$ satisfy for all $r\in\p{0,a}$, $u\in\R^d$
that $P\p{r,u}=r^{-p}U\p{r\theta\p{u}}$, let $A,\mu\in C\p{\p{0,a},\R}$ satisfy
for all $r\in\p{0,a}$ that
\begin{equation}\llabel{minimum}
 A\p{r}=-r^{-p}\min_{x\in\R^n,\ \abs x=r}U\p{x}
 \qquad\text{and}\qquad
 \mu\p{r}=\min_{u\in\mathcal B}\p{P\p{r,u}+A\p{r}+\abs u^2},
\end{equation}
and assume $\limsup_{r\to0}\abs{A\p{r}-1}=0$ \cfload.
\end{athm}

\begin{athm}{lemma}{lem:profile}
\leavevmode\begingroup\raggedright
Assume \cref{set:polar} and for every $g\in C^2\p{\Omega,\Sym\p{n}}$ let
$\mathcal A_g=\set{e\in\R^n\colon e\text{ is an \admissible{} for }\p{g,U,0}}$ \cfload.
Then\par\endgroup
\begin{enumerate}[label=(\roman*)]
\item\llabel{bounds} there exist $\delta\in\p{0,a}$, $c\in\p{0,\infty}$ such
that for all $r\in\p{0,\delta}$, $u,v\in\mathcal B$ it holds that
\begin{equation}\llabel{lipschitz}
 \abs{P\p{r,u}-P\p{r,v}}+\abs{P_u\p{r,u}-P_u\p{r,v}}
 +\abs{\p{\radial P}\p{r,u}-\p{\radial P}\p{r,v}}\le cr^{-b}\abs{u-v}
\end{equation}
and
\item\llabel{direction} it holds for all $g\in C^2\p{\Omega,\Sym\p{n}}$
with $g\p{0}=\mathbb I_n$ that
$\p{e_1\in\mathcal A_g}\Longleftrightarrow\p{\limsup_{r\to0}\mu\p{r}=0}$.
\end{enumerate}
\cfout
\end{athm}

\begin{aproof}
\argument{the chain rule; the assumption that for all $r\in\p{0,a}$,
 $u\in\R^d$ it holds that $P\p{r,u}=r^{-p}U\p{r\theta\p{u}}$}{
 that for all $r\in\p{0,a}$, $u\in\mathcal B$ it holds that
 \begin{equation}\llabel{derivatives}
 P_u\p{r,u}=r^{1-p}\theta'\p{u}^\top\p{\nabla U}\p{r\theta\p{u}}
 \quad\text{and}\quad
 \p{\radial P}\p{r,u}=-pP\p{r,u}+r^{1-p}\ip{\p{\nabla U}\p{r\theta\p{u}},\theta\p{u}}\dott
 \end{equation}}
\argument{\lref{derivatives}; the assumption that $U\in\Cloc\p{\Omega,\R}$;
 the assumption that $\p{\nabla U}\p{0}=0$; the mean value theorem;
 the fact that $\theta\in C^\infty\p{\R^d,\R^n}$}{
 \lref{lipschitz}\dott}
In the following let $g\in C^2\p{\Omega,\Sym\p{n}}$ satisfy $g\p{0}=\mathbb I_n$ and let
\begin{equation}\llabel{sequences}
 \mathcal X=\set{\p{r,u}\in\p{0,a}^\N\times\mathcal B^\N\colon
 \limsup_{j\to\infty}\p{r_j+\abs{u_j}+\abs{P\p{r_j,u_j}+1}}=0}\ifnocf.
\end{equation}
\cfload[.]
\argument{\cref{lem:pbm-depth}; \cref{set:polar.minimum}; \lref{sequences};
 the assumption that $\limsup_{r\to0}\abs{A\p{r}-1}=0$;
 the fact that $\p{\normalx_{g,0}}'\p{0}=\mathbb I_n$;
 the fact that $\theta$ is a diffeomorphism onto
 $\set{x\in\R^n\backslash\set{-e_1}\colon\abs x=1}$}{
 that $\p{e_1\in\mathcal A_g}\Longleftrightarrow\p{\mathcal X\ne\varnothing}$\dott}
\argument{\lref{sequences}; \cref{set:polar.minimum}; the extreme value theorem;
 the fact that $\mu$ is \sdef{}; the o-minimal monotonicity theorem;
 the assumption that $\limsup_{r\to0}\abs{A\p{r}-1}=0$}{
 that $\p{\mathcal X\ne\varnothing}\Longleftrightarrow\p{\limsup_{r\to0}\mu\p{r}=0}$\dott}
\end{aproof}

\begin{athm}{lemma}{lem:angular-coefficients}
Let $d\in\N$, $p\in\co{2,\infty}$, let $n=d+1$, let
$\xi=\p{0,0,0,-1,0}\in\R^d\times\R^d\times\R^d\times\R\times\R$,
let $\pi\colon\R^{3d+2}\to\R^{2d+1}$ satisfy for all
$x=\p{u,y,z,A,F}\in\R^{3d+2}$ that $\pi x=\p{u,y,A}$,
and for every $a\in\p{0,\infty}$ let $\Omega_a=\set{q\in\R^n\colon\abs q<a}$ \cfload.
Then there exist $\delta\in\p{0,1/2}$, $\beta\in\co{1,\infty}$ such that
for all $a\in\p{0,\infty}$, $g\in C^2\p{\Omega_a,\Sym\p{n}}$ with $g\p{0}=\mathbb I_n$
there exists $\rho\in\p{0,a}$ such that
\begin{enumerate}[label=(\roman*)]
\item\llabel{matrix} it holds for all $r\in\p{0,\rho}$, $x\in \ball_\delta\p{\xi}$ that
\begin{equation}\llabel{uniform}
 \mathbb I_d\preceq\linertia_g\p{r,\pi x}\preceq3\mathbb I_d
 \qquad\text{and}\qquad
 \opnorm{\partial_x\inertia_{g,p}\p{r,x}}
 +\opnorm{\partial_x\p{\linertia_g\p{r,\pi x}}}\le\beta,
\end{equation}
\item\llabel{zero} it holds that
$\limsup_{r\searrow0}\sup_{x\in \ball_\delta\p{\xi}}
 \opnorm{\p{\radial\linertia_g}\p{r,\pi x}}=0
 $ and $\limsup_{r\searrow0}\opnorm{\linertia_g\p{r,\pi\xi}-2\mathbb I_d}=0$,
and
\item\llabel{jet} it holds for all $m\in\N\cap\co{2,\infty}$, $b\in\p{0,\infty}$, $G\in C^\infty\p{\Omega_b,\Sym\p{n}}$
with $g\in C^m\p{\Omega_a,\Sym\p{n}}$ and $\jet_0^{m-1}g=\jet_0^{m-1}G$ that
$\limsup_{r\searrow0}r^{-m}\p{\sup_{x\in \ball_\delta\p{\xi}}
 \abs{\inertia_{g,p}\p{r,x}-\inertia_{G,p}\p{r,x}}}<\infty$.
\end{enumerate}
\cfout
\end{athm}

\begin{aproof}
Throughout this proof let $\theta=\stereo_d$, let
$\mathcal M=\set{B\in\R^{n\times n}\colon\opnorm{B-\mathbb I_n}<1/2}$, let
$\mathcal T=\R^{n\times n\times n}$, and let
$H\colon\R^d\times\R^d\to\R$ satisfy for all $u,y\in\R^d$ that
$H\p{u,y}=\p{1+\abs{\theta'\p{u}y}^2}^{1/2}$ \cfload.
\argument{the fact that for all $u\in\R^d$ it holds that $\abs{\theta\p{u}}=1$;
 the fact that $\theta'\p{0}^\top\theta'\p{0}=\mathbb I_d$; the product rule}{
 that for all $u\in\R^d$ it holds that
 \begin{equation}\llabel{zero-jet}
 H\p{u,0}=1,\qquad H_y\p{u,0}=0,\qquad\text{and}\qquad
 \p{\Hess_y H}\p{0,0}=\mathbb I_d\dott
 \end{equation}}
\argument{\lref{zero-jet}; the fact that $\theta$ is analytic; the chain rule;
 the fact that for all $u,y\in\R^d$ it holds that $\abs{\theta\p{u}+\theta'\p{u}y}=H\p{u,y}$;
 the fact that for all $B\in\mathcal M$, $v\in\R^n$ it holds that
 $\ip{v,Bv}\ge\abs v^2/2$}{
 that there exist an analytic $\Psi\colon\R^{3d+2}\times\mathcal M\times\mathcal T\to\R^d$
 and an analytic $\Xi\colon\R^{2d+1}\times\mathcal M\to\R^{d\times d}$
 with $\Xi\p{\pi\xi,\mathbb I_n}=2\mathbb I_d$ such that for all
 $a\in\p{0,\infty}$, $g\in C^2\p{\Omega_a,\Sym\p{n}}$, $r\in\p{0,a}$,
 $x=\p{u,y,z,A,F}\in\R^{3d+2}$ with $g\p{r\theta\p{u}}\in\mathcal M$ it holds that
 \begin{equation}\llabel{dependence}
 \inertia_{g,p}\p{r,x}=\Psi\p{x,g\p{r\theta\p{u}},rg'\p{r\theta\p{u}}}
 \quad\text{and}\quad
 \linertia_g\p{r,\pi x}=\Xi\p{\pi x,g\p{r\theta\p{u}}}\dott
 \end{equation}}
\argument{\lref{dependence}; the fact that $\Xi\p{\pi\xi,\mathbb I_n}=2\mathbb I_d$;
 the extreme value theorem; the chain rule;
 the fact that for all $a\in\p{0,\infty}$, $g\in C^2\p{\Omega_a,\Sym\p{n}}$
 with $g\p{0}=\mathbb I_n$ it holds that
 $\limsup_{r\to0}\sup_{q\in\Omega_r}
 \p{\opnorm{g\p{q}-\mathbb I_n}+r\opnorm{g'\p{q}}+r^2\opnorm{g''\p{q}}}=0$}{
 \lref{uniform,zero}\dott}
In the following let $a,b\in\p{0,\infty}$,
$m\in\N\cap\co{2,\infty}$, $g\in C^m\p{\Omega_a,\Sym\p{n}}$,
$G\in C^\infty\p{\Omega_b,\Sym\p{n}}$ satisfy $g\p{0}=\mathbb I_n$ and
$\jet_0^{m-1}g=\jet_0^{m-1}G$ \cfload.
\argument{Taylor's theorem; the assumption that $\jet_0^{m-1}g=\jet_0^{m-1}G$}{
 that
 \begin{equation}\llabel{metric}
 \textstyle \limsup_{r\to0}r^{-m}\p[\big]{\sup_{q\in\Omega_r}
 \p{\opnorm{g\p{q}-G\p{q}}+r\opnorm{g'\p{q}-G'\p{q}}}}<\infty\dott
 \end{equation}}
\argument{\lref{metric}; \lref{dependence}; the mean value theorem}{
 \lref{jet}\dott}
\end{aproof}

\begin{athm}{lemma}{lem:recovery}
Let $d\in\N$, $a,\alpha\in\p{0,\infty}$, $p\in\co{2,\infty}$, let $n=d+1$,
let $\Omega=\set{x\in\R^n\colon\abs x<a}$, let $g\in C^2\p{\Omega,\Sym\p{n}}$,
$U\in\Cloc\p{\Omega,\R}$ satisfy $g\p{0}=\mathbb I_n$, $U\p{0}=0$, and
$\limsup_{s\to0}\abs{s^{-p}\depth_{g,U,0}\p{s}-\alpha}=0$,
let $\theta=\stereo_d$, let $P\colon\p{0,a}\times\R^d\to\R$ satisfy
for all $r\in\p{0,a}$, $u\in\R^d$ that $P\p{r,u}=r^{-p}U\p{r\theta\p{u}}$,
and let $u\in C^2\p{\p{0,a},\R^d}$ satisfy $\residual_{g,p,P}\br{u}=0$ and
\begin{equation}\llabel{goal}
 \limsup_{r\to0}\p{\abs{u\p{r}}+\abs{\p{\Euler u}\p{r}}+\abs{P\p{r,u\p{r}}+\alpha}}=0\ifnocf.
\end{equation}
\cfload[.]
Then there exists $q\in C^2\p{\oc{-\infty,0},\Omega}$ such that $q$ is a \escape{} for $\p{g,U,0,e_1}$ \cfout.
\end{athm}

\begin{aproof}
Throughout this proof let $y=\Euler u$, let
$\p{x,A,H}\colon\p{0,a}\to\Omega\times\R\times\p{0,\infty}$ satisfy for all
$r\in\p{0,a}$ that $x\p{r}=r\theta\p{u\p{r}}$, $A\p{r}=P\p{r,u\p{r}}$, and
$H\p{r}=\factorH_g\p{r,u\p{r},y\p{r}}$, let
$\mathcal O=\set{\p{r,v,w}\in\p{0,a}\times\R^d\times\R^d\colon P\p{r,v}<0}$,
let $F\colon\mathcal O\to\p{0,\infty}$ satisfy for all $\p{r,v,w}\in\mathcal O$
that $F\p{r,v,w}=r^{1+p/2}\p{-2P\p{r,v}}^{1/2}\factorH_g\p{r,v,w}$, let
$\mathcal A=\set{\p{z,h}\in\Omega\times\p{\R^n\backslash\set{0}}\colon U\p{z}<0}$,
and let $J\colon\mathcal A\to\p{0,\infty}$ satisfy for all $\p{z,h}\in\mathcal A$
that $J\p{z,h}=\p{-2U\p{z}\ip{h,g\p{z}h}}^{1/2}$ \cfload.
\argument{\lref{goal}; the fact that $\theta\p{0}=e_1$; the chain rule;
 \cref{lem:normal-ball}; the assumption that $g\p{0}=\mathbb I_n$}{
 that $\limsup_{r\to0}\p{\abs{x'\p{r}-e_1}+\abs{H\p{r}-1}}=0$ and
 that there exists $R\in\p{0,a}$ such that $\sup_{r\in\oc{0,R}}A\p{r}<0$ and
 $x\p{\oc{0,R}}\subseteq\Dom\p{\normalx_{g,0}}$\dott}
In the following let $T\colon\oc{0,R}\to\R$ satisfy for all $r\in\oc{0,R}$ that
\begin{equation}\llabel{time}
 T\p{r}=-\int_r^R\frac{H\p{v}}{v^{p/2}\p{-2A\p{v}}^{1/2}}\dd v\ifnocf.
\end{equation}
\cfload[.]
\argument{\lref{time}; \lref{goal}; the integral comparison test;
 the assumption that $p\ge2$; the fact that $\limsup_{r\to0}\abs{H\p{r}-1}=0$}{
 that $T\p{\oc{0,R}}=\oc{-\infty,0}$ and that $\inf_{r\in\oc{0,R}}T'\p{r}>0$\dott}
In the following let $\rho=T^{-1}$, let $q=x\circ\rho$, let
$M=\p{g\circ q}\Cov^g_{\dot q}\dot q+\p{\nabla U}\circ q$,
let $\xi\colon\oc{0,R}\to\mathcal O$ and $\zeta\colon\oc{0,R}\to\mathcal A$
satisfy for all $r\in\oc{0,R}$ that $\xi\p{r}=\p{r,u\p{r},y\p{r}}$ and
$\zeta\p{r}=\p{x\p{r},\p{\Euler x}\p{r}}$ \cfload.
\argument{\lref{time}; \lref{goal}; the inverse function theorem;
 the fact that for all $r\in\oc{0,R}$ it holds that
 $\ip{x'\p{r},g\p{x\p{r}}x'\p{r}}=\p{H\p{r}}^2$}{
 that for all $t\in\oc{-\infty,0}$ it holds that
 \begin{equation}\llabel{speed}
 \rho'\p{t}=\frac{\p{\rho\p{t}}^{p/2}\p{-2A\p{\rho\p{t}}}^{1/2}}{H\p{\rho\p{t}}}
 \qquad\text{and}\qquad \En_{g,U}\p{q\p{t},q'\p{t}}=0\dott
 \end{equation}}
\argument{the product rule; the chain rule; the assumption that
 $\residual_{g,p,P}\br{u}=0$}{
 that for all $r\in\oc{0,R}$ it holds that
 \begin{equation}\llabel{jacobi}
 \p{\Euler\p{F_w\circ\xi}}\p{r}-F_v\p{\xi\p{r}}
 =\frac{r^{1+p/2}H\p{r}}{\p{-2A\p{r}}^{1/2}}\residual_{g,p,P}\br{u}\p{r}=0\dott
 \end{equation}}
\argument{\lref{speed}; the chain rule; the fact that $q=x\circ\rho$}{
 that for all $t\in\oc{-\infty,0}$, $r\in\oc{0,R}$ with $r=\rho\p{t}$
 it holds that
 \begin{equation}\llabel{momentum}
 J_h\p{\zeta\p{r}}=g\p{q\p{t}}q'\p{t}
 \qquad\text{and}\qquad
 J_z\p{\zeta\p{r}}=\frac{r}{\rho'\p{t}}
 \p{\tfrac12\p{\nabla_z\ip{q'\p{t},g\p{z}q'\p{t}}}|_{z=q\p{t}}
       -\p{\nabla U}\p{q\p{t}}}\dott
 \end{equation}}
\argument{\lref{jacobi}; the chain rule; the product rule;
 the fact that for all $\p{r,v,w}\in\mathcal O$ it holds that
 $F\p{r,v,w}=J\p{r\theta\p{v},r\theta\p{v}+r\theta'\p{v}w}$}{
 that for all $r\in\oc{0,R}$ it holds that
 \begin{equation}\llabel{project}
 0=\p{\Euler\p{F_w\circ\xi}}\p{r}-F_v\p{\xi\p{r}}
 =r\theta'\p{u\p{r}}^\top\p{\p{\Euler\p{J_h\circ\zeta}}\p{r}-J_z\p{\zeta\p{r}}}\dott
 \end{equation}}
\argument{\lref{project}; \lref{momentum}; \lref{speed};
 the chain rule; the product rule}{
 that for all $t\in\oc{-\infty,0}$ it holds that
 \begin{equation}\llabel{components}
 \theta'\p{u\p{\rho\p{t}}}^\top M\p{t}=0
 \qquad\text{and}\qquad
 \ip{M\p{t},q'\p{t}}=\tfrac{\mathrm d}{\mathrm dt}\En_{g,U}\p{q\p{t},q'\p{t}}=0\dott
 \end{equation}}
\argument{\lref{components}; the fact that for all $t\in\oc{-\infty,0}$ it holds that
 $\ip{\theta\p{u\p{\rho\p{t}}},q'\p{t}}=\rho'\p{t}>0$;
 the fact that for all $v\in\R^d$ it holds that
 $\ker\p{\theta'\p{v}^\top}=\Span_\R\set{\theta\p{v}}$}{
 that $M=0$ and that $q$ is a \orbit{} for $\p{g,U}$\dott}
In the following let $X=\normalx_{g,0}\circ x|_{\oc{0,R}}$ and let
$S=\dg_g\p{0,x\p{\cdot}}|_{\oc{0,R}}$ \cfload.
\argument{\lref{goal}; the fact that $\p{\normalx_{g,0}}'\p{0}=\mathbb I_n$;
 the chain rule; the fact that for all $r\in\oc{0,R}$ it holds that
 $S\p{r}=\abs{X\p{r}}$}{
 that
 \begin{equation}\llabel{normal}
 \limsup_{r\to0}
 \p{\abs{X\p{r}/r-e_1}+\abs{X'\p{r}-e_1}+\abs{S'\p{r}-1}}=0\dott
 \end{equation}}
\argument{\lref{normal}; \lref{speed}; \lref{goal}; the fact that $M=0$;
 the fact that $\limsup_{t\to-\infty}\rho\p{t}=0$;
 the fact that $\limsup_{r\to0}\abs{H\p{r}-1}=0$;
 the assumption that $\limsup_{s\to0}\abs{s^{-p}\depth_{g,U,0}\p{s}-\alpha}=0$}{
 that there exists $b\in\oc{-\infty,0}$ such that
 $\p{\oc{-\infty,0}\ni t\mapsto q\p{b+t}\in\Omega}$ is a \escape{} for $\p{g,U,0,e_1}$\dott}
\end{aproof}

\begin{athm}{lemma}{lem:compact-orbits}
Let $d\in\N$, $a,\alpha\in\p{0,\infty}$, $p\in\co{2,\infty}$, let $n=d+1$,
let $\Omega=\set{x\in\R^n\colon\abs x<a}$, let $g\in C^2\p{\Omega,\Sym\p{n}}$,
$P\in\Cloc\p{\p{0,a}\times\R^d,\R}$, and let
$O=\set{\p{r,u,y}\in\p{0,a}\times\R^d\times\R^d\colon P\p{r,u}<0}$ \cfload.
Then
\begin{enumerate}[label=(\roman*)]
\item\llabel{local} there exists a locally Lipschitz continuous
$F\colon O\to\R^d$ such that for every interval with nonempty interior
$I\subseteq\p{0,a}$ and every $u\in C^2\p{I,\R^d}$ with
$\forall\,r\in I\colon\p{r,u\p{r},\p{\Euler u}\p{r}}\in O$ it holds that
\begin{equation}\llabel{spray}
 \p{\residual_{g,p,P}\br{u}=0}\Longleftrightarrow
 \p{\forall\,r\in I\colon \p{\Euler^2u}\p{r}=F\p{r,u\p{r},\p{\Euler u}\p{r}}}
\end{equation}
and
\item\llabel{compact} for all $R\in\p{0,a}$, $\psi\in C\p{\oc{0,R},\co{0,\infty}}$
with $\limsup_{r\to0}\psi\p{r}=0$ and with the property that
for all $\rho\in\p{0,R}$ there exists $u\in C^2\p{\br{\rho,R},\R^d}$ with
$\residual_{g,p,P}\br{u}=0$ such that for all $r\in\br{\rho,R}$ it holds that
\begin{equation}\llabel{assumption}
 \abs{u\p{r}}+\abs{\p{\Euler u}\p{r}}+\abs{P\p{r,u\p{r}}+\alpha}
 \le\min\set{\psi\p{r},\alpha/2}
\end{equation}
we have that there exists $u\in C^2\p{\oc{0,R},\R^d}$ with $\residual_{g,p,P}\br{u}=0$
such that for all $r\in\oc{0,R}$ it holds that
\begin{equation}\llabel{result}
 \abs{u\p{r}}+\abs{\p{\Euler u}\p{r}}+\abs{P\p{r,u\p{r}}+\alpha}
 \le\min\set{\psi\p{r},\alpha/2}.
\end{equation}
\end{enumerate}
\cfout
\end{athm}

\begin{aproof}
Throughout this proof let $H=\factorH_g$ and let $\theta=\stereo_d$ \cfload.
\argument{the chain rule; the strict Cauchy--Schwarz inequality;
 the fact that for all $u\in\R^d$ it holds that
 $\theta'\p{u}^\top\theta\p{u}=0$ and $\operatorname{rank}\p{\theta'\p{u}}=d$}{
 that for all $x=\p{r,u,y}\in O$, $v\in\R^d\backslash\set{0}$ it holds that
 \begin{equation}\llabel{positive}
 H\p{x}\ip{v,\p{\Hess_y H}\p{x}v}
 =\ip{\theta'\p{u}v,g\p{r\theta\p{u}}\theta'\p{u}v}-\ip{H_y\p{x},v}^2>0\dott
 \end{equation}}
In the following let $F\colon O\to\R^d$ satisfy for all $\p{r,u,y}\in O$,
$A\in\R$ with $A=P\p{r,u}$ that
\begin{equation}\llabel{formula}
 F\p{r,u,y}=-\p{\linertia_g\p{r,u,y,A}}^{-1}
 \p{P_u\p{r,u}+\inertia_{g,p}\p{r,u,y,0,A,\p{\radial P}\p{r,u}+\ip{P_u\p{r,u},y}}}\ifnocf.
\end{equation}
\cfload[.]
\argument{\lref{positive}; \lref{formula}; the assumption that
 $P\in\Cloc\p{\p{0,a}\times\R^d,\R}$;
 the assumption that $g\in C^2\p{\Omega,\Sym\p{n}}$; the chain rule}{
 \lref{local}\dott}
In the following let $R\in\p{0,a}$, $\psi\in C\p{\oc{0,R},\co{0,\infty}}$
satisfy $\limsup_{r\to0}\psi\p{r}=0$ and for every $j\in\N$ let
$\delta_j=\p{j+1}^{-1}R$ and let $w_j\in C^2\p{\br{\delta_j,R},\R^d}$ satisfy for all
$r\in\br{\delta_j,R}$ that $\residual_{g,p,P}\br{w_j}\p{r}=0$ and
\begin{equation}\llabel{family}
 \abs{w_j\p{r}}+\abs{\p{\Euler w_j}\p{r}}+\abs{P\p{r,w_j\p{r}}+\alpha}
 \le\min\set{\psi\p{r},\alpha/2}\ifnocf.
\end{equation}
\cfload[.]
\argument{\lref{spray}; \lref{family}; the extreme value theorem;
 the fact that $F$ is locally Lipschitz continuous}{
 that for all $k\in\N$ it holds that
 \begin{equation}\llabel{bounded}
 \textstyle \sup_{j\in\N,\ j\ge k}\sup_{r\in\br{\delta_k,R}}\abs{\p{\Euler^2w_j}\p{r}}
 \le\sup_{\substack{\p{r,u,y}\in O,\ \delta_k\le r\le R\\
 \abs u+\abs y\le\alpha/2,\ P\p{r,u}\le-\alpha/2}}
 \abs{F\p{r,u,y}}<\infty\dott
 \end{equation}}
\argument{\lref{bounded}; \lref{family}; the Arzel\`a--Ascoli theorem;
 the diagonal subsequence theorem; the fundamental theorem of calculus}{
 that there exist a strictly increasing $\nu\colon\N\to\N$ and
 $u\in C^1\p{\oc{0,R},\R^d}$ such that for all $k\in\N$ it holds that
 \begin{equation}\llabel{limit}
 \limsup_{j\to\infty}\sup_{r\in\br{\delta_k,R}}
 \p{\abs{w_{\nu\p{j}}\p{r}-u\p{r}}+\abs{\p{\Euler w_{\nu\p{j}}}\p{r}-\p{\Euler u}\p{r}}}=0\dott
 \end{equation}}
\argument{\lref{limit}; \lref{family}; \lref{spray};
 the fundamental theorem of calculus; the Heine--Cantor theorem}{
 that $u\in C^2\p{\oc{0,R},\R^d}$, $\residual_{g,p,P}\br{u}=0$, and
 $\forall\,r\in\oc{0,R}\colon\abs{u\p{r}}+\abs{\p{\Euler u}\p{r}}+\abs{P\p{r,u\p{r}}+\alpha}
 \le\min\set{\psi\p{r},\alpha/2}$\dott}
\argument{\lref{assumption}; \lref{family}; \lref{limit}; the axiom of choice}{
 \lref{compact}\dott}
\end{aproof}

\begin{athm}{lemma}{lem:extend-angular}
Let $d\in\N$, $a\in\p{0,\infty}$, $p\in\co{2,\infty}$, let $n=d+1$,
let $\Omega=\set{x\in\R^n\colon\abs x<a}$, let $g\in C^2\p{\Omega,\Sym\p{n}}$,
$P\in\Cloc\p{\p{0,a}\times\R^d,\R}$, $c\in C^2\p{\p{0,a},\R^d}$,
$b\in\p{0,a}$, $\omega,\psi\in C\p{\p{0,b},\p{0,\infty}}$ satisfy
\begin{equation}\llabel{initial}
 \limsup_{r\to0}\psi\p{r}=0
 \qquad\text{and}\qquad
 \sup_{r\in\p{0,b}}P\p{r,c\p{r}}<0,
\end{equation}
let $\xi\colon\p{0,b}\times\R^d\times\R^d\to\co{0,\infty}$ satisfy for all
$r\in\p{0,b}$, $x,y\in\R^d$ that $\xi\p{r,x,y}=\abs{x-c\p{r}}+\abs{y-\p{\Euler c}\p{r}}$,
and assume for all $\rho\in\p{0,b}$, $s\in\p{\rho,b}$, $u\in C^2\p{\br{\rho,s},\R^d}$ with $\residual_{g,p,P}\br{u}=0$, $\xi\p{\rho,u\p{\rho},\p{\Euler u}\p{\rho}}=0$, and
$\forall\,r\in\br{\rho,s}\colon\xi\p{r,u\p{r},\p{\Euler u}\p{r}}\le\omega\p{r}$ that
\begin{equation}\llabel{improvement}
 \xi\p{s,u\p{s},\p{\Euler u}\p{s}}\le\omega\p{s}/2\qquad\text{and}\qquad
 \abs{u\p{s}}+\abs{\p{\Euler u}\p{s}}+\abs{P\p{s,u\p{s}}+1}\le\psi\p{s}\ifnocf.
\end{equation}
\cfload[.]
Then there exist $R\in\p{0,b}$, $u\in C^2\p{\oc{0,R},\R^d}$ with
$\residual_{g,p,P}\br{u}=0$ such that for all $r\in\oc{0,R}$ it holds that
\begin{equation}\llabel{solution}
 \abs{u\p{r}}+\abs{\p{\Euler u}\p{r}}+\abs{P\p{r,u\p{r}}+1}\le\psi\p{r}\ifnocf.
\end{equation}
\cfout[.]
\end{athm}

\begin{aproof}
Throughout this proof let $R\in\p{0,b}$ satisfy $\sup_{r\in\oc{0,R}}\psi\p{r}<1/2$
and let $\rho\in\p{0,R}$ \cfload.
\argument{\lref{initial}; \itref{lem:compact-orbits}{local};
 the Picard--Lindel\"of theorem; the fact that $\omega\p{\rho}>0$}{
 that there exist $\sigma\in\oc{\rho,b}$, $u\in C^2\p{\co{\rho,\sigma},\R^d}$
 with $\residual_{g,p,P}\br{u}=0$, $u\p{\rho}=c\p{\rho}$, and
 $\p{\Euler u}\p{\rho}=\p{\Euler c}\p{\rho}$ such that $u$ is a maximal forward
 solution of $\residual_{g,p,P}\br{u}=0$ in
 $\set{\p{r,x,y}\in\p{0,b}\times\R^d\times\R^d\colon
 \p{P\p{r,x}<0}\land\p{\abs{x-c\p{r}}+\abs{y-\p{\Euler c}\p{r}}<\omega\p{r}}}$
 for the state $\p{u,\Euler u}$\dott}
In the following let $I=\co{\rho,\sigma}\cap\br{\rho,R}$ \cfload.
\argument{\lref{improvement}; the fact that $\xi\p{\rho,u\p{\rho},\p{\Euler u}\p{\rho}}=0$;
 the fact that $\forall\,r\in I\colon\xi\p{r,u\p{r},\p{\Euler u}\p{r}}<\omega\p{r}$;
 the fact that $u$ and $\psi$ are continuous}{
 that for all $r\in I$ it holds that
 \begin{equation}\llabel{strict}
 \xi\p{r,u\p{r},\p{\Euler u}\p{r}}\le\omega\p{r}/2\qquad\text{and}\qquad
 \abs{u\p{r}}+\abs{\p{\Euler u}\p{r}}+\abs{P\p{r,u\p{r}}+1}\le\psi\p{r}<1/2\dott
 \end{equation}}
\argument{\lref{strict}; \itref{lem:compact-orbits}{local};
 the fact that $\inf_{r\in\br{\rho,R}}\omega\p{r}>0$;
 the continuation theorem for ordinary \DEs}{
 that $\sigma>R$\dott}
\argument{\lref{strict}; the fact that $I=\br{\rho,R}$;
 \itref{lem:compact-orbits}{compact}; \lref{initial}}{\lref{solution}\dott}
\end{aproof}

\subsection{Quadratic depth}\label{sec:lip-quadratic}

\begin{athm}{proposition}{prop:quadratic}
Assume \cref{set:polar}, assume $p=2$ and $\limsup_{r\to0}\mu\p{r}=0$,
and let $g\in C^2\p{\Omega,\Sym\p{n}}$ satisfy $g\p{0}=\mathbb I_n$ \cfload.
Then there exists $q\in C^2\p{\oc{-\infty,0},\Omega}$ such that $q$ is a \escape{} for $\p{g,U,0,e_1}$ \cfout.
\end{athm}

\begin{aproof}
\argument{the assumption that $U\in\Cloc\p{\Omega,\R}$;
 the assumption that $\p{\nabla U}\p{0}=0$; the chain rule;
 the assumption that $p=2$}{
 that \llabel{gradient}$\limsup_{r\to0}\abs{P_u\p{r,0}}
 \le\limsup_{r\to0}r^{-1}\abs{\p{\nabla U}\p{re_1}}<\infty$\dott}
\argument{\lref{gradient}; \cref{lem:profile.lipschitz}; \cref{set:polar.minimum};
 the assumption that $p=2$; the assumption that $\limsup_{r\to0}\mu\p{r}=0$;
 the assumption that $\limsup_{r\to0}\abs{A\p{r}-1}=0$}{
 that $\limsup_{r\to0}\abs{P\p{r,0}+1}=0$ and
 \begin{equation}\llabel{bounded}
 \limsup_{r\to0}\sup_{u\in\mathcal B}\p{\abs{P\p{r,u}}+\abs{P_u\p{r,u}}}<\infty\dott
 \end{equation}}
\argument{the extreme value theorem; the definable choice theorem;
 the $C^1$ cell decomposition theorem; the fact that $\radial P$ is \sdef{}}{
 that there exist $\sigma\in\p{0,a}$ and an \sdef{} $v\in C^1\p{\p{0,\sigma},\mathcal B}$
 such that for all $r\in\p{0,\sigma}$ it holds that
 \begin{equation}\llabel{maximum}
 \abs{\p{\radial P}\p{r,v\p{r}}}=\max_{u\in\mathcal B}\abs{\p{\radial P}\p{r,u}}\dott
 \end{equation}}
In the following let $f\colon\p{0,\sigma}\to\R$ satisfy for all $r\in\p{0,\sigma}$
that $f\p{r}=P\p{r,v\p{r}}$ \cfload.
\argument{\lref{bounded}; the o-minimal monotonicity theorem;
 the fact that $f$ and $v$ are \sdef{}; the fundamental theorem of calculus;
 the chain rule}{
 that $\limsup_{r\to0}\p{\abs{\p{\Euler v}\p{r}}+\abs{\p{\Euler f}\p{r}}}=0$ and
 $\limsup_{r\to0}\abs{\p{\radial P}\p{r,v\p{r}}}=0$\dott}
\argument{\lref{maximum}; \cref{lem:power-law}; the o-minimal monotonicity theorem;
 the fact that $\limsup_{r\to0}\abs{\p{\radial P}\p{r,v\p{r}}}=0$;
 the fact that $\limsup_{r\to0}\abs{P\p{r,0}+1}=0$;
 the assumption that $\limsup_{r\to0}\abs{A\p{r}-1}=0$}{
 that there exist $\delta\in\oc{0,1}$, $c\in\p{0,\infty}$, $\eta\in\p{0,\sigma}$
 such that for all $r\in\p{0,\eta}$ it holds that
 \begin{equation}\llabel{small}
 \abs{P\p{r,0}+1}+\abs{A\p{r}-1}+\sup_{u\in\mathcal B}\abs{\p{\radial P}\p{r,u}}
 \le cr^\delta\dott
 \end{equation}}
In the following let $\mathcal O=\set{\p{r,u,y}\in\p{0,a}\times\R^d\times\R^d\colon P\p{r,u}<0}$
and let $F\colon\mathcal O\to\R$ and $M\colon\mathcal O\to\R$ satisfy for all
$\p{r,u,y}\in\mathcal O$ that $F\p{r,u,y}=\p{-2P\p{r,u}}^{1/2}\factorH_g\p{r,u,y}$ and
$M\p{r,u,y}=F\p{r,u,y}-\ip{y,F_y\p{r,u,y}}$ \cfload.
\argument{\lref{small}; \lref{bounded}; the assumption that $g\p{0}=\mathbb I_n$;
 the mean value theorem; the fact that $\theta'\p{0}^\top\theta'\p{0}=\mathbb I_d$;
 the fact that $\delta\le1$}{
 that there exist $\beta\in\co{1+c,\infty}$, $\epsilon\in\p{0,1/4}$,
 $\tau\in\p{0,\eta}$ such that for all $r\in\p{0,\tau}$, $u,y\in\R^d$
 with $\abs u+\abs y\le\epsilon$ it holds that
 \begin{equation}\llabel{convex}
 -3/2<P\p{r,u}<-1/2,\qquad \abs{P_u\p{r,u}}\le\beta,\qquad
 \p{\Hess_y F}\p{r,u,y}\succeq\beta^{-1}\mathbb I_d,
 \end{equation}
 \begin{equation}\llabel{radial}
 \abs{\p{\radial F}\p{r,u,y}}+\abs{F_y\p{r,u,0}}\le\beta r^\delta,
 \qquad\text{and}\qquad
 \abs{F\p{r,u,0}-\p{-2P\p{r,u}}^{1/2}}\le\beta r^\delta\dott
 \end{equation}}
\argument{\lref{convex}; \lref{radial}; \lref{small}; the fundamental theorem of calculus;
 the fact that for all $\p{r,u,y}\in\mathcal O$ it holds that
 $M_y\p{r,u,y}=-\p{\Hess_y F}\p{r,u,y}y$ and $P\p{r,u}\ge-A\p{r}$}{
 that for all $r\in\p{0,\tau}$, $u,y\in\R^d$ with $\abs u+\abs y\le\epsilon$
 it holds that
 \begin{equation}\llabel{upper}
 M\p{r,u,y}\le\sqrt2+3\beta r^\delta-\p{2\beta}^{-1}\abs y^2
 \qquad\text{and}\qquad M\p{r,0,0}\ge\sqrt2-3\beta r^\delta\dott
 \end{equation}}
In the following let $K=\beta\p{12+2\p{1+\gamma}/\delta}^{1/2}$,
let $L=\beta+K+2\p{1+\beta}K/\delta$, let $\rho\in\p{0,\tau}$,
$s\in\p{\rho,\tau}$, $u\in C^2\p{\br{\rho,s},\R^d}$ satisfy
$\residual_{g,p,P}\br{u}=0$, $u\p{\rho}=\p{\Euler u}\p{\rho}=0$, and
$\sup_{r\in\br{\rho,s}}\p{\abs{u\p{r}}+\abs{\p{\Euler u}\p{r}}}\le\epsilon$,
let $y=\Euler u$, let $\xi\colon\br{\rho,s}\to\mathcal O$ satisfy for all
$r\in\br{\rho,s}$ that $\xi\p{r}=\p{r,u\p{r},y\p{r}}$, and let $W=M\circ\xi$ \cfload.
\argument{\lref{convex}; \lref{radial}; the product rule; the chain rule;
 the assumption that $\residual_{g,p,P}\br{u}=0$}{
 that for all $r\in\br{\rho,s}$ it holds that
 \begin{equation}\llabel{monotonicity}
 \p{\Euler W}\p{r}=\p{\radial F}\p{\xi\p{r}}+\gamma\ip{y\p{r},F_y\p{\xi\p{r}}}
 \ge-\p{1+\gamma}\beta r^\delta\dott
 \end{equation}}
\argument{\lref{monotonicity}; \lref{upper}; the fundamental theorem of calculus;
 the assumption that $u\p{\rho}=\p{\Euler u}\p{\rho}=0$}{
 that for all $r\in\br{\rho,s}$ it holds that
 \begin{equation}\llabel{estimate}
 \abs{\p{\Euler u}\p{r}}\le Kr^{\delta/2}
 \qquad\text{and}\qquad \abs{u\p{r}}\le\p{2K/\delta}r^{\delta/2}\dott
 \end{equation}}
\argument{\lref{estimate}; \lref{convex}; \lref{small}; the mean value theorem}{
 that $\abs{u\p{s}}+\abs{\p{\Euler u}\p{s}}+\abs{P\p{s,u\p{s}}+1}\le Ls^{\delta/2}$\dott}
\argument{\cref{lem:extend-angular}; \lref{estimate}; \lref{small}; \lref{convex};
 the fact that $\limsup_{r\searrow0}Lr^{\delta/2}=0$}{
 that there exist $R\in\p{0,\tau}$, $w\in C^2\p{\oc{0,R},\R^d}$ with
 $\residual_{g,p,P}\br{w}=0$ such that for all $r\in\oc{0,R}$ it holds that
 $\abs{w\p{r}}+\abs{\p{\Euler w}\p{r}}+\abs{P\p{r,w\p{r}}+1}\le Lr^{\delta/2}$\dott}
\argument{\cref{lem:pbm-depth}; \cref{lem:recovery};
 the assumption that $\limsup_{r\to0}\abs{A\p{r}-1}=0$;
 the fact that $\delta>0$}{
 that there exists $q\in C^2\p{\oc{-\infty,0},\Omega}$ such that
 $q$ is a \escape{} for $\p{g,U,0,e_1}$\dott}
\end{aproof}

\subsection{A finite-order criterion for directional escape}\label{sec:lip-criterion}

\begin{athm}{definition}{def:transport}
Let $d,B,N\in\N$, $a\in\p{0,1}$, $\lambda\in\br{1,B}$, $k\in\p{0,\infty}$
satisfy $N>B$, let $O\subseteq\p{0,\infty}\times\R^d$ be open with
$\p{0,a}\times\R^d\subseteq O$, let
$Q=\set{\p{r,z}\in\p{0,a}\times\R^d\colon\abs z<2r^B}$, let
$P\in\Cloc\p{O,\R}$, $c\in C^2\p{\p{0,a},\R^d}$, $A\in C^1\p{\p{0,a},\R}$,
$h\in C^1\p{\p{0,a},\R^d}$, $V\in C^1\p{Q,\R}$, and let
$J\colon Q\to\R^d$ be locally Lipschitz continuous \cfload.
Then we say that $\p{\lambda,k,c,A,h,V,J}$ is a transport system of order
$\p{B,N}$ for $P$ if and only if
\begin{enumerate}[label=(\roman*)]
\item\llabel{excess} it holds for all $\p{r,z}\in Q$ that
$A\p{r}=P\p{r,c\p{r}}$, $h\p{r}=P_u\p{r,c\p{r}}$, and
\begin{equation}\llabel{values}
 V\p{r,z}=P\p{r,c\p{r}+z}-A\p{r}-\ip{h\p{r},z}+\lambda\abs z^2,
\end{equation}
\item\llabel{small} it holds that
\begin{equation}\llabel{limits}
 \limsup_{r\to0}\p{\abs{c\p{r}}+\abs{\p{\Euler c}\p{r}}+\abs{\p{\Euler^2 c}\p{r}}
 +\abs{A\p{r}+1}+\abs{\p{\Euler A}\p{r}}+\abs{h\p{r}}+\abs{\p{\Euler h}\p{r}}}=0,
\end{equation}
\item\llabel{field} it holds for all $\p{r,z}\in Q$ that
$V\p{r,z}\ge\abs z^2$, $\abs{J\p{r,z}}\le B\abs z$, and
\begin{equation}\llabel{transport}
 \abs{\p{\radial V}\p{r,z}+\ip{V_z\p{r,z},J\p{r,z}}}\le BV\p{r,z}+kr^{2N},
\end{equation}
and
\item\llabel{paths} it holds for every $l\in\p{0,a}$, $u\in\p{l,a}$,
every absolutely continuous $z\colon\br{l,u}\to\R^d$, and Lebesgue almost all
$r\in\p{l,u}$ with $\forall\,t\in\br{l,u}\colon\p{t,z\p{t}}\in Q$ that
$\abs{r\frac{\mathrm d}{\mathrm dr}J\p{r,z\p{r}}}
 \le B\p{\abs{z\p{r}}+r\abs{z'\p{r}}}$.
\end{enumerate}
\cfout
\end{athm}

\begin{athm}{definition}{def:approximation}
Let $d,B,N\in\N$, $p\in\R$ satisfy $2<p<B<N$, let $n=d+1$,
let $O\subseteq\p{0,\infty}\times\R^d$ be open, let
$G\in C^\infty\p{\R^n,\R^{n\times n}}$, $P\in\Cloc\p{O,\R}$,
and for every $a\in\p{0,1}$ let $\Omega_a=\set{x\in\R^n\colon\abs x<a}$,
let $D_a=\p{0,a}\times\R^d$, and let
$Q_a=\set{\p{r,z}\in D_a\colon\abs z<2r^B}$ \cfload.
Then we say that $\p{G,p,P}$ has an angular approximation of order $\p{B,N}$
if and only if there exist $a\in\p{0,1}$, $\lambda\in\br{1,B}$, $k\in\p{0,\infty}$,
$c\in C^2\p{\p{0,a},\R^d}$, $A\in C^1\p{\p{0,a},\R}$, $h\in C^1\p{\p{0,a},\R^d}$,
$V\in C^1\p{Q_a,\R}$ and a locally Lipschitz continuous $J\colon Q_a\to\R^d$
with $D_a\subseteq O$ and $G\p{\Omega_a}\subseteq\Sym\p{n}$ such that
\begin{enumerate}[label=(\roman*)]
\item\llabel{field} it holds that $\p{\lambda,k,c,A,h,V,J}$ is a \transdata{}
of order $\p{B,N}$ for $P$ and
\item\llabel{center} it holds for all $r\in\p{0,a}$ that
$\abs{\residual_{G|_{\Omega_a},p,P}\br{c}\p{r}}\le kr^N$.
\end{enumerate}
\cfout
\end{athm}

\begin{athm}{setting}{set:perturbation}
Let $d,N\in\N$, $p\in\p{2,\infty}$, $B\in\N\cap\p{p,\infty}$, $a\in\p{0,1}$, $\lambda\in\br{1,B}$,
$k\in\p{0,\infty}$, $\delta\in\p{0,1/2}$, $\beta\in\co{1,\infty}$,
let $K_0=100\beta^2\p{B+1}^2$, let $K_1=100K_0\p{B+1}^2$,
assume $N>K_1$, let $n=d+1$, let $\Omega=\set{x\in\R^n\colon\abs x<a}$,
let $O=\p{0,a}\times\R^d$, let $Q=\set{\p{r,z}\in O\colon\abs z<2r^B}$,
let $g\in C^2\p{\Omega,\Sym\p{n}}$, $P\in\Cloc\p{O,\R}$,
$c\in C^2\p{\p{0,a},\R^d}$, $A\in C^1\p{\p{0,a},\R}$,
$h\in C^1\p{\p{0,a},\R^d}$, $V\in C^1\p{Q,\R}$,
let $J\colon Q\to\R^d$ be locally Lipschitz continuous,
assume that $\p{\lambda,k,c,A,h,V,J}$ is a \transdata{} of order $\p{B,N}$
for $P$, assume
\begin{equation}\llabel{lip}
 \textstyle \limsup_{r\to0}r^{p-2}
 \br[\big]{\sup_{x,y\in \ball_{1/4}\p{0},\ x\ne y}\frac{\abs{P_u\p{r,x}-P_u\p{r,y}}}{\abs{x-y}}}<\infty,
\end{equation}
let $\xi=\p{0,0,0,-1,0}\in\R^d\times\R^d\times\R^d\times\R\times\R$,
let $\pi\colon\R^{3d+2}\to\R^{2d+1}$ satisfy for all
$x=\p{u,y,z,s,t}\in\R^{3d+2}$ that $\pi x=\p{u,y,s}$, assume for all
$r\in\p{0,a}$, $x\in \ball_\delta\p{\xi}$ that
\begin{equation}\llabel{coefficient}
 \mathbb I_d\preceq\linertia_g\p{r,\pi x}\preceq3\mathbb I_d
 \qquad\text{and}\qquad
 \opnorm{\partial_x\inertia_{g,p}\p{r,x}}+\opnorm{\partial_x\p{\linertia_g\p{r,\pi x}}}\le\beta,
\end{equation}
let $\Lambda\colon\p{0,a}\to\R^{d\times d}$ satisfy for all $r\in\p{0,a}$
that $\Lambda\p{r}=\linertia_g\p{r,c\p{r},\p{\Euler c}\p{r},A\p{r}}$,
assume for all $r\in\p{0,a}$ that
\begin{equation}\llabel{center}
 \opnorm{\p{\Euler\Lambda}\p{r}}\le1
 \qquad\text{and}\qquad\abs{\residual_{g,p,P}\br{c}\p{r}}\le kr^N,
\end{equation}
and let $\chi\colon\R^d\times\R^d\to\co{0,\infty}$ satisfy for all
$z,y\in\R^d$ that $\chi\p{z,y}=\abs z+\abs y$ \cfload.
\end{athm}

\begin{athm}{lemma}{lem:angular-error}
Assume \cref{set:perturbation}, let $T=\set{\p{r,z,y}\in Q\times\R^d\colon
\chi\p{z,y}\le r^B}$, let $X\colon T\to\R^{3d+2}$ satisfy for all
$\p{r,z,y}\in T$ that
\begin{equation}\llabel{state}
 X\p{r,z,y}=\p[\Bigg]{\begin{aligned}
 &c\p{r}+z,\p{\Euler c}\p{r}+y,0,P\p{r,c\p{r}+z},\\
 &\p{\radial P}\p{r,c\p{r}+z}+\ip{P_u\p{r,c\p{r}+z},\p{\Euler c}\p{r}+y}
 \end{aligned}},
\end{equation}
and let $L\colon T\to\R^{d\times d}$ and $\mathcal K\colon T\to\R^d$
satisfy for all $t=\p{r,z,y}\in T$ that
$L\p{t}=\linertia_g\p{r,\pi X\p{t}}$ and $\mathcal K\p{t}=\inertia_{g,p}\p{r,X\p{t}}$ \cfload.
Then there exist $b\in\p{0,a}$, $\alpha\in\p{0,\infty}$ such that
\begin{enumerate}[label=(\roman*)]
\item\llabel{state-estimate} it holds for all $\p{r,z,y}\in T$ with $r<b$ that
$\mathbb I_d\preceq\Lambda\p{r}\preceq3\mathbb I_d$ and $\abs{P\p{r,c\p{r}+z}-A\p{r}}\le 3\abs z$
and
\item\llabel{displacement} it holds for all $t=\p{r,z,y}\in T$, $w\in\R^d$
with $r<b$ and $L\p{t}\p{\p{\Euler^2c}\p{r}+w}+\mathcal K\p{t}+P_u\p{r,c\p{r}+z}=0$ that
$\abs{\Lambda\p{r}w+V_z\p{r,z}}\le K_0\chi\p{z,y}+\alpha r^N$.
\end{enumerate}
\cfout
\end{athm}

\begin{aproof}
Throughout this proof let $Z\colon\p{0,a}\to\R^{3d+2}$ satisfy for all
$r\in\p{0,a}$ that $Z\p{r}=X\p{r,0,0}$ and let $F\colon T\to\R^d$ satisfy
for all $t=\p{r,z,y}\in T$ that
\begin{equation}\llabel{forcing}
 F\p{t}=2\lambda z-\residual_{g,p,P}\br{c}\p{r}
 -\p{L\p{t}-\Lambda\p{r}}\p{\Euler^2c}\p{r}-\mathcal K\p{t}+\mathcal K\p{r,0,0}\ifnocf.
\end{equation}
\cfload[.]
\argument{\cref{set:perturbation.lip}; the assumption that $B>p$;
 the assumption that $\p{\lambda,k,c,A,h,V,J}$ is a \transdata{} of order
 $\p{B,N}$ for $P$; the mean value theorem}{
 that there exists $\eta\in\p{0,a}$ such that for all $\p{r,z,y}\in T$
 with $r<\eta$ it holds that
 \begin{equation}\llabel{small}
 \abs{V_z\p{r,z}}\le1,\qquad
 \abs z^2\le V\p{r,z}\le\abs z,\qquad\text{and}\qquad
 \abs{P\p{r,c\p{r}+z}-A\p{r}}\le3\abs z\dott
 \end{equation}}
\argument{\lref{state}; the chain rule; the product rule;
 the assumption that $\p{\lambda,k,c,A,h,V,J}$ is a \transdata{} of order
 $\p{B,N}$ for $P$}{
 that for all $\p{r,z,y}\in T$ it holds that
 \begin{equation}\llabel{variation}
 \begin{split}
 \abs{X\p{r,z,y}-Z\p{r}}
 \le{}&\chi\p{z,y}+\abs{P\p{r,c\p{r}+z}-A\p{r}}+\abs{\p{\Euler h}\p{r}}\abs z\\
 &{}+\p{\abs{h\p{r}}+2\lambda\abs z}\abs y+BV\p{r,z}+kr^{2N}
 +\abs{V_z\p{r,z}}\p{\abs y+B\abs z}\dott
 \end{split}
 \end{equation}}
\argument{\lref{small}; \lref{variation}; the fact that
 $\limsup_{r\to0}\p{\abs{Z\p{r}-\xi}+\abs{h\p{r}}+\abs{\p{\Euler h}\p{r}}
 +\abs{\p{\Euler^2c}\p{r}}}=0$}{
 that there exists $\sigma\in\p{0,\eta}$ such that for all $\p{r,z,y}\in T$
 with $r<\sigma$ it holds that
 \begin{equation}\llabel{increment}
 X\p{r,z,y}\in \ball_\delta\p{\xi},\quad
 \abs{\p{\Euler^2c}\p{r}}\le1,\quad\text{and}\quad
 \abs{X\p{r,z,y}-Z\p{r}}\le12\p{B+1}\chi\p{z,y}+kr^{2N}\dott
 \end{equation}}
\argument{\lref{forcing}; \cref{set:perturbation.center,set:perturbation.coefficient};
 \lref{increment}; the mean value theorem; the assumption that $\lambda\le B$}{
 that for all $t=\p{r,z,y}\in T$ with $r<\sigma$ it holds that
 \begin{equation}\llabel{comparison}
 \abs{F\p{t}}+2\opnorm{L\p{t}-\Lambda\p{r}}\le K_0\chi\p{z,y}+10\beta kr^N\dott
 \end{equation}}
\argument{\lref{forcing}; the fact that for all $\p{r,z,y}\in T$ it holds that
 $V_z\p{r,z}=P_u\p{r,c\p{r}+z}-h\p{r}+2\lambda z$}{
 that for all $t=\p{r,z,y}\in T$, $w\in\R^d$ with
 $L\p{t}\p{\p{\Euler^2c}\p{r}+w}+\mathcal K\p{t}+P_u\p{r,c\p{r}+z}=0$ it holds that
 \begin{equation}\llabel{exact}
 L\p{t}w+V_z\p{r,z}=F\p{t}\dott
 \end{equation}}
In the following let $\alpha=10\beta k$ and let $b\in\p{0,\sigma}$
satisfy $K_0b^B+\alpha b^N\le1$ \cfload.
\argument{\lref{small}; \lref{increment}; \cref{set:perturbation.coefficient};
 \lref{comparison}; \lref{exact}}{
 that \llabel{bound}for all $t=\p{r,z,y}\in T$, $w\in\R^d$ with $r<b$ and
 $L\p{t}\p{\p{\Euler^2c}\p{r}+w}+\mathcal K\p{t}+P_u\p{r,c\p{r}+z}=0$ it holds that
 $\abs w\le2$\dott}
\argument{\lref{bound}; \lref{comparison}; \lref{exact}; the triangle inequality}{
 \lref{displacement}\dott}
\argument{\lref{small}; \lref{increment}; \cref{set:perturbation.coefficient}}{
 \lref{state-estimate}\dott}
\end{aproof}

\begin{athm}{lemma}{lem:angular-energy}
Assume \cref{set:perturbation} \cfload.
Then there exist $R\in\p{0,a}$, $u\in C^2\p{\oc{0,R},\R^d}$ with
$\residual_{g,p,P}\br{u}=0$ such that
\begin{equation}\llabel{conclusion}
 \limsup_{r\to0}\p{\abs{u\p{r}}+\abs{\p{\Euler u}\p{r}}+\abs{P\p{r,u\p{r}}+1}}=0\ifnocf.
\end{equation}
\cfout[.]
\end{athm}

\begin{aproof}
\argument{\cref{lem:angular-error}; the chain rule}{
 that there exist $\eta\in\p{0,a}$, $\alpha\in\p{0,\infty}$ such that for all
 $\rho\in\p{0,\eta}$, $s\in\p{\rho,\eta}$, $z\in C^2\p{\br{\rho,s},\R^d}$,
 $r\in\br{\rho,s}$ with $\residual_{g,p,P}\br{c+z}=0$ and
 $\chi\p{z\p{r},\p{\Euler z}\p{r}}\le r^B$ it holds that
 \begin{equation}\llabel{estimates}
 \mathbb I_d\preceq\Lambda\p{r}\preceq3\mathbb I_d,\qquad
 \abs{P\p{r,c\p{r}+z\p{r}}-A\p{r}}\le3\abs{z\p{r}},
 \end{equation}
 \begin{equation}\llabel{force}
 \text{and}\qquad
 \abs{\Lambda\p{r}\p{\Euler^2z}\p{r}+V_z\p{r,z\p{r}}}
 \le K_0\chi\p{z\p{r},\p{\Euler z}\p{r}}+\alpha r^N\dott
 \end{equation}}
In the following let $\gamma=k+\alpha^2$, let
$\sigma=2\p{B+1}\gamma^{1/2}\p{2N-K_1}^{-1/2}$, let $b\in\p{0,\eta}$ satisfy
$\sigma b^{N-B}\le1/2$ and $\sup_{r\in\p{0,b}}A\p{r}\le-1/2$,
let $\omega\colon\p{0,b}\to\p{0,\infty}$ and $\psi\colon\p{0,b}\to\p{0,\infty}$
satisfy for all $r\in\p{0,b}$ that
\begin{equation}\llabel{moduli}
 \omega\p{r}=r^B\qquad\text{and}\qquad
 \psi\p{r}=\abs{c\p{r}}+\abs{\p{\Euler c}\p{r}}+\abs{A\p{r}+1}+4\sigma r^N,
\end{equation}
let $\rho\in\p{0,b}$, $s\in\p{\rho,b}$, let $I=\br{\rho,s}$,
let $z\in C^2\p{I,\R^d}$ satisfy $\residual_{g,p,P}\br{c+z}=0$ and
$z\p{\rho}=\p{\Euler z}\p{\rho}=0$, let $\zeta\colon I\to\co{0,\infty}$ satisfy
for all $r\in I$ that $\zeta\p{r}=\chi\p{z\p{r},\p{\Euler z}\p{r}}$,
assume for all $r\in I$ that $\zeta\p{r}\le\omega\p{r}$, and let
$Y\colon I\to\R^d$, $w\colon I\to\R^d$, and $E\colon I\to\R$ satisfy
for all $r\in I$ that
\begin{equation}\llabel{energy}
 Y\p{r}=J\p{r,z\p{r}},\quad w\p{r}=\p{\Euler z}\p{r}-Y\p{r},\quad\text{and}\quad
 E\p{r}=\tfrac12\ip{w\p{r},\Lambda\p{r}w\p{r}}+V\p{r,z\p{r}}\ifnocf.
\end{equation}
\cfload[.]
\argument{\lref{energy}; \lref{estimates,force}; the assumption that
 $\p{\lambda,k,c,A,h,V,J}$ is a \transdata{} of order $\p{B,N}$ for $P$}{
 that $E\p{\rho}=0$, that $Y$ and $E$ are absolutely continuous,
 that for all $r\in I$ it holds that
 \begin{equation}\llabel{coercive}
 \abs{w\p{r}}^2\le2E\p{r}\qquad\text{and}\qquad
 \p{\zeta\p{r}}^2\le4\p{B+1}^2E\p{r},
 \end{equation}
 and that for Lebesgue almost all $r\in I$ it holds that
 $r\abs{Y'\p{r}}\le B\zeta\p{r}$\dott}
\argument{\lref{energy}; the product rule; the chain rule}{
 that for Lebesgue almost all $r\in I$ it holds that
 \begin{equation}\llabel{cancellation}
 \begin{split}
 rE'\p{r}={}&\ip{w\p{r},\Lambda\p{r}\p{\Euler^2z}\p{r}+V_z\p{r,z\p{r}}-r\Lambda\p{r}Y'\p{r}}\\
 &{}+\tfrac12\ip{w\p{r},\p{\Euler\Lambda}\p{r}w\p{r}}
 +\p{\radial V}\p{r,z\p{r}}+\ip{V_z\p{r,z\p{r}},Y\p{r}}\dott
 \end{split}
 \end{equation}}
\argument{\lref{cancellation}; \lref{coercive}; \lref{estimates,force};
 \cref{set:perturbation.center}; the fact that for Lebesgue almost all
 $r\in I$ it holds that $r\abs{Y'\p{r}}\le B\zeta\p{r}$;
 the assumption that $\p{\lambda,k,c,A,h,V,J}$ is a \transdata{}
 of order $\p{B,N}$ for $P$; Young's inequality}{
 that for Lebesgue almost all $r\in I$ it holds that
 \begin{equation}\llabel{linear}
 \begin{split}
 rE'\p{r}&\le\p{K_0+3B}\zeta\p{r}\abs{w\p{r}}+\tfrac32\abs{w\p{r}}^2
 +BV\p{r,z\p{r}}+\gamma r^{2N}\\
 &\le K_1 E\p{r}+\gamma r^{2N}\dott
 \end{split}
 \end{equation}}
\argument{\lref{linear}; \lref{coercive}; the fact that $E\p{\rho}=0$;
 the assumption that $N>K_1$; Gronwall's inequality}{
 that for all $r\in I$ it holds that
 \begin{equation}\llabel{gronwall}
 \frac{\p{\zeta\p{r}}^2}{4\p{B+1}^2}\le E\p{r}
 \le\gamma\int_\rho^r\p{r/t}^{K_1}t^{2N-1}\dd t
 \le\frac{\gamma r^{2N}}{2N-K_1}\dott
 \end{equation}}
\argument{\lref{moduli}; \lref{gronwall}; \lref{estimates,force};
 the fact that $\sigma b^{N-B}\le1/2$}{
 that for all $\tau\in\p{0,b}$, $t\in\p{\tau,b}$, $v\in C^2\p{\br{\tau,t},\R^d}$
 with $\residual_{g,p,P}\br{c+v}=0$, $v\p{\tau}=\p{\Euler v}\p{\tau}=0$, and
 $\forall\,r\in\br{\tau,t}\colon\chi\p{v\p{r},\p{\Euler v}\p{r}}\le\omega\p{r}$
 it holds that
 \begin{equation}\llabel{improved}
 \chi\p{v\p{t},\p{\Euler v}\p{t}}\le\sigma t^N\le\omega\p{t}/2
 \end{equation}
 \begin{equation}\llabel{smallness}
 \text{and}\qquad
 \abs{c\p{t}+v\p{t}}+\abs{\p{\Euler c}\p{t}+\p{\Euler v}\p{t}}
 +\abs{P\p{t,c\p{t}+v\p{t}}+1}\le\psi\p{t}\dott
 \end{equation}}
\argument{\lref{improved,smallness}; \cref{lem:extend-angular}; the fact that
 $\sup_{r\in\p{0,b}}A\p{r}\le-1/2$; the fact that $\limsup_{r\to0}\psi\p{r}=0$}{
 \lref{conclusion}\dott}
\end{aproof}

\begin{athm}{proposition}{prop:lip-criterion}
Let $d,B\in\N$, $p\in\R$ satisfy $2<p<B$, let $n=d+1$, and for every $a\in\p{0,1}$
let $\Omega_a=\set{q\in\R^n\colon\abs q<a}$ \cfload.
Then there exists $N\in\N\cap\p{B,\infty}$ such that for all
$a\in\p{0,1}$, $g\in C^N\p{\Omega_a,\Sym\p{n}}$, $G\in C^\infty\p{\R^n,\R^{n\times n}}$,
all open $O\subseteq\p{0,\infty}\times\R^d$, and all $P\in\Cloc\p{O,\R}$
with $g\p{0}=\mathbb I_n$ and $\jet_0^{N-1}g=\jet_0^{N-1}G$, with
\begin{equation}\llabel{lip}
 \textstyle \limsup_{r\to0}r^{p-2}
 \br[\big]{\sup_{x,y\in \ball_{1/4}\p{0},\ x\ne y}\frac{\abs{P_u\p{r,x}-P_u\p{r,y}}}{\abs{x-y}}}<\infty,
\end{equation}
and with the property that $\p{G,p,P}$ has an \angdata{} of order $\p{B,N}$
there exist $R\in\p{0,a}$, $u\in C^2\p{\oc{0,R},\R^d}$ with
$\oc{0,R}\times\R^d\subseteq O$ and $\residual_{g,p,P}\br{u}=0$ such that
\begin{equation}\llabel{conclusion}
 \limsup_{r\to0}\p{\abs{u\p{r}}+\abs{\p{\Euler u}\p{r}}+\abs{P\p{r,u\p{r}}+1}}=0\ifnocf.
\end{equation}
\cfout[.]
\end{athm}

\begin{aproof}
Throughout this proof let
$\xi=\p{0,0,0,-1,0}\in\R^d\times\R^d\times\R^d\times\R\times\R$ and
let $\pi\colon\R^{3d+2}\to\R^{2d+1}$ satisfy for all
$x=\p{u,y,z,s,t}\in\R^{3d+2}$ that $\pi x=\p{u,y,s}$ \cfload.
\argument{\itref{lem:angular-coefficients}{matrix}}{
 that there exist $\delta\in\p{0,1/2}$, $\beta\in\co{1,\infty}$ such that for all
 $a\in\p{0,1}$, $g\in C^2\p{\Omega_a,\Sym\p{n}}$ with $g\p{0}=\mathbb I_n$ there
 exists $\rho\in\p{0,a}$ such that for all $r\in\p{0,\rho}$, $x\in \ball_\delta\p{\xi}$
 it holds that
 \begin{equation}\llabel{coefficients}
 \mathbb I_d\preceq\linertia_g\p{r,\pi x}\preceq3\mathbb I_d
 \qquad\text{and}\qquad
 \opnorm{\partial_x\inertia_{g,p}\p{r,x}}+\opnorm{\partial_x\p{\linertia_g\p{r,\pi x}}}\le\beta\dott
 \end{equation}}
In the following let $N\in\N$, $a\in\p{0,1}$, $g\in C^N\p{\Omega_a,\Sym\p{n}}$,
$G\in C^\infty\p{\R^n,\R^{n\times n}}$ satisfy
$N>10^4\beta^2\p{B+1}^4$, $g\p{0}=\mathbb I_n$, and
$\jet_0^{N-1}g=\jet_0^{N-1}G$, let $O\subseteq\p{0,\infty}\times\R^d$ be open,
let $P\in\Cloc\p{O,\R}$, assume that $\p{G,p,P}$ has an \angdata{} of order $\p{B,N}$,
assume
\begin{equation}\llabel{gradient}
 \textstyle \limsup_{r\to0}r^{p-2}
 \br[\big]{\sup_{x,y\in \ball_{1/4}\p{0},\ x\ne y}\frac{\abs{P_u\p{r,x}-P_u\p{r,y}}}{\abs{x-y}}}<\infty,
\end{equation}
and for every $t\in\p{0,1}$ let
$Q_t=\set{\p{r,z}\in\p{0,t}\times\R^d\colon\abs z<2r^B}$ \cfload.
\argument{the assumption that $\p{G,p,P}$ has an \angdata{} of order $\p{B,N}$}{
 that there exist $b\in\p{0,a}$, $\lambda\in\br{1,B}$, $k\in\p{0,\infty}$,
 $c\in C^2\p{\p{0,b},\R^d}$, $A\in C^1\p{\p{0,b},\R}$, $h\in C^1\p{\p{0,b},\R^d}$,
 $V\in C^1\p{Q_b,\R}$ and a locally Lipschitz continuous $J\colon Q_b\to\R^d$
 with $\p{0,b}\times\R^d\subseteq O$, $G\p{\Omega_b}\subseteq\Sym\p{n}$, and
 $\forall\,r\in\p{0,b}\colon\abs{\residual_{G|_{\Omega_b},p,P}\br{c}\p{r}}\le kr^N$
 such that $\p{\lambda,k,c,A,h,V,J}$ is a \transdata{} of order $\p{B,N}$ for
 $P$\dott}
In the following let $X\colon\p{0,b}\to\R^{3d+2}$ and
$\Lambda\colon\p{0,b}\to\R^{d\times d}$ satisfy for all $r\in\p{0,b}$ that
\begin{equation}\llabel{center}
 X\p{r}=\p{c\p{r},\p{\Euler c}\p{r},\p{\Euler^2c}\p{r},A\p{r},\p{\Euler A}\p{r}}
 \qquad\text{and}\qquad\Lambda\p{r}=\linertia_g\p{r,\pi X\p{r}}\ifnocf.
\end{equation}
\cfload[.]
\argument{\lref{center}; the fact that $\p{\lambda,k,c,A,h,V,J}$ is a
 \transdata{} of order $\p{B,N}$ for $P$}{
 that
 \begin{equation}\llabel{limit}
 \limsup_{r\to0}\p{\abs{X\p{r}-\xi}+r\abs{\p{\pi\circ X}'\p{r}}}=0\dott
 \end{equation}}
\argument{\lref{limit}; \cref{lem:angular-coefficients}; the chain rule;
 the assumption that $\jet_0^{N-1}g=\jet_0^{N-1}G$;
 the fact that for all $r\in\p{0,b}$ it holds that
 $\abs{\residual_{G|_{\Omega_b},p,P}\br{c}\p{r}}\le kr^N$}{
 that there exist $\eta\in\p{0,b}$, $\kappa\in\co{k,\infty}$ such that
 for all $r\in\p{0,\eta}$ it holds that
 \begin{equation}\llabel{actual}
 \opnorm{\p{\Euler\Lambda}\p{r}}\le1\qquad\text{and}\qquad
 \abs{\residual_{g,p,P}\br{c}\p{r}}\le\kappa r^N\dott
 \end{equation}}
\argument{\lref{actual}; \lref{coefficients}; \lref{gradient};
 the assumption that $N>10^4\beta^2\p{B+1}^4$; the fact that
 $\p{\lambda,\kappa,c,A,h,V,J}$ is a \transdata{} of order $\p{B,N}$ for
 $P$; \cref{lem:angular-energy}}{
 \lref{conclusion}\dott}
\end{aproof}

\subsection{A family of angular profiles}\label{sec:lip-field}

\begin{athm}{setting}{set:family}
Assume \cref{set:formal}, assume $I=\N$, assume that $\mathcal U$ is
nonprincipal, let $d,h\in\N$, $p\in\Lambda\cap\p{2,\infty}$, let $n=d+1$,
let $\gamma=1+p/2$, let $\mathcal B=\set{u\in\R^d\colon\abs u\le1/4}$,
let $O\subseteq\R^h\times\p{0,1}\times\R^d$ be open and \sdef{},
let $\mathscr P\in\Cloc\p{O,\R}$ be \sdef{},
let $Z\subseteq\R^h$ be nonempty and \sdef{},
let $\epsilon\colon Z\to\p{0,1}$ satisfy for all $z\in Z$ that
$\set{z}\times\p{0,\epsilon\p{z}}\times\R^d\subseteq O$,
assume for all $z\in Z$ that
\begin{equation}\llabel{limits}
 \limsup_{s\to0}
 \p{\abs{1+\min_{u\in\mathcal B}\mathscr P\p{z,s,u}}
 +\abs{1+\min_{u\in\mathcal B}\p{\mathscr P\p{z,s,u}+\abs u^2}}}=0
\end{equation}
\begin{equation}\llabel{slope}
 \text{and}\qquad
 \textstyle \limsup_{s\to0}s^{p-2}\br[\big]{\sup_{u,w\in\mathcal B,\ u\ne w}
 \frac{\abs{\mathscr P_u\p{z,s,u}-\mathscr P_u\p{z,s,w}}}{\abs{u-w}}}<\infty,
\end{equation}
let $\p{\eta_i}_{i\in\N}\in Z^\N$, let $\zeta=\br{\p{\eta_i}_{i\in\N}}$,
let $P=\mathscr P\p{\zeta,\cdot,\cdot}$, for every $i\in\N$ let
$G_i\colon\R^n\to\R^{n\times n}$ be symmetric and polynomial with
$G_i\p{0}=\mathbb I_n$ and $\deg G_i<i$, and for every $j\in\N$ let
$M_j=\br{\p{\jet_0^jG_i}_{i\in\N}}$, let $\sigma_j\in\Bbbk_{>0}$ satisfy for
all $q\in F^n$ with $\abs q<\sigma_j$ that $M_j\p{q}\in\Sym\p{n}\p{F}$, and
let $g_j=M_j|_{\set{q\in F^n\colon\abs q<\sigma_j}}$ \cfload.
\end{athm}

\begin{athm}{lemma}{lem:truncations}
Assume \cref{set:family}, let $S=\mathcal B\p{F}$,
let $W=\set{u\in S\colon\p{v\p{u}>0}\land\p{v\p{P\p{r,u}+1}>0}}$,
let $X\colon W\to F^{3d+2}$ satisfy for all $u\in W$ that
$X\p{u}=\p{u,Du,D^2u,P\p{r,u},D\p{P\p{r,u}}}$, and for every $j\in\N$ let
$\Phi_j\colon W\to F^d$ satisfy for all $u\in W$ that
$\Phi_j\p{u}=\inertia_{g_j,p}\p{r,X\p{u}}$ \cfload.
Then there exists $J\colon W\to F^d$ such that
\begin{enumerate}[label=(\roman*)]
\item\llabel{value} it holds for all $u\in W$, $j\in\N$ that
$v\p{J\p{u}-\Phi_j\p{u}}\ge j+1$ and $v\p{J\p{u}}\ge\min\set{1,v\p{u}}$ and
\item\llabel{increment} it holds for all $u,w\in W$, $a\in\p{0,\infty}$ with
$\min\set{v\p{w-u},v\p{P\p{r,w}-P\p{r,u}}}\ge a$ that
\begin{equation}\llabel{difference}
 v\p{J\p{w}-J\p{u}-2a\p{a+\gamma}\p{w-u}}>a.
\end{equation}
\end{enumerate}
\cfout
\end{athm}

\begin{aproof}
Throughout this proof let $\xi=\p{0,0,0,-1,0}\in F^d\times F^d\times F^d\times F^2$,
let $\theta=\stereo_d$, and for every $j\in\N$ let
$\Psi_j=\inertia_{g_j,p}$ \cfload.
\argument{the assumption that for all $x\in F$ it holds that $v\p{Dx}\ge v\p{x}$;
 the fact that $D1=0$}{
 that for all $u\in W$ it holds that $v\p{X\p{u}-\xi}>0$\dott}
\argument{the fact that for all $j,k\in\N$ with $k\ge j$ it holds that
 $\jet_0^j M_k=M_j$; the fact that for all $j\in\N$ it holds that
 $M_j\in\p{\Bbbk\br{x_1,x_2,\dots,x_n}}^{n\times n}$; the fact that $v\p{r}=1$}{
 that for all $u\in W$, $j,k\in\N$ with $k\ge j$ it holds that
 \begin{equation}\llabel{jets}
 \min\set{v\p{\p{M_k-M_j}\p{r\theta\p{u}}},1+v\p{\p{\p{M_k}'-\p{M_j}'}\p{r\theta\p{u}}}}\ge j+1\dott
 \end{equation}}
\argument{\lref{jets}; the chain rule; the mean value theorem;
 the fact that for all $u\in W$, $j\in\N$ it holds that
 $v\p{X\p{u}-\xi}>0$ and $\res\p{M_j\p{r\theta\p{u}}}=\mathbb I_n$}{
 that for all $u\in W$, $j,k\in\N$ with $k\ge j$ it holds that
 $v\p{\Phi_k\p{u}-\Phi_j\p{u}}\ge j+1$\dott}
\argument{the assumption that $F$ is spherically complete;
 the fact that for all $u\in W$, $j,k\in\N$ with $k\ge j$ it holds that
 $v\p{\Phi_k\p{u}-\Phi_j\p{u}}\ge j+1$}{
 that there exists $J\colon W\to F^d$ such that for all $u\in W$, $j\in\N$
 it holds that
 \begin{equation}\llabel{limit}
 v\p{J\p{u}-\Phi_j\p{u}}\ge j+1\dott
 \end{equation}}
\argument{the chain rule; the fact that for all $j\in\N$ it holds that
 $M_j\p{0}=\mathbb I_n$; the fact that for all $u\in F^d$ it holds that
 $\theta'\p{u}^\top\theta\p{u}=0$; the fact that $\theta'\p{0}^\top\theta'\p{0}=\mathbb I_d$}{
 that for all $j\in\N$, $u,y,z\in F^d$, $A,H\in F$ it holds that
 \begin{equation}\llabel{derivative}
 \Psi_j\p{0,u,0,0,A,H}=0\qquad\text{and}\qquad
 \p{\Psi_j\p{0,\cdot}}'\p{\xi}\p{u,y,z,A,H}=2\p{z+\gamma y}\dott
 \end{equation}}
\argument{\lref{limit}; \lref{derivative}; the mean value theorem;
 the fact that for all $u\in W$ it holds that
 $\min\set{v\p{Du},v\p{D^2u}}\ge v\p{u}$ and $v\p{X\p{u}-\xi}>0$}{
 \lref{value}\dott}
In the following let $u,w\in W$, $a\in\p{0,\infty}$, $j\in\N$ satisfy
$\min\set{v\p{w-u},v\p{P\p{r,w}-P\p{r,u}}}\ge a$ and $j>a$ \cfload.
\argument{\lref{derivative}; Taylor's theorem; the fact that $v\p{X\p{w}-X\p{u}}\ge a$;
 the fact that $v\p{X\p{u}-\xi}>0$; the fact that $v\p{r}=1$}{
 that
 \begin{equation}\llabel{linear}
 v\p{\Phi_j\p{w}-\Phi_j\p{u}-2\p{D^2+\gamma D}\p{w-u}}>a\dott
 \end{equation}}
\argument{\itref{lem:types}{jets}; the fact that $v\p{w-u}\ge a$;
 the assumption that for all $x\in F$ it holds that $v\p{Dx}\ge v\p{x}$}{
 that for all $l\in\set{1,2}$ it holds that
 \begin{equation}\llabel{power}
 v\p{D^l\p{w-u}-a^l\p{w-u}}>a\dott
 \end{equation}}
\argument{\lref{linear}; \lref{power}; \lref{limit}; the assumption that $j>a$}{
 \lref{difference}\dott}
\end{aproof}

\subsection{A supported formal angular curve}\label{sec:lip-match}

\begin{athm}{lemma}{lem:lip-match}
Assume \cref{set:family} \cfload.
Then there exist $c\in F^d$, $\lambda\in\co{1,\infty}$ such that
\begin{enumerate}[label=(\roman*)]
\item\llabel{state} it holds that
$\min\set{v\p{c},v\p{P\p{r,c}+1},v\p{P_u\p{r,c}}}>0$,
\item\llabel{residual} it holds for all $j\in\N$ that
$v\p{P_u\p{r,c}+\inertia_{g_j,p}\p{r,c,Dc,D^2c,P\p{r,c},D\p{P\p{r,c}}}}\ge j+1$,
\item\llabel{support} it holds for all $z\in F^d$ with $c+z\in\mathcal B\p{F}$ that
$P\p{r,c+z}-P\p{r,c}-\ip{P_u\p{r,c},z}\ge-\lambda\abs z^2/2$,
and
\item\llabel{field} it holds that $D\dcl_T\p{K,c,Dc}\subseteq\overline{\dcl_T\p{K,c,Dc}}$.
\end{enumerate}
\cfout
\end{athm}

\begin{aproof}
Throughout this proof let $S=\mathcal B\p{F}$, let $f=P\p{r,\cdot}|_S$,
let $A=-\min_{u\in S}f\p{u}$, let $\mu=\min_{u\in S}\p{f\p{u}+A+\abs u^2}$,
let $W=\set{u\in S\colon\p{v\p{u}>0}\land\p{v\p{f\p{u}+1}>0}}$,
let $k\colon\co{0,\infty}\to\co{0,\infty}$ satisfy for all $a\in\co{0,\infty}$
that $k\p{a}=2a\p{a+\gamma}$, and for every $j\in\N$ let $\Phi_j\colon W\to F^d$
satisfy for all $u\in W$ that
$\Phi_j\p{u}=\inertia_{g_j,p}\p{r,u,Du,D^2u,f\p{u},D\p{f\p{u}}}$ \cfload.
\argument{\cref{set:family.limits}; \L o\'s's theorem;
 the fact that for all $x\in\Bbbk_{>0}$ it holds that $0<r<x$}{
 that $v\p{A-1}>0$ and $v\p{\mu}>0$\dott}
In the following let $a\in\p{0,1}$ satisfy $2a<v\p{\mu}$ and let
$\xi\in\argmin_{u\in S}\p{f\p{u}+k\p{a}\abs u^2/2}$ \cfload.
\argument{the extreme value theorem for definably compact sets;
 the fact that $\min_{u\in S}\p{f\p{u}+A+\abs u^2}=\mu$}{
 that
 \begin{equation}\llabel{initial}
 0\le f\p{\xi}+A+k\p{a}\abs{\xi}^2/2\le\max\set{1,k\p{a}/2}\mu\dott
 \end{equation}}
\argument{\lref{initial}; the fact that $v\p{A-1}>0$; the assumption that $2a<v\p{\mu}$}{
 that $\xi\in W$ and $v\p{\xi}>a$\dott}
\argument{\cref{lem:truncations}}{
 that there exists $J\colon W\to F^d$ such that for all $u,w\in W$,
 $j\in\N$, $s\in\p{0,\infty}$ with $\min\set{v\p{w-u},v\p{f\p{w}-f\p{u}}}\ge s$
 it holds that
 \begin{equation}\llabel{inertia}
 v\p{J\p{u}-\Phi_j\p{u}}\ge j+1,\quad v\p{J\p{u}}\ge\min\set{1,v\p{u}},
 \quad\text{and}\quad
 v\p{J\p{w}-J\p{u}-k\p{s}\p{w-u}}>s\dott
 \end{equation}}
\argument{\lref{inertia}; the fact that $\xi\in W$; the fact that $v\p{\xi}>a$;
 the assumption that $a<1$}{
 that \llabel{start}$v\p{J\p{\xi}-k\p{a}\xi}>a$\dott}
\argument{\lref{start}; \lref{inertia}; \cref{lem:regularization};
 the fact that $\xi\in\argmin_{u\in S}\p{f\p{u}+k\p{a}\abs u^2/2}$;
 the fact that $k$ is strictly increasing}{
 that there exist $c\in W$, $\lambda\in\co{1,\infty}$ such that for all $y\in S$
 it holds that
 \begin{equation}\llabel{supporting}
 f\p{y}-f\p{c}+\ip{J\p{c},y-c}\ge-\lambda\abs{y-c}^2/2\dott
 \end{equation}}
\argument{\lref{supporting}; the fact that $c\in\operatorname{int}\p{S}$;
 Fermat's theorem}{
 that \llabel{stationary}$P_u\p{r,c}+J\p{c}=0$\dott}
\argument{\lref{stationary}; \lref{supporting}; \lref{inertia}; the fact that $c\in W$}{
 \lref{state,residual,support}\dott}
In the following let $E=\dcl_T\p{K,c,Dc}$, let $H=P\p{r,c}$,
and for every $j\in\N$ let $L_j=\linertia_{g_j}\p{r,c,Dc,H}$ and let
$Y_j=\inertia_{g_j,p}\p{r,c,Dc,0,H,DH}$ \cfload.
\argument{\lref{state}; \lref{residual}; the chain rule;
 the fact that $DH=\p{\radial P}\p{r,c}+\ip{P_u\p{r,c},Dc}$;
 the fact that for all $j\in\N$ it holds that $\res L_j=2\mathbb I_d$}{
 that for all $j\in\N$ it holds that
 \begin{equation}\llabel{solve}
 L_j\in\operatorname{GL}_d\p{E},\qquad Y_j\in E^d,\qquad\text{and}\qquad
 v\p{D^2c+\p{L_j}^{-1}\p{P_u\p{r,c}+Y_j}}\ge j+1\dott
 \end{equation}}
\argument{\lref{solve}; the fact that $P_u\p{r,c}\in E^d$}{
 that \llabel{closure}$D^2c\in\p{\overline E}^d$\dott}
\argument{\lref{closure}; \itref{lem:valuation-closure}{generator};
 the fact that $Dc\in E^d$}{\lref{field}\dott}
\end{aproof}

\subsection{Realization of finitely many conditions}\label{sec:lip-real}

\begin{athm}{lemma}{lem:lip-specialize}
Assume \cref{set:formal} and let $E\in\mathfrak E$ satisfy $\rankT\p{E/K}<\infty$ and $DE\subseteq\overline E$ \cfload.
Then there exist $H\in\mathfrak H$, $\iota\in\mathfrak J_H$ such that
for all $m,M\in\N$, $x=\p{x_1,x_2,\dots,x_m}\in\p{\overline E}^m$ and all
$K$-definable $A\subseteq F^m$ with $x\in A$ there exists
$y=\p{y_1,y_2,\dots,y_m}\in H^m\cap A$ such that
\begin{enumerate}[label=(\roman*)]
\item\llabel{approximation} it holds for all $j\in\Nzero$ that
$v\p{D^jy-D^jx}>M$ and
\item\llabel{jets} it holds for all $j\in\Nzero$, $a,b\in\set{1,2,\dots,m}$
with $x_b=D^jx_a$ that
\begin{equation}\llabel{error}
 \abs{D^jy_a-y_b}\le r^M
 \qquad\text{and}\qquad
 \partial^j\iota\p{y_a}-\iota\p{y_b}\in\mathcal O_M.
\end{equation}
\end{enumerate}
\cfout
\end{athm}

\begin{aproof}
\argument{\cref{pbv:lem-closure-cofinal}; the assumption that $\rankT\p{E/K}<\infty$;
 the assumption that $DE\subseteq\overline E$}{
 that there exist $H\in\mathfrak H$, $\iota\in\mathfrak J_H$
 such that $\overline E\subseteq\overline H$\dott}
In the following let $m,M\in\N$, $x\in\p{\overline E}^m$ and let
$A\subseteq F^m$ be $K$-definable with $x\in A$ \cfload.
\argument{the cell decomposition theorem; the basis theorem for definable closure; \cref{lem:interior}}{
 that there exist $k\in\set{0,1,\dots,m}$, $u\in\p{\overline E}^k$,
 an open $K$-definable $O\subseteq F^k$, and a continuous $K$-definable
 $\phi\colon O\to F^m$ such that $u\in O$, $\phi\p{u}=x$, and $\phi\p{O}\subseteq A$\dott}
\argument{the fact that $\phi$ is continuous at $u$; the fact that $O$ is open;
 the fact that $\overline E\subseteq\overline H$;
 the fact that $\forall\,z\in F_{>0}\colon\exists\,j\in\N\colon r^j<z$}{
 that there exists $w\in O\cap H^k$ such that $\abs{\phi\p{w}-x}<r^{M+1}$\dott}
In the following let $y=\phi\p{w}$ \cfload.
\argument{the fact that $\dcl_T\p{H}=H$; the fact that $\phi\p{O}\subseteq A$;
 the fact that $\abs{y-x}<r^{M+1}$; the assumption that
 for all $z\in F$ it holds that $v\p{Dz}\ge v\p{z}$}{
 that $y\in H^m\cap A$ and that for all $j\in\Nzero$ it holds that
 $v\p{D^jy-D^jx}\ge v\p{y-x}>M$\dott}
\argument{the fact that for all $j\in\Nzero$ it holds that $v\p{D^jy-D^jx}>M$; the ultrametric inequality;
 \cref{lem:types.test}; the fact that $\iota$ is a \drealize{} of $\p{H,D}$}{
 \lref{error}\dott}
\end{aproof}

\begin{athm}{lemma}{lem:real-tests}
Assume \cref{set:formal}, let $E\in\mathfrak E$ satisfy $\rankT\p{E/K}<\infty$ and $DE\subseteq\overline E$,
let $m,l,M\in\N$, $\p{\tau_i}_{i\in I}\in\p{\R^l}^I$, $x\in\p{\overline E}^m$,
let $\alpha=\br{\p{\tau_i}_{i\in I}}$, and let
$A\subseteq\R^l\times\p{0,1}\times\p{\R^m}^3$ be \sdef{}
with $\p{\alpha,r,x,Dx,D^2x}\in A\p{F}$ \cfload.
Then there exists $S\in\mathcal U$ such that for all $i\in S$ there
exist $a\in\p{0,1}$, $X,Y,Z\in C^2\p{\p{0,a},\R^m}$ such that for all $s\in\p{0,a}$
it holds that
\begin{equation}\llabel{test}
 \p{\tau_i,s,X\p{s},Y\p{s},Z\p{s}}\in A\qquad\text{and}\qquad
 \abs{\p{\Euler X}\p{s}-Y\p{s}}+\abs{\p{\Euler^2 X}\p{s}-Z\p{s}}\le s^M\ifnocf.
\end{equation}
\cfout[.]
\end{athm}

\begin{aproof}
Throughout this proof let
$B=\set{u\in\p{F^m}^3\colon\p{\alpha,r,u}\in A\p{F}}$ \cfload.
\argument{\itref{lem:valuation-closure}{differential};
 the assumption that $DE\subseteq\overline E$; the assumption that $x\in\p{\overline E}^m$;
 the assumption that $\p{\alpha,r,x,Dx,D^2x}\in A\p{F}$}{
 that \llabel{point}$\p{x,Dx,D^2x}\in B\cap\p{\overline E}^{3m}$\dott}
\argument{\lref{point}; \cref{lem:lip-specialize};
 the fact that $B$ is $K$-definable; the fact that $2\sqrt m r<1$}{
 that there exist $H\in\mathfrak H$, $\iota\in\mathfrak J_H$,
 $\p{u,w_1,w_2}\in B\cap H^{3m}$ such that
 $\abs{Du-w_1}+\abs{D^2u-w_2}\le r^M$\dott}
\argument{\itref{lem:types}{type}; the fact that
 $\p{\alpha,r,u,w_1,w_2}\in A\p{F}$; the fact that
 $\abs{Du-w_1}+\abs{D^2u-w_2}\le r^M$; the fact that $\iota$ is a
 \drealize{} of $\p{H,D}$; the assumption that $\mathcal U$ is an ultrafilter on $I$}{
 \lref{test}\dott}
\end{aproof}

\begin{athm}{lemma}{lem:chain-lift}
Let $d,m,l,k,B,N,M\in\N$, $p\in\p{2,\infty}$, $\beta\in\co{1,\infty}$,
$a,\delta\in\p{0,1}$ satisfy $B>\max\set{k,\beta+p+2}$, $N>B$,
$M>2N+k+p$, and $2a^B<\delta$, let $Q=\p{-\delta,\delta}^d$, let
$T=\set{\p{s,z}\in\p{0,a}\times Q\colon\abs z<2s^B}$,
let $U\subseteq\R^m$ be open, let $L\subseteq\R^l$ be open,
let $W\in C^1\p{U\times Q,\R}$, let $J\colon L\times Q\to\R^d$
be locally Lipschitz continuous, let $O\subseteq L\times Q$ be open
with $J|_O\in C^1\p{O,\R^d}$, let $X\in C^1\p{\p{0,a},U}$, $Y\in C\p{\p{0,a},\R^m}$,
$\xi\in C^1\p{\p{0,a},L}$, $\nu\in C\p{\p{0,a},\R^l}$ satisfy for all $s\in\p{0,a}$ that
\begin{equation}\llabel{error}
 \max\set{\abs{\p{\Euler X}\p{s}-Y\p{s}},\abs{\p{\Euler\xi}\p{s}-\nu\p{s}}}\le s^M,
\end{equation}
assume for all $s\in\p{0,a}$, $z,y\in Q$ that
\begin{equation}\llabel{vertical}
 J\p{\xi\p{s},0}=0\qquad\text{and}\qquad
 \abs{J\p{\xi\p{s},z}-J\p{\xi\p{s},y}}\le\beta\abs{z-y},
\end{equation}
assume for Lebesgue almost all $\p{s,z}\in T$ that
\begin{equation}\llabel{base}
 \p{\xi\p{s},z}\in O,\qquad
 \opnorm{J_\xi\p{\xi\p{s},z}}\le s^{-k}\abs z,\qquad\text{and}\qquad
 \abs{J_\xi\p{\xi\p{s},z}\nu\p{s}}\le\beta\abs z,
\end{equation}
assume for all $\p{s,z}\in T$ that
\begin{equation}\llabel{scaled}
 W\p{X\p{s},z}\ge0,\qquad \opnorm{W_x\p{X\p{s},z}}\le s^{-k},
\end{equation}
\begin{equation}\llabel{transport}
 \text{and}\qquad
 \abs{W_x\p{X\p{s},z}Y\p{s}+\ip{W_z\p{X\p{s},z},J\p{\xi\p{s},z}}}\le\beta W\p{X\p{s},z},
\end{equation}
and let $V\colon T\to\R$ and $H\colon T\to\R^d$ satisfy for all $\p{s,z}\in T$
that $V\p{s,z}=s^{1-p}W\p{X\p{s},z}$ and $H\p{s,z}=J\p{\xi\p{s},z}$ \cfload.
Then
\begin{enumerate}[label=(\roman*)]
\item\llabel{regular} it holds that $V\in C^1\p{T,\R}$ and that $H$ is locally Lipschitz continuous,
\item\llabel{field} it holds for all $\p{s,z}\in T$ that
\begin{equation}\llabel{excess}
 \abs{H\p{s,z}}\le B\abs z\qquad\text{and}\qquad
 \abs{\p{\radial V}\p{s,z}+\ip{V_z\p{s,z},H\p{s,z}}}\le BV\p{s,z}+s^{2N},
\end{equation}
and
\item\llabel{curve} it holds for all $b\in\p{0,a}$, $e\in\p{b,a}$,
all absolutely continuous $z\colon\br{b,e}\to\R^d$, and Lebesgue almost all
$s\in\p{b,e}$ with $\forall\,u\in\br{b,e}\colon\p{u,z\p{u}}\in T$ that
$\abs{s\frac{\mathrm d}{\mathrm ds}H\p{s,z\p{s}}}
 \le B\p{\abs{z\p{s}}+s\abs{z'\p{s}}}$.
\end{enumerate}
\cfout
\end{athm}

\begin{aproof}
\argument{the assumption that $W\in C^1\p{U\times Q,\R}$;
 the assumption that $J$ is locally Lipschitz continuous;
 the assumption that $X$ and $\xi$ are continuously differentiable;
 the chain rule}{\lref{regular}\dott}
\argument{the product rule; the chain rule; \lref{error}; \lref{scaled,transport}}{
 that for all $\p{s,z}\in T$ it holds that
 \begin{equation}\llabel{actual}
 \begin{split}
 &\abs{\p{\radial V}\p{s,z}+\ip{V_z\p{s,z},H\p{s,z}}}\\
 &\le\p{p-1+\beta}V\p{s,z}+s^{1-p}\opnorm{W_x\p{X\p{s},z}}\abs{\p{\Euler X}\p{s}-Y\p{s}}\\
 &\le\p{p-1+\beta}V\p{s,z}+s^{M-k+1-p}\dott
 \end{split}
 \end{equation}}
\argument{\lref{actual}; \lref{vertical}; \lref{scaled,transport};
 the fact that $B>\beta+p+2$; the assumption that $M>2N+k+p$}{
 \lref{field}\dott}
\argument{\lref{error}; \lref{base}; the chain rule}{
 that for Lebesgue almost all $\p{s,z}\in T$ it holds that
 \begin{equation}\llabel{horizontal}
 \abs{\p{\radial H}\p{s,z}}
 \le\abs{J_\xi\p{\xi\p{s},z}\nu\p{s}}+s^{M-k}\abs z\le\p{\beta+1}\abs z\dott
 \end{equation}}
\argument{\lref{horizontal}; \lref{vertical}; \lref{regular}; \cref{lem:path};
 the fact that $B>\beta+1$}{\lref{curve}\dott}
\end{aproof}

\subsection{Angular transport and the proof of the stability classification}

\label{sec:angular-transport}

\label{sec:lip-return}

\begin{athm}{proposition}{prop:indices}
Assume \cref{set:family} and for every $i\in\N$ let
$\mathcal P_i=\mathscr P\p{\eta_i,\cdot,\cdot}$ \cfload.
Then there exists $B\in\N\cap\p{p,\infty}$ such that for all
$N\in\N\cap\p{B,\infty}$ there exists $S\in\mathcal U$ such that
for all $i\in S$ it holds that $i>N$ and that $\p{G_i,p,\mathcal P_i}$
has an \angdata{} of order $\p{B,N}$ \cfout.
\end{athm}

\begin{aproof}
\argument{\cref{lem:lip-match}; the fact that for all $a\in\co{1,\infty}$, $z\in F^d$
 it holds that $\p{1+a/2}\abs z^2-a\abs z^2/2=\abs z^2$}{
 that there exist $u\in F^d$, $\lambda\in\co{1,\infty}$ with
 $\min\set{v\p{u},v\p{P\p{r,u}+1},v\p{P_u\p{r,u}}}>0$,
 $D\dcl_T\p{K,u,Du}\subseteq\overline{\dcl_T\p{K,u,Du}}$, and
 \begin{equation}\llabel{jet}
 \forall\,j\in\N\colon
 v\p{P_u\p{r,u}+\inertia_{g_j,p}\p{r,u,Du,D^2u,P\p{r,u},D\p{P\p{r,u}}}}\ge j+1
 \end{equation}
 such that for all $z\in F^d$ with $u+z\in\mathcal B\p{F}$ it holds that
 \begin{equation}\llabel{support}
 P\p{r,u+z}-P\p{r,u}-\ip{P_u\p{r,u},z}+\lambda\abs z^2\ge\abs z^2\dott
 \end{equation}}
In the following let $E=\dcl_T\p{K,u,Du}$, let $m=h+2d+2$,
let $x=\p{\zeta,r,u,P\p{r,u},P_u\p{r,u}}$, let $\delta=\p{16d}^{-1}$,
let $Q=\p{-\delta,\delta}^d$, let
\begin{equation}\llabel{domain}
 U=\set{\p{\eta,s,c,A,b}\in\R^h\times\p{0,1}\times\R^d\times\R\times\R^d
 \colon\forall\,z\in\overline Q\colon\p{\eta,s,c+z}\in O},
\end{equation}
let $W\colon U\times Q\to\R$ satisfy for all
$y=\p{\eta,s,c,A,b}\in U$, $z\in Q$ that
\begin{equation}\llabel{scaled}
 W\p{y,z}=s^{p-1}\p{\mathscr P\p{\eta,s,c+z}-A-\ip{b,z}+\lambda\abs z^2},
\end{equation}
and let
\begin{equation}\llabel{parameters}
 V=\set{y\in U\colon \p{W\p{y,0}=0}\land
 \p{\forall\,z\in Q\colon\abs{W_z\p{y,z}}\le1}}\ifnocf.
\end{equation}
\cfload[.]
\argument{\lref{domain}; \lref{scaled}; the assumption that $\mathscr P\in\Cloc\p{O,\R}$;
 the assumption that $\mathscr P$ is \sdef{}; the assumption that $p\in\Lambda$;
 the Heine--Borel theorem}{
 that $U$ is open, that $W\in C^1\p{U\times Q,\R}$, and that $U$, $V$, and $W$
 are \sdef{}\dott}
\argument{\lref{scaled}; \lref{parameters}; \lref{support}; \cref{set:family.slope};
 \L o\'s's theorem; the fact that $v\p{u}>0$; the fact that $v\p{r}=1$}{
 that $x\in V\p{F}$ and that for all $z\in Q\p{F}$ it holds that
 \begin{equation}\llabel{vertical}
 W\p{x,z}\ge r^{p-1}\abs z^2\dott
 \end{equation}}
\argument{\itref{lem:valuation-closure}{differential}; the fact that $x\in E^m$;
 the fact that $DE\subseteq\overline E$; the basis theorem for definable closure;
 \cref{lem:interior}; the $C^1$ cell decomposition theorem; the fact that $r\notin\R$}{
 that there exist $l\in\N$, $\xi\in\p{\overline E}^l$, an open \sdef{}
 $L\subseteq\R^l$, and \sdef{} $\phi,\psi\in C^1\p{L,\R^m}$ such that
 \begin{equation}\llabel{basis}
 \xi\in L\p{F},\qquad\rankT\p{\xi/\R}=l,\qquad
 \phi\p{\xi}=x,\qquad\text{and}\qquad\psi\p{\xi}=Dx\dott
 \end{equation}}
\argument{\lref{basis}; \lref{parameters}; \lref{vertical};
 \itref{lem:valuation-closure}{rate}; \cref{lem:formal-selection};
 the mean value theorem; the fact that $W\in C^1\p{U\times Q,\R}$}{
 that there exist $\beta\in\co{1,\infty}$, an open \sdef{} $L'\subseteq L$,
 a locally Lipschitz continuous \sdef{} $J\colon L'\times Q\to\R^d$,
 an open \sdef{} $R\subseteq L'\times Q$, and $\kappa,\rho\in F_{>0}$ with $\rho<\delta$, $\xi\in L'\p{F}$, $J|_R\in C^1\p{R,\R^d}$,
 $\dim\set{z\in Q\p{F}\colon\p{\xi,z}\notin R\p{F}}<d$, and $J\p{\xi,0}=0$ such that
 for all $z,y\in Q\p{F}$ it holds that
 \begin{equation}\llabel{relative}
 \abs{J\p{\xi,z}-J\p{\xi,y}}\le\beta\abs{z-y},\qquad
 \abs{W_x\p{x,z}Dx+\ip{W_z\p{x,z},J\p{\xi,z}}}\le\beta W\p{x,z},
 \end{equation}
 \begin{equation}\llabel{derivatives}
 \text{and}\qquad
 \p{\p{\p{\xi,z}\in R\p{F}}\land\p{\abs z<\rho}}\Longrightarrow
 \p{\p{\opnorm{J_\xi\p{\xi,z}}\le\kappa\abs z}\land
 \p{\abs{J_\xi\p{\xi,z}D\xi}\le\beta\abs z}}\dott
 \end{equation}}
\argument{\lref{relative,derivatives}; the extreme value theorem for definably compact sets;
 the fact that for all $s\in F_{>0}$ there exists $j\in\N$ such that $s>r^j$}{
 that there exists $k\in\N$ such that
 \begin{equation}\llabel{radius}
 4r^k<\rho,\qquad \kappa<r^{-k},\qquad\text{and}\qquad
 \sup_{z\in Q\p{F},\ \abs z\le 2r^k}\opnorm{W_x\p{x,z}}\le r^{-k}\dott
 \end{equation}}
In the following let $B\in\N$ satisfy $B>\max\set{\lambda,k,\beta+p+2}$,
let $N,\ell\in\N$ satisfy $N>B$ and $\ell>2N+k+p$, let $q=m+l$, let $X=\p{x,\xi}$,
and let $\pi\colon\R^m\to\R^d$, $\alpha\colon\R^m\to\R$, and
$\omega\colon\R^m\to\R^d$ satisfy for all $y=\p{\eta,s,c,A,b}\in\R^m$
that $\pi y=c$, $\alpha y=A$, and $\omega y=b$ \cfload.
\argument{the fact that $\min\set{v\p{u},v\p{P\p{r,u}+1},v\p{P_u\p{r,u}}}>0$;
 the assumption that for all $z\in F$ it holds that $v\p{Dz}\ge v\p{z}$;
 the fact that for all $a,b\in\R$ with $a<b$ it holds that $\Q\cap\p{a,b}\ne\varnothing$}{
 that there exists $\tau\in\Q\cap\p{0,1}$ such that
 \begin{equation}\llabel{power}
 \abs{\p{u,Du,D^2u,P\p{r,u}+1,D\p{P\p{r,u}},P_u\p{r,u},D\p{P_u\p{r,u}}}}\le r^\tau\dott
 \end{equation}}
In the following let $\mathfrak M$ be the space of symmetric polynomial
matrix functions from $\R^n$ to $\R^{n\times n}$ of degree at most $N$
with coordinates given by the monomial coefficients of the upper triangular entries,
let $\mathcal D=U\times L'\times\R^m\times\R^l$, let
\begin{equation}\llabel{fibres}
 \mathcal L=\set*{\begin{aligned}
 f\in L'\colon{}&\p{J\p{f,0}=0}\land\p{\dim\set{z\in Q\colon\p{f,z}\notin R}<d}\\
 &{}\land\p{\forall\,z,w\in Q\colon\abs{J\p{f,z}-J\p{f,w}}\le\beta\abs{z-w}}
 \end{aligned}},
\end{equation}
for every $s\in\p{0,1}$ let $\Omega_s=\set{a\in\R^n\colon\abs a<2s}$,
and let $\mathscr B_s=\set{z\in Q\colon\abs z<2s^B}$,
for every $s\in\p{0,1}$, $z\in\mathscr B_s$ let
\begin{equation}\llabel{bounds}
 \mathscr C_{s,z}=\set*{\begin{aligned}
 &\p{y,f,w,\nu}\in\mathcal D\colon\p{f\in\mathcal L}
 \land\p{W\p{y,z}\ge s^{p-1}\abs z^2}\land\p{\opnorm{W_x\p{y,z}}\le s^{-k}}\\
 &{}\land\p{\abs{W_x\p{y,z}w+\ip{W_z\p{y,z},J\p{f,z}}}\le\beta W\p{y,z}}\\
 &{}\land\p{\p{\p{f,z}\in R}\Longrightarrow
 \p{\p{\opnorm{J_\xi\p{f,z}}\le s^{-k}\abs z}\land\p{\abs{J_\xi\p{f,z}\nu}\le\beta\abs z}}}
 \end{aligned}},
\end{equation}
for every $s\in\p{0,1}$ let $\mathcal E_s=\bigcap_{z\in\mathscr B_s}\mathscr C_{s,z}$,
and let
\begin{equation}\llabel{tests}
 \mathcal A=\set*{\begin{aligned}
 &\p{\eta,H,s,\p{y,f},\p{w,\nu},\p{j,e}}\in
 Z\times\mathfrak M\times\p{0,1}\times\p{\R^q}^3\colon\\
 & \p{H\p{\Omega_s}\subseteq\Sym\p{n}}\land\p{\p{y,f,w,\nu}\in\mathcal E_s}\\
 & {}\land\p{y=\p{\eta,s,\pi y,\mathscr P\p{\eta,s,\pi y},\mathscr P_u\p{\eta,s,\pi y}}}\\
 & {}\land\p{\abs{\p{\pi y,\pi w,\pi j,\alpha y+1,\alpha w,\omega y,\omega w}}\le s^\tau}\\
 & {}\land\p{\abs{\omega y+\inertia_{H|_{\Omega_s},p}\p{s,\pi y,\pi w,\pi j,\alpha y,\alpha w}}
 \le s^N}
 \end{aligned}}\ifnocf.
\end{equation}
\cfload[.]
\argument{\lref{fibres}; \lref{bounds}; \lref{tests}; the definability of dimension theorem;
 the assumption that $p\in\Lambda$; the fact that $\tau\in\Q$;
 the fact that $\mathscr P$, $W$, $J$, and $R$ are \sdef{};
 the fact that $\mathfrak M$ is a finite-dimensional real vector space}{
 that $\mathcal A$ is \sdef{}\dott}
\argument{\lref{tests}; \lref{power}; \lref{jet}; \lref{vertical}; \lref{relative,derivatives};
 \lref{radius}; the fact that $v\p{r}=1$; the fact that $M_N\p{0}=\mathbb I_n$;
 the fact that $2r<\sigma_N$}{
 that
 \begin{equation}\llabel{member}
 \p{\zeta,M_N,r,X,DX,D^2X}\in\mathcal A\p{F}\dott
 \end{equation}}
\argument{\lref{member}; \cref{lem:real-tests}; the fact that $\mathcal A$ is \sdef{};
 the fact that $X\in\p{\overline E}^q$; the fact that $DE\subseteq\overline E$;
 the fact that $\rankT\p{E/K}\le2d$; the fact that $M_N=\br{\p{\jet_0^N G_i}_{i\in\N}}$;
 the assumption that $\mathcal U$ is nonprincipal}{
 that there exists $S\in\mathcal U$ with $\min S>N$ such that for all
 $i\in S$ there exist $a\in\p{0,1}$, $\mathcal X,\mathcal Y,\mathcal Z\in C^2\p{\p{0,a},\R^q}$
 with $2a^B<\delta$, $G_i\p{\Omega_a}\subseteq\Sym\p{n}$, and
 $\p{0,a}\times\R^d\subseteq\Dom\p{\mathcal P_i}$ such that for all $s\in\p{0,a}$
 it holds that
 \begin{equation}\llabel{real}
 \p{\eta_i,\jet_0^N G_i,s,\mathcal X\p{s},\mathcal Y\p{s},\mathcal Z\p{s}}\in\mathcal A
 \qquad\text{and}\qquad
 \abs{\p{\Euler\mathcal X}\p{s}-\mathcal Y\p{s}}
 +\abs{\p{\Euler^2\mathcal X}\p{s}-\mathcal Z\p{s}}\le s^\ell\dott
 \end{equation}}
In the following let $i\in S$ \cfload.
\argument{\lref{real}; \lref{tests}; \lref{bounds}}{
 that there exist $a\in\p{0,1}$, $\mathcal X=\p{y,f},\mathcal Y=\p{w,\nu},\mathcal Z=\p{j,e}
 \in C^2\p{\p{0,a},\R^q}$ with $2a^B<\delta$, $G_i\p{\Omega_a}\subseteq\Sym\p{n}$,
 and $\p{0,a}\times\R^d\subseteq\Dom\p{\mathcal P_i}$ such that for all $s\in\p{0,a}$
 it holds that
 \begin{equation}\llabel{curves}
 \p{\eta_i,\jet_0^N G_i,s,\mathcal X\p{s},\mathcal Y\p{s},\mathcal Z\p{s}}\in\mathcal A,\qquad
 \p{y\p{s},f\p{s},w\p{s},\nu\p{s}}\in\mathcal E_s,
 \end{equation}
 \begin{equation}\llabel{velocity}
 \text{and}\qquad
 \abs{\p{\Euler\mathcal X}\p{s}-\mathcal Y\p{s}}
 +\abs{\p{\Euler^2\mathcal X}\p{s}-\mathcal Z\p{s}}\le s^\ell\dott
 \end{equation}}
In the following let $c=\pi\circ y$, let $A=\alpha\circ y$, let $b=\omega\circ y$,
let $\mathcal Q=\set{\p{s,z}\in\p{0,a}\times Q\colon\abs z<2s^B}$,
and let $\mathcal V\colon\mathcal Q\to\R$ and $\mathscr J\colon\mathcal Q\to\R^d$
satisfy for all $\p{s,z}\in\mathcal Q$ that $\mathcal V\p{s,z}=s^{1-p}W\p{y\p{s},z}$
and $\mathscr J\p{s,z}=J\p{f\p{s},z}$ \cfload.
\argument{\lref{curves,velocity}; \lref{tests}; \lref{bounds}; \lref{scaled};
 the fact that $\tau>0$}{
 that for all $\p{s,z}\in\mathcal Q$ it holds that
 \begin{equation}\llabel{excess}
 A\p{s}=\mathcal P_i\p{s,c\p{s}},\qquad b\p{s}=\p{\mathcal P_i}_u\p{s,c\p{s}},
 \end{equation}
 \begin{equation}\llabel{lower}
 \text{and}\qquad
 \mathcal V\p{s,z}=\mathcal P_i\p{s,c\p{s}+z}-A\p{s}-\ip{b\p{s},z}+\lambda\abs z^2\ge\abs z^2
 \end{equation}
 and that
 \begin{equation}\llabel{small}
 \limsup_{s\to0}\abs{\p{c\p{s},\p{\Euler c}\p{s},\p{\Euler^2c}\p{s},A\p{s}+1,\p{\Euler A}\p{s},b\p{s},\p{\Euler b}\p{s}}}=0\dott
 \end{equation}}
\argument{\lref{tests}; \lref{curves,velocity}; \lref{excess,lower}; \lref{small};
 \cref{lem:angular-coefficients}; the mean value theorem;
 the fact that $\jet_0^N\p{G_i-\jet_0^N G_i}=0$; the fact that $\ell>N$}{
 that
 \begin{equation}\llabel{actual}
 \limsup_{s\to0}s^{-N}\abs{\residual_{G_i|_{\Omega_a},p,\mathcal P_i}\br{c}\p{s}}<\infty\dott
 \end{equation}}
\argument{\lref{fibres}; \lref{bounds}; \lref{curves,velocity}; the cell decomposition theorem;
 Fubini's theorem}{
 that for Lebesgue almost all $\p{s,z}\in\mathcal Q$ it holds that
 \begin{equation}\llabel{horizontal}
 \p{f\p{s},z}\in R,\qquad
 \opnorm{J_\xi\p{f\p{s},z}}\le s^{-k}\abs z,\qquad\text{and}\qquad
 \abs{J_\xi\p{f\p{s},z}\nu\p{s}}\le\beta\abs z\dott
 \end{equation}}
\argument{\lref{horizontal}; \lref{fibres}; \lref{bounds}; \lref{curves,velocity};
 \lref{excess,lower}; \lref{small}; \lref{actual}; \cref{lem:chain-lift};
 the assumption that $B>\max\set{\lambda,k,\beta+p+2}$;
 the assumption that $\ell>2N+k+p$}{
 that $\p{G_i,p,\mathcal P_i}$ has an \angdata{} of order $\p{B,N}$\dott}
\end{aproof}

\begin{athm}{setting}{set:normalization}
Assume \cref{set:lower}, assume $n\ge2$, let $d=n-1$,
let $\mathscr D\subseteq\Omega$ be an open ball about $o$, assume that $U|_{\mathscr D}$
is \sdef{}, let $\mathfrak L=\operatorname{GL}_n\p{\R}$,
let $p\in\co{2,\infty}$, let $\alpha\colon\mathfrak L\to\p{0,\infty}$ be \sdef{},
assume that $\p{\p{0,\infty}\ni t\mapsto t^p\in\R}$ is \sdef{},
assume for all $L\in\mathfrak L$ that
\begin{equation}\llabel{depth}
 \limsup_{t\to0}
 \abs{t^{-p}\p{U\p{o}-\min_{x\in\R^n,\ \abs x=t}U\p{o+Lx}}-\alpha\p{L}}=0,
\end{equation}
let $\theta=\stereo_d$, let $\mathcal B=\set{u\in\R^d\colon\abs u\le1/4}$,
for every $L\in\mathfrak L$ let $\phi_L\colon\R^n\to\R^n$ satisfy for
all $x\in\R^n$ that $\phi_L\p{x}=o+Lx$, let
$\mathsf W_L\colon\p{\phi_L}^{-1}\p{\mathscr D}\to\R$ satisfy for all $x\in\p{\phi_L}^{-1}\p{\mathscr D}$ that
$\mathsf W_L\p{x}=\p{\alpha\p{L}}^{-1}\p{U\p{\phi_L\p{x}}-U\p{o}}$, let
$\mathsf O_L=\set{\p{t,u}\in\p{0,1}\times\R^d\colon\phi_L\p{t\theta\p{u}}\in \mathscr D}$,
and let $\mathsf P_L\colon \mathsf O_L\to\R$ satisfy for all $\p{t,u}\in \mathsf O_L$ that
$\mathsf P_L\p{t,u}=t^{-p}\mathsf W_L\p{t\theta\p{u}}$, and let
\begin{equation}\llabel{directions}
 \mathfrak D=\set{L\in\mathfrak L\colon
 \limsup_{t\to0}\abs{1+\min_{u\in\mathcal B}\p{\mathsf P_L\p{t,u}+\abs u^2}}=0}\ifnocf.
\end{equation}
\cfload[.]
\end{athm}

\begin{athm}{lemma}{lem:normalized-family}
Assume \cref{set:normalization}, let
$O=\set{\p{L,A,t,u}\in\mathfrak L\times\p{0,\infty}\times\p{0,1}\times\R^d
 \colon\p{t,u}\in \mathsf O_L}$,
let $Z=\set{\p{L,A}\in\mathfrak D\times\p{0,\infty}\colon A=\alpha\p{L}}$,
let $\mathscr P\colon O\to\R$ satisfy for all $\p{L,A,t,u}\in O$ that
\begin{equation}\llabel{family}
 \mathscr P\p{L,A,t,u}=\frac{U\p{\phi_L\p{t\theta\p{u}}}-U\p{o}}{At^p},
\end{equation}
and for every $g\in C^2\p{\Omega,\Sym\p{n}}$ let
$\mathcal A_g=\set{e\in\R^n\colon e\text{ is an \admissible{} for }\p{g,U,o}}$ \cfload.
Then
\begin{enumerate}[label=(\roman*)]
\item\llabel{smooth} it holds that $\mathscr P\in\Cloc\p{O,\R}$, that
$O$, $Z$, and $\mathscr P$ are \sdef{}, and that $Z\ne\varnothing$,
\item\llabel{choice} it holds for all $g\in C^2\p{\Omega,\Sym\p{n}}$ that
$\mathcal A_g=\set{e\in\R^n\colon\exists\,L\in\mathfrak D\colon
 \p{L^\top g\p{o}L=\mathbb I_n}\land\p{Le_1=e}}$,
\item\llabel{bounds} it holds for all $\zeta\in Z$ that
\begin{equation}\llabel{minima}
 \limsup_{t\to0}
 \p{\abs{1+\min_{u\in\mathcal B}\mathscr P\p{\zeta,t,u}}
 +\abs{1+\min_{u\in\mathcal B}\p{\mathscr P\p{\zeta,t,u}+\abs u^2}}}=0
\end{equation}
\begin{equation}\llabel{derivative}
 \text{and}\qquad
 \textstyle \limsup_{t\to0}t^{p-2}
 \br[\big]{\sup_{u,w\in\mathcal B,\ u\ne w}
 \frac{\abs{\mathscr P_u\p{\zeta,t,u}-\mathscr P_u\p{\zeta,t,w}}}{\abs{u-w}}}<\infty,
\end{equation}
and
\item\llabel{open} for all $\zeta\in Z$ there exists $a\in\p{0,1}$ such that
$\set{\zeta}\times\p{0,a}\times\R^d\subseteq O$.
\end{enumerate}
\cfout
\end{athm}

\begin{aproof}
\argument{\lref{family}; \cref{set:normalization.depth,set:normalization.directions};
 the assumption that $U|_{\mathscr D}$ is \sdef{}; the chain rule}{
 that $\mathscr P\in\Cloc\p{O,\R}$ and that $O$, $Z$, and $\mathscr P$ are \sdef{}\dott}
\argument{the assumption that $\mathscr D$ is open; the fact that $o\in \mathscr D$;
 the fact that for all $u\in\R^d$ it holds that $\abs{\theta\p{u}}=1$}{
 \lref{open}\dott}
\argument{\lref{family}; \lref{open}; \itref{lem:profile}{bounds};
 \cref{set:normalization.depth,set:normalization.directions};
 the fact that for all $L\in\mathfrak L$ it holds that $\mathsf W_L\p{0}=0$
 and $\p{\nabla \mathsf W_L}\p{0}=0$}{
 \lref{bounds}\dott}
\argument{\itref{lem:change}{direction}; \itref{lem:profile}{direction};
 \cref{set:normalization.depth,set:normalization.directions};
 the fact that for all $L\in\mathfrak L$ it holds that $\phi_L'\p{0}=L$;
 the fact that for all $g\in C^2\p{\Omega,\Sym\p{n}}$, $e\in\mathcal A_g$
 it holds that $\ip{e,g\p{o}e}=1$; the Gram--Schmidt theorem}{
 \lref{choice}\dott}
\argument{\lref{choice}; \itref{lem:pbm-depth}{existence};
 the fact that $C^2\p{\Omega,\Sym\p{n}}\ne\varnothing$}{
 that $Z\ne\varnothing$\dott}
\end{aproof}

\begin{athm}{lemma}{lem:uniform-data}
Assume \cref{set:normalization}, assume $p>2$, let $\mathcal I=\N\cap\p{p,\infty}$,
let $N\colon\mathcal I\to\N$ satisfy for all $B\in\mathcal I$ that $N\p{B}>B$,
and for every $j\in\N$ let $\mathcal G_j$ be the set of symmetric polynomial
matrix functions $G\colon\R^n\to\R^{n\times n}$ with $\deg G<j$ and
$G\p{0}=\mathbb I_n$ \cfload.
Then there exists $\ell\in\N\cap\co{2,\infty}$ such that for all
$m\in\N\cap\co{\ell,\infty}$, $L\in\mathfrak D$, $G\in\mathcal G_m$
there exists $B\in\mathcal I$ with $N\p{B}\le \ell$
such that $\p{G,p,\mathsf P_L}$ has an \angdata{} of order $\p{B,N\p{B}}$ \cfout.
\end{athm}

\begin{aproof}
Throughout this proof for every $j\in\N$, $B\in\mathcal I$ let
\begin{equation}\llabel{test}
 \mathcal A_{j,B}=\set{\p{L,G}\in\mathfrak D\times\mathcal G_j\colon
 \p{G,p,\mathsf P_L}\text{ has an \angdata{} of order }\p{B,N\p{B}}},
\end{equation}
for every $j\in\N$ let
$\mathcal V_j=\bigcup_{B\in\mathcal I,\ N\p{B}\le j}\mathcal A_{j,B}$,
and let $\mathcal U$ be a nonprincipal ultrafilter on $\N$ \cfload.
\argument{\itref{lem:normalized-family}{smooth};
 the fact that for all $i\in\N$ it holds that
 $\p{\R^n\ni x\mapsto\mathbb I_n\in\R^{n\times n}}\in\mathcal G_i$;
 the axiom of choice}{
 that there exist $\p{\mathsf L_i,\mathsf G_i}\in\mathfrak D\times\mathcal G_i$, $i\in\N$,
 such that for all $i\in\N$ it holds that
 \begin{equation}\llabel{choice}
 \p{\p{\mathsf L_i,\mathsf G_i}\in\mathcal V_i}\Longrightarrow
 \p{\mathcal V_i=\mathfrak D\times\mathcal G_i}\dott
 \end{equation}}
\argument{\L o\'s's theorem; the compactness theorem; \cref{lem:pb-germ-extension};
 \cref{lem:normalized-family}; \cref{prop:indices};
 the fact that for all $i\in\N$ it holds that $\p{\mathsf L_i,\mathsf G_i}\in\mathfrak D\times\mathcal G_i$;
 the fact that for all $L\in\mathfrak D$, $\p{s,u}\in \mathsf O_L$
 it holds that $\mathsf P_L\p{s,u}=\p{\alpha\p{L}}^{-1}s^{-p}\p{U\p{\phi_L\p{s\theta\p{u}}}-U\p{o}}$}{
 that \llabel{transfer}there exists $B\in\mathcal I$ such that for all $k\in\N\cap\p{B,\infty}$
 there exists $S\in\mathcal U$ such that for all $i\in S$ it holds that
 $i>k$ and that $\p{\mathsf G_i,p,\mathsf P_{\mathsf L_i}}$ has an \angdata{} of order $\p{B,k}$\dott}
\argument{\lref{transfer}; \lref{test}; the assumption that $N\p{B}>B$;
 the fact that $\varnothing\notin\mathcal U$}{
 that \llabel{one}there exists $\ell\in\N\cap\p{N\p{B},\infty}$ such that
 $\p{\mathsf L_{\ell},\mathsf G_{\ell}}\in\mathcal V_{\ell}$\dott}
\argument{\lref{one}; \lref{choice}}{
 that $\mathcal V_{\ell}=\mathfrak D\times\mathcal G_{\ell}$\dott}
In the following let $m\in\N\cap\co{\ell,\infty}$, $L\in\mathfrak D$,
$G\in\mathcal G_m$ and let $H=\jet_0^{\ell-1}G$ \cfload.
\argument{\lref{test}; the fact that $H\in\mathcal G_{\ell}$;
 the fact that $\mathcal V_{\ell}=\mathfrak D\times\mathcal G_{\ell}$}{
 that \llabel{model}there exists $b\in\mathcal I$ with $N\p{b}\le \ell$ such that
 $\p{H,p,\mathsf P_L}$ has an \angdata{} of order $\p{b,N\p{b}}$\dott}
\argument{\lref{model}; \itref{lem:angular-coefficients}{jet};
 the fact that $\jet_0^{\ell-1}G=\jet_0^{\ell-1}H$;
 the fact that $G\p{0}=H\p{0}=\mathbb I_n$; the fact that $N\p{b}\le \ell$}{
 that $\p{G,p,\mathsf P_L}$ has an \angdata{} of order $\p{b,N\p{b}}$\dott}
\end{aproof}

\begin{athm}{lemma}{lem:pullback-jet}
Let $n,m\in\N$, let $\Omega\subseteq\R^n$ be open, let
$o\in\Omega$, $g\in C^m\p{\Omega,\Sym\p{n}}$, $L\in\operatorname{GL}_n\p{\R}$,
and let $\phi\colon\R^n\to\R^n$ satisfy for all $x\in\R^n$ that $\phi\p{x}=o+Lx$ \cfload.
Then it holds for all $x\in\R^n$ that
\begin{equation}\llabel{polynomial}
 \p{\jet_0^{m-1}\p{\pull{\phi}g}}\p{x}=L^\top\p{\jet_o^{m-1}g}\p{o+Lx}L\ifnocf.
\end{equation}
\cfout[.]
\end{athm}

\begin{aproof}
\argument{the chain rule; Taylor's theorem; the fact that for all
 $x\in\phi^{-1}\p{\Omega}$ it holds that $\p{\pull{\phi}g}\p{x}=L^\top g\p{o+Lx}L$}{
 \lref{polynomial}\dott}
\end{aproof}

\begin{athm}{proposition}{prop:uniform-order}
Assume \cref{set:normalization}, assume $p>2$, let
$\mathcal I=\N\cap\p{p,\infty}$, and for every $a\in\p{0,1}$ let
$\mathscr B_a=\ball_a\p{0}$ \cfload.
Then there exist $\ell\in\N\cap\co{2,\infty}$ and $N\colon\mathcal I\to\N$
with $\forall\,B\in\mathcal I\colon N\p{B}>B$ such that
\begin{enumerate}[label=(\roman*)]
\item\llabel{transfer} for all $B\in\mathcal I$,
$L\in\mathfrak D$, $a\in\p{0,1}$, $g\in C^{N\p{B}}\p{\mathscr B_a,\Sym\p{n}}$,
$G\in C^\infty\p{\R^n,\R^{n\times n}}$ with $g\p{0}=\mathbb I_n$,
$\phi_L\p{\mathscr B_a}\subseteq \mathscr D$, and $\jet_0^{N\p{B}-1}g=\jet_0^{N\p{B}-1}G$
and with the property that $\p{G,p,\mathsf P_L}$ has an \angdata{} of order $\p{B,N\p{B}}$
there exist $R\in\p{0,a}$, $u\in C^2\p{\oc{0,R},\R^d}$ with
$\residual_{g,p,\mathsf P_L}\br{u}=0$ such that
$\limsup_{t\to0}\p{\abs{u\p{t}}+\abs{\p{\Euler u}\p{t}}+\abs{\mathsf P_L\p{t,u\p{t}}+1}}=0$,
\item\llabel{model} for all $m\in\N\cap\co{\ell,\infty}$, $h\in C^m\p{\Omega,\Sym\p{n}}$,
$L\in\mathfrak D$ with $L^\top h\p{o}L=\mathbb I_n$ there exists
$B\in\mathcal I$ with $N\p{B}\le\ell$ such that
$\p{\pull{\phi_L}\p{\jet_o^{m-1}h},p,\mathsf P_L}$ has an \angdata{} of order
$\p{B,N\p{B}}$, and
\item\llabel{solution} for all $L\in\mathfrak D$, $a\in\p{0,1}$, $g\in C^\ell\p{\mathscr B_a,\Sym\p{n}}$
with $g\p{0}=\mathbb I_n$ and $\phi_L\p{\mathscr B_a}\subseteq\mathscr D$
there exist $R\in\p{0,a}$, $u\in C^2\p{\oc{0,R},\R^d}$ with
$\residual_{g,p,\mathsf P_L}\br{u}=0$ such that
$\limsup_{t\to0}\p{\abs{u\p{t}}+\abs{\p{\Euler u}\p{t}}+\abs{\mathsf P_L\p{t,u\p{t}}+1}}=0$.
\end{enumerate}
\cfout
\end{athm}

\begin{aproof}
Throughout this proof for every $m\in\N$ let $\mathcal G_m$ be the set
of symmetric polynomial matrix functions $G\colon\R^n\to\R^{n\times n}$
with $G\p{0}=\mathbb I_n$ and $\deg G<m$ \cfload.
\argument{\cref{prop:lip-criterion}; \itref{lem:normalized-family}{smooth,bounds};
 the axiom of choice}{
 \lref{transfer}\dott}
\argument{\lref{transfer}; \cref{lem:uniform-data}; the fact that for all $B\in\mathcal I$
 it holds that $N\p{B}>B$}{
 that \llabel{polynomials}there exists $\ell\in\N\cap\co{2,\infty}$ such that for all
 $m\in\N\cap\co{\ell,\infty}$, $L\in\mathfrak D$, $G\in\mathcal G_m$
 there exists $B\in\mathcal I$ with $N\p{B}\le\ell$ such that
 $\p{G,p,\mathsf P_L}$ has an \angdata{} of order $\p{B,N\p{B}}$\dott}
\argument{\lref{polynomials}; \cref{lem:pullback-jet.polynomial}; Taylor's theorem;
 the fact that for all $L\in\mathfrak D$, $h\in C^2\p{\Omega,\Sym\p{n}}$ it holds that
 $\p{\pull{\phi_L}h}\p{0}=L^\top h\p{o}L$}{
 \lref{model}\dott}
\argument{Taylor's theorem; the fact that $\ell\ge2$}{
 that for all $a\in\p{0,1}$, $g\in C^\ell\p{\mathscr B_a,\Sym\p{n}}$,
 $k\in\N$ with $g\p{0}=\mathbb I_n$ and $k\le\ell$ it holds that
 \begin{equation}\llabel{truncated}
 \jet_0^{\ell-1}g\in\mathcal G_\ell\qquad\text{and}\qquad
 \jet_0^{k-1}\p{\jet_0^{\ell-1}g}=\jet_0^{k-1}g\dott
 \end{equation}}
\argument{\lref{transfer}; \lref{truncated}; the fact that for all $L\in\mathfrak D$,
 $G\in\mathcal G_\ell$ there exists $B\in\mathcal I$ with $N\p{B}\le\ell$ such that
 $\p{G,p,\mathsf P_L}$ has an \angdata{} of order $\p{B,N\p{B}}$}{
 \lref{solution}\dott}
\end{aproof}

\begin{athm}{proposition}{prop:finite-escape}
Assume \cref{set:normalization} \cfload.
Then there exists $\ell\in\N\cap\co{2,\infty}$ with $\p{p=2}\Rightarrow\p{\ell=2}$
such that for all $g\in C^{\ell}\p{\Omega,\Sym\p{n}}$, $e\in\R^n$ with the
property that $e$ is an \admissible{} for $\p{g,U,o}$ there exists
$q\in C^2\p{\oc{-\infty,0},\Omega}$ such that $q$ is a \escape{} for $\p{g,U,o,e}$ \cfout.
\end{athm}

\begin{aproof}
Throughout this proof let $I=\oc{-\infty,0}$, for every $a\in\p{0,1}$ let
$\mathscr B_a=\ball_a\p{0}$, for every $L\in\mathfrak D$ let
$\mathcal I_L=\set{a\in\p{0,1}\colon\phi_L\p{\mathscr B_a}\subseteq\mathscr D}$, and let
\begin{equation}\llabel{orders}
 \mathcal A=\set*{\begin{aligned}
 &m\in\N\cap\co{2,\infty}\colon
 \forall\,L\in\mathfrak D\colon\forall\,a\in\mathcal I_L\colon\\
 &\quad\forall\,h\in C^m\p{\mathscr B_a,\Sym\p{n}}\colon
 \p{h\p{0}=\mathbb I_n}\Longrightarrow\\
 &\quad\p{\set{y\in C^2\p{I,\mathscr B_a}\colon
 y\text{ is a \escape{} for }\p{h,\mathsf W_L|_{\mathscr B_a},0,e_1}}\ne\varnothing}
 \end{aligned}}\ifnocf.
\end{equation}
\cfload[.]
\argument{\cref{set:normalization.depth,set:normalization.directions};
 \itref{lem:pbm-depth}{affine,normal}; the fact that for all $x\in\co{2,\infty}$, $y\in\p{x,\infty}$ it holds that $\limsup_{s\searrow0}s^{y-x}=0$}{
 that for all $L\in\mathfrak D$, $a\in\mathcal I_L$,
 $h\in C^2\p{\mathscr B_a,\Sym\p{n}}$ with $h\p{0}=\mathbb I_n$ it holds that
 \begin{equation}\llabel{normalized}
 \limsup_{s\to0}\abs{s^{-p}\depth_{h,\mathsf W_L|_{\mathscr B_a},0}\p{s}-1}=0,\qquad
 \limsup_{s\to0}\abs{1+s^{-p}\min_{x\in\R^n,\ \abs x=s}\mathsf W_L\p{x}}=0,
 \end{equation}
 \begin{equation}\llabel{fiber}
 \text{and}\qquad
 \limsup_{s\to0}\abs{1+\min_{u\in\mathcal B}\p{\mathsf P_L\p{s,u}+\abs u^2}}=0\dott
 \end{equation}}
We claim that
\begin{equation}\llabel{goal}
 \mathcal A\ne\varnothing\qquad\text{and}\qquad \p{p=2}\Rightarrow\p{2\in\mathcal A}\ifnocf.
\end{equation}
\cfload[.]
To prove \lref{goal}, we distinguish between the case $p=2$ and the case $p>2$.
\argument{the assumption that $p\ge2$}{that $\p{p=2}\lor\p{p>2}$\dott}
We first prove \lref{goal} in the case $p=2$.
\argument{\lref{normalized,fiber}; \lref{orders}; \cref{prop:quadratic};
 the assumption that $p=2$; the fact that for all $L\in\mathfrak D$ it holds that
 $\mathsf W_L\p{0}=0$, that $\p{\nabla \mathsf W_L}\p{0}=0$, and that $\mathsf W_L$ is \sdef{}}{
 that $2\in\mathcal A$\dott}
This proves \lref{goal} in the case $p=2$.
Finally, we prove \lref{goal} in the case $p>2$.
\argument{\itref{prop:uniform-order}{solution}; the assumption that $p>2$}{
 that there exists $m\in\N\cap\co{2,\infty}$ such that for all $L\in\mathfrak D$,
 $a\in\mathcal I_L$, $h\in C^m\p{\mathscr B_a,\Sym\p{n}}$ with $h\p{0}=\mathbb I_n$ there exist $R\in\p{0,a}$, $u\in C^2\p{\oc{0,R},\R^d}$
 with $\residual_{h,p,\mathsf P_L}\br{u}=0$ such that
 \begin{equation}\llabel{angular}
 \limsup_{s\to0}\p{\abs{u\p{s}}+\abs{\p{\Euler u}\p{s}}+\abs{\mathsf P_L\p{s,u\p{s}}+1}}=0\dott
 \end{equation}}
\argument{\lref{angular}; \lref{normalized,fiber}; \cref{lem:recovery};
 \itref{lem:change}{motion}; \lref{orders};
 the fact that for all $a\in\p{0,1}$, $R\in\p{0,a}$ it holds that $\mathscr B_R\subseteq\mathscr B_a$}{
 that $m\in\mathcal A$\dott}
This proves \lref{goal} in the case $p>2$.
We have thus proved \lref{goal}.
In the following let $\ell=\min\mathcal A$, let $g\in C^{\ell}\p{\Omega,\Sym\p{n}}$,
and let $e\in\R^n$ be an \admissible{} for $\p{g,U,o}$ \cfload.
\argument{\itref{lem:normalized-family}{choice}; the assumption that
 $e$ is an \admissible{} for $\p{g,U,o}$; the assumption that $\mathscr D$ is open}{
 that there exist $L\in\mathfrak D$, $a\in\p{0,1}$ such that
 $Le_1=e$, $L^\top g\p{o}L=\mathbb I_n$, and $\phi_L\p{\mathscr B_a}\subseteq \mathscr D$\dott}
\argument{\lref{orders}; \lref{goal}; the fact that $\ell\in\mathcal A$;
 the fact that $\p{\pull{\p{\phi_L|_{\mathscr B_a}}}g}\p{0}=\mathbb I_n$;
 the fact that $Le_1=e$; \itref{lem:change}{motion}}{
 that there exists $q\in C^2\p{I,\Omega}$ such that $q$ is a \escape{} for $\p{g,U,o,e}$\dott}
\end{aproof}

\begin{athm}{lemma}{lem:instability}
Let $n\in\N$, let $\Omega\subseteq\R^n$ be open, let $o\in\Omega$,
$g\in C^2\p{\Omega,\Sym\p{n}}$, $U\in\Cloc\p{\Omega,\R}$, $e\in\R^n$, and let
$q\in C^2\p{\oc{-\infty,0},\Omega}$ be a \escape{} for $\p{g,U,o,e}$ \cfload.
Then $\p{o,0}$ is not a \stabeq{} of $\Newt_{g,U}$ \cfout.
\end{athm}

\begin{aproof}
Throughout this proof let $\varepsilon=\abs{q\p{0}-o}$ and for every
$a\in\p{0,\infty}$ let $y_a\colon\br{0,a}\to\Omega$ satisfy for all $t\in\br{0,a}$
that $y_a\p{t}=q\p{t-a}$ \cfload.
\argument{the assumption that $q$ is a \escape{} for $\p{g,U,o,e}$;
 the chain rule}{
 that $\varepsilon>0$ and that for all $a\in\p{0,\infty}$ it holds that
 $y_a$ is a \orbit{} for $\p{g,U}$ and that $\abs{y_a\p{a}-o}=\varepsilon$\dott}
\argument{the fact that $\limsup_{t\to-\infty}\p{\abs{q\p{t}-o}+\abs{q'\p{t}}}=0$}{
 that \llabel{small}for all $\delta\in\p{0,\infty}$ there exists $a\in\p{0,\infty}$ such
 that $\abs{y_a\p{0}-o}+\abs{y_a'\p{0}}<\delta$\dott}
\argument{\lref{small}; \itref{lem:energy-stability}{endpoint}; the fact that
 $\varepsilon>0$; the fact that for all $a\in\p{0,\infty}$ it holds that
 $y_a$ is a \orbit{} for $\p{g,U}$ and that $\abs{y_a\p{a}-o}=\varepsilon$}{
 that $\p{o,0}$ is not a \stabeq{} of $\Newt_{g,U}$\dott}
\end{aproof}

\begin{athm}{theorem}{th:pbm-negative}
Assume \cref{set:lower}, let $g\in C^\infty\p{\Omega,\Sym\p{n}}$,
and let $e\in\R^n$ be an \admissible{} for $\p{g,U,o}$ \cfload.
Then
\begin{enumerate}[label=(\roman*)]
\item\llabel{trajectory} there exists $q\in C^2\p{\oc{-\infty,0},\Omega}$ such that $q$ is a \escape{} for $\p{g,U,o,e}$ and
\item\llabel{unstable} it holds that $\p{o,0}$ is not a \stabeq{} of $\Newt_{g,U}$.
\end{enumerate}
\cfout
\end{athm}

\begin{aproof}
\argument{\cref{lem:line}; \cref{lem:pbm-depth}; \cref{prop:finite-escape};
 the assumption that $U$ is \localdef{}; the fact that $\p{n=1}\lor\p{n\ge2}$;
 the fact that for all $m\in\N$ it holds that $g\in C^m\p{\Omega,\Sym\p{n}}$;
 the assumption that $e$ is an \admissible{} for $\p{g,U,o}$}{
 \lref{trajectory}\dott}
\argument{\lref{trajectory}; \cref{lem:instability}}{\lref{unstable}\dott}
\end{aproof}

\resumeproof{th:pb-phase-classification}

\begin{aproof}
Throughout this proof let
$M=\set{o\in\Omega\colon o\text{ is a strict local minimum of }U}$,
let $S=\set{z\in\Omega\times\R^n\colon z\text{ is a \stabeq{} of }f}$,
let $A=\set{o\in\Omega\colon\p{o,0}\in S}$, and for every $o\in\Omega$
let $Z_o=U^{-1}\p{\set{U\p{o}}}$ \cfload.
\argument{\lref{field};
 the assumption that $\nabla U$ is locally Lipschitz continuous}{
 that $f=\Newt_{g,U}$ and $U\in\Cloc\p{\Omega,\R}$\dott}
\argument{\itref{lem:energy-stability}{minimum,critical};
 the fact that $f=\Newt_{g,U}$}{
 that
 \begin{equation}\llabel{stationary}
 M\times\set{0}\subseteq S=A\times\set{0}
 \subseteq\p{\nabla U}^{-1}\p{\set{0}}\times\set{0}\dott
 \end{equation}}
\argument{\lref{stationary}; \itref{lem:pbm-depth}{existence};
 \itref{th:pbm-negative}{unstable}; the assumption that $U$ is \localdef{}}{
 that for all $o\in A$ it holds that
 \begin{equation}\llabel{lower}
 o\notin\overline{\set{x\in\Omega\colon U\p{x}<U\p{o}}}\dott
 \end{equation}}
\argument{\lref{lower}; the assumption that $U$ is \localdef{};
 the Bolzano--Weierstrass theorem; the fact that for all $o\in\Omega$
 it holds that $g\p{o}$ is positive definite}{
 that \llabel{tangent}for all $o\in A\backslash M$ there exist $r\in\p{0,\infty}$,
 $e\in\R^n$ with $\ball_r\p{o}\subseteq\Omega$ and
 $\inf_{x\in \ball_r\p{o}}U\p{x}=U\p{o}$ such that $e$ is a \tandir{} of
 $Z_o\cap \ball_r\p{o}$ at $o$ for $g\p{o}$\dott}
\argument{\lref{tangent}; \cref{th:pb-smooth-min};
 the fact that for all $o\in\Omega$ it holds that $\Newt_{g,U-U\p{o}}=\Newt_{g,U}$;
 the normal neighborhood theorem; the fact that for all $o\in\Omega$,
 $r\in\p{0,\infty}$ with $\ball_r\p{o}\subseteq\Omega$ it holds that
 $\dg_{g|_{\ball_r\p{o}}}\p{o,\cdot}$ is continuous at $o$}{
 that \llabel{departure}for all $o\in A\backslash M$ there exists $\varepsilon\in\p{0,\infty}$
 such that for all $\delta\in\p{0,\infty}$ there exist $a\in\p{0,\infty}$,
 $x\in C^2\p{\br{0,a},\Omega}$ with $\abs{x\p{0}-o}+\abs{x'\p{0}}<\delta$ and
 $\abs{x\p{a}-o}\ge\varepsilon$ such that $x$ is a \orbit{} for $\p{g,U}$\dott}
\argument{\lref{departure}; \itref{lem:energy-stability}{endpoint}; the fact that
 $f=\Newt_{g,U}$; the fact that for all $o\in A$ it holds that $\p{o,0}\in S$}{
 that $A\backslash M=\varnothing$\dott}
\argument{\lref{stationary}; the fact that $A\subseteq M$}{
 that $\p{\p{q,v}\in S}\Longleftrightarrow\p{\p{q\in M}\land\p{v=0}}$\dott}
\end{aproof}

\resumeproof{cor:analytic-lagrange-dirichlet}

\begin{aproof}
Throughout this proof let
$M=\set{x\in\Omega\colon x\text{ is a strict local minimum of }U}$
and let $S=\set{z\in\Omega\times\R^n\colon z\text{ is a \stabeq{} of }f}$ \cfload.
\argument{\cite[Fact~3.1(1)]{vdm}; \cite[Subsection~3.1]{wilkie-ominimal};
 the assumption that $U$ is analytic}{
 that $\R_{\mathrm{an}}$ is a \PB{} and that $U$ is locally
 $\R_{\mathrm{an}}$-definable\cfadd{definition:locally-definable-function}\dott}
\argument{the assumption that $g$ and $U$ are analytic; the mean value theorem}{
 that $g\in C^\infty\p{\Omega,\Sym\p{n}}$ and $U\in\Cloc\p{\Omega,\R}$\dott}
\argument{\lref{field}; \cref{th:pb-phase-classification};
 the fact that $U$ is locally $\R_{\mathrm{an}}$-definable}{
 that $\p{\p{q,0}\in S}\Longleftrightarrow\p{q\in M}$\dott}
\end{aproof}

\begin{athm}{corollary}{cor:pbm-regularity}
Assume \cref{set:lower} \cfload.
Then there exists $\ell\in\N\cap\co{2,\infty}$ such that
\begin{enumerate}[label=(\roman*)]
\item\llabel{order} for all $m\in\N\cap\co{\ell,\infty}$, $g\in C^m\p{\Omega,\Sym\p{n}}$,
$e\in\R^n$ with the property that $e$ is an \admissible{} for $\p{g,U,o}$
there exists $q\in C^2\p{\oc{-\infty,0},\Omega}$ such that
$q$ is a \escape{} for $\p{g,U,o,e}$,
\item\llabel{instability} it holds for all $m\in\N\cap\co{\ell,\infty}$,
$g\in C^m\p{\Omega,\Sym\p{n}}$ that $\p{o,0}$ is not a \stabeq{} of $\Newt_{g,U}$, and
\item\llabel{quadratic} it holds that
\begin{equation}\llabel{order-two}
 \p{\p{n=1}\lor\p{\limsup_{r\to0}r^{-2}
 \p{U\p{o}-\min_{x\in\Omega,\ \abs{x-o}=r}U\p{x}}>0}}
 \Longrightarrow\p{\ell=2}.
\end{equation}
\end{enumerate}
\cfout
\end{athm}

\begin{aproof}
\argument{\cref{lem:line}; \cref{lem:pbm-depth}; \cref{prop:finite-escape};
 the assumption that $U$ is \localdef{}; the fact that $\p{n=1}\lor\p{n\ge2}$}{
 \lref{order,quadratic}\dott}
\argument{\lref{order}; \itref{lem:pbm-depth}{existence};
 \cref{lem:instability}}{
 \lref{instability}\dott}
\end{aproof}

\begin{athm}{example}{ex:hessian}
Let $U\colon\R^2\to\R$ satisfy for all $x,y\in\R$ that
\begin{equation}\llabel{function}
 U\p{x,y}=-x^6+\p{y-x^2}^2+\p{\max\set{y-x^2,0}}^2\ifnocf.
\end{equation}
\cfload[.]
Then
\begin{enumerate}[label=(\roman*)]
\item\llabel{regularity} it holds that $U\in\Cloc\p{\R^2,\R}$ and that
$U$ is semialgebraic,
\item\llabel{jump} it holds for all $x,y\in\R$ with $y\ne x^2$ that
$\partial_y^2U\p{x,y}=2+2\mathbf1_{\p{x^2,\infty}}\p{y}$,
\item\llabel{rays} it holds for all $x\in\p{-1,1}\backslash\set{0}$ that
$U\p{x,x^2}=-x^6<0<x^4-x^6=U\p{x,0}$,
\item\llabel{depth} it holds that
$\limsup_{r\searrow0}\abs{1+r^{-6}\min_{x,y\in\R,\ x^2+y^2=r^2}U\p{x,y}}=0$,
\item\llabel{directions} it holds for all $g\in C^2\p{\R^2,\Sym\p{2}}$
with $g\p{0}=\mathbb I_2$ that
\begin{equation}\llabel{sides}
 \set{e\in\R^2\colon e\text{ is an \admissible{} for }\p{g,U,0}}
 =\set{\p{1,0},\p{-1,0}},
\end{equation}
and
\item\llabel{orbits} there exists $m\in\N\cap\co{2,\infty}$ such that for all
$g\in C^m\p{\R^2,\Sym\p{2}}$, $e\in\set{\p{1,0},\p{-1,0}}$ with $g\p{0}=\mathbb I_2$
there exists $q\in C^2\p{\oc{-\infty,0},\R^2}$ such that $q$ is a \escape{} for $\p{g,U,0,e}$.
\end{enumerate}
\cfout
\end{athm}

\begin{aproof}
Throughout this proof let $f\colon\R\to\R$ satisfy for all $t\in\R$ that
$f\p{t}=\p{\max\set{t,0}}^2$ \cfload.
\argument{\lref{function}; the fact that for all $t\in\R$ it holds that
 $f'\p{t}=2\max\set{t,0}$; the Tarski--Seidenberg theorem; the chain rule}{
 \lref{regularity,jump,rays}\dott}
\argument{\lref{function}; \lref{rays}; the fact that for all $x,y\in\R$
 it holds that $-U\p{x,y}\le x^6\le\abs{\p{x,y}}^6$;
 the fact that $\limsup_{x\to0,\ x\ne0}\abs{\abs{\p{x,x^2}}^{-1}\abs x-1}=0$;
 the intermediate value theorem}{
 \lref{depth}\dott}
\argument{\lref{depth}; \lref{rays}; the fact that for all $x,y\in\R$
 it holds that $-U\p{x,y}\le x^6$; \cref{cor:pbm-directions};
 the fact that $\p{\nabla U}\p{0}=0$}{
 \lref{sides}\dott}
\argument{\lref{regularity}; \lref{sides}; \lref{rays}; \cref{cor:pbm-regularity};
 the fact that $\p{\nabla U}\p{0}=0$}{
 \lref{orbits}\dott}
\end{aproof}

\section{An explicit metric jet bound for \texorpdfstring{$C^2$}{C2} potentials}

\label{sec:quantitative}

\subsection{The model in normal coordinates}\label{sec:pbm-model}

\begin{athm}{lemma}{lem:holder}
Let $n\in\N$, let $\Omega\subseteq\R^n$ be open, let $o\in\Omega$,
let $\mathcal S$ be a \PB, and let $U\in C^2\p{\Omega,\R}$ be \localdef{} \cfload.
Then there exist $\eta\in\oc{0,1}$, $a,c\in\p{0,\infty}$ with
$\ball_a\p{o}\subseteq\Omega$ such that for all $x,y\in \ball_a\p{o}$ it holds that
$\opnorm{\p{\Hess U}\p{x}-\p{\Hess U}\p{y}}\le c\abs{x-y}^\eta$ \cfout.
\end{athm}

\begin{aproof}
Throughout this proof let $a\in\p{0,\infty}$ satisfy $\overline{\ball_{2a}\p{o}}
\subseteq\Omega$ and $\operatorname{Graph}\p{U|_{\ball_{2a}\p{o}}}\in\mathcal S_{n+1}$,
let $B=\overline{\ball_a\p{o}}$, and let $\omega\colon\br{0,2a}\to\co{0,\infty}$
satisfy for all $t\in\br{0,2a}$ that
\begin{equation}\llabel{modulus}
 \omega\p{t}=\max_{x,y\in B,\ \abs{x-y}\le t}\opnorm{\p{\Hess U}\p{x}-\p{\Hess U}\p{y}}\ifnocf.
\end{equation}
\cfload[.]
\argument{\lref{modulus}; the extreme value theorem; the Heine--Cantor theorem;
 the fact that $\p{\Hess U}|_B$ is \sdef{}}{
 that $\omega$ is \sdef{} and that $\limsup_{t\to0}\omega\p{t}=0$\dott}
\argument{\cref{lem:power-law}; the o-minimal monotonicity theorem;
 the fact that $\limsup_{t\to0}\omega\p{t}=0$; the fact that $\omega$ is bounded and \sdef{}}{
 that there exist $\eta\in\oc{0,1}$, $c\in\p{0,\infty}$ such that for all
 $t\in\br{0,2a}$ it holds that $\omega\p{t}\le ct^\eta$\dott}
\end{aproof}

\begin{athm}{lemma}{lem:normal-jets}
Let $n,m\in\N$ satisfy $m\ge3$, let $\Omega\subseteq\R^n$ be open,
let $o\in\Omega$, $g\in C^{m+2}\p{\Omega,\Sym\p{n}}$,
$L\in\operatorname{GL}_n\p{\R}$ satisfy $L^\top g\p{o}L=\mathbb I_n$,
let $\Phi=\exp_o^g\circ L$, let $k=\pull{\Phi}g$, and for every $a\in\p{0,\infty}$
let $\mathscr B_a=\set{x\in\R^n\colon\abs x<a}$ \cfload.
Then
\begin{enumerate}[label=(\roman*)]
\item\llabel{regularity} there exists $a\in\p{0,\infty}$ with
$\Phi|_{\mathscr B_a}\in C^{m+1}\p{\mathscr B_a,\Omega}$,
$\p{\jet_0^m\Phi}\p{\mathscr B_a}\subseteq\Omega$, and
$k|_{\mathscr B_a},\p{\jet_0^{m-1}k}|_{\mathscr B_a}\in C^m\p{\mathscr B_a,\Sym\p{n}}$
such that $a$ is a \normalrad{} for $\p{g,o}$,
\item\llabel{radial} it holds for all $a\in\p{0,\infty}$, $x\in\mathscr B_a$
with the property that $a$ is a \normalrad{} for $\p{g,o}$ that
\begin{equation}\llabel{gauss}
 k\p{0}=\mathbb I_n\qquad\text{and}\qquad
 k\p{x}x=\p{\jet_0^{m-1}k}\p{x}x=x,
\end{equation}
and
\item\llabel{jet} it holds for all $\widetilde g\in C^{m+2}\p{\Omega,\Sym\p{n}}$
with $\jet_o^{m-1}\widetilde g=\jet_o^{m-1}g$ that
\begin{equation}\llabel{polynomials}
 \jet_0^m\p{\exp_o^{\widetilde g}\circ L}=\jet_0^m\Phi
 \qquad\text{and}\qquad
 \jet_0^{m-1}\p{\pull{\p{\exp_o^{\widetilde g}\circ L}}\widetilde g}=\jet_0^{m-1}k.
\end{equation}
\end{enumerate}
\cfout
\end{athm}

\begin{aproof}
\argument{\cref{lem:normal-ball}; the differentiable dependence theorem for
 ordinary \DEs; the assumption that $g\in C^{m+2}\p{\Omega,\Sym\p{n}}$;
 the fact that $\Phi'\p{0}=L$}{
 that there exists $b\in\p{0,\infty}$ with $\Phi|_{\mathscr B_b}\in C^{m+1}\p{\mathscr B_b,\Omega}$
 and $k|_{\mathscr B_b}\in C^m\p{\mathscr B_b,\Sym\p{n}}$ such that $b$ is a \normalrad{} for $\p{g,o}$\dott}
\argument{\cref{lem:normal-ball}; the fact that $\p{\jet_0^m\Phi}\p{0}=o$;
 the fact that $\p{\jet_0^{m-1}k}\p{0}=L^\top g\p{o}L=\mathbb I_n$;
 the fact that $\Sym\p{n}$ is open in $\set{A\in\R^{n\times n}\colon A^\top=A}$}{
 \lref{regularity}\dott}
\argument{the Gauss lemma; the assumption that $L^\top g\p{o}L=\mathbb I_n$;
 Taylor's theorem}{
 \lref{gauss}\dott}
In the following let $\widetilde g\in C^{m+2}\p{\Omega,\Sym\p{n}}$ satisfy
$\jet_o^{m-1}\widetilde g=\jet_o^{m-1}g$, let $\Psi=\exp_o^{\widetilde g}\circ L$,
let $z\in\R^n$, $\delta\in\p{0,\infty}$ satisfy for all $t\in\p{-\delta,\delta}$
that $tz\in\Dom\p{\Phi}\cap\Dom\p{\Psi}$, let $I=\p{-\delta,\delta}$, and let
$x\colon I\to\Omega$ and $y\colon I\to\Omega$ satisfy for all $t\in I$
that $x\p{t}=\Phi\p{tz}$ and $y\p{t}=\Psi\p{tz}$ \cfload.
\argument{the assumption that $\jet_o^{m-1}\widetilde g=\jet_o^{m-1}g$;
 the inverse matrix differentiation rule; the product rule}{
 that for all $v,w\in\R^n$ it holds that
 \begin{equation}\llabel{connection}
 \jet_o^{m-2}\p{\Christ^g\p{\cdot,v,w}}
 =\jet_o^{m-2}\p{\Christ^{\widetilde g}\p{\cdot,v,w}}\dott
 \end{equation}}
\argument{\lref{connection}; the chain rule; the fact that for all $t\in I$ it holds that
 $x''\p{t}=-\Christ^g\p{x\p{t},x'\p{t},x'\p{t}}$ and
 $y''\p{t}=-\Christ^{\widetilde g}\p{y\p{t},y'\p{t},y'\p{t}}$}{
 that for all $j\in\set{2,3,\dots,m}$ it holds that
 \begin{equation}\llabel{recurrence}
 \p{\jet_0^{j-1}x=\jet_0^{j-1}y}\Longrightarrow\p{x^{\p{j}}\p{0}=y^{\p{j}}\p{0}}\dott
 \end{equation}}
\argument{\lref{recurrence}; the well-ordering theorem for $\N$;
 the fact that $\p{x\p{0},x'\p{0}}=\p{o,Lz}=\p{y\p{0},y'\p{0}}$}{
 that $\jet_0^m x=\jet_0^m y$\dott}
\argument{the fact that $\jet_0^m x=\jet_0^m y$;
 the chain rule; the polarization identity}{
 that \llabel{equal}$\jet_0^m\Psi=\jet_0^m\Phi$\dott}
\argument{\lref{equal}; the product rule; the chain rule;
 the assumption that $\jet_o^{m-1}\widetilde g=\jet_o^{m-1}g$; the fact that
 $k=\p{\Phi'}^\top\p{g\circ\Phi}\Phi'$}{
 \lref{polynomials}\dott}
\end{aproof}

\begin{athm}{setting}{set:model}
Assume \cref{set:normalization}, assume $U|_{\mathscr D}\in C^2\p{{\mathscr D},\R}$,
let $\eta\in\oc{0,1}$ satisfy
$\sup_{x,y\in {\mathscr D},\ x\ne y}\abs{x-y}^{-\eta}\opnorm{\p{\Hess U}\p{x}-\p{\Hess U}\p{y}}<\infty$,
let $b=p-2$, let $\gamma=1+p/2$, let $\tau\in\R$, $m\in\N$ satisfy
\begin{equation}\llabel{order}
 \tau>\max\set{1,b/\eta}\qquad\text{and}\qquad m>b+\tau+1,
\end{equation}
let $g\in C^{m+2}\p{\Omega,\Sym\p{n}}$, $L\in\mathfrak D$ satisfy
$L^\top g\p{o}L=\mathbb I_n$, let $\mu=\alpha\p{L}$, let
$a\in\p{0,1}$ be a \normalrad{} for $\p{g,o}$, let
$B=\set{z\in\R^n\colon\abs z<a}$, let $\Phi=\p{\exp_o^g\circ L}|_B$,
let $k=\pull{\Phi}g$, let $\widehat\Phi=\jet_0^m\Phi$, let
$\widehat k=\p{\jet_0^{m-1}k}|_B$, assume $\Phi\in C^{m+1}\p{B,\mathscr D}$,
$\widehat\Phi\p{B}\subseteq\mathscr D$, and $k,\widehat k\in C^m\p{B,\Sym\p{n}}$,
let $P,\widehat P\in C^2\p{\p{0,a}\times\R^d,\R}$
satisfy for all $r\in\p{0,a}$, $u\in\R^d$ that
\begin{equation}\llabel{potential}
 P\p{r,u}=r^{-p}\p{U\p{\Phi\p{r\theta\p{u}}}-U\p{o}}
 \qquad\text{and}\qquad
 \widehat P\p{r,u}=r^{-p}\p{U\p{\widehat\Phi\p{r\theta\p{u}}}-U\p{o}},
\end{equation}
and let $G,\widehat G\in C^m\p{\p{-a,a}\times\R^d,\Sym\p{d}}$ satisfy for all
$r\in\p{-a,a}$, $u\in\R^d$ that
\begin{equation}\llabel{metric}
 G\p{r,u}=\theta'\p{u}^\top k\p{r\theta\p{u}}\theta'\p{u}
 \qquad\text{and}\qquad
 \widehat G\p{r,u}=\theta'\p{u}^\top \widehat k\p{r\theta\p{u}}\theta'\p{u}\ifnocf.
\end{equation}
\cfload[.]
\end{athm}

\begin{athm}{lemma}{lem:pbm-jets}
Assume \cref{set:model} and let
$\mathcal X=\set{\id,\radial,\partial_{u_1},\partial_{u_2},\dots,\partial_{u_d}}$ \cfload.
Then
\begin{enumerate}[label=(\roman*)]
\item\llabel{definable} it holds that $\widehat P$ and $\widehat G$ are \sdef{} and that
$G\p{0,0}=\widehat G\p{0,0}=\mathbb I_d$,
\item\llabel{error} it holds for all $X\in\mathcal X$ that
\begin{equation}\llabel{comparison}
 \limsup_{r\to0}\sup_{u\in\mathcal B}
 \p{r^{b-m}\abs{\p{X\p{P-\widehat P}}\p{r,u}}+r^{-m}\opnorm{\p{X\p{G-\widehat G}}\p{r,u}}}<\infty,
\end{equation}
\item\llabel{holder} it holds for all $X\in\mathcal X$ that
\begin{equation}\llabel{seminorm}
 \limsup_{r\to0}r^b\br[\bigg]{\sup_{u,v\in\mathcal B,\ u\ne v}
 \p{\abs{\p{X\widehat P}_u\p{r,u}}+
 \frac{\abs{\p{X\widehat P}_u\p{r,u}-\p{X\widehat P}_u\p{r,v}}}{\abs{u-v}^\eta}}}<\infty,
\end{equation}
and
\item\llabel{witness} there exists an \sdef{} $\xi\colon\p{0,a}\to\mathcal B$
such that
\begin{equation}\llabel{minimum}
 \limsup_{r\to0}\p{\abs{\xi\p{r}}+\abs{\widehat P\p{r,\xi\p{r}}+\mu}
 +\abs{\min_{u\in\mathcal B}\widehat P\p{r,u}+\mu}}=0.
\end{equation}
\end{enumerate}
\cfout
\end{athm}

\begin{aproof}
Throughout this proof let $O=\p{0,a}\times\R^d$, let $Y\colon O\to\mathscr D$
and $\widehat Y\colon O\to\mathscr D$ satisfy for all $\p{r,u}\in O$ that
$Y\p{r,u}=\Phi\p{r\theta\p{u}}$ and $\widehat Y\p{r,u}=\widehat\Phi\p{r\theta\p{u}}$,
and for every $j\in\set{d,n}$ let
$\mathfrak h_j\colon C\p{\mathcal B,\R^j}\to\br{0,\infty}$ satisfy for all
$f\in C\p{\mathcal B,\R^j}$ that
\begin{equation}\llabel{norm}
 \textstyle \mathfrak h_j\p{f}=\sup_{u\in\mathcal B}\abs{f\p{u}}
 +\sup_{u,v\in\mathcal B,\ u\ne v}\frac{\abs{f\p{u}-f\p{v}}}{\abs{u-v}^{\eta}}\ifnocf.
\end{equation}
\cfload[.]
\argument{\cref{set:model.potential,set:model.metric}; the assumption that
 $U|_{\mathscr D}$ is \sdef{}; the fact that $\theta'\p{0}^\top\theta'\p{0}=\mathbb I_d$;
 \cref{lem:normal-jets.gauss}; the assumption that $\p{\p{0,\infty}\ni r\mapsto r^p\in\R}$
 is \sdef{}}{\lref{definable}\dott}
\argument{Taylor's theorem; the chain rule; the assumption that
 $\widehat\Phi=\jet_0^m\Phi$; the assumption that $\widehat k=\p{\jet_0^{m-1}k}|_B$;
 \cref{set:model.metric}}{
 that there exist $c\in\p{0,\infty}$, $\delta\in\p{0,a}$ such that for all
 $r\in\p{0,\delta}$, $u\in\mathcal B$, $X\in\mathcal X$ it holds that
 \begin{equation}\llabel{position}
 \abs{\p{X\p{Y-\widehat Y}}\p{r,u}}\le cr^{m+1}
 \qquad\text{and}\qquad \opnorm{\p{X\p{G-\widehat G}}\p{r,u}}\le cr^m\dott
 \end{equation}}
\argument{\lref{position}; the assumption that $\p{\nabla U}\p{o}=0$;
 the mean value theorem; the chain rule; the fact that $\Phi\p{0}=\widehat\Phi\p{0}=o$;
 the assumption that $U|_{\mathscr D}\in C^2\p{\mathscr D,\R}$}{
 that for all $X\in\mathcal X$ it holds that
 \begin{equation}\llabel{composition}
 \limsup_{r\to0}r^{-m-2}
 \p[\Big]{\sup_{u\in\mathcal B}\abs{\p{X\p{U\circ Y-U\circ\widehat Y}}\p{r,u}}}<\infty\dott
 \end{equation}}
\argument{\lref{position}; \lref{composition}; \cref{set:model.potential};
 the product rule; the fact that $p=b+2$}{\lref{comparison}\dott}
\argument{\lref{norm}; the mean value theorem; the chain rule;
 the fact that $\widehat\Phi$ is polynomial; the assumption that $\p{\nabla U}\p{o}=0$}{
 that for all $X,Z\in\mathcal X$ it holds that
 \begin{equation}\llabel{scaled}
 \limsup_{r\to0}r^{-1}\p{\mathfrak h_n\p{\p{XZ\p{\widehat Y-o}}\p{r,\cdot}}+
 \mathfrak h_n\p{\p{\nabla U}\circ\widehat Y\p{r,\cdot}}}<\infty\dott
 \end{equation}}
\argument{\lref{norm}; \lref{scaled}; the assumption that
 $\sup_{x,y\in\mathscr D,\ x\ne y}\opnorm{\p{\Hess U}\p{x}-\p{\Hess U}\p{y}}
 \abs{x-y}^{-\eta}<\infty$; the chain rule; the H\"older norm product inequality}{
 that for all $X\in\mathcal X$ it holds that
 \begin{equation}\llabel{product}
 \limsup_{r\to0}r^{-2}\mathfrak h_d\p{\p{X\p{U\circ\widehat Y}}_u\p{r,\cdot}}<\infty\dott
 \end{equation}}
\argument{\lref{product}; \lref{norm}; \cref{set:model.potential};
 the product rule; the fact that $p=b+2$}{\lref{seminorm}\dott}
\argument{\itref{lem:normalized-family}{choice}; \cref{lem:pbm-depth};
 \cref{set:normalization.depth}; \lref{comparison}; the fact that for all
 $\p{r,u}\in O$ it holds that $\normalx_{g,o}\p{\Phi\p{r\theta\p{u}}}=rL\theta\p{u}$;
 the inverse function theorem; the fact that $m>b$}{
 that there exist $\p{\rho_j}_{j\in\N}\in\p{0,a}^\N$, $\p{\zeta_j}_{j\in\N}\in\mathcal B^\N$
 such that
 \begin{equation}\llabel{sequence}
 \limsup_{j\to\infty}\p{\rho_j+\abs{\zeta_j}+\abs{\widehat P\p{\rho_j,\zeta_j}+\mu}}=0
 \qquad\text{and}\qquad
 \liminf_{r\to0}\min_{u\in\mathcal B}\widehat P\p{r,u}\ge-\mu\dott
 \end{equation}}
\argument{\lref{sequence}; \lref{definable}; the extreme value theorem;
 the definable choice theorem; the o-minimal monotonicity theorem}{
 that there exists an \sdef{} $\xi\colon\p{0,a}\to\mathcal B$ with
 $\forall\,r\in\p{0,a}\colon\xi\p{r}\in\argmin_{u\in\mathcal B}
 \p{\abs u^2+\abs{\widehat P\p{r,u}+\mu}^2}$ such that
 \begin{equation}\llabel{selection}
 \limsup_{r\to0}\p{\abs{\xi\p{r}}+\abs{\widehat P\p{r,\xi\p{r}}+\mu}}=0\dott
 \end{equation}}
\argument{\lref{selection}; \lref{sequence}; the fact that for all $r\in\p{0,a}$
 it holds that $\min_{u\in\mathcal B}\widehat P\p{r,u}\le\widehat P\p{r,\xi\p{r}}$}{
 \lref{minimum}\dott}
\end{aproof}

\subsection{The angular equation in normal coordinates}\label{sec:pbm-angular}

\begin{athm}{setting}{set:normal-flow}
Assume \cref{set:model}, let $\mathcal I=\set{\p{P,G,k},\p{\widehat P,\widehat G,\widehat k}}$,
let $\mathcal O=\p{-a,a}\times\R^d\times\R^d$, let
$\mathcal V=\p{0,a}\times\R^d\times\R^d$, for every $H\in\set{G,\widehat G}$
let $\mathsf S_H=\radial H$, let $Q_H\colon\mathcal O\to\co{1,\infty}$,
$\mathscr R_H\colon\mathcal O\to\R^d$, and $\mathscr L_H\colon\mathcal O\to\R^{d\times d}$
satisfy for all $x=\p{r,u,y}\in\mathcal O$ that
\begin{equation}\llabel{coefficients}
 Q_H\p{x}=1+\ip{y,H\p{r,u}y},\quad
 \mathscr R_H\p{x}=\tfrac{H\p{r,u}y}{Q_H\p{x}},\quad\text{and}\quad
 \mathscr L_H\p{x}=\tfrac{H\p{r,u}}{Q_H\p{x}}-\mathscr R_H\p{x}\p{\mathscr R_H\p{x}}^\top,
\end{equation}
let $\mathcal A_H\colon\mathcal O\to\R^d$ satisfy for all
$x=\p{r,u,y}\in\mathcal O$ that
\begin{equation}\llabel{kinetic}
 \mathcal A_H\p{x}=-\Christ^{H\p{r,\cdot}}\p{u,y,y}
 -\p{H\p{r,u}}^{-1}\mathsf S_H\p{r,u}y-\tfrac12\ip{y,\mathsf S_H\p{r,u}y}y-\gamma Q_H\p{x}y,
\end{equation}
and let $\mathscr J_H\colon\mathcal O\times\R^d\times\R^2\to\R^d$
satisfy for all $x\in\mathcal O$, $z\in\R^d$, $A,F\in\R$ that
\begin{equation}\llabel{inertia}
 \mathscr J_H\p{x,z,A,F}=-2A\mathscr L_H\p{x}\p{z-\mathcal A_H\p{x}}-F\mathscr R_H\p{x},
\end{equation}
for every $V\in\set{P,\widehat P}$ let
$\Pi_V\colon\mathcal V\to\R$ satisfy for all $\p{r,u,y}\in\mathcal V$
that $\Pi_V\p{r,u,y}=\p{\radial V}\p{r,u}+\ip{V_u\p{r,u},y}$ and let
$D_V=\set{\p{r,u,y}\in\mathcal V\colon V\p{r,u}<0}$, and for every
$\p{V,H}\in\set{\p{P,G},\p{\widehat P,\widehat G}}$ let
$\mathscr B_{V,H}\colon D_V\to\R^d$ satisfy for all $x=\p{r,u,y}\in D_V$ that
\begin{equation}\llabel{acceleration}
 \mathscr B_{V,H}\p{x}=\mathcal A_H\p{x}
 +\tfrac{Q_H\p{x}\p{\p{H\p{r,u}}^{-1}+yy^\top}}{-2V\p{r,u}}
 \p{\Pi_V\p{x}\mathscr R_H\p{x}-V_u\p{r,u}}\ifnocf.
\end{equation}
\cfload[.]
\end{athm}

\begin{athm}{lemma}{lem:normal-equation}
Assume \cref{set:normal-flow} and let $\Xi\colon\mathcal O\to\co{0,\infty}$
satisfy for all $x\in\mathcal O$ that
\begin{equation}\llabel{difference}
 \Xi\p{x}=\abs{\p{\mathscr R_G-\mathscr R_{\widehat G}}\p{x}}
 +\opnorm{\p{\mathscr L_G-\mathscr L_{\widehat G}}\p{x}}
 +\abs{\p{\mathcal A_G-\mathcal A_{\widehat G}}\p{x}}\ifnocf.
\end{equation}
\cfload[.]
Then
\begin{enumerate}[label=(\roman*)]
\item\llabel{matrix} it holds for all $\p{V,H,h}\in\mathcal I$,
$x=\p{r,u,y}\in\mathcal O$ that
\begin{equation}\llabel{inverse}
 \mathscr L_H\p{x}\in\Sym\p{d},\quad
 \p{\factorH_h\p{x}}^2=Q_H\p{x},\quad\text{and}\quad
 \p{\mathscr L_H\p{x}}^{-1}=Q_H\p{x}\p{\p{H\p{r,u}}^{-1}+yy^\top},
\end{equation}
\item\llabel{residual} it holds for all $\p{V,H,h}\in\mathcal I$, $x\in\mathcal O$,
$z\in\R^d$, $A,F\in\R$ that
$\inertia_{h,p}\p{x,z,A,F}=\mathscr J_H\p{x,z,A,F}$,
\item\llabel{force} it holds for every $\p{V,H,h}\in\mathcal I$,
every interval with nonempty interior $I\subseteq\p{0,a}$, and every
$u\in C^2\p{I,\R^d}$, $r\in I$ with $V\p{r,u\p{r}}<0$ that
\begin{equation}\llabel{equation}
 \residual_{h,p,V}\br{u}\p{r}=-2V\p{r,u\p{r}}\mathscr L_H\p{r,u\p{r},\p{\Euler u}\p{r}}
 \p{\p{\Euler^2u}\p{r}-\mathscr B_{V,H}\p{r,u\p{r},\p{\Euler u}\p{r}}},
\end{equation}
\item\llabel{origin} it holds for all $H\in\set{G,\widehat G}$ that
$\mathscr R_H,\mathcal A_H\in C^2\p{\mathcal O,\R^d}$,
$\mathscr L_H\in C^2\p{\mathcal O,\Sym\p{d}}$, and $\mathscr L_H\p{0,0,0}=\mathbb I_d$,
\item\llabel{linear} it holds for all $H\in\set{G,\widehat G}$,
$r\in\p{-a,a}$, $u,y\in\R^d$ that
\begin{equation}\llabel{differential}
 \mathscr R_H\p{r,u,0}=\mathcal A_H\p{r,u,0}=0\qquad\text{and}\qquad
 \p{\mathcal A_H}'\p{0,0,0}\p{r,u,y}=-\gamma y,
\end{equation}
and
\item\llabel{comparison} it holds for all $c\in\p{0,\infty}$ that
$\limsup_{r\searrow0}r^{-m}
 \p{\sup_{u\in\mathcal B,\ y\in\R^d,\ \abs y\le c}\Xi\p{r,u,y}}<\infty$.
\end{enumerate}
\cfout
\end{athm}

\begin{aproof}
Throughout this proof let $\p{V,H,h}\in\mathcal I$, let $T=\factorH_h$,
and let $Y\colon\mathcal O\to\R^d$ satisfy for all $\p{r,u,y}\in\mathcal O$
that $Y\p{r,u,y}=H\p{r,u}y$ \cfload.
\argument{\cref{lem:normal-jets.gauss}; \cref{set:model.metric};
 \cref{set:normal-flow.coefficients}; the fact that for all $u\in\R^d$
 it holds that $\theta'\p{u}^\top\theta\p{u}=0$ and $\abs{\theta\p{u}}=1$;
 the Sherman--Morrison formula; the Cauchy--Schwarz inequality}{
 \lref{matrix}\dott}
\argument{\lref{matrix}; \cref{set:normal-flow.coefficients,set:normal-flow.kinetic};
 \itref{lem:pbm-jets}{definable}; the fact that $m\ge3$;
 the fact that for all $u\in\R^d$ it holds that $\mathsf S_H\p{0,u}=0$; the product rule}{
 \lref{origin,linear}\dott}
\argument{\cref{lem:pbm-jets.comparison};
 \cref{set:normal-flow.coefficients,set:normal-flow.kinetic};
 the mean value theorem; the fact that for all $x\in\mathcal O$ it holds that $Q_H\p{x}\ge1$;
 the fact that $\inf_{u\in\mathcal B}\det H\p{0,u}>0$}{
 \lref{comparison}\dott}
In the following let $x=\p{r,u,y}\in\mathcal O$, $z\in\R^d$, $A,F\in\R$,
let $\xi=\p{r,y,z}$, let $\chi=\Christ^{H\p{r,\cdot}}\p{u,y,y}$,
let $S=\mathsf S_H\p{r,u}$, let $M=H\p{r,u}$, let $q=Q_H\p{x}$, and let
$w=Y\p{x}$ \cfload.
\argument{the product rule; the fact that
 $2M\chi=2\p{H_u\p{r,u}y}y-\p{Q_H}_u\p{x}$}{
 that
 \begin{equation}\llabel{differentiate}
 \p{Q_H}'\p{x}\xi=2\ip{w,z+\chi}+\ip{y,Sy}
 \qquad\text{and}\qquad
 Y'\p{x}\xi-\tfrac12\p{Q_H}_u\p{x}=M\p{z+\chi}+Sy\dott
 \end{equation}}
\argument{\lref{inverse}; \lref{differentiate}; the quotient rule;
 the fact that $T_y\p{x}=\p{T\p{x}}^{-1}w$; \cref{set:normal-flow.kinetic}}{
 that
 \begin{equation}\llabel{normalized}
 \begin{split}
 \frac{\p{T_y}'\p{x}\xi+\gamma T_y\p{x}-T_u\p{x}}{T\p{x}}
 &=\frac{M\p{z+\chi}+Sy+\gamma w}q-\frac{\p{Q_H}'\p{x}\xi}{2q^2}w\\
 &=\mathscr L_H\p{x}\p{z-\mathcal A_H\p{x}}\dott
 \end{split}
 \end{equation}}
\argument{\lref{normalized}; the fact that $\p{T\p{x}}^{-1}T_y\p{x}=\mathscr R_H\p{x}$;
 \cref{set:normal-flow.inertia}}{\lref{residual}\dott}
\argument{\lref{inverse}; \lref{residual}; \cref{set:normal-flow.acceleration};
 the chain rule}{\lref{equation}\dott}
\end{aproof}

\subsection{Finite matching by quadratic regularization}\label{sec:pbm-matching}
In the proof of \Cref{lem:matched} below we adapt Yuan's quadratic
regularization of spherical minima (cf.\ \cite[(2.18) and Section~3]{yuan}).

\begin{athm}{setting}{set:matching}
Assume \cref{set:formal}, assume $I=\set{1}$, let $d\in\N$,
$a,\alpha,\gamma,R\in\p{0,\infty}$, let $\mathcal B=\set{u\in\R^d\colon\abs u\le R}$,
let $S=\mathcal B\p{F}$, let $O\subseteq\p{0,a}\times\R^d$ be open with
$\p{0,a}\times\mathcal B\subseteq O$, let $V\in C^2\p{O,\R}$ be \sdef{},
let $J\colon O\times\p{\R^d}^2\to\R^d$ and
$\xi\colon\p{0,a}\to\mathcal B$ be \sdef{}, assume
\begin{equation}\llabel{minimum}
 \limsup_{s\to0}
 \p{\abs{\xi\p{s}}+\abs{V\p{s,\xi\p{s}}+\alpha}
 +\abs{\min_{u\in\mathcal B}V\p{s,u}+\alpha}}=0,
\end{equation}
let $f=V\p{r,\cdot}$, let $A\colon S\to F^d$ satisfy for all $x\in S$ that
$A\p{x}=J\p{r,x,Dx,D^2x}$, let $\varphi=2\alpha X\p{X+\gamma}\in\R\br{X}$, and let
$\epsilon\colon\p{0,\infty}\to\p{0,\infty}$ satisfy for all $\rho\in\p{0,\infty}$,
$s\in\co{\rho,\infty}$, $x,y\in S$ with $\min\set{v\p{x},v\p{f\p{x}+\alpha}}\ge\rho$,
$v\p{y-x}\ge s$, and $v\p{f\p{y}-f\p{x}}\ge s+\rho$ that
\begin{equation}\llabel{increment}
 v\p{A\p{x}}\ge\rho\qquad\text{and}\qquad
 v\p{A\p{y}-A\p{x}-\varphi\p{D}\p{y-x}}\ge s+\epsilon\p{\rho}\ifnocf.
\end{equation}
\cfload[.]
\end{athm}

\begin{athm}{lemma}{lem:static}
Assume \cref{set:formal}, assume $I=\set{1}$, let $E\in\mathfrak E$,
$d\in\N$, $\ell\in\p{0,\infty}$,
let $O\subseteq F^d$ be open and $E$-definable, let $f\in C^2\p{O,F}$
be $E$-definable, let $x\in O$, $\nu\in\p{0,\infty}$, $\lambda\in\p{\nu,\infty}$ satisfy $\p{\Hess f}\p{x}\succeq-\nu\mathbb I_d$,
let $b=-\nabla f-\lambda\id_O$, let
$A=\res\p{\p{\p{\Hess f}\p{x}+\lambda\mathbb I_d}^{-1}}$,
and assume
\begin{equation}\llabel{approximate}
 \sup_{u,w\in E^d} v\p{\p{x,b\p{x}}-\p{u,w}}\ge\ell\ifnocf.
\end{equation}
\cfload[.]
Then there exists $y\in E^d$ such that $v\p{x+Ab\p{x}-y}>\ell$ \cfout.
\end{athm}

\begin{aproof}
Throughout this proof let $\mathcal D=\set{z\in O\colon\det\p{\p{\Hess f}\p{z}+\lambda\mathbb I_d}\ne0}$,
let $H\colon \mathcal D\to F^{d\times d}$ satisfy for all $z\in \mathcal D$ that
$H\p{z}=\p{\p{\Hess f}\p{z}+\lambda\mathbb I_d}^{-1}$, and let
$Y=\id_O+Ab$ \cfload.
\argument{\lref{approximate}; the assumption that $\p{\Hess f}\p{x}\succeq-\nu\mathbb I_d$;
 the spectral theorem; the assumption that $\lambda>\nu$; the fact that for all $s,t\in\R$ with $s<t$ it holds that $\Q\cap\p{s,t}\ne\varnothing$}{
 that $\opnorm{H\p{x}}\le\p{\lambda-\nu}^{-1}$ and that there exist
 $\beta,\zeta\in\Q\cap\p{0,\infty}$, $u,w\in E^d$ such that
 \begin{equation}\llabel{parameters}
 \beta<\ell<\beta+\zeta,\qquad
 \opnorm{H\p{x}-A}<r^\zeta,\qquad\text{and}\qquad
 \abs{\p{x,b\p{x}}-\p{u,w}}<r^\beta\dott
 \end{equation}}
In the following let
$V=\set{z\in \mathcal D\colon\p{\opnorm{H\p{z}-A}<r^\zeta}\land
 \p{\abs{\p{z,b\p{z}}-\p{u,w}}<r^\beta}}$ \cfload.
\argument{the fact that for all $z\in\mathcal D$ it holds that $H\p{z}b'\p{z}=-\mathbb I_d$; the chain rule}{
 that for all $z\in V$, $h\in F^d$ it holds that
 \begin{equation}\llabel{static}
 Y'\p{z}h=\p{A-H\p{z}}b'\p{z}h\qquad\text{and}\qquad
 \abs{Y'\p{z}h}\le r^\zeta\abs{b'\p{z}h}\dott
 \end{equation}}
\argument{\lref{static}; \lref{parameters}; \cref{lem:small-image};
 the fact that $A\in\R^{d\times d}$; the fact that $V$ is open and $E$-definable;
 the fact that for all $z,y\in V$ it holds that $\abs{b\p{z}-b\p{y}}\le2r^\beta$}{
 that there exists $y\in E^d$ such that $v\p{Y\p{x}-y}\ge\beta+\zeta>\ell$\dott}
\end{aproof}

\begin{athm}{setting}{set:supported}
Assume \cref{set:matching}, let $\rho\in\p{0,1}$, for every $h\in\p{0,\infty}$ let
\begin{equation}\llabel{pairs}
 \mathcal Q_h=\set{\p{x,b}\in S\times F^d\colon
 \forall\,z\in S\colon f\p{z}-f\p{x}+\ip{b,z-x}
 \ge-\tfrac12\varphi\p{h}\abs{z-x}^2},
\end{equation}
and let
$\mathcal W=\set{\p{x,b}\in S\times F^d\colon
 \min\set{v\p{x},v\p{b},v\p{f\p{x}+\alpha}}\ge\rho}$ \cfload.
\end{athm}

\begin{athm}{lemma}{lem:comparison}
Assume \cref{set:supported}, let $h,k\in\p{0,\infty}$,
$\p{x,b}\in\mathcal Q_h\cap\mathcal W$, $\p{y,c}\in\mathcal Q_k$ \cfload.
Then
\begin{enumerate}[label=(\roman*)]
\item\llabel{stationary} it holds that $b=-\p{\nabla f}\p{x}$ and
$\p{\Hess f}\p{x}\succeq-\varphi\p{h}\mathbb I_d$,
\item\llabel{compare} it holds that
$\p{\varphi\p{k}-\varphi\p{h}}\abs{y-x}
 \le 2\abs{c-\varphi\p{k}y-\p{b-\varphi\p{k}x}}$,
\item\llabel{small} it holds for all $s\in\co{\rho,\infty}$ with $k>h$
and $v\p{c-\varphi\p{k}y-\p{b-\varphi\p{k}x}}\ge s$ that
$\p{y,c}\in\mathcal W$ and $\min\set{v\p{y-x},v\p{c-b}}\ge s$, and
\item\llabel{dynamic} it holds for all $s\in\co{\rho,\infty}$ with $\p{y,c}\in\mathcal W$ and
$v\p{y-x}\ge s$ that
\begin{equation}\llabel{cancel}
 v\p{f\p{y}-f\p{x}}\ge s+\rho,\qquad
 v\p{A\p{y}-A\p{x}-\varphi\p{D}\p{y-x}}\ge s+\epsilon\p{\rho},
\end{equation}
\begin{equation}\llabel{leading}
 \text{and}\qquad
  v\p{A\p{y}-A\p{x}-\varphi\p{s}\p{y-x}}>s.
\end{equation}
\end{enumerate}
\cfout
\end{athm}

\begin{aproof}
\argument{\cref{set:supported.pairs}; the fact that $x\in\operatorname{int}\p{S}$;
 Fermat's theorem; the second derivative test}{
 \lref{stationary}\dott}
\argument{\cref{set:supported.pairs}; the assumption that $\p{x,b}\in\mathcal Q_h$;
 the assumption that $\p{y,c}\in\mathcal Q_k$}{
 that
 \begin{equation}\llabel{two}
 -\ip{b,y-x}-\tfrac12\varphi\p{h}\abs{y-x}^2
 \le f\p{y}-f\p{x}\le-\ip{c,y-x}+\tfrac12\varphi\p{k}\abs{y-x}^2\dott
 \end{equation}}
\argument{\lref{two}; the Cauchy--Schwarz inequality}{
 \lref{compare}\dott}
\argument{\lref{compare}; \lref{two}; the fact that $\varphi|_{\co{0,\infty}}$ is strictly increasing; the assumption that $\p{x,b}\in\mathcal W$;
 the ultrametric inequality}{
 \lref{small}\dott}
\argument{\lref{two}; the fact that for all $s\in\co{\rho,\infty}$ it holds that $2s\ge s+\rho$;
 \cref{set:matching.increment}; \itref{lem:types}{jets}}{
 \lref{dynamic}\dott}
\end{aproof}

\begin{athm}{setting}{set:chain}
Assume \cref{set:supported}, let $\tau\in\p{\rho,\infty}$,
$E\in\mathfrak H$, for every $\ell\in\R$ let
$N_\ell=E+\set{z\in F\colon v\p{z}>\ell}$, assume for all
$\ell\in\R$, $p\in\R\br{X}\backslash\set{0}$, $z\in F$ with
$p\p{D}z\in N_\ell$ that $z\in N_\ell$, let
$\mathcal P=\p{0,\tau+1}\times\co{\rho,\infty}\times E^d\times E^d$,
for every $i\in\mathcal P$ let $h_i,s_i\in\R$, $x_i,b_i\in E^d$
satisfy $i=\p{h_i,s_i,x_i,b_i}$, let
\begin{equation}\llabel{states}
 \mathcal A=\set{i\in\mathcal P\colon
 \p{h_i<s_i}\land\p{\p{x_i,b_i}\in\mathcal Q_{h_i}\cap\mathcal W}
 \land\p{v\p{A\p{x_i}-b_i}\ge s_i}},
\end{equation}
and let $\prec$ be the relation on $\mathcal A$ with
\begin{equation}\llabel{order}
 \forall\,i,j\in\mathcal A\colon
 \p{i\prec j}\Longleftrightarrow
 \p{\p{s_i<s_j}\land\p{v\p{\p{x_j,b_j}-\p{x_i,b_i}}\ge s_i}}\ifnocf.
\end{equation}
\cfload[.]
\end{athm}

\begin{athm}{lemma}{lem:chain-limit}
Assume \cref{set:chain}, let $B\subseteq\mathcal A$ be a nonempty chain for
$\prec$ with $\sup_{i\in B}s_i\le\tau$, and let $\ell=\sup_{i\in B}s_i$ \cfload.
Then there exists $\p{z,c}\in\mathcal Q_\ell\cap\mathcal W$ such that
\begin{enumerate}[label=(\roman*)]
\item\llabel{ball} it holds for all $i\in B$ that $v\p{\p{z,c}-\p{x_i,b_i}}\ge s_i$,
\item\llabel{defect} it holds that $v\p{A\p{z}-c}>\ell$, and
\item\llabel{dynamic} it holds that $c-\varphi\p{D}z\in\p{N_\ell}^d$.
\end{enumerate}
\cfout
\end{athm}

\begin{aproof}
Throughout this proof let $\nu=\varphi\p{\ell}$ and for every $w\in F^d$
let $\Phi_w\colon S\to F$ satisfy for all $y\in S$ that
$\Phi_w\p{y}=f\p{y}+\nu\abs y^2/2+\ip{w,y}$ \cfload.
\argument{\cref{set:chain.order}; the assumption that $B$ is a chain for $\prec$;
 the ultrametric inequality}{
 that for all $i,j\in B$ with $s_i\le s_j$ it holds that
 \begin{equation}\llabel{nested}
 v\p{\p{b_j-\nu x_j}-\p{b_i-\nu x_i}}\ge s_i\dott
 \end{equation}}
\argument{\lref{nested}; the assumption that $F$ is spherically complete;
 the fact that for all $\lambda,\lambda'\in\R$ with $\lambda<\lambda'$ it holds that $\Q\cap\p{\lambda,\lambda'}\ne\varnothing$}{
 that there exists $\beta_0\in F^d$ such that for all $i\in B$ it holds that
 \begin{equation}\llabel{forcing}
 v\p{\beta_0-b_i+\nu x_i}\ge s_i\dott
 \end{equation}}
\argument{\lref{forcing}; \cref{set:supported.pairs,set:chain.states};
 the extreme value theorem for definably compact sets; \itref{lem:comparison}{small};
 the fact that for all $i\in B$ it holds that $h_i<s_i\le\ell$}{
 that there exists $\p{u,w}\in\mathcal Q_\ell\cap\mathcal W$ with
 $u\in\argmin_{y\in S}\Phi_{\beta_0}\p{y}$ and $w=\beta_0+\nu u$
 such that for all $i\in B$ it holds that
 \begin{equation}\llabel{first}
 v\p{\p{u,w}-\p{x_i,b_i}}\ge s_i\dott
 \end{equation}}
\argument{\lref{first}; \cref{lem:comparison.leading}; \cref{set:chain.states};
 the ultrametric inequality}{
 that for all $i\in B$ it holds that
 \begin{equation}\llabel{first-error}
 v\p{A\p{u}-w}\ge\min\set{v\p{A\p{u}-A\p{x_i}},v\p{A\p{x_i}-b_i},v\p{b_i-w}}\ge s_i\dott
 \end{equation}}
In the following let $\beta_1=A\p{u}-\nu u$ \cfload.
\argument{\lref{first-error}; the fact that $w=\beta_0+\nu u$;
 the fact that $\ell=\sup_{i\in B}s_i$}{
 that \llabel{correction}$v\p{\beta_1-\beta_0}\ge\ell$\dott}
\argument{\lref{correction}; \lref{forcing}; \cref{set:supported.pairs,set:chain.states};
 the extreme value theorem for definably compact sets; \itref{lem:comparison}{small}}{
 that there exists $\p{z,c}\in\mathcal Q_\ell\cap\mathcal W$ with
 $z\in\argmin_{y\in S}\Phi_{\beta_1}\p{y}$ and $c=\beta_1+\nu z$
 such that for all $i\in B$ it holds that
 \begin{equation}\llabel{second}
 v\p{\p{z,c}-\p{x_i,b_i}}\ge s_i\dott
 \end{equation}}
\argument{\lref{first}; \lref{second}; the ultrametric inequality;
 the fact that $\ell=\sup_{i\in B}s_i$}{
 that \llabel{close}$v\p{z-u}\ge\ell$\dott}
\argument{\lref{close}; \cref{lem:comparison.leading};
 the fact that $c=A\p{u}+\nu\p{z-u}$}{
 that
 \begin{equation}\llabel{improved}
 v\p{A\p{z}-c}=v\p{A\p{z}-A\p{u}-\varphi\p{\ell}\p{z-u}}>\ell\dott
 \end{equation}}
\argument{\lref{second}; \cref{lem:comparison.cancel}; the fact that
 $\epsilon\p{\rho}>0$; the fact that $\ell=\sup_{i\in B}s_i$}{
 that there exists $i\in B$ such that
 \begin{equation}\llabel{precision}
 v\p{A\p{z}-A\p{x_i}-\varphi\p{D}\p{z-x_i}}\ge s_i+\epsilon\p{\rho}>\ell\dott
 \end{equation}}
\argument{\lref{improved}; \lref{precision}; the fact that $DE\subseteq E$;
 the fact that $A\p{x_i},x_i\in E^d$; the ultrametric inequality}{
 \lref{dynamic}\dott}
\end{aproof}

\begin{athm}{lemma}{lem:improve}
Assume \cref{set:chain} and let $B\subseteq\mathcal A$ be a nonempty chain
for $\prec$ with $\sup_{i\in B}s_i\le\tau$ \cfload.
Then there exists $j\in\mathcal A$ such that for all $i\in B$ it holds
that $i\prec j$ \cfout.
\end{athm}

\begin{aproof}
Throughout this proof let $\ell=\sup_{i\in B}s_i$, let $\nu=\varphi\p{\ell}$,
let $\sigma\in\p{\ell,\infty}$, let $\lambda=\varphi\p{\sigma}$, let
$W=F/N_\ell$ be the real quotient vector space, and let
$\pi\colon F\to W$ be the quotient projection \cfload.
\argument{\cref{lem:chain-limit}; the assumption that $\ell\le\tau$}{
 that there exists $\p{z,c}\in\mathcal Q_\ell\cap\mathcal W$ with
 $\forall\,i\in B\colon v\p{\p{z,c}-\p{x_i,b_i}}\ge s_i$ such that
 \begin{equation}\llabel{pair}
 v\p{A\p{z}-c}>\ell\qquad\text{and}\qquad c-\varphi\p{D}z\in\p{N_\ell}^d\dott
 \end{equation}}
\argument{\lref{pair}; \itref{lem:comparison}{stationary};
 the assumption that $\alpha,\gamma\in\p{0,\infty}$; the assumption that $\sigma>\ell$}{
 that $c=-\p{\nabla f}\p{z}$, $\lambda>\nu$, and
 $\p{\Hess f}\p{z}+\lambda\mathbb I_d\succeq\p{\lambda-\nu}\mathbb I_d$\dott}
In the following let $H=\res\p{\p{\p{\Hess f}\p{z}+\lambda\mathbb I_d}^{-1}}$,
let $Q=\mathbb I_d+H\p{\varphi-\lambda}\in\R\br{X}^{d\times d}$, and let $p=\det Q$ \cfload.
\argument{\lref{pair}; the fact that for all $i\in B$ it holds that
 $x_i,b_i\in E^d$; the fact that $\ell=\sup_{i\in B}s_i$}{
 that
 \begin{equation}\llabel{graph}
 \sup_{u,w\in E^d}v\p{\p{z,c-\lambda z}-\p{u,w}}\ge\ell\dott
 \end{equation}}
\argument{\lref{graph}; \cref{lem:static}; the fact that $c=-\p{\nabla f}\p{z}$;
 the fact that $\p{\Hess f}\p{z}\succeq-\nu\mathbb I_d$;
 the fact that $f$ is $E$-definable; the fact that $\lambda>\nu$}{
 that
 \begin{equation}\llabel{static}
 \pi\p{z}+H\pi\p{c-\lambda z}=0\dott
 \end{equation}}
\argument{\lref{pair}; \lref{static}; the fact that $DE\subseteq E$;
 the assumption that for all $y\in F$ it holds that $v\p{Dy}\ge v\p{y}$;
 the fact that $H\in\R^{d\times d}$; the adjugate identity}{
 that
 \begin{equation}\llabel{polynomial}
 Q\p{D}z\in\p{N_\ell}^d,\qquad p\p{D}z\in\p{N_\ell}^d,\qquad\text{and}\qquad p\p{\sigma}=1\dott
 \end{equation}}
\argument{\lref{polynomial}; \lref{pair}; the assumption that
 for all $y\in F$ with $p\p{D}y\in N_\ell$ it holds that $y\in N_\ell$;
 the fact that $DN_\ell\subseteq N_\ell$}{
 that \llabel{classes}$z,c\in\p{N_\ell}^d$\dott}
\argument{\lref{classes}; \lref{pair}; the fact that $N_\ell=E+\set{y\in F\colon v\p{y}>\ell}$}{
 that there exist $u,w\in E^d$, $\eta\in\p{\ell,\infty}$ such that
 \begin{equation}\llabel{approx}
 \min\set{v\p{u-z},v\p{w-c},v\p{A\p{z}-c}}\ge\eta\dott
 \end{equation}}
In the following let $\delta\in\p{\ell,\min\set{\eta,\tau+1}}$ and let
$\beta=w-\varphi\p{\delta}u$ \cfload.
\argument{the extreme value theorem for definably compact sets;
 the fact that $E$ is an elementary subfield of $F$;
 the fact that $\beta\in E^d$; \cref{set:supported.pairs}}{
 that there exists $\p{y,\chi}\in\mathcal Q_\delta\cap\p{E^d\times E^d}$
 with $y\in\argmin_{q\in S}\p{f\p{q}+\varphi\p{\delta}\abs q^2/2+\ip{\beta,q}}$
 such that $\chi=\beta+\varphi\p{\delta}y$\dott}
\argument{\lref{approx}; \itref{lem:comparison}{small}; the fact that $\delta>\ell$;
 the fact that $\chi-\varphi\p{\delta}y=w-\varphi\p{\delta}u$}{
 that \llabel{new}$\p{y,\chi}\in\mathcal W$ and $v\p{\p{y,\chi}-\p{z,c}}\ge\eta$\dott}
\argument{\lref{new}; \cref{lem:comparison.leading}; \lref{approx}; \lref{pair};
 \cref{set:chain.states,set:chain.order}; the ultrametric inequality}{
 that $\p{\delta,\eta,y,\chi}\in\mathcal A$ and
 $\forall\,i\in B\colon i\prec\p{\delta,\eta,y,\chi}$\dott}
\end{aproof}

\begin{athm}{lemma}{lem:matched}
Assume \cref{set:chain} and assume
\begin{equation}\llabel{initial}
 v\p{\xi\p{r}}\ge\rho\qquad\text{and}\qquad
 \min\set{v\p{f\p{\xi\p{r}}+\alpha},v\p{\min_{z\in S}f\p{z}+\alpha}}\ge2\rho\ifnocf.
\end{equation}
\cfload[.]
Then there exist $z\in E^d$, $\lambda\in\p{0,\infty}$, $\kappa,\nu\in\Q$
with $\max\set{\tau,\lambda}<\kappa<\nu<\tau+1$ such that
\begin{equation}\llabel{accuracy}
 \min\set{v\p{z},v\p{f\p{z}+\alpha}}\ge\rho,\qquad
 v\p{\p{\nabla f}\p{z}+A\p{z}}>\nu,\qquad\text{and}\qquad
 \p{\Hess f}\p{z}\succeq-\varphi\p{\lambda}\mathbb I_d\ifnocf.
\end{equation}
\cfout[.]
\end{athm}

\begin{aproof}
Throughout this proof let $\delta=\rho/2$ \cfload.
\argument{the extreme value theorem for definably compact sets;
 the fact that $S$ and $f$ are $E$-definable; the fact that $E$ is an
 elementary subfield of $F$}{
 that there exists $u\in S\cap E^d$ such that
 $u\in\argmin_{y\in S}\p{f\p{y}+\varphi\p{\delta}\abs y^2/2}$\dott}
In the following let $w=\varphi\p{\delta}u$ \cfload.
\argument{\lref{initial}; the fact that
 $f\p{u}+\varphi\p{\delta}\abs u^2/2\le f\p{\xi\p{r}}+\varphi\p{\delta}\abs{\xi\p{r}}^2/2$;
 the fact that $\varphi\p{\delta}>0$; \cref{set:supported.pairs}}{
 that $\p{u,w}\in\mathcal Q_\delta$, $\min\set{v\p{u},v\p{w}}\ge\rho$, and
 $v\p{f\p{u}+\alpha}\ge2\rho$\dott}
\argument{\cref{set:matching.increment}; \cref{set:chain.states};
 the fact that $\p{u,w}\in\mathcal Q_\delta\cap\mathcal W$;
 the fact that $\delta<\rho$; the ultrametric inequality}{
 that \llabel{start}$\p{\delta,\rho,u,w}\in\mathcal A$\dott}
\argument{\lref{start}; \cref{set:chain.order}; the ultrametric inequality;
 the Hausdorff maximal principle}{
 that there exists a maximal chain $B\subseteq\mathcal A$ such that
 $\p{\delta,\rho,u,w}\in B$\dott}
\argument{\cref{lem:improve}; the fact that $B$ is a nonempty maximal chain
 in $\p{\mathcal A,\prec}$}{
 that \llabel{large}there exists $i\in B$ such that $s_i>\tau$\dott}
\argument{\lref{large}; \cref{set:chain.states}; the fact that for all $\lambda,\lambda'\in\R$ with $\lambda<\lambda'$ it holds that $\Q\cap\p{\lambda,\lambda'}\ne\varnothing$}{
 that \llabel{gap}there exist $\kappa,\nu\in\Q$ such that
 $\max\set{\tau,h_i}<\kappa<\nu<\min\set{s_i,\tau+1}$\dott}
\argument{\lref{gap}; \itref{lem:comparison}{stationary}; \cref{set:chain.states};
 the fact that $\p{x_i,b_i}\in\mathcal Q_{h_i}\cap\mathcal W$}{
 \lref{accuracy}\dott}
\end{aproof}

\begin{athm}{definition}{def:hardy}
Let $\mathcal S$ be a \PB, let $\mathcal G$ be the ring of real unary germs
at $0^+$, let $t$ be the identity germ, and let $H\subseteq\mathcal G$ \cfload.
Then we say that $H$ is an $\mathcal S$-closed Hardy field if and only if
\begin{enumerate}[label=(\roman*)]
\item\llabel{field} it holds that $H$ is a subfield of $\mathcal G$ and that $t\in H$,
\item\llabel{derivative} it holds for all $f\in H$ that $f$ is continuously
differentiable and that $f'\in H$, and
\item\llabel{composition} it holds for all $m\in\N$, $x\in H^m$ and
all \sdef{} $f\colon\R^m\to\R$ that $f\circ x\in H$.
\end{enumerate}
\cfout
\end{athm}

\begin{athm}{proposition}{prop:pbm-center}
Assume \cref{set:matching} and let $\tau\in\p{0,\infty}$ \cfload.
Then there exist $E\in\mathfrak H$, $\iota\in\mathfrak J_E$,
$z\in E^d$, $\lambda\in\p{0,\infty}$,
$\kappa,\nu\in\Q$, $\delta\in\p{0,a}$, $c\in C^3\p{\p{0,\delta},\mathcal B}$
with $\br{c}=\iota\p{z}$ and
$\max\set{\tau,\lambda}<\kappa<\nu<\tau+1$ such that
\begin{enumerate}[label=(\roman*)]
\item\llabel{field} it holds that $\iota\p{E}$ is an \hardy{},
\item\llabel{limit} it holds that
$\limsup_{s\to0}\p{\abs{c\p{s}}+\abs{V\p{s,c\p{s}}+\alpha}}=0$, and
\item\llabel{residual} it holds for all $s\in\p{0,\delta}$ that
\begin{equation}\llabel{estimate}
 \abs{V_u\p{s,c\p{s}}+J\p{s,c\p{s},\p{\Euler c}\p{s},\p{\Euler^2c}\p{s}}}\le s^\nu
 \qquad\text{and}\qquad
 \p{\Hess_u V}\p{s,c\p{s}}\succeq-\varphi\p{\lambda}\mathbb I_d.
\end{equation}
\end{enumerate}
\cfout
\end{athm}

\begin{aproof}
Throughout this proof for every $\ell\in\R$ let
$\mathfrak m_\ell=\set{x\in F\colon v\p{x}>\ell}$ \cfload.
\argument{\cref{lem:quotient}; the assumption that $I=\set{1}$}{
 that there exist $E\in\mathfrak H$, $\iota\in\mathfrak J_E$ such that
 \begin{equation}\llabel{quotient}
 \forall\,\ell\in\R,\ p\in\R\br{X}\backslash\set{0},\ x\in F\colon
 \p{p\p{D}x\in E+\mathfrak m_\ell}\Longrightarrow\p{x\in E+\mathfrak m_\ell}\dott
 \end{equation}}
\argument{the fact that $\iota\in\mathfrak J_E$;
 the fact that $r^{-1}\in E$}{
 that for all $x\in E$ it holds that $\p{\iota\p{x}}'=\iota\p{r^{-1}Dx}$
 and that $\iota\p{E}$ is an \hardy{}\dott}
\argument{\cref{set:matching.minimum}; \cref{lem:power-law}; the o-minimal monotonicity theorem;
 the assumption that $V$ and $\xi$ are \sdef{}}{
 that there exists $\rho\in\p{0,\min\set{1,\tau}}$ such that
 \begin{equation}\llabel{initial}
 v\p{\xi\p{r}}\ge\rho\qquad\text{and}\qquad
 \min\set{v\p{f\p{\xi\p{r}}+\alpha},v\p{\min_{x\in S}f\p{x}+\alpha}}\ge2\rho\dott
 \end{equation}}
\argument{\lref{initial}; \lref{quotient}; \cref{lem:matched}}{
 that there exist $z\in E^d$, $\lambda\in\p{0,\infty}$, $\kappa,\nu\in\Q$
 with $\max\set{\tau,\lambda}<\kappa<\nu<\tau+1$ such that
 \begin{equation}\llabel{orders}
 \min\set{v\p{z},v\p{f\p{z}+\alpha}}\ge\rho,\qquad
 v\p{\p{\nabla f}\p{z}+A\p{z}}>\nu,\qquad\text{and}\qquad
 \p{\Hess f}\p{z}\succeq-\varphi\p{\lambda}\mathbb I_d\dott
 \end{equation}}
\argument{\lref{orders}; \itref{lem:types}{term,type}; the assumption that $R>0$;
 the fact that $\iota\in\mathfrak J_E$;
 the fact that $D\p{E}\subseteq E$}{
 that there exist $b\in\p{0,a}$, $u\in C^3\p{\p{0,b},\mathcal B}$ with $\br{u}=\iota\p{z}$
 such that $\limsup_{s\to0}\p{\abs{u\p{s}}+\abs{V\p{s,u\p{s}}+\alpha}}=0$
 and $\forall\,j\in\set{1,2}\colon \br{\Euler^ju}=\iota\p{D^jz}$\dott}
\argument{\lref{orders}; \cref{lem:types.test}; the fact that $\nu\in\Q$;
 the fact that $A\p{z}=J\p{r,z,Dz,D^2z}$; the fact that $\br{u}=\iota\p{z}$;
 the fact that $\forall\,j\in\set{1,2}\colon \br{\Euler^ju}=\iota\p{D^jz}$}{
 that there exists $\delta\in\p{0,b}$ such that for all $s\in\p{0,\delta}$
 it holds that
 \begin{equation}\llabel{real}
 \abs{V_u\p{s,u\p{s}}+J\p{s,u\p{s},\p{\Euler u}\p{s},\p{\Euler^2u}\p{s}}}\le s^\nu
 \qquad\text{and}\qquad
 \p{\Hess_u V}\p{s,u\p{s}}\succeq-\varphi\p{\lambda}\mathbb I_d\dott
 \end{equation}}
\argument{\lref{real}; the fact that $\br{u|_{\p{0,\delta}}}=\br{u}$;
 the fact that $\limsup_{s\to0}\p{\abs{u\p{s}}+\abs{V\p{s,u\p{s}}+\alpha}}=0$;
 the fact that $\iota\p{E}$ is an \hardy{}}{
 \lref{field,limit,residual}\dott}
\end{aproof}

\begin{athm}{lemma}{lem:hardy}
Let $\mathcal S$ be a \PB, let $H$ be an \hardy{}, and let $f\in H$ \cfload.
Then
\begin{enumerate}[label=(\roman*)]
\item\llabel{lower} it holds that
$\p{\liminf_{s\to0} f\p{s}>-\infty}
 \Longrightarrow\p{\limsup_{s\to0}\max\set{0,\p{\Euler f}\p{s}}=0}$
and
\item\llabel{bounded} it holds for all $j\in\N$ that
$\p{\limsup_{s\to0}\abs{f\p{s}}<\infty}
 \Longrightarrow\p{\limsup_{s\to0}\abs{\p{\Euler^jf}\p{s}}=0}$.
\end{enumerate}
\cfout
\end{athm}

\begin{aproof}
\argument{the intermediate value theorem;
 the fact that $\forall\,u\in H\backslash\set{0}\colon u^{-1}\in H$;
 the fact that $\forall\,u\in H\colon u'\in H$}{
 that for all $u\in H$ there exists $\delta\in\p{0,\infty}$ such that
 \begin{equation}\llabel{monotone}
 \p{\inf_{s\in\p{0,\delta}}u'\p{s}\ge0}\lor\p{\sup_{s\in\p{0,\delta}}u'\p{s}\le0}\dott
 \end{equation}}
\argument{\lref{monotone}; the monotone convergence theorem for real functions;
 the fact that $\forall\,u\in H\colon \Euler u\in H$}{
 that for all $u\in H$ it holds that
 $\liminf_{s\to0}\p{\Euler u}\p{s}=\limsup_{s\to0}\p{\Euler u}\p{s}$\dott}
\argument{the fundamental theorem of calculus;
 the fact that for all $\delta\in\p{0,\infty}$ it holds that
 $\lim_{s\to0}\int_s^\delta t^{-1}\dd t=\infty$;
 the fact that for all $u\in H$ it holds that
 $\liminf_{s\to0}\p{\Euler u}\p{s}=\limsup_{s\to0}\p{\Euler u}\p{s}$}{
 that for all $u\in H$ with $\liminf_{s\to0}u\p{s}>-\infty$ it holds that
 \begin{equation}\llabel{positive}
 \limsup_{s\to0}\p{\Euler u}\p{s}\le0\dott
 \end{equation}}
\argument{\lref{positive}; the assumption that $f\in H$}{\lref{lower}\dott}
\argument{\lref{positive}; the fact that $\forall\,u\in H\colon -u\in H$}{
 that for all $u\in H$ with $\limsup_{s\to0}\abs{u\p{s}}<\infty$ it holds
 that $\limsup_{s\to0}\abs{\p{\Euler u}\p{s}}=0$\dott}
\argument{the fact that for all $u\in H$ with $\limsup_{s\to0}\abs{u\p{s}}<\infty$
 it holds that $\limsup_{s\to0}\abs{\p{\Euler u}\p{s}}=0$;
 the fact that $\forall\,u\in H\colon\Euler u\in H$;
 the well-ordering principle for $\N$}{\lref{bounded}\dott}
\end{aproof}

\begin{athm}{lemma}{lem:inertia-gain}
Assume \cref{set:formal}, assume $I=\set{1}$, let $d\in\N$,
$a,\alpha,\gamma\in\p{0,\infty}$, let $V\in C^2\p{\p{0,a}\times\R^d,\R}$,
$\Psi\in C^2\p{\p{-a,a}\times\p{\R^d}^3\times\R^2,\R^d}$ be \sdef{},
assume for all $s\in\p{-a,a}$, $u,y,z\in\R^d$, $w,\pi\in\R$ that
\begin{equation}\llabel{linear}
 \Psi\p{s,u,0,0,w,\pi}=0
 \qquad\text{and}\qquad
 \Psi'\p{0}\p{s,u,y,z,w,\pi}=2\alpha\p{z+\gamma y},
\end{equation}
let $f=V\p{r,\cdot}$, let $A\colon F^d\to F^d$ satisfy for all $x\in F^d$ that
\begin{equation}\llabel{inertia}
 A\p{x}=\Psi\p{r,x,Dx,D^2x,f\p{x}+\alpha,\p{\radial V}\p{r,x}+\ip{V_u\p{r,x},Dx}},
\end{equation}
let $\varphi=2\alpha X\p{X+\gamma}\in\R\br{X}$, and let $\rho\in\p{0,\infty}$,
$s\in\co{\rho,\infty}$, $x,y\in F^d$ satisfy
$\min\set{v\p{x},v\p{f\p{x}+\alpha}}\ge\rho$, $v\p{y-x}\ge s$, and
$v\p{f\p{y}-f\p{x}}\ge s+\rho$ \cfload.
Then
\begin{equation}\llabel{gain}
 v\p{A\p{x}}\ge\rho\qquad\text{and}\qquad
 v\p{A\p{y}-A\p{x}-\varphi\p{D}\p{y-x}}\ge s+\min\set{1,\rho}\ifnocf.
\end{equation}
\cfout[.]
\end{athm}

\begin{aproof}
Throughout this proof let $\epsilon=\min\set{1,\rho}$, let
$Y=\p{r,x,0,0,f\p{x}+\alpha,D\p{f\p{x}}}$, and for every $u\in F^d$ let
$Z_u=\p{r,u,Du,D^2u,f\p{u}+\alpha,D\p{f\p{u}}}$ \cfload.
\argument{\lref{inertia}; the assumption that $D$ is a \Tder{} on $F$;
 the fact that $Dr=r$}{
 that for all $u\in F^d$ it holds that $A\p{u}=\Psi\p{Z_u}$\dott}
\argument{the assumption that for all $z\in F$ it holds that $v\p{Dz}\ge v\p{z}$;
 the assumption that $\min\set{v\p{x},v\p{f\p{x}+\alpha}}\ge\rho$;
 the assumption that $v\p{y-x}\ge s$;
 the assumption that $v\p{f\p{y}-f\p{x}}\ge s+\rho$}{
 that
 \begin{equation}\llabel{orders}
 \min\set{v\p{Y},v\p{Z_x},v\p{Z_y}}\ge\epsilon,\qquad
 v\p{Z_x-Y}\ge\rho,\qquad\text{and}\qquad v\p{Z_y-Z_x}\ge s\dott
 \end{equation}}
\argument{\lref{orders}; the mean value theorem; Taylor's theorem;
 the assumption that $\Psi$ is twice continuously differentiable;
 the fact that $\R$ is an elementary subfield of $F$}{
 that
 \begin{equation}\llabel{taylor}
 v\p{\Psi\p{Z_x}-\Psi\p{Y}}\ge\rho\qquad\text{and}\qquad
 v\p{\Psi\p{Z_y}-\Psi\p{Z_x}-\Psi'\p{0}\p{Z_y-Z_x}}\ge s+\epsilon\dott
 \end{equation}}
\argument{\lref{taylor}; \lref{linear};
 the fact that for all $u\in F^d$ it holds that $A\p{u}=\Psi\p{Z_u}$;
 the fact that $\varphi\p{D}=2\alpha\p{D^2+\gamma D}$}{\lref{gain}\dott}
\end{aproof}

\begin{athm}{proposition}{prop:model-center}
Assume \cref{set:normal-flow} \cfload.
Then there exist an \hardy{} $\mathscr H$ and $\lambda\in\p{0,\infty}$,
$\kappa,\nu\in\Q$, $\delta\in\p{0,a}$, $c\in C^3\p{\p{0,\delta},\R^d}$ with
$\br{c}\in\p{\mathscr H}^d$ and $\max\set{\tau,\lambda}<\kappa<\nu<\tau+1$
such that
\begin{enumerate}[label=(\roman*)]
\item\llabel{limit} it holds that
$\limsup_{r\to0}\p{\abs{c\p{r}}+\abs{\widehat P\p{r,c\p{r}}+\mu}}=0$ and
\item\llabel{accuracy} it holds for all $r\in\p{0,\delta}$ that
$\abs{\residual_{\widehat k,p,\widehat P}\br{c}\p{r}}\le r^\nu
 $ and $\p{\Hess_u\widehat P}\p{r,c\p{r}}\succeq-2\mu\lambda\p{\lambda+\gamma}\mathbb I_d$.
\end{enumerate}
\cfout
\end{athm}

\begin{aproof}
Throughout this proof let $I=\set{1}$, let $\mathcal U=\set{I}$, let
$\Psi\colon\mathcal O\times\R^d\times\R^2\to\R^d$ satisfy for all $x\in\mathcal O$,
$z\in\R^d$, $w,\pi\in\R$ that $\Psi\p{x,z,w,\pi}=\mathscr J_{\widehat G}\p{x,z,w-\mu,\pi}$,
let $J\colon\mathcal V\times\R^d\to\R^d$ satisfy for all $x=\p{r,u,y}\in\mathcal V$,
$z\in\R^d$ that
\begin{equation}\llabel{inertia}
 J\p{x,z}=\Psi\p{x,z,\widehat P\p{r,u}+\mu,\Pi_{\widehat P}\p{x}},
\end{equation}
and let $\epsilon\colon\p{0,\infty}\to\p{0,\infty}$ satisfy for all
$\rho\in\p{0,\infty}$ that $\epsilon\p{\rho}=\min\set{1,\rho}$ \cfload.
\argument{\itref{lem:pbm-jets}{definable}; \itref{lem:normal-equation}{origin};
 \cref{set:normal-flow.inertia}; \lref{inertia}}{
 that $J$ and $\Psi$ are \sdef{} and that
 $\Psi\in C^2\p{\mathcal O\times\R^d\times\R^2,\R^d}$\dott}
\argument{\cref{lem:normal-equation.differential}; \cref{set:normal-flow.inertia};
 the product rule; the fact that $\mathscr L_{\widehat G}\p{0,0,0}=\mathbb I_d$}{
 that for all $x=\p{r,u,y}\in\mathcal O$, $z\in\R^d$, $w,\pi\in\R$ it holds that
 \begin{equation}\llabel{linear}
 \Psi\p{r,u,0,0,w,\pi}=0\qquad\text{and}\qquad
 \Psi'\p{0}\p{x,z,w,\pi}=2\mu\p{z+\gamma y}\dott
 \end{equation}}
\argument{\lref{inertia}; \itref{lem:normal-equation}{residual}; the chain rule}{
 that for all $h\in\p{0,a}$, $u\in C^2\p{\p{0,h},\R^d}$, $r\in\p{0,h}$ it holds that
 \begin{equation}\llabel{residual}
 \residual_{\widehat k,p,\widehat P}\br{u}\p{r}
 =\p{\widehat P}_u\p{r,u\p{r}}+J\p{r,u\p{r},\p{\Euler u}\p{r},\p{\Euler^2u}\p{r}}\dott
 \end{equation}}
\argument{\lref{linear}; \lref{inertia}; \lref{residual};
 the compactness theorem for first-order logic; \cref{lem:pb-germ-extension};
 the fact that $\R^I/\mathcal U\cong\R$; \cref{lem:inertia-gain};
 the fact that $\forall\,\rho\in\p{0,\infty}\colon\epsilon\p{\rho}=\min\set{1,\rho}$;
 \itref{lem:pbm-jets}{definable,witness}; the fact that $J$ and $\Psi$ are \sdef{};
 \cref{prop:pbm-center}}{\lref{limit,accuracy}\dott}
\end{aproof}

\subsection{The angular force on a shrinking tube}\label{sec:pbm-passage}

\begin{athm}{setting}{set:center}
Assume \cref{set:normal-flow}, let $\mathscr H$ be an \hardy{},
let $\lambda\in\p{0,\infty}$, $\kappa,\nu\in\Q$, $\delta\in\p{0,a}$,
$c\in C^3\p{\p{0,\delta},\R^d}$ satisfy $\br{c}\in\p{\mathscr H}^d$ and
$\max\set{\tau,\lambda}<\kappa<\nu<\tau+1$, let $v=\Euler c$,
let $X\colon\p{0,\delta}\to\mathcal V$ and $Y\colon\p{0,\delta}\to\p{0,a}\times\R^d$
satisfy for all $r\in\p{0,\delta}$ that $X\p{r}=\p{r,c\p{r},v\p{r}}$ and
$Y\p{r}=\p{r,c\p{r}}$, let $A=\widehat P\circ Y$, let $h=\p{\widehat P}_u\circ Y$,
let $H=\p{\Hess_u\widehat P}\circ Y$, assume
$\limsup_{r\to0}\p{\abs{c\p{r}}+\abs{A\p{r}+\mu}}=0$,
assume for all $r\in\p{0,\delta}$ that
\begin{equation}\llabel{center}
 A\p{r}<0,\qquad
 \abs{\residual_{\widehat k,p,\widehat P}\br{c}\p{r}}\le r^\nu,\qquad\text{and}\qquad
 H\p{r}\succeq-2\mu\lambda\p{\lambda+\gamma}\mathbb I_d,
\end{equation}
and let $M\colon\p{0,\delta}\to\Sym\p{d}$ satisfy for all $r\in\p{0,\delta}$ that
\begin{equation}\llabel{mass}
 M\p{r}=\p{-2A\p{r}}^{-1}\p{\mathscr L_{\widehat G}\p{X\p{r}}}^{-1}\ifnocf.
\end{equation}
\cfload[.]
\end{athm}

\begin{athm}{lemma}{lem:center-limits}
Assume \cref{set:center} \cfload.
Then
\begin{enumerate}[label=(\roman*)]
\item\llabel{field} it holds that $\br{A}\in\mathscr H$, $\br{v},\br{h}\in\p{\mathscr H}^d$,
and $\br{H},\br{M}\in\p{\mathscr H}^{d\times d}$,
\item\llabel{limits} it holds that
\begin{equation}\llabel{small}
 \limsup_{r\to0}
 \p{\abs{v\p{r}}+\abs{\p{\Euler v}\p{r}}+\abs{\p{\Euler A}\p{r}}+\abs{h\p{r}}
 +\abs{\p{\Euler h}\p{r}}+\opnorm{M\p{r}-\p{2\mu}^{-1}\mathbb I_d}}=0,
\end{equation}
and
\item\llabel{acceleration} it holds that
$\limsup_{r\to0}r^{-\nu}
 \abs{\p{\Euler v}\p{r}-\mathscr B_{\widehat P,\widehat G}\p{r,c\p{r},v\p{r}}}<\infty$.
\end{enumerate}
\cfout
\end{athm}

\begin{aproof}
\argument{\itref{lem:pbm-jets}{definable}; \cref{set:center.mass};
 \cref{lem:normal-equation.inverse}; the assumption that $\mathscr H$ is an \hardy{};
 the assumption that $\br{c}\in\p{\mathscr H}^d$}{\lref{field}\dott}
\argument{\lref{field}; \itref{lem:hardy}{bounded};
 the assumption that $\limsup_{r\to0}\p{\abs{c\p{r}}+\abs{A\p{r}+\mu}}=0$}{
 that
 \begin{equation}\llabel{velocity}
 \limsup_{r\to0}\p{\abs{v\p{r}}+\abs{\p{\Euler v}\p{r}}+\abs{\p{\Euler A}\p{r}}}=0\dott
 \end{equation}}
\argument{\lref{velocity}; \cref{set:center.mass}; \itref{lem:normal-equation}{origin};
 the assumption that $\limsup_{r\to0}\p{\abs{c\p{r}}+\abs{A\p{r}+\mu}}=0$;
 the fact that $\p{\Sym\p{d}\ni Z\mapsto Z^{-1}\in\Sym\p{d}}$ is continuous}{
 that
 \begin{equation}\llabel{multiplier}
 \limsup_{r\to0}\opnorm{M\p{r}-\p{2\mu}^{-1}\mathbb I_d}=0\dott
 \end{equation}}
\argument{\cref{lem:normal-equation.equation}; \cref{set:center.center};
 \cref{set:center.mass}; \lref{multiplier}}{\lref{acceleration}\dott}
\argument{\cref{set:normal-flow.acceleration}; \cref{lem:normal-equation.inverse};
 \cref{set:center.mass}; the chain rule}{
 that for all $r\in\p{0,\delta}$ it holds that
 \begin{equation}\llabel{gradient}
 M\p{r}h\p{r}=\mathcal A_{\widehat G}\p{X\p{r}}
 -\mathscr B_{\widehat P,\widehat G}\p{X\p{r}}
 +\p{\Euler A}\p{r}M\p{r}\mathscr R_{\widehat G}\p{X\p{r}}\dott
 \end{equation}}
\argument{\lref{gradient}; \lref{acceleration}; \lref{velocity}; \lref{multiplier};
 \itref{lem:normal-equation}{origin,linear}; the fact that $\nu>0$;
 the fact that $\limsup_{r\to0}\opnorm{\p{M\p{r}}^{-1}}<\infty$}{
 that $\limsup_{r\to0}\abs{h\p{r}}=0$\dott}
\argument{\lref{field}; \lref{velocity}; \lref{multiplier}; \itref{lem:hardy}{bounded};
 the fact that $\limsup_{r\to0}\abs{h\p{r}}=0$}{\lref{small}\dott}
\end{aproof}

\begin{athm}{lemma}{lem:kinetic-variation}
Let $d\in\N$, $\gamma,\mu\in\p{0,\infty}$,
let $O\subseteq\R^{1+2d}$ be an open neighborhood of $0$,
let $\mathcal K=\R^d\times\operatorname{GL}_d\p{\R}\times\R^d$,
let $K=\p{A,L,R}\in C^1\p{O,\mathcal K}$ satisfy for all $u,v\in\R^d$ that
$A'\p{0}\p{0,u,v}=-\gamma v$,
let $\mathcal P=\p{-\infty,0}\times\R$, let
$F\colon\mathcal K\times\mathcal P\times\R^d\to\R^d$ satisfy for all
$\p{a,H,b}\in\mathcal K$, $\p{p,t}\in\mathcal P$, $c\in\R^d$ that
\begin{equation}\llabel{force}
 F\p{\p{a,H,b},\p{p,t},c}=a+\p{-2p}^{-1}H^{-1}\p{tb-c},
\end{equation}
for every $j\in\N$ let $x_j\in O$, $s_j\in\p{0,\infty}$,
$\xi_j,\omega_j,w_j,\widehat w_j\in\R^d$,
$\widehat K_j=\p{\widehat A_j,\widehat L_j,\widehat R_j}\in\mathcal K$,
$P_j,\widehat P_j=\p{\widehat p_j,\widehat t_j}\in\mathcal P$,
let $y_j=x_j+\p{0,\xi_j,\omega_j}\in O$, and let
$M_j=\p{-2\widehat p_j}^{-1}\p{\widehat L_j}^{-1}$, and assume
\begin{equation}\llabel{base}
 \limsup_{j\to\infty}\p{\abs{x_j}+s_j+\abs{w_j}+\abs{\widehat P_j-\p{-\mu,0}}}=0,
\end{equation}
\begin{equation}\llabel{shift}
 \limsup_{j\to\infty}\p{s_j}^{-1}\p{\abs{\xi_j}+\abs{\omega_j}}<\infty,
 \qquad\text{and}\qquad
 \limsup_{j\to\infty}\p{s_j}^{-1}
 \p{\abs{K\p{x_j}-\widehat K_j}+\abs{P_j-\widehat P_j}}=0\ifnocf.
\end{equation}
\cfload[.]
Then
\begin{equation}\llabel{error}
 \limsup_{j\to\infty}\p{s_j}^{-1}
 \abs{F\p{K\p{y_j},P_j,w_j}-F\p{\widehat K_j,\widehat P_j,\widehat w_j}
 +\gamma\omega_j+M_j\p{w_j-\widehat w_j}}=0\ifnocf.
\end{equation}
\cfout[.]
\end{athm}

\begin{aproof}
Throughout this proof let $z=\p{K\p{0},\p{-\mu,0},0}$ and for every $j\in\N$ let
$\zeta_j=\p{K\p{y_j},P_j,w_j}$ and let $\eta_j=\p{\widehat K_j,\widehat P_j,w_j}$ \cfload.
\argument{\lref{base,shift}; the mean value theorem;
 the assumption that $K\in C^1\p{O,\mathcal K}$}{
 that
 \begin{equation}\llabel{size}
 \limsup_{j\to\infty}\p{\abs{\zeta_j-z}+\abs{\eta_j-z}}=0
 \qquad\text{and}\qquad
 \limsup_{j\to\infty}\p{s_j}^{-1}\abs{\zeta_j-\eta_j}<\infty\dott
 \end{equation}}
\argument{\lref{force}; \lref{size}; the mean value theorem;
 the fact that $F$ is continuously differentiable}{
 that
 \begin{equation}\llabel{linear}
 \limsup_{j\to\infty}\p{s_j}^{-1}\abs{F\p{\zeta_j}-F\p{\eta_j}-F'\p{z}\p{\zeta_j-\eta_j}}=0\dott
 \end{equation}}
\argument{\lref{force}; the product rule; the fact that $L\p{0}\in\operatorname{GL}_d\p{\R}$}{
 that for all $a,b\in\R^d$, $H\in\R^{d\times d}$, $p,t\in\R$ it holds that
 \begin{equation}\llabel{differential}
 F'\p{z}\p{\p{a,H,b},\p{p,t},0}=a+\p{2\mu}^{-1}t\p{L\p{0}}^{-1}R\p{0}\dott
 \end{equation}}
\argument{\lref{differential}; \lref{base,shift}; the mean value theorem;
 the assumption that for all $u,v\in\R^d$ it holds that $A'\p{0}\p{0,u,v}=-\gamma v$}{
 that
 \begin{equation}\llabel{drift}
 \limsup_{j\to\infty}\p{s_j}^{-1}\abs{F'\p{z}\p{\zeta_j-\eta_j}+\gamma\omega_j}=0\dott
 \end{equation}}
\argument{\lref{linear}; \lref{drift}; \lref{force}; the fact that for all $j\in\N$
 it holds that $F\p{\eta_j}=F\p{\widehat K_j,\widehat P_j,\widehat w_j}-M_j\p{w_j-\widehat w_j}$}{
 \lref{error}\dott}
\end{aproof}

\begin{athm}{lemma}{lem:pbm-mass}
Assume \cref{set:center}, let $\beta\in\p{0,\infty}$, and for every $r\in\p{0,\delta}$
let $\mathcal T_r=\set{\p{\xi,\omega}\in\R^d\times\R^d\colon
 \abs\xi+\abs\omega\le\beta r^\kappa}$ \cfload.
Then
\begin{enumerate}[label=(\roman*)]
\item\llabel{potential} it holds that
$\limsup_{r\to0}\sup_{\p{\xi,\omega}\in\mathcal T_r}\abs{P\p{r,c\p{r}+\xi}+\mu}=0$,
\item\llabel{domain} there exists $\epsilon\in\p{0,\delta}$ such that
$\forall\,r\in\p{0,\epsilon},\ \p{\xi,\omega}\in\mathcal T_r\colon
 \p{r,c\p{r}+\xi,v\p{r}+\omega}\in D_P$, and
\item\llabel{acceleration} it holds that
\begin{equation}\llabel{tube}
 \limsup_{r\to0}r^{-\kappa}
 \p[\Big]{\sup_{\p{\xi,\omega}\in\mathcal T_r}
 \abs{\mathscr B_{P,G}\p{r,c\p{r}+\xi,v\p{r}+\omega}-\p{\Euler v}\p{r}
 +\gamma\omega+M\p{r}H\p{r}\xi}}=0.
\end{equation}
\end{enumerate}
\cfout
\end{athm}

\begin{aproof}
Throughout this proof let $\mathcal Z=\set{\id,\radial,\partial_{u_1},
\partial_{u_2},\dots,\partial_{u_d}}$, for every $r\in\p{0,\delta}$, $\xi\in\R^d$ let
$W_{r,\xi}=\p{r,c\p{r}+\xi}$, and for every $r\in\p{0,\delta}$,
$\p{\xi,\omega}\in\mathcal T_r$ let $Z_{r,\xi,\omega}=\p{r,c\p{r}+\xi,v\p{r}+\omega}$ \cfload.
\argument{\cref{set:model.order}; the fact that $\tau<\kappa<\nu<\tau+1$;
 the assumption that $0<\eta\le1$}{
 that $m-b>\kappa$, $\eta\kappa>b$, and $2\kappa-b>\kappa$\dott}
\argument{\cref{lem:pbm-jets.comparison}; \cref{lem:pbm-jets.seminorm};
 Taylor's theorem; the fact that $\limsup_{r\to0}\abs{c\p{r}}=0$;
 the fact that $\limsup_{r\searrow0}r^{-\kappa}\p{r^{m-b}+r^{\p{1+\eta}\kappa-b}}=0$}{
 that for all $T\in\mathcal Z$ it holds that
 \begin{equation}\llabel{taylor}
 \textstyle \limsup_{r\to0}r^{-\kappa}\p[\big]{\sup_{\p{\xi,\omega}\in\mathcal T_r}
 \abs{\p{TP}\p{W_{r,\xi}}-\p{T\widehat P}\p{Y\p{r}}-\ip{\p{T\widehat P}_u\p{Y\p{r}},\xi}}}=0\dott
 \end{equation}}
\argument{\lref{taylor}; \cref{lem:center-limits.small};
 the fact that $h=\p{\widehat P}_u\circ Y$}{
 that
 \begin{equation}\llabel{depth}
 \textstyle \limsup_{r\to0}r^{-\kappa}\p[\big]{\sup_{\p{\xi,\omega}\in\mathcal T_r}
 \abs{P\p{W_{r,\xi}}-A\p{r}}}=0\dott
 \end{equation}}
\argument{\lref{depth}; the fact that $\limsup_{r\to0}\abs{A\p{r}+\mu}=0$}{
 \lref{potential}\dott}
\argument{\lref{potential}; the fact that $\mu>0$}{
 that there exists $\epsilon\in\p{0,\delta}$ such that for all $r\in\p{0,\epsilon}$,
 $\p{\xi,\omega}\in\mathcal T_r$ it holds that $Z_{r,\xi,\omega}\in D_P$\dott}
\argument{the chain rule; Schwarz's theorem on mixed partial derivatives}{
 that for all $r\in\p{0,\delta}$ it holds that
 \begin{equation}\llabel{cancel}
 \p{\Euler h}\p{r}=\p{\radial \widehat P}_u\p{Y\p{r}}+H\p{r}v\p{r}
 \qquad\text{and}\qquad \p{\Euler A}\p{r}=\Pi_{\widehat P}\p{X\p{r}}\dott
 \end{equation}}
\argument{\cref{lem:pbm-jets.seminorm}; the fact that $2\kappa-b>\kappa$;
 the fact that $\forall\,r\in\p{0,\delta},\ \p{\xi,\omega}\in\mathcal T_r\colon
 \abs\xi\abs\omega\le\beta^2r^{2\kappa}$}{
 that
 \begin{equation}\llabel{product}
 \textstyle \limsup_{r\to0}r^{-\kappa}\p[\big]{\sup_{\p{\xi,\omega}\in\mathcal T_r}
 \abs{\ip{H\p{r}\xi,\omega}}}=0\dott
 \end{equation}}
\argument{\lref{cancel}; \lref{taylor}; \lref{product}; \cref{lem:center-limits.small};
 the fact that for all $\p{r,u,y}\in\mathcal V$ it holds that
 $\Pi_P\p{r,u,y}=\p{\radial P}\p{r,u}+\ip{P_u\p{r,u},y}$}{
 that
 \begin{equation}\llabel{changes}
 \textstyle \limsup_{r\to0}r^{-\kappa}\p[\big]{\sup_{\p{\xi,\omega}\in\mathcal T_r}
 \p{\abs{P_u\p{W_{r,\xi}}-h\p{r}-H\p{r}\xi}
 +\abs{\Pi_P\p{Z_{r,\xi,\omega}}-\p{\Euler A}\p{r}}}}=0\dott
 \end{equation}}
\argument{\lref{changes}; \cref{lem:center-limits.small};
 \cref{lem:pbm-jets.seminorm}; the fact that $\kappa>b$}{
 that
 \begin{equation}\llabel{small}
 \limsup_{r\to0}\sup_{\p{\xi,\omega}\in\mathcal T_r}
 \p{\abs{P_u\p{W_{r,\xi}}}+\abs{\Pi_P\p{Z_{r,\xi,\omega}}}}=0\dott
 \end{equation}}
\argument{\itref{lem:normal-equation}{comparison}; \cref{lem:center-limits.small};
 the fact that $\limsup_{r\to0}\abs{c\p{r}}=0$; the fact that $m>\kappa$}{
 that
 \begin{equation}\llabel{coefficients}
 \limsup_{r\to0}r^{-\kappa}
 \p{\abs{\p{\mathcal A_G-\mathcal A_{\widehat G}}\p{X\p{r}}}
 +\opnorm{\p{\mathscr L_G-\mathscr L_{\widehat G}}\p{X\p{r}}}
 +\abs{\p{\mathscr R_G-\mathscr R_{\widehat G}}\p{X\p{r}}}}=0\dott
 \end{equation}}
\argument{\lref{changes}; \lref{depth}; \lref{coefficients}; \lref{small};
 \cref{lem:center-limits.small}; \cref{set:center.mass}; \lref{cancel};
 \cref{set:normal-flow.acceleration}; \cref{lem:normal-equation.inverse};
 \itref{lem:normal-equation}{origin,linear}; \cref{lem:kinetic-variation};
 the sequential criterion for limits; the fact that $\mu>0$}{
 that
 \begin{equation}\llabel{variation}
 \textstyle\limsup_{r\to0}r^{-\kappa}
 \p[\big]{\sup_{\p{\xi,\omega}\in\mathcal T_r}
 \abs{\mathscr B_{P,G}\p{Z_{r,\xi,\omega}}-\mathscr B_{\widehat P,\widehat G}\p{X\p{r}}
 +\gamma\omega+M\p{r}\p{P_u\p{W_{r,\xi}}-h\p{r}}}}=0\dott
 \end{equation}}
\argument{\lref{variation}; \lref{changes}; \cref{lem:center-limits.small};
 \itref{lem:center-limits}{acceleration}; the assumption that $\nu>\kappa$;
 the triangle inequality}{\lref{tube}\dott}
\end{aproof}

\subsection{Tracking by weighted energy}\label{sec:pbm-linear}

\begin{athm}{lemma}{lem:pbm-tube}
Let $d\in\N$, $\lambda,\gamma\in\p{0,\infty}$, $\kappa\in\p{\lambda,\infty}$,
$b\in\R$, let $I=\p{-\infty,b}$, for every $i\in\set{1,2,\dots,d}$ let
$\ell_i\colon I\to\R$ be differentiable with
\begin{equation}\llabel{spectral}
 \liminf_{\sigma\to-\infty}\ell_i\p{\sigma}\ge-\lambda\p{\lambda+\gamma}
 \qquad\text{and}\qquad
 \limsup_{\sigma\to-\infty}\max\set{0,\ell_i'\p{\sigma}}=0,
\end{equation}
let $\Lambda\colon I\to\R^{d\times d}$ satisfy for all $\sigma\in I$ that
$\Lambda\p{\sigma}=\diag\p{\ell_1\p{\sigma},\ell_2\p{\sigma},\dots,\ell_d\p{\sigma}}$,
let $O\subseteq I\times\R^d\times\R^d$ be open, let $F\in C^1\p{O,\R^d}$,
let $f\colon O\to\R^d$ satisfy for all $\p{\sigma,x,y}\in O$ that
$f\p{\sigma,x,y}=F\p{\sigma,x,y}+\gamma y+\Lambda\p{\sigma}x$,
for every $B\in\p{0,\infty}$, $\sigma\in I$ let
$\mathcal T_{B,\sigma}=\set{\p{x,y}\in\R^d\times\R^d\colon
 \abs x+\abs y\le B\exp\p{\kappa\sigma}}$, and assume for all
$B\in\p{0,\infty}$ that
\begin{equation}\llabel{domain}
 \exists\,a\in I\colon\forall\,\sigma\in\oc{-\infty,a}\colon
 \set{\sigma}\times\mathcal T_{B,\sigma}\subseteq O
 \quad\text{and}\quad
 \limsup_{\sigma\to-\infty}\exp\p{-\kappa\sigma}
 \p[\Big]{\sup_{\p{x,y}\in\mathcal T_{B,\sigma}}\abs{f\p{\sigma,x,y}}}=0\ifnocf.
\end{equation}
\cfload[.]
Then there exist $t\in I$, $B\in\p{0,\infty}$, $z\in C^2\p{\oc{-\infty,t},\R^d}$
such that for all $\sigma\in\oc{-\infty,t}$ it holds that
\begin{equation}\llabel{solution}
 \p{z\p{\sigma},z'\p{\sigma}}\in\mathcal T_{B,\sigma}
 \qquad\text{and}\qquad
 z''\p{\sigma}=F\p{\sigma,z\p{\sigma},z'\p{\sigma}}\ifnocf.
\end{equation}
\cfout[.]
\end{athm}

\begin{aproof}
Throughout this proof let $\delta\in\p{0,2\p{\kappa-\lambda}^2}$, let
$B=1+\p{1+\lambda}2^{1/2}\delta^{-1/2}$, let $w\colon\R^d\times\R^d\to\R^d$
satisfy for all $x,y\in\R^d$ that $w\p{x,y}=y-\lambda x$, let
$E\colon I\times\R^d\times\R^d\to\R$ satisfy for all
$\sigma\in I$, $x=\p{x_1,x_2,\dots,x_d},y\in\R^d$ that
\begin{equation}\llabel{energy}
 E\p{\sigma,x,y}=\abs{w\p{x,y}}^2+
 {\textstyle \sum_{i=1}^d\p{\ell_i\p{\sigma}+\lambda\p{\lambda+\gamma}+\delta}\p{x_i}^2},
\end{equation}
let $J\colon O\to\R$ satisfy for all $q=\p{\sigma,x,y}\in O$ that
$J\p{q}=E'\p{q}\p{1,y,F\p{q}}$, and for every $\sigma\in I$ let
$K_\sigma=\set{\p{x,y}\in\R^d\times\R^d\colon E\p{\sigma,x,y}\le\exp\p{2\kappa\sigma}}$ \cfload.
\argument{\lref{spectral}; \lref{energy}; \lref{domain}; the triangle inequality;
 the fact that $\delta>0$}{
 that there exists $a\in I$ such that for all $\sigma\in\oc{-\infty,a}$,
 $x,y\in\R^d$ it holds that
 \begin{equation}\llabel{lower}
 E\p{\sigma,x,y}\ge\abs{w\p{x,y}}^2+\tfrac\delta2\abs x^2,\qquad
 K_\sigma\subseteq\mathcal T_{B,\sigma},\qquad\text{and}\qquad
 \set{\sigma}\times\mathcal T_{B,\sigma}\subseteq O\dott
 \end{equation}}
\argument{\lref{energy}; the product rule;
 the assumption that for all $\p{\sigma,x,y}\in O$ it holds that
 $f\p{\sigma,x,y}=F\p{\sigma,x,y}+\gamma y+\Lambda\p{\sigma}x$}{
 that for all $\p{\sigma,x,y}\in O$ it holds that
 \begin{equation}\llabel{derivative}
 \begin{aligned}
 J\p{\sigma,x,y}-2\lambda E\p{\sigma,x,y}
 &=-2\p{\gamma+2\lambda}\abs{w\p{x,y}}^2+2\delta\ip{x,w\p{x,y}}\\
 &\quad+2\ip{w\p{x,y},f\p{\sigma,x,y}}+\sum_{i=1}^d\ell_i'\p{\sigma}\p{x_i}^2\dott
 \end{aligned}
 \end{equation}}
\argument{\lref{lower}; Young's inequality}{
 that for all $\sigma\in\oc{-\infty,a}$, $x,y\in\R^d$ it holds that
 \begin{equation}\llabel{cross}
 2\delta\abs x\abs{w\p{x,y}}\le\p{2\delta}^{1/2}E\p{\sigma,x,y}\dott
 \end{equation}}
\argument{\lref{spectral}; \lref{domain}; \lref{derivative}; \lref{lower}; \lref{cross};
 the Cauchy--Schwarz inequality; the fact that $\p{2\delta}^{1/2}<2\p{\kappa-\lambda}$}{
 that there exists $t\in\oc{-\infty,a}$ such that for all
 $\sigma\in\oc{-\infty,t}$, $x,y\in\R^d$ with $E\p{\sigma,x,y}=\exp\p{2\kappa\sigma}$
 it holds that
 \begin{equation}\llabel{boundary}
 J\p{\sigma,x,y}<2\kappa E\p{\sigma,x,y}\dott
 \end{equation}}
In the following for every $j\in\N$ let $s_j=t-j$ and let
$L_j=\set{\p{\sigma,x,y}\in O\colon \p{\sigma\in\br{s_j,t}}\land\p{\p{x,y}\in K_\sigma}}$ \cfload.
\argument{\lref{lower}; the Heine--Borel theorem; the fact that $E$ is continuous}{
 that for all $j\in\N$ it holds that $L_j$ is compact and that
 $\sup_{\p{\sigma,x,y}\in L_j}\p{\abs x+\abs y+\abs{F\p{\sigma,x,y}}}<\infty$\dott}
\argument{\lref{boundary}; the chain rule; the Picard--Lindel\"of theorem;
 the continuation theorem for ordinary \DEs; the axiom of choice;
 the fact that for all $j\in\N$ it holds that $L_j$ is compact;
 the fact that $\forall\,j\in\N\colon E\p{s_j,0,0}<\exp\p{2\kappa s_j}$}{
 that there exist $u_j\in C^2\p{\br{s_j,t},\R^d}$, $j\in\N$, with
 $\forall\,j\in\N\colon u_j\p{s_j}=u_j'\p{s_j}=0$ such that for all $j\in\N$,
 $\sigma\in\br{s_j,t}$ it holds that
 \begin{equation}\llabel{truncated}
 \p{\sigma,u_j\p{\sigma},u_j'\p{\sigma}}\in L_j
 \qquad\text{and}\qquad u_j''\p{\sigma}=F\p{\sigma,u_j\p{\sigma},u_j'\p{\sigma}}\dott
 \end{equation}}
\argument{\lref{truncated}; the fact that for all $k\in\N$ it holds that
 $\sup_{\p{\sigma,x,y}\in L_k}\p{\abs x+\abs y+\abs{F\p{\sigma,x,y}}}<\infty$}{
 that for all $k\in\N$ it holds that
 \begin{equation}\llabel{uniform}
 \sup_{j\in\N,\ j\ge k}\sup_{\sigma\in\br{s_k,t}}
 \p{\abs{u_j\p{\sigma}}+\abs{u_j'\p{\sigma}}+\abs{u_j''\p{\sigma}}}<\infty\dott
 \end{equation}}
\argument{\lref{uniform}; the Arzel\`a--Ascoli theorem; Cantor's diagonal argument;
 the fundamental theorem of calculus}{
 that there exist $z\in C^1\p{\oc{-\infty,t},\R^d}$ and a strictly increasing
 $\psi\colon\N\to\N$ such that for all $k\in\N$ it holds that
 \begin{equation}\llabel{convergence}
 \limsup_{j\to\infty}\sup_{\sigma\in\br{s_k,t}}
 \p{\abs{u_{\psi\p{j}}\p{\sigma}-z\p{\sigma}}+\abs{u_{\psi\p{j}}'\p{\sigma}-z'\p{\sigma}}}=0\dott
 \end{equation}}
\argument{\lref{truncated}; \lref{convergence}; the Heine--Cantor theorem;
 the fundamental theorem of calculus; the assumption that $F\in C^1\p{O,\R^d}$;
 the fact that for all $k\in\N$ it holds that $L_k$ is compact}{
 that for all $k\in\N$, $\sigma\in\br{s_k,t}$ it holds that
 \begin{equation}\llabel{integral}
 \p{\sigma,z\p{\sigma},z'\p{\sigma}}\in L_k\qquad\text{and}\qquad
 z'\p{\sigma}=z'\p{t}-{\textstyle \int_\sigma^t F\p{s,z\p{s},z'\p{s}}\dd s}\dott
 \end{equation}}
\argument{\lref{integral}; \lref{lower}; the fundamental theorem of calculus;
 the fact that $\bigcup_{k=1}^\infty\br{s_k,t}=\oc{-\infty,t}$}{
 \lref{solution}\dott}
\end{aproof}

\begin{athm}{lemma}{lem:frame}
Assume \cref{set:center} \cfload.
Then there exist $\epsilon\in\p{0,\delta}$, $T\in C^3\p{\p{0,\epsilon},\operatorname{GL}_d\p{\R}}$,
$\Lambda=\p{\Lambda_{ij}}_{i,j\in\set{1,2,\dots,d}}\in C^1\p{\p{0,\epsilon},\R^{d\times d}}$
such that
\begin{enumerate}[label=(\roman*)]
\item\llabel{diagonal} it holds for all $r\in\p{0,\epsilon}$ that
$\Lambda\p{r}$ is diagonal, that $M\p{r}H\p{r}T\p{r}=T\p{r}\Lambda\p{r}$, and that
$\Lambda\p{r}=T\p{r}^\top H\p{r}T\p{r}$,
\item\llabel{frame} it holds that
\begin{equation}\llabel{bounded}
 \limsup_{r\to0}\p{\opnorm{T\p{r}}+\opnorm{\p{T\p{r}}^{-1}}}<\infty
 \qquad\text{and}\qquad
 \limsup_{r\to0}\p{\opnorm{\p{\Euler T}\p{r}}+\opnorm{\p{\Euler^2T}\p{r}}}=0,
\end{equation}
and
\item\llabel{eigenvalues} it holds for all $i\in\set{1,2,\dots,d}$ that
\begin{equation}\llabel{bounds}
 \liminf_{r\to0}\Lambda_{ii}\p{r}\ge-\lambda\p{\lambda+\gamma}
 \qquad\text{and}\qquad \limsup_{r\to0}\max\set{0,\p{\Euler\Lambda_{ii}}\p{r}}=0.
\end{equation}
\end{enumerate}
\cfout
\end{athm}

\begin{aproof}
\argument{\itref{lem:center-limits}{field}; the spectral theorem;
 the semialgebraic choice theorem; the assumption that $\mathscr H$ is an \hardy{};
 the fact that $\forall\,r\in\p{0,\delta}\colon H\p{r}^\top=H\p{r}$}{
 that there exist $\epsilon\in\p{0,\delta}$, $O\in C^3\p{\p{0,\epsilon},\operatorname O\p{d}}$,
 $\Lambda\in C^1\p{\p{0,\epsilon},\R^{d\times d}}$ with
 $\br{O},\br{\Lambda}\in\p{\mathscr H}^{d\times d}$ and
 $M|_{\p{0,\epsilon}}\in C^3\p{\p{0,\epsilon},\Sym\p{d}}$ such that for all
 $r\in\p{0,\epsilon}$ it holds that $\Lambda\p{r}$ is diagonal and that
 \begin{equation}\llabel{spectral}
 O\p{r}^\top\p{M\p{r}}^{1/2}H\p{r}\p{M\p{r}}^{1/2}O\p{r}=\Lambda\p{r}\dott
 \end{equation}}
In the following let $T\colon\p{0,\epsilon}\to\operatorname{GL}_d\p{\R}$ satisfy
for all $r\in\p{0,\epsilon}$ that $T\p{r}=\p{M\p{r}}^{1/2}O\p{r}$ \cfload.
\argument{\lref{spectral}; the fact that
 $\forall\,r\in\p{0,\epsilon}\colon T\p{r}T\p{r}^\top=M\p{r}$}{\lref{diagonal}\dott}
\argument{\itref{lem:center-limits}{field}; the fact that $\br{O}\in\p{\mathscr H}^{d\times d}$;
 the fact that $\p{\Sym\p{d}\ni Z\mapsto Z^{1/2}\in\Sym\p{d}}$ is analytic and \sdef{}}{
 that $T\in C^3\p{\p{0,\epsilon},\operatorname{GL}_d\p{\R}}$ and
 $\br{T}\in\p{\mathscr H}^{d\times d}$\dott}
\argument{\cref{lem:center-limits.small};
 the fact that $\forall\,r\in\p{0,\epsilon}\colon T\p{r}^\top T\p{r}=O\p{r}^\top M\p{r}O\p{r}$;
 the fact that $\forall\,r\in\p{0,\epsilon}\colon O\p{r}^\top O\p{r}=\mathbb I_d$}{
 that
 \begin{equation}\llabel{gram}
 \limsup_{r\to0}\opnorm{T\p{r}^\top T\p{r}-\p{2\mu}^{-1}\mathbb I_d}=0\dott
 \end{equation}}
\argument{\lref{gram}; \itref{lem:hardy}{bounded}; the fact that
 $\br{T}\in\p{\mathscr H}^{d\times d}$; the fact that $\mu>0$}{\lref{bounded}\dott}
\argument{\lref{diagonal}; \cref{set:center.center}; \lref{gram}}{
 that for all $i\in\set{1,2,\dots,d}$ it holds that
 $\liminf_{r\to0}\Lambda_{ii}\p{r}\ge-\lambda\p{\lambda+\gamma}$\dott}
\argument{\itref{lem:hardy}{lower}; the fact that $\br{\Lambda}\in\p{\mathscr H}^{d\times d}$;
 the fact that for all $i\in\set{1,2,\dots,d}$ it holds that
 $\liminf_{r\to0}\Lambda_{ii}\p{r}\ge-\lambda\p{\lambda+\gamma}$}{
 \lref{eigenvalues}\dott}
\end{aproof}

\begin{athm}{proposition}{prop:pbm-angular}
Assume \cref{set:center} \cfload.
Then there exist $R\in\p{0,\delta}$, $u\in C^2\p{\p{0,R},\R^d}$ such that
\begin{enumerate}[label=(\roman*)]
\item\llabel{equation} it holds that $\residual_{k,p,P}\br{u}=0$,
\item\llabel{precision} it holds that
$\limsup_{r\to0}r^{-\kappa}\p{\abs{u\p{r}-c\p{r}}+\abs{\p{\Euler u}\p{r}-v\p{r}}}<\infty$,
and
\item\llabel{limit} it holds that
$\limsup_{r\to0}\p{\abs{u\p{r}}+\abs{\p{\Euler u}\p{r}}+\abs{P\p{r,u\p{r}}+\mu}}=0$.
\end{enumerate}
\cfout
\end{athm}

\begin{aproof}
\argument{\cref{lem:frame}}{
 that there exist $\epsilon\in\p{0,\delta}$,
 $\Lambda\in C^1\p{\p{0,\epsilon},\R^{d\times d}}$,
 $T\in C^3\p{\p{0,\epsilon},\operatorname{GL}_d\p{\R}}$ with
 \begin{equation}\llabel{derivatives}
 \limsup_{r\to0}\p{\opnorm{T\p{r}}+\opnorm{\p{T\p{r}}^{-1}}}<\infty
 \qquad\text{and}\qquad
 \limsup_{r\to0}\p{\opnorm{\p{\Euler T}\p{r}}+\opnorm{\p{\Euler^2T}\p{r}}}=0
 \end{equation}
 such that for all $r\in\p{0,\epsilon}$, $i\in\set{1,2,\dots,d}$ it holds
 that $\Lambda\p{r}$ is diagonal, that $M\p{r}H\p{r}T\p{r}=T\p{r}\Lambda\p{r}$,
 that $\liminf_{s\to0}\Lambda_{ii}\p{s}\ge-\lambda\p{\lambda+\gamma}$,
 and that $\limsup_{s\to0}\max\set{0,\p{\Euler\Lambda_{ii}}\p{s}}=0$\dott}
In the following let $I=\p{-\infty,\log\epsilon}$, for every $\sigma\in I$
let $\varrho_\sigma=\exp\p{\sigma}$, let $\xi_\sigma\colon\R^d\to\R^d$ satisfy
for all $x\in\R^d$ that $\xi_\sigma\p{x}=T\p{\varrho_\sigma}x$, and let
$\omega_\sigma\colon\R^d\times\R^d\to\R^d$ satisfy for all $x,y\in\R^d$
that $\omega_\sigma\p{x,y}=\p{\Euler T}\p{\varrho_\sigma}x+T\p{\varrho_\sigma}y$,
let $Z\colon I\times\R^d\times\R^d\to\mathcal V$ satisfy for all
$\p{\sigma,x,y}\in I\times\R^d\times\R^d$ that
$Z\p{\sigma,x,y}=X\p{\varrho_\sigma}+\p{0,\xi_\sigma\p{x},\omega_\sigma\p{x,y}}$,
let $O=Z^{-1}\p{D_P}$, let $F\colon O\to\R^d$ satisfy for all
$q=\p{\sigma,x,y}\in O$ that
\begin{equation}\llabel{force}
 T\p{\varrho_\sigma}F\p{q}=\mathscr B_{P,G}\p{Z\p{q}}
 -\p{\Euler v}\p{\varrho_\sigma}-\p{\Euler^2T}\p{\varrho_\sigma}x-2\p{\Euler T}\p{\varrho_\sigma}y,
\end{equation}
and for every $\beta\in\p{0,\infty}$, $\sigma\in I$ let
$K_{\beta,\sigma}=\set{\p{x,y}\in\R^d\times\R^d\colon
 \abs x+\abs y\le\beta\p{\varrho_\sigma}^\kappa}$ \cfload.
\argument{\lref{force}; \cref{set:normal-flow.acceleration};
 the fact that $T\in C^3\p{\p{0,\epsilon},\operatorname{GL}_d\p{\R}}$;
 the assumption that $c\in C^3\p{\p{0,\delta},\R^d}$;
 the assumption that $P$ is twice continuously differentiable}{
 that $O$ is open and that $F\in C^1\p{O,\R^d}$\dott}
\argument{\lref{derivatives}; \itref{lem:pbm-mass}{domain};
 the triangle inequality}{
 that for all $\beta\in\p{0,\infty}$ there exist $s\in I$, $w\in\p{0,\infty}$
 such that for all $\sigma\in\oc{-\infty,s}$, $\p{x,y}\in K_{\beta,\sigma}$
 it holds that
 \begin{equation}\llabel{domain}
 \p{\sigma,x,y}\in O\qquad\text{and}\qquad
 \abs{\xi_\sigma\p{x}}+\abs{\omega_\sigma\p{x,y}}\le w\p{\varrho_\sigma}^\kappa\dott
 \end{equation}}
\argument{\lref{force}; the fact that
 $\forall\,r\in\p{0,\epsilon}\colon M\p{r}H\p{r}T\p{r}=T\p{r}\Lambda\p{r}$}{
 that for all $q=\p{\sigma,x,y}\in O$ it holds that
 \begin{equation}\llabel{transport}
 \begin{aligned}
 T\p{\varrho_\sigma}\p{F\p{q}+\gamma y+\Lambda\p{\varrho_\sigma}x}
 &=\mathscr B_{P,G}\p{Z\p{q}}-\p{\Euler v}\p{\varrho_\sigma}+\gamma\omega_\sigma\p{x,y}
   +M\p{\varrho_\sigma}H\p{\varrho_\sigma}\xi_\sigma\p{x}\\
 &\quad-\p{\p{\Euler^2T}\p{\varrho_\sigma}+\gamma\p{\Euler T}\p{\varrho_\sigma}}x-2\p{\Euler T}\p{\varrho_\sigma}y\dott
 \end{aligned}
 \end{equation}}
\argument{\lref{transport}; \lref{domain}; \cref{lem:pbm-mass.tube};
 \lref{derivatives}; the triangle inequality}{
 that for all $\beta\in\p{0,\infty}$ it holds that
 \begin{equation}\llabel{small}
 \textstyle \limsup_{\sigma\to-\infty}\p{\varrho_\sigma}^{-\kappa}
 \p[\big]{\sup_{\p{x,y}\in K_{\beta,\sigma}}
 \abs{F\p{\sigma,x,y}+\gamma y+\Lambda\p{\varrho_\sigma}x}}=0\dott
 \end{equation}}
\argument{\lref{domain}; \lref{small}; \cref{lem:frame.bounds};
 the chain rule; \cref{lem:pbm-tube}; the fact that $F\in C^1\p{O,\R^d}$;
 the fact that for all $r\in\p{0,\epsilon}$ it holds that $\Lambda\p{r}$ is diagonal;
 the fact that $\forall\,\sigma\in I\colon\p{\Lambda\circ\exp}'\p{\sigma}=\p{\Euler\Lambda}\p{\varrho_\sigma}$}{
 that there exist $t\in I$, $\beta\in\p{0,\infty}$, $z\in C^2\p{\oc{-\infty,t},\R^d}$
 such that for all $\sigma\in\oc{-\infty,t}$ it holds that
 \begin{equation}\llabel{system}
 \p{z\p{\sigma},z'\p{\sigma}}\in K_{\beta,\sigma}\qquad\text{and}\qquad
 z''\p{\sigma}=F\p{\sigma,z\p{\sigma},z'\p{\sigma}}\dott
 \end{equation}}
In the following let $R=\exp\p{t}$ and let $u\colon\p{0,R}\to\R^d$ satisfy
for all $r\in\p{0,R}$ that $u\p{r}=c\p{r}+T\p{r}z\p{\log r}$ \cfload.
\argument{\lref{force}; \lref{system}; the product rule; the chain rule}{
 that for all $\sigma\in\p{-\infty,t}$ it holds that
 \begin{equation}\llabel{back}
 \p{\varrho_\sigma,u\p{\varrho_\sigma},\p{\Euler u}\p{\varrho_\sigma}}=Z\p{\sigma,z\p{\sigma},z'\p{\sigma}}
 \qquad\text{and}\qquad
 \p{\Euler^2u}\p{\varrho_\sigma}=\mathscr B_{P,G}\p{Z\p{\sigma,z\p{\sigma},z'\p{\sigma}}}\dott
 \end{equation}}
\argument{\lref{back}; \cref{lem:normal-equation.equation};
 the fact that $Z\p{O}\subseteq D_P$; the fact that $u\in C^2\p{\p{0,R},\R^d}$}{
 \lref{equation}\dott}
\argument{\lref{back}; \lref{domain}; \lref{system}; the fact that
 $\exp\p{\p{-\infty,t}}=\p{0,R}$}{\lref{precision}\dott}
\argument{\lref{precision}; \itref{lem:pbm-mass}{potential};
 \cref{lem:center-limits.small}; the fact that $\limsup_{r\to0}\abs{c\p{r}}=0$}{
 \lref{limit}\dott}
\end{aproof}

\begin{athm}{theorem}{th:pbm-direction}
Assume \cref{set:model} \cfload.
Then there exists $q\in C^2\p{\oc{-\infty,0},\Omega}$ such that $q$ is a
\escape{} for $\p{g,U,o,Le_1}$ \cfout.
\end{athm}

\begin{aproof}
\argument{\cref{prop:model-center}; \cref{lem:normal-equation.inverse};
 \cref{prop:pbm-angular}; the fact that $\mu>0$}{
 that there exist $\epsilon\in\p{0,a}$, $u\in C^2\p{\p{0,\epsilon},\R^d}$ such that
 \begin{equation}\llabel{angular}
 \residual_{k,p,P}\br{u}=0\qquad\text{and}\qquad
 \limsup_{r\to0}\p{\abs{u\p{r}}+\abs{\p{\Euler u}\p{r}}+\abs{P\p{r,u\p{r}}+\mu}}=0\dott
 \end{equation}}
In the following let $V=\set{x\in\R^n\colon\abs x<\epsilon}$,
let $\psi=\Phi|_V$, let $h=k|_V$, and let $W=U\circ\psi-U\p{o}$ \cfload.
\argument{\cref{lem:normal-jets.gauss}; the chain rule;
 the assumption that $a$ is a \normalrad{} for $\p{g,o}$}{
 that $\psi$ is a diffeomorphism onto an open neighborhood of $o$,
 that $\psi'\p{0}=L$, that $h=\pull{\psi}g$, and that $h\p{0}=\mathbb I_n$\dott}
\argument{\cref{lem:change.invariance}; \cref{lem:pbm-depth.asymptotic};
 \itref{lem:pbm-depth}{affine}; \cref{set:normalization.depth};
 the assumption that $L^\top g\p{o}L=\mathbb I_n$;
 the fact that $\mu=\alpha\p{L}$}{
 that $\limsup_{s\to0}\abs{s^{-p}\depth_{h,W,0}\p{s}-\mu}=0$\dott}
\argument{\lref{angular}; \cref{set:model.potential}; \cref{lem:recovery};
 the fact that $h\p{0}=\mathbb I_n$; the fact that $W\p{0}=0$;
 the fact that $\limsup_{s\to0}\abs{s^{-p}\depth_{h,W,0}\p{s}-\mu}=0$}{
 that there exists $y\in C^2\p{\oc{-\infty,0},V}$ such that $y$ is a \escape{}
 for $\p{h,W,0,e_1}$\dott}
\argument{\itref{lem:change}{motion}; the fact that $\psi'\p{0}=L$;
 the fact that $y$ is a \escape{} for $\p{h,W,0,e_1}$}{
 that there exists $q\in C^2\p{\oc{-\infty,0},\Omega}$ such that $q$ is a
 \escape{} for $\p{g,U,o,Le_1}$\dott}
\end{aproof}

\begin{athm}{example}{ex:multiplier}
Let $J\in\R^{3\times3}$ satisfy $J^\top=-J$ and $Je_1=e_2+e_3$,
let $g\colon\R^3\to\Sym\p{3}$ satisfy for all $x\in\R^3$ that
$g\p{x}=\mathbb I_3+\p{Jx}\p{Jx}^\top$, let $U\colon\R^3\to\R$ satisfy for all
$x\in\R^3$ that $U\p{x}=-\p{x_1}^6+\p{x_2}^2+2\p{x_3}^2$,
let $\theta=\p{\theta_1,\theta_2,\theta_3}=\stereo_2$,
let $P\colon\p{0,\infty}\times\R^2\to\R$ satisfy for all
$r\in\p{0,\infty}$, $u\in\R^2$ that $P\p{r,u}=r^{-6}U\p{r\theta\p{u}}$,
and for every $r\in\p{0,\infty}$ let
$G_r=\theta'\p{0}^\top g\p{re_1}\theta'\p{0}$, let $M_r=\tfrac12\p{G_r}^{-1}$,
and let $H_r=\p{\Hess_u P}\p{r,0}$ \cfload.
Then
\begin{enumerate}[label=(\roman*)]
\item\llabel{normal} it holds for all $x\in\R^3$ that $\exp_0^g\p{x}=x$,
\item\llabel{center} it holds for all $r\in\p{0,\infty}$ that $P\p{r,0}=\min_{u\in\R^2}P\p{r,u}=-1$ and
$P_u\p{r,0}=0$,
\item\llabel{coefficients} it holds for all $r\in\p{0,\infty}$ that
\begin{equation}\llabel{matrices}
 G_r=\mathbb I_2+r^2\p*{\begin{matrix}1&1\\1&1\end{matrix}}
 \qquad\text{and}\qquad H_r=6\mathbb I_2+2r^{-4}\diag\p{1,2},
\end{equation}
and
\item\llabel{error} it holds that
\begin{equation}\llabel{order}
 \limsup_{r\to0}\abs{r^{-2}\opnorm{M_r-\tfrac12\mathbb I_2}-1}=0
 \qquad\text{and}\qquad
 \limsup_{r\to0}\abs{r^2\opnorm{\p{M_r-\tfrac12\mathbb I_2}H_r}-10^{1/2}}=0.
\end{equation}
\end{enumerate}
\cfout
\end{athm}

\begin{aproof}
\argument{the assumption that $J^\top=-J$; the product rule}{
 that for all $x\in\R^3$, $t\in\R$ it holds that
 $g\p{tx}x=x$ and $\Christ^g\p{tx,x,x}=0$\dott}
\argument{the geodesic equation; the Picard--Lindel\"of theorem;
 the fact that $\forall\,x\in\R^3,\ t\in\R\colon\Christ^g\p{tx,x,x}=0$}{
 \lref{normal}\dott}
\argument{the assumption that $Je_1=e_2+e_3$; the chain rule;
 the fact that $\theta\p{0}=e_1$; the fact that $\theta'\p{0}=\p{e_2,e_3}$;
 the fact that $\p{\Hess\theta_1}\p{0}=-\mathbb I_2$;
 the fact that $\forall\,x\in\R^3\colon U\p{x}\ge-\abs x^6$;
 the fact that $\forall\,u\in\R^2\colon\abs{\theta\p{u}}=1$}{\lref{center,coefficients}\dott}
\argument{\lref{matrices}; the Sherman--Morrison formula}{
 that for all $r\in\p{0,\infty}$ it holds that
 \begin{equation}\llabel{difference}
 M_r-\tfrac12\mathbb I_2=-\frac{r^2}{2\p{1+2r^2}}
 \p*{\begin{matrix}1&1\\1&1\end{matrix}}\dott
 \end{equation}}
\argument{\lref{difference}; \lref{matrices};
 the fact that $\forall\,x,y\in\R^2\colon\opnorm{xy^\top}=\abs x\abs y$}{
 \lref{order}\dott}
\end{aproof}

\begin{athm}{corollary}{cor:pbm-explicit}
Assume \cref{set:lower}, let $V\subseteq\Omega$ be an open ball about $o$,
assume $U|_V\in C^2\p{V,\R}$, let $p\in\co{2,\infty}$, $\mu\in\p{0,\infty}$,
$\eta\in\oc{0,1}$ satisfy
\begin{equation}\llabel{data}
 \limsup_{r\to0}\abs{r^{-p}\p{U\p{o}-\min_{x\in V,\ \abs{x-o}=r}U\p{x}}-\mu}=0
\end{equation}
\begin{equation}\llabel{smoothness}
 \text{and}\qquad \sup_{x,y\in V,\ x\ne y}
 \abs{x-y}^{-\eta}\opnorm{\p{\Hess U}\p{x}-\p{\Hess U}\p{y}}<\infty,
\end{equation}
let $b=p-2$, let $\tau\in\R$, $m\in\N$ satisfy
$\tau>\max\set{1,b/\eta}$ and $m>b+\tau+1$, and let
$g\in C^{m+2}\p{\Omega,\Sym\p{n}}$ \cfload.
Then
\begin{enumerate}[label=(\roman*)]
\item\llabel{escape} for all $e\in\R^n$ with the property that $e$ is
an \admissible{} for $\p{g,U,o}$ there exists $q\in C^2\p{\oc{-\infty,0},\Omega}$
such that $q$ is a \escape{} for $\p{g,U,o,e}$,
\item\llabel{unstable} it holds that $\p{o,0}$ is not a \stabeq{} of $\Newt_{g,U}$,
and
\item\llabel{jet} it holds for all $\widetilde g\in C^{m+2}\p{\Omega,\Sym\p{n}}$
with $\jet_o^{m-1}\widetilde g=\jet_o^{m-1}g$ that
\begin{equation}\llabel{fixed}
 \jet_0^m\exp_o^{\widetilde g}=\jet_0^m\exp_o^g
 \qquad\text{and}\qquad
 \jet_0^{m-1}\p{\pull{\p{\exp_o^{\widetilde g}}}\widetilde g}
 =\jet_0^{m-1}\p{\pull{\p{\exp_o^g}}g}.
\end{equation}
\end{enumerate}
\cfout
\end{athm}

\begin{aproof}
Throughout this proof let $\mathfrak L=\operatorname{GL}_n\p{\R}$,
let $\mathscr D\subseteq V$ be an open ball about $o$ with
$\operatorname{Graph}\p{U|_{\mathscr D}}\in\mathcal S_{n+1}$, and let
$\mathcal E=\set{e\in\R^n\colon e\text{ is an \admissible{} for }\p{g,U,o}}$ \cfload.
\argument{\lref{data,smoothness}; \itref{lem:pbm-depth}{power,affine};
 the fact that $U|_{\mathscr D}$ is \sdef{};
 the fact that for all $s,t\in\R$ with $s<t$ it holds that
 $\limsup_{r\searrow0}r^{t-s}=0$}{
 that $\p{\p{0,\infty}\ni r\mapsto r^p\in\R}$ is \sdef{} and that
 there exists an \sdef{} $\alpha\colon\mathfrak L\to\p{0,\infty}$ with
 $\alpha\p{\mathbb I_n}=\mu$ such that for all $L\in\mathfrak L$ it holds that
 \begin{equation}\llabel{exponent}
 \limsup_{r\to0}
 \abs{r^{-p}\p{U\p{o}-\min_{x\in\R^n,\ \abs x=r}U\p{o+Lx}}-\alpha\p{L}}=0\dott
 \end{equation}}
We claim that for all $e\in\mathcal E$ it holds that
\begin{equation}\llabel{directions}
 \set{q\in C^2\p{\oc{-\infty,0},\Omega}\colon
 q\text{ is a \escape{} for }\p{g,U,o,e}}\ne\varnothing\ifnocf.
\end{equation}
\cfload[.]
To prove \lref{directions}, we distinguish between the case $n=1$ and the case $n\ge2$.
\argument{the assumption that $n\in\N$}{that $\p{n=1}\lor\p{n\ge2}$\dott}
We first prove \lref{directions} in the case $n=1$.
\argument{\cref{lem:line}; the assumption that $n=1$;
 the fact that $g\in C^2\p{\Omega,\Sym\p{1}}$}{\lref{directions}\dott}
This proves \lref{directions} in the case $n=1$.
Finally, we prove \lref{directions} in the case $n\ge2$.
In the following let $d=n-1$, let $\theta=\stereo_d$, let
$\mathcal B=\set{u\in\R^d\colon\abs u\le1/4}$, and let $e\in\mathcal E$ \cfload.
\argument{\lref{exponent}; \itref{lem:normalized-family}{choice};
 the fact that $U|_{\mathscr D}$ is \sdef{}; the assumption that $e\in\mathcal E$}{
 that there exists $L\in\mathfrak L$ with
 $L^\top g\p{o}L=\mathbb I_n$ and $Le_1=e$ such that
 \begin{equation}\llabel{direction}
 \textstyle \limsup_{r\searrow0}\abs{1+\min_{u\in\mathcal B}
 \p{\frac{U\p{o+rL\theta\p{u}}-U\p{o}}{\alpha\p{L}r^p}+\abs u^2}}=0\dott
 \end{equation}}
\argument{\lref{direction}; \lref{exponent}; \lref{data,smoothness};
 \itref{lem:normal-jets}{regularity}; \cref{th:pbm-direction};
 the fact that $m\ge3$; the fact that $\mathscr D$ is open;
 the fact that $L^\top g\p{o}L=\mathbb I_n$; the fact that $Le_1=e$}{
 \lref{directions}\dott}
This proves \lref{directions} in the case $n\ge2$.
We have thus proved \lref{directions}.
\argument{\lref{directions}; the fact that for all $e\in\mathcal E$ it holds that
 $e$ is an \admissible{} for $\p{g,U,o}$}{\lref{escape}\dott}
\argument{\lref{escape}; \itref{lem:pbm-depth}{existence};
 \cref{lem:instability}}{\lref{unstable}\dott}
In the following let $A=\p{g\p{o}}^{-1/2}$ \cfload.
\argument{\cref{lem:normal-jets.polynomials}; \cref{lem:pullback-jet.polynomial};
 the chain rule; the fact that $A^\top g\p{o}A=\mathbb I_n$;
 the fact that $A\in\mathfrak L$}{\lref{fixed}\dott}
\end{aproof}

\subsubsection*{Acknowledgements}
This work has been partially supported by the National Natural Science Foundation of China (NSFC)
under grant number W2531010 (second author). This work has also been supported by the Ministry of Culture and
Science NRW as part of the Lamarr Fellow Network (third author). We also gratefully acknowledge the Cluster of
Excellence EXC 2044/2-390685587, Mathematics M\"unster: Dynamics-Geometry-Structure funded by the
Deutsche Forschungsgemeinschaft (DFG, German Research Foundation).

\subsubsection*{Formal verification in {\sc Lean}}\label{sec:lean}
We formalized the theorems, propositions, lemmas, corollaries, and examples
in {\sc Lean}~4~\cite{lean4} using Mathlib~\cite{mathlib2020}.
The code is at
\url{https://github.com/formalmaths/lagrange-dirichlet-converse}.
The \href{https://github.com/formalmaths/lagrange-dirichlet-converse/blob/v1.0.0/lean/README.md}{{\sc Lean} project guide}
explains how to check the proofs. The
\href{https://github.com/formalmaths/lagrange-dirichlet-converse/blob/v1.0.0/lean/PaperIndex.md}{paper-to-\textsc{Lean} index}
links each numbered item to the corresponding declarations in release \texttt{v1.0.0}.

In the namespace \texttt{LagrangeDirichlet}, the formalizations of
\Cref{th:pb-euclidean-classification}, \Cref{th:pb-phase-classification}, and
\Cref{cor:analytic-lagrange-dirichlet} are
\href{https://github.com/formalmaths/lagrange-dirichlet-converse/blob/v1.0.0/lean/LagrangeDirichlet/ClassificationStatements.lean\#L79}{\texttt{euclidean\_phase\_classification\_local}},
\href{https://github.com/formalmaths/lagrange-dirichlet-converse/blob/v1.0.0/lean/LagrangeDirichlet/ClassificationStatements.lean\#L61}{\texttt{riemannian\_phase\_classification}}, and
\href{https://github.com/formalmaths/lagrange-dirichlet-converse/blob/v1.0.0/lean/LagrangeDirichlet/RestrictedAnalytic/Main.lean\#L141}{\texttt{RestrictedAnalytic.analytic\_corollary}},
respectively.
An automated audit checks that the proof
library uses no axioms other than \texttt{propext}, \texttt{Classical.choice},
and \texttt{Quot.sound}.

\subsubsection*{Use of large language models}
OpenAI's GPT-5.6 Sol, GPT-6 Astra/Sol, and GPT-6.1 Astra (Codex/ChatGPT)
were used extensively in the development of the mathematical arguments and
the preparation of this manuscript. The accompanying Lean formalization
was prepared by OpenAI's GPT-6.3 Astra (Codex). The authors take full
responsibility for all sentences, statements, and arguments in this article.

\clearpage
\phantomsection
\addcontentsline{toc}{section}{References}
\bibliographystyle{amsplain}
\bibliography{lagrange-dirichlet-converse}

\end{document}